\documentclass[10pt,letterpaper]{amsart}
\numberwithin{equation}{section}
\numberwithin{figure}{section}

\usepackage{amssymb}
\usepackage{mathtools}
\usepackage[headings]{fullpage}
\usepackage{amsmath}
\usepackage{mathrsfs}
\usepackage[dvipsnames]{xcolor}
\usepackage{tikz-cd}
\usepackage[numbers,square]{natbib}
\usepackage{hyperref}
\hypersetup{
    bookmarksopen=true,
    bookmarksopenlevel=1,
    bookmarksdepth=3,
    colorlinks=true,
    linkcolor=blue,
    urlcolor=red,
    citecolor=Green,
    pdftitle={The Weight of Three Flags},
    pdfauthor={Reuven Hodges, Hanzhang Yin}
    }
\providecommand{\doi}[1]{\href{https://doi.org/#1}{doi:\nolinkurl{#1}}}
\usepackage{enumitem}
\makeatletter
\def\theenumi{\@alph\c@enumi}

\renewcommand{\part}{\@startsection{part}{0}{\z@}%
  {1.2\linespacing\@plus.5\linespacing}{.6\linespacing}%
  {\normalfont\large\bfseries\centering\let\@secnumfont\bfseries}}
\renewcommand{\subsubsection}{\@startsection{subsubsection}{3}{\z@}
  {-.65\linespacing\@plus.25\linespacing}{-.5em}
  {\normalfont\bfseries\let\@secnumfont\bfseries}}
\makeatother

\theoremstyle{plain}
\newtheorem{theorem}[equation]{Theorem}
\newtheorem{lemma}[equation]{Lemma}
\newtheorem{proposition}[equation]{Proposition}
\newtheorem{corollary}[equation]{Corollary}
\newtheorem{maintheorem}[equation]{Theorem}
\theoremstyle{definition}
\newtheorem{definition}[equation]{Definition}
\newtheorem{construction}[equation]{Construction}
\newtheorem{example}[equation]{Example}
\newtheorem{remark}[equation]{Remark}

\AddToHook{env/example/begin}{\pushQED{\qed}}
\AddToHook{env/example/end}{\popQED}
\AddToHook{env/construction/begin}{\pushQED{\qed}}
\AddToHook{env/construction/end}{\popQED}
\AddToHook{env/remark/begin}{\pushQED{\qed}}
\AddToHook{env/remark/end}{\popQED}

\usepackage[T1]{fontenc}
\usepackage{lmodern}
\newcommand{\Fl}{\operatorname{Fl}}
\newcommand{\Inc}{\mathsf{Inc}}
\newcommand{\hatInc}{\mathsf{I}\widehat{\mathsf{nc}}}
\newcommand{\cP}{\#\mathrm P}
\newcommand{\ProblemName}[1]{\textnormal{\textsc{#1}}}
\newcommand{\Schubert}{\ProblemName{Schubert}}
\DeclareMathOperator{\diag}{diag}
\DeclareMathOperator{\rank}{rank}
\DeclareMathOperator{\tr}{tr}
\DeclareMathOperator{\Mat}{Mat}
\DeclareMathOperator{\Sol}{Sol}
\DeclareMathOperator{\Par}{Par}
\DeclareMathOperator{\Lab}{Lab}
\DeclareMathOperator{\Res}{Res}

\DeclareMathOperator{\Span}{span}

\DeclareMathOperator{\ord}{ord}
\DeclareMathOperator{\orddet}{orddet}

\newcommand{\Q}{\mathbb Q}
\newcommand{\R}{\mathbb R}
\newcommand{\F}{\mathbb F}

\newcommand{\id}{\mathrm{id}}
\newcommand{\Id}{\mathrm{Id}}
\newcommand{\Mk}{\Inc^{\#}}
\newcommand{\Fk}{F_\bullet}
\newcommand{\Gk}{G_\bullet}
\newcommand{\Hk}{H_\bullet}
\newcommand{\Ek}{E_\bullet}

\newcommand{\X}{\mathsf X}
\newcommand{\Y}{\mathsf Y}

\title[The Weight of Three Flags]{The Weight of Three Flags}

\author{Reuven Hodges}
\address{Department of Mathematics, University of Kansas, Lawrence, KS, 66045, USA}
\email{rmhodges@ku.edu}
\author{Hanzhang Yin}
\address{Department of Mathematics, University of Kansas, Lawrence, KS, 66045, USA}
\email{hanyin@ku.edu}

\date{}
\begin{document}

\begin{abstract}
We prove that $\Schubert$, the problem of computing type~A Schubert structure constants, belongs to $\cP$. Together with known hardness results, this establishes that $\Schubert$ is $\cP$-complete. Our proof rests on a new counting rule arising from the Marsh--Rietsch parametrization of Deodhar components in open Richardson varieties. This rule expresses each Schubert structure constant as a sum of weights indexed by combinatorial objects we call \emph{consistent labels}. The same labels are consistent in every characteristic, and the weight of each label counts the distinct solutions of the generic Schubert problem that carry it. Each weight is both the absolute value of the determinant of an integer matrix and a ramification index in the field extension generated by the Deodhar parameters of such a solution. A tensor rank argument shows that every solution carries a unique label. Because this argument holds over valued division rings, it also allows us to use noncommuting matrices to test consistency in deterministic polynomial time. We also prove Sottile's transversality conjecture in type~A. More generally, in arbitrary characteristic, Schubert cells in general position on any complete or partial flag variety of type~A meet transversely at every point of their intersection, in every expected dimension.
\end{abstract}
\maketitle

\makeatletter
\def\toclevel@section{0}
\def\toclevel@subsection{1}
\makeatother
\section{Introduction}\label{sec:introduction}

In complex projective three-space, exactly two lines meet four given lines in general position. Schubert's method of accounting for the number two is particularly beautiful. Move the first two lines until they intersect, and do the same with the remaining two, keeping the configuration otherwise general. Each pair now determines a point and a plane. A line drawn through the two points gives one solution, while the line of intersection of the two planes gives the other~\cite[\S1]{KL72}.

Neither construction makes sense for the four lines we started with. What we carry back to general position is the number two. This \emph{principle of conservation of number} lay at the heart of Hermann Schubert's \emph{Kalk\"ul der abz\"ahlenden Geometrie}, published in 1879~\cite{S79}. In 1900 Hilbert devoted the fifteenth of his problems to the foundations of Schubert's calculus. He asked for a rigorous justification of the numbers Schubert had obtained and a precise account of the limits of the method~\cite[Problem~15]{H02}. In modern terms, the lines meeting a given line form a Schubert variety in the Grassmannian. As the given line moves, the cohomology class of this variety stays fixed. The product of the four classes has degree two~\cite[\S4]{KL72}.

The subsequent history of Schubert calculus presents a striking parallel. On Grassmannians, the Littlewood--Richardson rule counts tableaux in place of points of intersection~\cite{LR34,BKT04}. The search for an analogous rule for complete flag varieties, posed explicitly by Stanley~\cite[Problem~11]{S00}, has become one of the guiding problems of algebraic combinatorics. Yet, just as Schubert could put conservation of number to work long before its precise scope was understood, one can state and prove the Littlewood--Richardson rule without ever defining the term \emph{combinatorial rule}. To say what would constitute a solution to Stanley's problem, and especially to entertain the possibility of proving that no such rule exists, one needs a definition.

Such a definition came from the theory of computation. In 1979, exactly a century after Schubert's \emph{Kalk\"ul} appeared, Valiant introduced the counting class $\cP$~\cite{V79}. Following Pak~\cite[\S3.1]{P24}, we take membership in $\cP$ as one precise formulation of what it means for a function to admit a combinatorial interpretation. On each input, the function must count binary strings of polynomial length that pass a polynomial-time test.

For Schubert structure constants, we have known all along what to count. Given three general reference flags, we count the flags satisfying prescribed incidence conditions with respect to each of them. The difficulty lies in passing from these geometric objects to discrete objects whose validity can be checked efficiently. In this paper, we accomplish this by returning to one of the central ideas of Schubert's calculus, the freedom to choose the configuration in which we count.

\subsection{The counting problem}\label{subsec:counting-problem}
Let $S_n$ be the symmetric group on $n$ letters and $\Fl(n)$ the variety of complete flags in $\mathbb C^n$. For $a\in S_n$, write $\ell(a)$ for its number of inversions and $\sigma_a$ for the Schubert class of complex codimension $\ell(a)$ represented by the opposite Schubert variety indexed by $a$. The classes $\sigma_a$ form a $\mathbb Z$-basis of $H^*(\Fl(n),\mathbb Z)$. The \emph{Schubert structure constants} are defined by
\[
  \sigma_u\sigma_v=\sum_{w\in S_n}c^w_{u,v}\,\sigma_w.
\]
Equivalently, $c^w_{u,v}$ is the coefficient of the Schubert polynomial $\mathfrak S_w$ in the expansion of $\mathfrak S_u\mathfrak S_v$ in the Schubert basis indexed by all finite permutations~\cite{LS82}, \cite[Corollaries~6.1 and~12.3(2)]{PS09}. A triple $(u,v;w)$ is \emph{balanced} if $\ell(u)+\ell(v)=\ell(w)$. The coefficient is zero unless the triple is balanced.

Given a permutation triple $\mathbf w=(u,v;w)$ in explicit one-line notation, $\Schubert$ returns $c^w_{u,v}$ in binary. We work in the binary Turing model and write $|\mathbf w|$ for the bit length of the encoding specified in Section~\ref{subsec:verifier}. A function belongs to $\cP$ if its value on each input $x$ is the number of strings $\eta\in\{0,1\}^{p_{\mathrm{wit}}(|x|)}$ for which $V(x,\eta)=1$, for a fixed polynomial $p_{\mathrm{wit}}$ and a deterministic polynomial-time predicate $V$~\cite[\S2.6]{P24}.

Our witnesses are built from combinatorial objects we call \emph{labels}. A label $L=(\mathcal P,\mathcal E)$ records a set partition $\mathcal P$ of the $N=\binom{n+1}{2}$ lower triangular positions of an $n\times n$ matrix and a nonsingular $\ell(w)\times\ell(w)$ integer matrix $\mathcal E$. We call $|\det\mathcal E|$ the \emph{weight} of $L$. Our counting rule expresses $c^w_{u,v}$ as the sum of the weights of certain labels, which we call \emph{consistent labels}. As we explain in Section~\ref{subsec:weight-formula}, the set of consistent labels depends on a choice of basis of $\Q^N$. For the following theorem, we use the basis given in~\eqref{eq:weights}.

\begin{maintheorem}\label{thm:main}
$\Schubert$ belongs to $\cP$. More precisely, there is a deterministic polynomial-time verifier $V$ with the following property. Let $\mathbf w=(u,v;w)\in S_n^3$ be a balanced triple with $u\le w$ and $v\le w$ in Bruhat order. Then the accepting witnesses of $V$ on input $\mathbf w$ are precisely the binary encodings of the pairs
\[
 (L,j),\qquad L=(\mathcal P,\mathcal E)\text{ a consistent label for }\mathbf w,
 \qquad j\in\{1,\ldots,|\det\mathcal E|\}.
\]
For all other inputs, $V$ accepts no witnesses.
\end{maintheorem}

We specify the encodings of inputs and witnesses in Section~\ref{subsec:verifier}. Each witness requires $O(n^4\log(n+1))$ bits before padding. In Appendix~\ref{app:rank-seven} we work out the counting rule for a triple in $S_7$.

A \emph{polynomial-time Turing reduction} from $f$ to $g$ computes $f$ in deterministic polynomial time with an oracle for $g$. Queries may depend on earlier answers. A \emph{polynomial-time metric reduction} computes a single query to $g$ in deterministic polynomial time and recovers $f(x)$ from $x$ and the answer in deterministic polynomial time. In a \emph{parsimonious reduction}, the answer to this single query must equal $f(x)$.

Liu and Meng~\cite[Corollary~C.3]{LM26margins} and Panova~\cite[Theorem~6.2]{P26} independently proved that computing Littlewood--Richardson coefficients for partitions given in unary is $\cP$-complete under polynomial-time Turing reductions. As Panova~\cite[Theorem~7.1]{P26} showed, this implies that $\Schubert$ is $\cP$-hard under polynomial-time Turing reductions, even for Grassmannian permutations with a common descent. Combining this hardness result with Theorem~\ref{thm:main} gives the following corollary.

\begin{corollary}\label{cor:complete}
$\Schubert$ is $\cP$-complete under polynomial-time Turing reductions.
\end{corollary}

In fact, our subsequent reduction from $\#\mathrm{SAT}$ on $3$-CNF formulas to $\Schubert$~\cite[\S1.2, Theorem~1.1]{HY26} shows that Corollary~\ref{cor:complete} holds even under polynomial-time metric reductions. The distinction between metric and parsimonious reductions is important here. Pak and Robichaux~\cite[Theorem~1.1]{PR26b} proved that deciding whether a Schubert structure constant is nonzero belongs to $\mathsf{RP}$. Consequently, a polynomial-time parsimonious reduction from $\#\mathrm{SAT}$ to $\Schubert$ would imply $\mathsf{NP}=\mathsf{RP}$. Given a $3$-CNF formula $\Phi$ on $m$ variables, our metric reduction constructs a Schubert structure constant $c$ such that $\#\mathrm{SAT}(\Phi)$ is the least nonnegative residue of $c$ modulo $2^{m+1}$. Thus, $\Phi$ is unsatisfiable precisely when $2^{m+1}$ divides $c$.

Our proof of Theorem~\ref{thm:main} rests on a geometric interpretation of the weights. We partition the points of a generic Schubert intersection into sets indexed by consistent labels. Two points lie in the same set precisely when their corresponding Deodhar parameters have equal valuations. Although it suffices for Theorem~\ref{thm:main} to work over $\mathbb C$, the same labels occur in every characteristic. The number of points in the set indexed by a label $L$, counted with multiplicity, is precisely the weight of $L$.

In fact, we show that the qualification \emph{counted with multiplicity} is unnecessary.

\subsection{Transversality in arbitrary characteristic}\label{subsec:intro-transversality}
\enlargethispage{-2\baselineskip}
A single line counted twice would account equally well for the degree two in the problem of the four lines. That there are two distinct lines is a further assertion. What guarantees this distinction for general choices of the four lines is transversality.

In characteristic zero, Kleiman's transversality theorem~\cite[Corollary~4(ii)]{Kle74}, applied to Schubert cells, provides this guarantee for Schubert problems on arbitrary flag varieties. In positive characteristic, however, Kleiman's theorem can fail even on a Grassmannian~\cite[Example~9]{Kle74}. Sottile~\cite[Introduction]{Sot03} conjectured that on a flag variety of a reductive group over an algebraically closed field, Schubert varieties in general position nevertheless meet transversely whenever their codimensions sum to the dimension of the ambient flag variety. For Grassmannians, this follows from work of Belkale~\cite[Corollary~9.2]{Bel06} and Vakil~\cite[Theorem~1.5 and Corollary~1.6(a)]{Vak06}.

We prove Sottile's conjecture in type~A. In fact, we establish a stronger transversality result for Schubert cells, without any restriction on the expected dimension of their intersection.

For a field $\Bbbk$, write $\Fl(n)$ for the variety of complete flags in $\Bbbk^n$. Given a complete flag $E_\bullet$ and a permutation $\gamma\in S_n$, we denote by $X_\gamma^\circ(E_\bullet)$ the Schubert cell indexed by $\gamma$ with respect to the reference flag $E_\bullet$, and by $X_\gamma(E_\bullet)$ its closure. Our convention is that $X_\gamma^\circ(E_\bullet)$ has dimension $\ell(\gamma)$. We give precise definitions in Section~\ref{subsec:transversality}.

\begin{theorem}[Transversality of Schubert cells]\label{thm:schubert-transversality}
Let $\Bbbk$ be an algebraically closed field of arbitrary characteristic. Let $r\ge1$ and let $E^1_\bullet,\ldots,E^r_\bullet$ be general complete flags in $\Bbbk^n$. For any permutations $\gamma_1,\ldots,\gamma_r\in S_n$, consider the Schubert cells
\[
 X^\circ_{\gamma_1}(E^1_\bullet),\ldots,X^\circ_{\gamma_r}(E^r_\bullet).
\]
Then the following hold.
\begin{enumerate}[label=\textup{(\roman*)},ref=\roman*]
\item\label{item:transversality-cells} These cells meet transversely at every point of their intersection.
\item\label{item:transversality-closures} If the codimensions of these cells sum to $\dim\Fl(n)$, then
\[
 \bigcap_{a=1}^r X_{\gamma_a}(E^a_\bullet)
 =
 \bigcap_{a=1}^r X^\circ_{\gamma_a}(E^a_\bullet)
\]
as subschemes of $\Fl(n)$, and this common intersection is finite and reduced.
\end{enumerate}
\end{theorem}

For integers $0<d_1<\cdots<d_s<n$, let $\Fl(d_1,\ldots,d_s;n)$ denote the partial flag variety parametrizing chains of subspaces of $\Bbbk^n$ of dimensions $d_1,\ldots,d_s$.

\begin{corollary}\label{cor:partial-flag-transversality}
Both assertions of Theorem~\ref{thm:schubert-transversality} hold for $\Fl(d_1,\ldots,d_s;n)$.
\end{corollary}

\subsection{The weight formula}\label{subsec:weight-formula}
We return to the problem of computing Schubert structure constants. Let $\Bbbk$ be an algebraically closed field of arbitrary characteristic and let $\mathbf w=(u,v;w)$ be a balanced triple. By Theorem~\ref{thm:schubert-transversality}, the corresponding general Schubert intersection consists of $c^w_{u,v}$ distinct points. We describe here the counting rule that arises from this intersection, leaving the details of its construction to Section~\ref{sec:labels}.

By a simultaneous change of coordinates, we may take the first and third reference flags to be the standard flag $\Ek$ and the flag obtained by reversing the standard basis, respectively. We take the second reference flag to be $g\Ek$, where $g$ is a lower triangular matrix whose $N=\binom{n+1}{2}$ entries on and below the diagonal are independent indeterminates over $\Bbbk$. We work over the algebraic closure of the rational function field $\Bbbk(g)$.

Let $\Fk$ be a flag in this intersection. Applying $g^{-1}$ puts the second reference flag in standard position and leaves the third reference flag fixed, since $g$ is lower triangular. Thus $\Fk$ and $\Gk=g^{-1}\Fk$ describe the same intersection point in two different coordinate systems. By Proposition~\ref{prop:flag-pairs}, computing $c^w_{u,v}$ amounts to counting pairs of flags $\Fk,\Gk$, one in each of two specified open Richardson varieties, satisfying
\[
 \Fk=g\Gk.
\]
The same proposition shows that we may assume $u\le w$ and $v\le w$ in Bruhat order, since otherwise $c^w_{u,v}=0$.

Both Richardson varieties lie in the same Schubert cell. In particular, we may obtain $\Fk$ and $\Gk$ from the same coordinate flag, determined by $w$, by applying lower unitriangular matrices $L_F$ and $L_G$, respectively. Thus $\Fk=g\Gk$ precisely when the \emph{incidence equation}
\[
 g=L_FS L_G^{-1}
\]
admits a lower triangular solution $S$ stabilizing this coordinate flag. As we explain in Section~\ref{subsec:incidence-map}, this amounts to requiring that $\ell(w)$ specified entries of $S$ vanish. Consequently, $c^w_{u,v}$ counts precisely the pairs of flags $\Fk,\Gk$ in the two Richardson varieties for which the incidence equation admits a solution with the prescribed pattern of zeros.

For fixed $L_F$ and $L_G$, the map $S\mapsto L_FS L_G^{-1}$ is $K$-linear even when the matrices have entries in a unital associative algebra over a field $K$. We develop the linear algebra of the incidence equation in this generality because it plays a central role in both parts of this paper. We count using its commutative realization and verify using its noncommutative realizations.

Deodhar~\cite{D85} decomposed each open Richardson variety into locally closed subvarieties, called \emph{Deodhar~components}, for which Marsh and Rietsch~\cite[Proposition~5.2]{MR04} gave explicit parametrizations. Proposition~\ref{prop:incidence-count} shows that every pair we count lies in the product of the two open Deodhar~components.

The Marsh--Rietsch parametrizations express $L_F$ and $L_G$ in terms of $\ell(v)$ and $\ell(u)$ nonzero parameters, respectively. Since $\mathbf w$ is balanced, there are $\ell(w)$ parameters in total. We call these the \emph{Deodhar parameters} and denote them by $q=(q_1,\ldots,q_{\ell(w)})$.

We solve the incidence equation for $S$ and impose the prescribed zeros to obtain
\[
 (L_F^{-1}gL_G)_{ij}=0\qquad\text{for each prescribed position }(i,j).
\]
Thus $c^w_{u,v}$ counts the solutions over $\overline{\Bbbk(g)}$ of $\ell(w)$ polynomial equations in $\ell(w)$ nonzero unknowns.

Our goal is to count these solutions without finding them individually. To do so, we group them according to the valuations of their Deodhar parameters.

Choose a basis $\omega=(\omega_p)_p$ of $\Q^N$ indexed by the lower triangular positions, and order $\Q^N$ lexicographically. We equip $\Bbbk(g)$ with the valuation $\nu_\omega$ trivial on $\Bbbk$ and determined by $\nu_\omega(g_p)=\omega_p$, where $g_p$ is the entry of $g$ in position $p$. We extend this valuation to $\overline{\Bbbk(g)}$.

The advantage of working with valuations is that whenever a sum has a unique summand of least valuation, the sum has that same valuation. We exploit this observation to encode the valuations of the Deodhar parameters by the combinatorial labels introduced in Section~\ref{subsec:counting-problem}. Roughly speaking, the partition $\mathcal P$ records which summands attain the least valuations in a system of equations obtained from the incidence equation, while the integer matrix $\mathcal E$ records the exponents of the corresponding lowest terms.

For a fixed choice of $\omega$, each label $L$ prescribes a unique tuple of valuations for the Deodhar parameters. We say that a solution \emph{carries} $L$ if its Deodhar parameters have these valuations. We call $L$ \emph{consistent} if the incidence equation admits a solution with these prescribed parameter valuations when we allow $g$ to be replaced by some lower triangular matrix whose entries have the same valuations as the corresponding entries of $g$. Thus every label carried by a solution is consistent.

In Section~\ref{sec:count} we show that a solution $q$ carries a label if and only if
\[
 \nu_\omega(q_1),\ldots,\nu_\omega(q_{\ell(w)})\quad\text{are linearly independent over }\Q.
\]
When such a label exists, it is unique.

We also count the solutions carrying each consistent label $L=(\mathcal P,\mathcal E)$. Passing to the lowest terms of the incidence equations gives a binomial system with exponent matrix $\mathcal E$. This system has $|\det\mathcal E|$ solutions counted with multiplicity, and its solutions need not be simple when the characteristic divides $\det\mathcal E$. Using the local B{\'e}zout theorem and the reducedness of the original system, we show that each solution of multiplicity $m$ lifts to precisely $m$ distinct solutions of the original system. Thus exactly $|\det\mathcal E|$ solutions carry $L$.

Consequently, for an arbitrary choice of basis $\omega$ of $\Q^N$, the sum of the weights of the consistent labels counts precisely those solutions whose parameter valuations are linearly independent over $\Q$. In particular, this sum is at most $c^w_{u,v}$. Without further restrictions on the choice of basis, the inequality can be strict. In Example~\ref{ex:missing-point} we exhibit a basis $\omega$ for which the unique solution of a Schubert problem carries no label.

The central problem is therefore to choose the valuation so that the Deodhar parameters of \emph{every} solution have linearly independent valuations. We impose the following condition on the basis $\omega$. In every $2\times 2$ submatrix of $g$ with all four entries nonzero, we require that the product of the diagonal entries have smaller valuation than the product of the antidiagonal entries. We call these the \emph{strict Monge inequalities}.

The key to establishing this independence is to return to the three reference flags. So far we have put two of the three pairs of reference flags in standard opposite position. Using the remaining pair, the first and second reference flags, gives a third description $\Hk$ of the same intersection point.

In Section~\ref{sec:span} we construct a tensor from the valuations of the entries of $g$. The strict Monge inequalities allow us to show that this tensor has rank $N$. On the other hand, each solution gives a second decomposition of the same tensor in terms of the three flags $\Fk,\Gk,\Hk$. This decomposition contains at most $N$ simple tensors, among whose first factors are the valuations of the Deodhar parameters of the solution. Since the tensor has rank $N$, these first factors must be linearly independent.

The argument of Section~\ref{sec:span} lies at the heart of this paper. In Part~\ref{part:count}, it ensures that every solution carries a label, completing the proof that our counting rule accounts for every point of the Schubert intersection. In Part~\ref{part:test}, we exploit the fact that we have established this independence in the considerably greater generality of valued division rings with abelian value groups. This allows us to show that, for any fixed basis $\omega$ satisfying the strict Monge inequalities, the set of consistent labels is independent of the ground field and that consistency can be tested using noncommuting matrix parameters of arbitrary size. The freedom to choose the ground field and matrix size makes deterministic polynomial-time verification possible.

For any basis $\omega$ of $\Q^N$ indexed by the lower triangular positions, write $\Lab_\omega(\mathbf w)$ for the set of consistent labels for $\mathbf w$ with respect to $\omega$. The weight $|\det\mathcal E|$ of a label $L=(\mathcal P,\mathcal E)$ also has a field-theoretic interpretation.

Suppose that $c^w_{u,v}>0$ and fix any solution $q_0$. In Lemma~\ref{lem:solution-embeddings} we show that $\Bbbk(g,q_0)$ is a separable extension of $\Bbbk(g)$ of degree $c^w_{u,v}$. The solutions of the incidence equations are precisely the images of $q_0$ under the $\Bbbk(g)$-embeddings of this field into $\overline{\Bbbk(g)}$. For a solution $q$ carrying the label $L$, let $e_L$ and $f_L$ denote the ramification index and residue degree, respectively, of the extension $\Bbbk(g)\subseteq\Bbbk(g,q)$. In Section~\ref{subsec:ramification} we define these invariants and show that both depend only on $L$.

\begin{theorem}[The weight formula]\label{thm:formula}
Let $\mathbf w=(u,v;w)$ be a balanced triple with $u\le w$ and $v\le w$ in Bruhat order. Let $\omega=(\omega_p)_p$ be a basis of $\Q^N$ indexed by the lower triangular positions and satisfying the strict Monge inequalities. Then
\begin{equation}\label{eq:formula}
 c^w_{u,v}
 =\sum_{L\in\Lab_\omega(\mathbf w)}e_L f_L
 =\sum_{(\mathcal P,\mathcal E)\in\Lab_\omega(\mathbf w)}|\det\mathcal E|.
\end{equation}
Each consistent label $L=(\mathcal P,\mathcal E)$ is carried by exactly $|\det\mathcal E|$ solutions and satisfies $e_L=|\det\mathcal E|$ and $f_L=1$.
\end{theorem}

When $c^w_{u,v}>0$ and $\omega$ satisfies the strict Monge inequalities, we deduce in Corollary~\ref{cor:label-extensions} that the consistent labels are in bijection with the extensions of $\nu_\omega$ to $\Bbbk(g,q_0)$. The extension corresponding to $L$ has ramification index $e_L$ and residue degree $f_L$. Under this bijection, the first equality in~\eqref{eq:formula} is the fundamental equality of valuation theory for $\Bbbk(g)\subseteq\Bbbk(g,q_0)$. Thus there is no defect, even in positive characteristic.

For the triple in Remark~\ref{rem:basis-dependence}, one choice of $\omega$ gives three consistent labels of weight one, while another gives two consistent labels of weights one and two. Taking $\omega$ to be the basis in~\eqref{eq:weights}, we see that $c^w_{u,v}$ counts precisely the pairs $(L,j)$ described in Theorem~\ref{thm:main}. Each such pair can be encoded in polynomially many bits, and the weight of a label can be computed in deterministic polynomial time. Thus, to deduce Theorem~\ref{thm:main} from Theorem~\ref{thm:formula}, it remains to give a deterministic polynomial-time algorithm for deciding whether a given label is consistent.

\subsection{Verifying consistency}\label{subsec:intro-verification}

Throughout this subsection, we fix a basis $\omega$ of $\Q^N$ satisfying the strict Monge inequalities. A proposed label $L=(\mathcal P,\mathcal E)$ prescribes the valuations of the Deodhar parameters. We call the lexicographically least position in each block of $\mathcal P$ its \emph{anchor}. We ask whether we can prescribe the anchor entries of $g$ freely and use the incidence equation to express each remaining entry $g_p$ uniquely as a linear combination of them. For consistency, the least valuation among the summands must be $\omega_p$. The difficulty is that the coefficients in these linear combinations are ratios of determinants. As Example~\ref{ex:minor-cancellation} shows, simply taking the minimum valuation over the products in a determinant expansion can lead us to reject a consistent label of weight one, since the terms of least valuation can cancel.

Theorem~\ref{thm:span}, which allowed us to show that every solution carries a label, is also the key to verifying consistency in polynomial time. To vary the valuation continuously along a real interval, we first replace the lexicographically ordered vectors $\omega_p\in\Q^N$ by real numbers while preserving the finitely many comparisons we need. In Section~\ref{sec:transfer} we then vary a real-valued valuation along an interval, keeping the valuations of the Deodhar parameters and the anchor entries fixed. The valuations of the remaining entries of $g$ are continuous piecewise affine functions. If they take their prescribed values at some point, Theorem~\ref{thm:span} forces them to lie in a fixed finite-dimensional $\Q$-vector space at all but countably many nearby points. This vector space is countable. On the other hand, an affine function of nonzero slope takes uncountably many distinct values on any nondegenerate interval, even after removing countably many points. Thus each of these functions is constant on every affine piece adjoining the given point. By repeating this argument on successive affine pieces, we show in Lemma~\ref{lem:constant-output} that the prescribed values persist throughout the interval.

We use this argument twice. First, in Lemma~\ref{lem:prime} we show that the set of consistent labels is independent of the ground field. We choose to work over $\F_2$. The construction of explicit matrix substitutions in Section~\ref{sec:rank} exploits the Frobenius automorphism of finite fields, and in characteristic two we can construct the requisite field extensions in deterministic polynomial time by successively adjoining roots of quadratic polynomials.

For the second application we use Theorem~\ref{thm:span} over a valued division algebra. Write $q=(x,y)$, where $x$ and $y$ parametrize $L_F$ and $L_G$, respectively. Proposition~\ref{prop:transfer} shows that the substitutions
\[
 x_i\longmapsto x_i\X_i,\qquad y_j\longmapsto y_j\Y_j^{\mathsf T}
\]
preserve consistency at any common matrix size if all entries are independent indeterminates over $\F_2(q)$.

At matrix size one, deciding whether the anchor entries uniquely determine the remaining entries of $g$ amounts to testing whether a determinant in commuting indeterminates vanishes identically. This is an instance of polynomial identity testing, which can be performed in randomized polynomial time by the Schwartz--Zippel lemma~\cite{S80,Z79}. For Theorem~\ref{thm:main}, however, we need a deterministic polynomial-time algorithm. Moreover, even knowing that the determinant is nonzero leaves us with the problem of computing the required valuations. The freedom to choose the matrix size allows us to bring techniques from noncommutative rank to bear on both problems.

In Section~\ref{sec:decode} we linearize the incidence equation using the factorizations of $L_F$ and $L_G$. The resulting affine linear pencil over $\F_2$ has two lists of variables acting by left and right multiplication. Variables in different lists therefore commute, while those in the same list need not. For these relations, Arvind, Chatterjee and Mukhopadhyay~\cite{ACM24} gave a deterministic polynomial-time rank algorithm over $\Q$.

When the pencil is invertible, the coefficients expressing nonanchor blocks of $g$ in terms of anchor blocks appear as blocks of its inverse. For each such block $B(q)$ we recover its minimum entry valuation from
\[
 \min_{r,s}\ord_\pi B_{rs}\bigl(\pi^{a_1},\ldots,\pi^{a_{\ell(w)}}\bigr),
\]
where $\pi$ is an indeterminate and $\ord_\pi$ is the $\pi$-adic valuation. After clearing denominators, we encode each parameter valuation as an integer $a_i$ in a base large enough to preserve the relevant lexicographic comparisons. These exponents can be exponentially large but have polynomial bit length.

In Section~\ref{sec:rank} we construct explicit matrix substitutions for a single list that preserve invertibility and minimum entry orders, drawing on the folded evaluation test of Chatterjee et al.~\cite[Section~5]{CGGRT} and the hitting lists over $\Q$ in~\cite[Sections~2--3 and~5]{OAI26}. Neither construction directly provides the result we need in the present generality, so we give a self-contained argument. To compute the degree of the Dieudonn\'e determinant in one list of noncommuting variables, Oki~\cite[Theorem~8.3 and Remark~8.4]{Oki23} used noncommutative rank and Hirai and Ikeda~\cite[Theorem~1.4 and Sections~3.2--3.3]{HI22} used cost scaling and truncation.

In Section~\ref{sec:solve} we combine two such substitutions, one for each list. For fixed list lengths and a bound on the pencil size, one explicit pair of matrix tuples suffices for all coefficient matrices and exponents. We compute the minimum entry orders of the inverse blocks by reading the exponents one bit at a time. The number of Laurent coefficients we retain per block is independent of the exponents. This gives the deterministic polynomial-time algorithm of Theorem~\ref{thm:scalar} even for exponents given in binary.

\subsection{Prior work}
Our approach owes much to the ideas pioneered in earlier work on this problem. Their influence extends well beyond the results we use directly.
On Grassmannians, Vakil's geometric Littlewood--Richardson rule returns to Schubert's idea of moving the figures. As two reference flags move into special position, the choices of components in the successive degenerations are recorded by checker games in bijection with Littlewood--Richardson tableaux~\cite{V06}. Knutson, Tao and Woodward~\cite{KTW04} gave a rule counting puzzles with prescribed boundary. On partial flag varieties, Purbhoo and Sottile~\cite{PuS09} gave a rule counting filtered tableaux for intersection numbers of Schubert classes pulled back from Grassmannians. Richmond~\cite{R12} showed that when a Schubert problem and its projection to a partial flag variety both have expected dimension zero, its intersection number factors as the product of the corresponding intersection numbers on the base and the fiber.

Positive rules are also known for Monk and Pieri products~\cite{M59,S96}, products on two- and three-step flag varieties~\cite{BKPT16,B15,KZ26a}, and products indexed by permutations with separated descents~\cite{H23,HP26,KZ26b}. An earlier special case of the latter is Kogan's rule~\cite{K01} for multiplying $\mathfrak S_u$ by $s_\lambda(x_1,\ldots,x_k)$ when $u$ has no descents after position~$k$. Building on work of Wyser~\cite{W13}, Pechenik and Weigandt~\cite{PW24} gave a positive rule for products indexed by two inverse Grassmannian permutations.

Knutson and Miller~\cite{KM05} used Gr\"obner degenerations of matrix Schubert varieties to give a geometric explanation of the pipe dream formula for Schubert polynomials. Knutson, Miller and Shimozono~\cite{KMS06} used related degenerations to obtain positive formulas for the type~A quiver polynomials of Buch and Fulton~\cite{BF99}. Buch, Sottile and Yong~\cite{BSY05} identified the corresponding quiver coefficients with particular Schubert structure constants and explained how the splitting formula of Buch, Kresch, Tamvakis and Yong~\cite{BKTY04} expresses these coefficients as counts of sequences of tableaux.

For arbitrary triples, Duan~\cite{D05} obtained a formula for Schubert structure constants using Bott--Samelson resolutions. Berenstein and Richmond~\cite{BR15} express $c^w_{u,v}$ as a sum over pairs of reduced subwords for $u$ and $v$ in a fixed reduced word for $w$, together with certain bijections from the positions common to both subwords to those in neither. Both formulas involve signs in general. Spink and Tewari~\cite[Theorem~A and \S1.1]{ST26} recently used Kostant's harmonic representatives to express each coefficient as a sum of squares of integers with positive rational weights. Lam~\cite[Theorem~1.3 and Remark~1.7]{Lam26} counts \emph{odd source words}, which index the rows of a placement matrix that lie outside the $\F_2$-span of the preceding rows. As the authors of both papers note, neither formula immediately establishes $\cP$ membership.

Adve, Robichaux and Yong discussed this question~\cite[\S4]{ARY19}. Robichaux, Yadav and Yong~\cite[\S2.4]{RYY20} suggested that even equivariant Schubert structure coefficients might admit a combinatorial rule establishing $\cP$ membership. Pak conjectured that $\Schubert\notin\cP$~\cite[Conjecture~10.1]{P24}. Morales observed that the alternating formula of Postnikov and Stanley~\cite[Corollary~17.13]{PS09} gives a difference of two $\cP$ counts~\cite[Proposition~10.2]{P24}. Pak and Robichaux gave another proof~\cite[Theorem~1.4]{PR25a} and a signed puzzle rule~\cite{PR26a}. In our earlier work~\cite[Theorems~1.4, 1.7 and~1.9]{HY26} we used a random seed to choose the reference flags. This gave two $\cP$ counts that bound the coefficient from below and above and agree with high probability. We also obtained an exact count with at most one $\mathrm{NP}$ query per branch and proved $\cP$ membership under either of two hardness hypotheses.

\medskip
\noindent\textbf{Organization of the paper.} In Part~\ref{part:count} we prove the weight formula of Theorem~\ref{thm:formula}. In Section~\ref{sec:labels} we establish the transversality results of Section~\ref{subsec:intro-transversality} and use the Marsh--Rietsch parametrization to define consistent labels. In Section~\ref{sec:count} we show that each solution carries at most one label and that the weight of each consistent label counts the solutions carrying it. In Section~\ref{sec:span} we introduce a third flag to show that every solution carries a label and identify each weight with a ramification index. In Part~\ref{part:test} we turn to polynomial-time verification. Section~\ref{sec:transfer} reduces the problem of testing consistency to computing valuations in characteristic two. In Section~\ref{sec:decode} we construct the verifier of Theorem~\ref{thm:main} using the algorithm of Theorem~\ref{thm:scalar}. In Section~\ref{sec:rank} we construct matrix substitutions that preserve invertibility and minimum entry orders. In Section~\ref{sec:solve} we use these substitutions to compute the orders in polynomial time, proving Theorem~\ref{thm:scalar}.

\makeatletter
\def\toclevel@part{0}
\def\toclevel@section{1}
\def\toclevel@subsection{2}
\makeatother

\part{A positive counting rule}\label{part:count}
\section{A positive formula for Schubert coefficients}\label{sec:labels}

We first prove Theorem~\ref{thm:schubert-transversality} and Corollary~\ref{cor:partial-flag-transversality} on the transversality of Schubert cells in arbitrary characteristic. In particular, for a balanced triple $(u,v;w)$, the corresponding Schubert intersection consists of $c^w_{u,v}$ distinct points.

We then use the geometry of Schubert varieties to express $c^w_{u,v}$ as a sum over a class of labels that we call \emph{consistent}. Each consistent label contributes its weight $|\det\mathcal E|$, where $\mathcal E$ is its exponent matrix. In Section~\ref{sec:count} we determine which intersection points the sum counts. In Section~\ref{sec:span} we show that it counts all of them and identify the weight of each consistent label with a ramification index.

\subsection{Transversality of Schubert cells in arbitrary characteristic}\label{subsec:transversality}

Throughout, let $\Bbbk$ be an algebraically closed field of arbitrary characteristic and let $n\ge1$. The complete flag variety $\Fl(n)$ parametrizes chains of subspaces
\[
 F_\bullet=(0=F_0\subset F_1\subset\cdots\subset F_n=\Bbbk^n)
\]
with $\dim F_i=i$. The variety $\Fl(n)$ is smooth of dimension $\binom n2$.

We regard $S_n$ as the symmetric group on $[n]=\{1,\ldots,n\}$ and multiply permutations by composition. For $1\le i<n$, the transposition $s_i=(i,i+1)\in S_n$ is a \emph{simple reflection}. Right multiplication by $s_i$ interchanges the entries in positions $i$ and $i+1$ in one-line notation. A \emph{reduced word} for $\gamma\in S_n$ is an expression for $\gamma$ as a product of the fewest possible simple reflections. The number of factors in any such expression is the number $\ell(\gamma)$ of inversions of $\gamma$. The longest permutation $w_0$ is given by $w_0(i)=n+1-i$.

Let $e_1,\ldots,e_n$ be the standard basis vectors of $\Bbbk^n$. For $\gamma\in S_n$, write $P_\gamma$ for the permutation matrix sending $e_i$ to $e_{\gamma(i)}$. Let $E_\bullet$ be the standard flag, with $E_i=\Span\{e_1,\ldots,e_i\}$ for $1\le i\le n$. The stabilizers of $E_\bullet$ and $P_{w_0}E_\bullet$ in $\mathrm{GL}_n(\Bbbk)$ are the groups $B^+$ and $B^-$ of invertible upper and lower triangular matrices, respectively.

The Bruhat decomposition expresses the flag variety as a disjoint union of \emph{Schubert cells} indexed by permutations,
\[
 \Fl(n)=\bigsqcup_{\gamma\in S_n} B^+P_\gamma E_\bullet .
\]
Explicitly, a flag $F_\bullet$ belongs to $B^+P_\gamma E_\bullet$ if and only if
\begin{equation}\label{eq:cell-ranks}
 \dim(F_i\cap E_j)=\#\{1\le r\le i\mid \gamma(r)\le j\}
 \qquad\text{for all }i,j\in[n].
\end{equation}
The cell $B^+P_\gamma E_\bullet$ is isomorphic to $\mathbb A^{\ell(\gamma)}$ and hence smooth. Its closure, the \emph{Schubert variety} $X_\gamma$, consists of the flags $F_\bullet$ for which $\dim(F_i\cap E_j)$ is at least the cardinality on the right-hand side of~\eqref{eq:cell-ranks} for all $1\le i,j\le n$~\cite[Lemma~6.1(b)--(d)]{Ful92}. More generally, let $G_\bullet=hE_\bullet$ be any complete flag, with $h\in\mathrm{GL}_n(\Bbbk)$. Replacing $E_j$ by $G_j$ in~\eqref{eq:cell-ranks} gives the Schubert cell $X_\gamma^\circ(G_\bullet)=hB^+P_\gamma E_\bullet$, whose closure is the Schubert variety $X_\gamma(G_\bullet)=hX_\gamma$. We call $G_\bullet$ the \emph{reference flag} for these rank conditions.

The \emph{Bruhat order} on $S_n$ is defined by declaring $\gamma\le\tau$ if $X_\gamma\subseteq X_\tau$. Since $X_\tau$ is closed and $B^+$-stable, this containment holds precisely when $P_\gamma E_\bullet\in X_\tau$. Applying the rank conditions defining $X_\tau$ and taking complements among the first $k$ entries gives \emph{Ehresmann's rank criterion}~\cite[Theorem~2.1.5]{BB05}. Namely, $\gamma\le\tau$ if and only if
\begin{equation}\label{eq:bruhat-rank}
 \#\{1\le r\le k\mid\gamma(r)>j\}
 \le \#\{1\le r\le k\mid\tau(r)>j\}
 \qquad\text{for all }k,j\in[n].
\end{equation}
Equivalently, for each $k$, the first $k$ entries of $\gamma$, arranged in increasing order, are componentwise less than or equal to the first $k$ entries of $\tau$, similarly arranged.

The \emph{opposite Schubert variety}
\[
 X^\gamma=\overline{B^-P_\gamma E_\bullet}=P_{w_0}X_{w_0\gamma}
\]
has codimension $\ell(\gamma)$. We write $\sigma_\gamma$ for its class in the integral Chow ring of $\Fl(n)$. Since the class of a Schubert variety is independent of the reference flag, $X_{w_0\gamma}$ also represents $\sigma_\gamma$.

The Schubert classes form a $\mathbb Z$-basis of the Chow ring~\cite[Lemma~6.1(e)]{Ful92}. Over $\mathbb C$, the cycle class map sends this basis to the Schubert basis of integral cohomology and is therefore an isomorphism of rings. To see why the multiplication table in this basis is independent of the ground field, we use Fulton's description of the flag variety in terms of quotient flags. Restriction of linear forms identifies $F_\bullet$ with the flag of quotients $F_i^*$ of $(\Bbbk^n)^*$. With respect to the dual basis $e_1^*,\ldots,e_n^*$, the rank conditions for $F_\bullet\in X^\gamma$ become
\[
 \rank\bigl(\Span\{e_1^*,\ldots,e_j^*\}\longrightarrow F_i^*\bigr)
 =i-\dim(F_i\cap P_{w_0}E_{n-j})
 \le \#\{1\le r\le i\mid\gamma(r)\le j\}
\]
for all $i,j\in[n]$. Fulton gives the same presentation of the Chow ring in every characteristic, with $\sigma_\gamma$ represented by the Schubert polynomial $\mathfrak S_\gamma$~\cite[Lemma~5.3 and Proposition~7.5]{Ful92}. Thus the coefficient of $\sigma_w$ in $\sigma_u\sigma_v$ is precisely the Schubert structure constant $c^w_{u,v}$ computed in the integral cohomology of the complex flag variety.

To interpret an intersection number as a count of distinct points, we need the Schubert cells to meet transversely for general reference flags. In characteristic zero, this follows by applying Kleiman's transversality theorem~\cite[Corollary~4(ii)]{Kle74} to the product of the $r$ Schubert cells and the diagonal in $\Fl(n)^r$, with $\mathrm{GL}_n(\Bbbk)^r$ acting componentwise. Since there are only finitely many choices of the $r$ permutations, a single dense open subset of $\Fl(n)^r$ suffices for all choices. To establish transversality in arbitrary characteristic, we show that the tuples of reference flags for which transversality fails lie in a proper closed subset of the product of flag varieties.

Fix a complete flag $F_\bullet$. The differential at the identity of the orbit map
\[
 \mathrm{GL}_n(\Bbbk)\longrightarrow\Fl(n),
 \qquad h\longmapsto hF_\bullet
\]
sends a matrix $A\in\Mat_n(\Bbbk)$ to the tangent vector represented by $(\Id+\epsilon A)F_\bullet$, where $\epsilon^2=0$. This tangent vector vanishes precisely when $A$ preserves $F_\bullet$. In a basis adapted to $F_\bullet$, the kernel therefore consists of the upper triangular matrices. Since this kernel has codimension $\binom n2=\dim\Fl(n)$, the differential induces an isomorphism
\[
 T_{F_\bullet}\Fl(n)
 \simeq \Mat_n(\Bbbk)\big/\{A\in\Mat_n(\Bbbk)\mid AF_i\subseteq F_i\text{ for all }1\le i\le n\}.
\]

We say that a matrix $C$ \emph{strictly lowers} $F_\bullet$ if $CF_i\subseteq F_{i-1}$ for every $1\le i\le n$. The nondegenerate trace pairing $(C,A)\mapsto\tr(CA)$ identifies $\Mat_n(\Bbbk)$ with its dual. Under this pairing, the annihilator of the upper triangular matrices consists of the strictly upper triangular matrices. Dualizing the preceding identification therefore gives the standard description of the cotangent space~\cite[Proposition~5.1.10 and Corollary~5.1.11]{BK05},
\[
 T^*_{F_\bullet}\Fl(n)
 \simeq\{C\in\Mat_n(\Bbbk)\mid CF_i\subseteq F_{i-1}\text{ for all }1\le i\le n\}.
\]
Under this identification, the projection $(F_\bullet,C)\mapsto C$ from $T^*\Fl(n)$ to the cone of nilpotent matrices in $\Mat_n(\Bbbk)$ is the \emph{Springer resolution}. Its fiber over $C$, the \emph{Springer fiber} of $C$, parametrizes the complete flags strictly lowered by $C$.

Let $r\ge1$ and let $E^1_\bullet,\ldots,E^r_\bullet$ be complete flags. For each $a\in[r]$, consider the unique Schubert cell containing $F_\bullet$ with reference flag $E^a_\bullet$. This cell is the orbit of $F_\bullet$ under the stabilizer of $E^a_\bullet$ in $\mathrm{GL}_n(\Bbbk)$. The stabilizer of $F_\bullet$ in this group is smooth, since it is the open subset of invertible matrices in the vector space of matrices preserving both flags. Consequently, the differential of the orbit map at the identity surjects onto the tangent space to the cell at $F_\bullet$. This tangent space therefore consists of the tangent vectors represented by matrices $A$ satisfying $AE^a_i\subseteq E^a_i$ for every $1\le i\le n$.

The \emph{conormal space} to the cell at $F_\bullet$ is the annihilator of its tangent space in $T^*_{F_\bullet}\Fl(n)$. Under the trace pairing, it consists precisely of the matrices $C$ strictly lowering both $F_\bullet$ and $E^a_\bullet$. Equivalently, a nilpotent matrix $C$ belongs to this conormal space precisely when $F_\bullet$ and $E^a_\bullet$ both lie in the Springer fiber of $C$.

Thus a conormal vector at $F_\bullet$ also defines a cotangent vector at the reference flag $E^a_\bullet$. This allows us to study the failure of transversality in $T^*(\Fl(n)^r)$, where we will use the following general dimension bound.

For a smooth variety $X$ over $\Bbbk$, let $\operatorname{pr}_1\colon T^*X\to X$ be the projection $(x,\xi)\mapsto x$. To evaluate the \emph{canonical one-form} $\theta$ on $\delta\in T_{(x,\xi)}(T^*X)$, we apply the covector $\xi$ to the image of $\delta$ in $T_xX$. Thus
\[
 \theta_{(x,\xi)}(\delta)=\xi\bigl(d(\operatorname{pr}_1)_{(x,\xi)}(\delta)\bigr).
\]

\begin{lemma}\label{lem:cotangent-dimension}
Let $X$ be a smooth variety over $\Bbbk$ and let $Z\subseteq T^*X$ be an irreducible subvariety. If the canonical one-form $\theta$ vanishes on $T_zZ$ for every $z$ in a dense smooth open subset of $Z$, then $\dim Z\le\dim X$.
\end{lemma}

\begin{proof}
Let $\iota\colon Z^\circ\hookrightarrow T^*X$ be the inclusion of this dense smooth open subset. Since $T_zZ^\circ=T_zZ$ for $z\in Z^\circ$, the hypothesis gives $\iota^*\theta=0$. Pullback commutes with exterior differentiation, so $\iota^*(d\theta)=d(\iota^*\theta)=0$. Thus $(d\theta)_z$ vanishes on every pair of vectors in $T_zZ$ for $z\in Z^\circ$. Cannas da Silva~\cite[Proposition~3.6 and Corollary~3.7]{CdS01} gives this argument for conormal bundles over $\R$.

Fix $z\in Z^\circ$. Since $X$ is smooth, we may choose local coordinates $x_1,\ldots,x_m$ near $\operatorname{pr}_1(z)$ whose differentials form a basis of the cotangent space at each point of this neighborhood. Writing a covector as $\sum_i\xi_i\,dx_i$, we have $\theta=\sum_i\xi_i\,dx_i$, so $d\theta=\sum_i d\xi_i\wedge dx_i$. In the coordinates $(x_1,\ldots,x_m,\xi_1,\ldots,\xi_m)$ the matrix of this form is
$\left(\begin{smallmatrix}0&-\Id_m\\ \Id_m&0\end{smallmatrix}\right)$, which is invertible in every characteristic.

The subspace $T_zZ$ of $T_z(T^*X)$ is therefore \emph{isotropic}, meaning that it is contained in its orthogonal complement with respect to $(d\theta)_z$. By nondegeneracy, the dimensions of these two subspaces sum to $2m$. Since $z$ is a smooth point of $Z$, we obtain $\dim Z=\dim T_zZ\le m\le\dim X$.
\end{proof}

We now characterize the tuples of reference flags for which transversality fails, without specifying the Schubert cells or their common point.

\begin{lemma}\label{lem:conormal-bound}
Let $r\ge1$ and consider the closed subset
\begin{equation}\label{eq:conormal-locus}
 \mathcal Z\coloneqq
 \left\{(E^a_\bullet,C_a)_{a=1}^r\in T^*(\Fl(n)^r)
 \;\middle|\;
 \sum_{a=1}^r C_a=0,\quad C_{a_1}\cdots C_{a_n}=0
 \ \text{for all }a_1,\ldots,a_n\in[r]\right\}.
\end{equation}
Then the following hold.
\begin{enumerate}[label=\textup{(\roman*)},ref=\roman*]
\item\label{item:conormal-criterion} For fixed reference flags $E^1_\bullet,\ldots,E^r_\bullet$, there exist Schubert cells, one with respect to each flag, that fail to meet transversely at some common point if and only if there exist matrices $C_1,\ldots,C_r$, not all zero, such that $(E^a_\bullet,C_a)_{a=1}^r\in\mathcal Z$.
\item\label{item:conormal-dimension} Every irreducible component of $\mathcal Z$ has dimension at most $r\dim\Fl(n)$.
\end{enumerate}
\end{lemma}

\begin{proof}
For~\eqref{item:conormal-criterion}, fix a complete flag $F_\bullet$. For each $a\in[r]$, the Bruhat decomposition gives a unique permutation $\gamma_a\in S_n$ such that
\[
 F_\bullet\in X_{\gamma_a}^\circ(E^a_\bullet)
 =\operatorname{Stab}_{\mathrm{GL}_n(\Bbbk)}(E^a_\bullet)\cdot F_\bullet.
\]
Taking codimensions in $T_{F_\bullet}\Fl(n)$, these Schubert cells meet transversely at $F_\bullet$ precisely when
\[
 \operatorname{codim}\Bigl(\bigcap_{a=1}^r T_{F_\bullet}X_{\gamma_a}^\circ(E^a_\bullet)\Bigr)
 =\sum_{a=1}^r\operatorname{codim} T_{F_\bullet}X_{\gamma_a}^\circ(E^a_\bullet).
\]
The annihilator of the intersection on the left is the sum of the conormal spaces $(T_{F_\bullet}X_{\gamma_a}^\circ(E^a_\bullet))^\perp$. Thus the left-hand side is the dimension of the sum of the conormal spaces, while the right-hand side is the sum of their dimensions. These are equal precisely when the sum is direct.

If transversality fails, there are therefore matrices $C_a\in(T_{F_\bullet}X_{\gamma_a}^\circ(E^a_\bullet))^\perp$, not all zero, with $\sum_a C_a=0$. Each $C_a$ strictly lowers both $F_\bullet$ and $E^a_\bullet$. Since every product of $n$ of these matrices sends $F_n$ into $F_0=0$, we have $(E^a_\bullet,C_a)_{a=1}^r\in\mathcal Z$.

Conversely, suppose that $(E^a_\bullet,C_a)_{a=1}^r\in\mathcal Z$ with the $C_a$ not all zero. To construct a complete flag strictly lowered by every $C_a$, we first construct a descending filtration with this property. Put
\[
 W_0=\Bbbk^n,\qquad W_{j+1}=\sum_{a=1}^r C_aW_j.
\]
Thus $W_j$ is the sum of the images of all products of $j$ matrices chosen from $C_1,\ldots,C_r$. Since deleting the rightmost factor of a product can only enlarge its image, we have $W_{j+1}\subseteq W_j$. Moreover, $W_n=0$ by the definition of $\mathcal Z$.

Discarding repeated subspaces and reading the filtration in reverse gives a partial flag. By inserting subspaces of the missing dimensions, we may extend this partial flag to a complete flag $F_\bullet$. We show that every such extension is strictly lowered by each $C_a$. For each $1\le i\le n$, let $j$ be maximal with $F_i\subseteq W_j$. Since $W_{j+1}$ is a step of the flag strictly contained in $F_i$, we have $C_aF_i\subseteq W_{j+1}\subseteq F_{i-1}$ for every $a\in[r]$.

For each $a\in[r]$, let $\gamma_a\in S_n$ be the unique permutation for which this flag $F_\bullet$ belongs to $X_{\gamma_a}^\circ(E^a_\bullet)$. Since $(E^a_\bullet,C_a)\in T^*\Fl(n)$, each $C_a$ also strictly lowers $E^a_\bullet$. Thus $C_a\in(T_{F_\bullet}X_{\gamma_a}^\circ(E^a_\bullet))^\perp$, and the nontrivial relation $\sum_a C_a=0$ shows that these cells fail to meet transversely at $F_\bullet$.

To prove~\eqref{item:conormal-dimension}, let $Z$ be an irreducible component of $\mathcal Z$, endowed with its reduced scheme structure. Write $\theta$ for the canonical one-form on $T^*(\Fl(n)^r)$. We claim that $Z$ has a dense smooth open subset $Z^\circ$ such that
\[
 \left.\theta_z\right|_{T_zZ}=0
 \qquad\text{for every }z\in Z^\circ.
\]
By Lemma~\ref{lem:cotangent-dimension} with $X=\Fl(n)^r$, this will give $\dim Z\le r\dim\Fl(n)$.

Here $\operatorname{pr}_1$ is the projection onto the first coordinate of each pair,
\[
 \operatorname{pr}_1\colon T^*(\Fl(n)^r)\longrightarrow\Fl(n)^r,\qquad
 (E^a_\bullet,C_a)_{a=1}^r\longmapsto (E^a_\bullet)_{a=1}^r.
\]
For a closed point $z=(E^a_\bullet,C_a)_{a=1}^r\in Z$ and $\delta\in T_zZ$, let $A_a\in\Mat_n(\Bbbk)$ represent the $a$th component of $d(\operatorname{pr}_1)_z(\delta)$ in $T_{E^a_\bullet}\Fl(n)$. By the definition of $\theta$ and the trace pairing,
\[
 \theta_z(\delta)=\sum_{a=1}^r\tr(C_a A_a).
\]
In particular, although both the flags and the matrices may vary along $\delta$, only the infinitesimal changes in the flags enter the sum.

At the generic point of $Z$, the construction in the proof of~\eqref{item:conormal-criterion} gives a complete flag $F_\bullet$ over $\Bbbk(Z)$ strictly lowered by every $C_a$. This flag defines a rational map $Z\dashrightarrow\Fl(n)$. Since $Z$ is reduced and $\Bbbk$ is algebraically closed, we may restrict to a dense smooth open subset of $Z$ on which this map is regular~\cite[Chapter~I, Theorem~5.3]{Har77}. The conditions $C_aF_i\subseteq F_{i-1}$ are closed and hold at the generic point, so they hold throughout this open subset.

By the Bruhat decomposition, the diagonal action of $\mathrm{GL}_n(\Bbbk)$ on $\Fl(n)\times\Fl(n)$ has finitely many locally closed orbits. Shrinking our open subset further, we may therefore assume that for each $a\in[r]$, the pair $(F_\bullet,E^a_\bullet)$ lies in a fixed orbit. Denote the resulting dense smooth open subset by $Z^\circ$. Since $Z^\circ$ is reduced, the morphism $z\mapsto(F_\bullet,E^a_\bullet)$ factors through this orbit.

Since $Z^\circ$ is smooth, a regular one-form on $Z^\circ$ is determined by its values at closed points. Fix a closed point $z\in Z^\circ$ and $\delta\in T_zZ$. The importance of having constructed $F_\bullet$ over $\Bbbk(Z)$ itself is that we can differentiate the map $z\mapsto F_\bullet$ directly along $\delta$, without having to lift $\delta$ to a possibly inseparable cover of $Z$. For each $a\in[r]$, the infinitesimal motion of the pair $(F_\bullet,E^a_\bullet)$ along $\delta$ is tangent to its diagonal orbit. The stabilizer of this pair is smooth, being the invertible locus in the vector space of matrices preserving both flags. Thus the differential of the orbit map at the identity surjects onto the tangent space to the orbit. We may therefore choose the representative $A_a\in\Mat_n(\Bbbk)$ so that it induces the infinitesimal motion of both $F_\bullet$ and $E^a_\bullet$.

Since $A_a$ and $A_1$ induce the same tangent vector at $F_\bullet$, their difference preserves $F_\bullet$. As $C_a$ strictly lowers $F_\bullet$, so does $C_a(A_a-A_1)$. In particular, this matrix has trace zero. Consequently,
\[
 \theta_z(\delta)=\sum_{a=1}^r\tr(C_aA_a)=\sum_{a=1}^r\tr(C_aA_1)=\tr\Bigl(\Bigl(\sum_{a=1}^r C_a\Bigr)A_1\Bigr)=0.
\]
This proves the claim.
\end{proof}

\begin{proof}[Proof of Theorem~\ref{thm:schubert-transversality}]
To prove~\eqref{item:transversality-cells}, let $\mathcal Z$ be as in~\eqref{eq:conormal-locus} and put
\[
 \mathcal Z^\times\coloneqq
 \left\{(E^a_\bullet,C_a)_{a=1}^r\in\mathcal Z
 \;\middle|\; (C_1,\ldots,C_r)\ne(0,\ldots,0)\right\}.
\]
Consider the restriction of the projection $\operatorname{pr}_1\colon T^*(\Fl(n)^r)\to\Fl(n)^r$ to $\mathcal Z^\times$. By Lemma~\ref{lem:conormal-bound}\eqref{item:conormal-criterion}, the image $\operatorname{pr}_1(\mathcal Z^\times)$ consists precisely of the tuples of reference flags for which some choice of Schubert cells fails to meet transversely at a common point.

Let $Z$ be an irreducible component of $\mathcal Z^\times$. The group $\Bbbk^\times$ acts on $\mathcal Z^\times$ by $t\cdot(E^a_\bullet,C_a)_{a=1}^r=(E^a_\bullet,tC_a)_{a=1}^r$. This action preserves $Z$, since the image of $\Bbbk^\times\times Z$ is irreducible and contains $Z$. Since at least one $C_a$ is nonzero, the orbit of each closed point $z\in Z$ is a punctured line through $z$ in the fiber of $\operatorname{pr}_1|_Z$ over $\operatorname{pr}_1(z)$. Thus the local dimension of this fiber at $z$ is at least one. By~\cite[Chapter~I, Theorem~1.14]{Sha13}, $\operatorname{pr}_1(Z)$ contains a dense open subset $U$ of $\overline{\operatorname{pr}_1(Z)}$. Applying the fiber dimension theorem~\cite[Chapter~I, \S6.3, Theorem~1.25(ii)]{Sha13} to the surjection $Z\cap\operatorname{pr}_1^{-1}(U)\to U$ and using Lemma~\ref{lem:conormal-bound}\eqref{item:conormal-dimension}, we obtain
\[
 \dim\overline{\operatorname{pr}_1(Z)}\le\dim Z-1\le r\dim\Fl(n)-1.
\]
Since $\mathcal Z^\times$ has finitely many irreducible components, the closure of $\operatorname{pr}_1(\mathcal Z^\times)$ is a proper closed subset of $\Fl(n)^r$. This proves~\eqref{item:transversality-cells}.

To prove~\eqref{item:transversality-closures}, suppose that the codimensions of the cells sum to $\dim\Fl(n)$ and let $F_\bullet$ be a closed point of $\bigcap_{a=1}^r X_{\gamma_a}(E^a_\bullet)$. For each $a\in[r]$, let $\tau_a\in S_n$ be the unique permutation such that $F_\bullet\in X^\circ_{\tau_a}(E^a_\bullet)$. Since $F_\bullet\in X_{\gamma_a}(E^a_\bullet)$, we have $\tau_a\le\gamma_a$ in Bruhat order. In particular, $\operatorname{codim}X^\circ_{\tau_a}(E^a_\bullet)\ge\operatorname{codim}X^\circ_{\gamma_a}(E^a_\bullet)$, with equality precisely when $\tau_a=\gamma_a$.

On the other hand, by~\eqref{item:transversality-cells}, the cells $X^\circ_{\tau_a}(E^a_\bullet)$ meet transversely at $F_\bullet$. Hence
\[
 \dim\Fl(n)
 =\sum_{a=1}^r\operatorname{codim}X^\circ_{\gamma_a}(E^a_\bullet)
 \le\sum_{a=1}^r\operatorname{codim}X^\circ_{\tau_a}(E^a_\bullet)
 \le\dim\Fl(n).
\]
It follows that $\tau_a=\gamma_a$ for every $a\in[r]$. Thus every closed point of the intersection of the Schubert varieties belongs to the intersection of the corresponding Schubert cells. Since the latter is an open subscheme of the former and its complement has no closed points, the two schemes coincide.

The tangent space to the scheme-theoretic intersection at $F_\bullet$ is $\bigcap_{a=1}^r T_{F_\bullet}X^\circ_{\gamma_a}(E^a_\bullet)$. By transversality, this subspace of $T_{F_\bullet}\Fl(n)$ has codimension $\dim\Fl(n)$ and is therefore zero. Let $\mathfrak m$ be the maximal ideal of the local ring of the intersection at $F_\bullet$. The tangent space is dual to $\mathfrak m/\mathfrak m^2$, so $\mathfrak m=\mathfrak m^2$. By Nakayama's lemma~\cite[Proposition~2.6]{AM69}, we have $\mathfrak m=0$. Thus the local ring at every closed point is a field, and the intersection is finite and reduced.
\end{proof}

Theorem~\ref{thm:schubert-transversality} also extends to partial flag varieties. For integers $0=d_0<d_1<\cdots<d_s<d_{s+1}=n$, the \emph{partial flag variety} $\Fl(d_1,\ldots,d_s;n)$ parametrizes chains of subspaces
\[
 F_\bullet=(0=F_0\subset F_{d_1}\subset\cdots\subset F_{d_s}\subset F_n=\Bbbk^n)
\]
with $\dim F_{d_i}=d_i$ for each $i\in[s]$. The natural projection $\pi\colon\Fl(n)\to\Fl(d_1,\ldots,d_s;n)$ retains the subspaces of dimensions $d_1,\ldots,d_s$.

To refine $F_\bullet$ to a complete flag, we choose a complete flag in each quotient $F_{d_{i+1}}/F_{d_i}$ for $0\le i\le s$. As $F_\bullet$ varies, these quotients form vector bundles on the partial flag variety. Over any open subset $U$ on which all these bundles are trivial, a choice of trivializations identifies $\pi$ with the projection
\[
 U\times\prod_{i=0}^s\Fl(d_{i+1}-d_i)\longrightarrow U.
\]
Since such open subsets cover the partial flag variety and each $\Fl(d_{i+1}-d_i)$ is smooth, $\pi$ is smooth.

The \emph{Schubert cells} in $\Fl(d_1,\ldots,d_s;n)$ with respect to a complete reference flag $E_\bullet$ are the orbits of $\operatorname{Stab}_{\mathrm{GL}_n(\Bbbk)}(E_\bullet)$, and their closures are the \emph{Schubert varieties}. By equivariance of $\pi$, each Schubert cell in $\Fl(n)$ maps onto a Schubert cell in $\Fl(d_1,\ldots,d_s;n)$ with the same reference flag.

\begin{proof}[Proof of Corollary~\ref{cor:partial-flag-transversality}]
Let $S_1,\ldots,S_r$ be Schubert cells in $\Fl(d_1,\ldots,d_s;n)$ with respect to general complete flags $E^1_\bullet,\ldots,E^r_\bullet$, respectively. Let $F_\bullet$ be a common point of these cells and choose any complete flag $\widetilde F_\bullet$ refining $F_\bullet$.

For each $a\in[r]$, let $\widetilde S_a$ be the Schubert cell containing $\widetilde F_\bullet$ with reference flag $E^a_\bullet$. Since $\pi(\widetilde S_a)=S_a$, the differential of $\pi$ maps $T_{\widetilde F_\bullet}\widetilde S_a$ into $T_{F_\bullet}S_a$. Taking annihilators gives
\[
 (d\pi_{\widetilde F_\bullet})^*\bigl((T_{F_\bullet}S_a)^\perp\bigr)
 \subseteq (T_{\widetilde F_\bullet}\widetilde S_a)^\perp.
\]
By Theorem~\ref{thm:schubert-transversality}\eqref{item:transversality-cells}, the conormal spaces on the right form a direct sum. Since $\pi$ is smooth, its differential is surjective and hence its dual is injective. Thus the conormal spaces $(T_{F_\bullet}S_a)^\perp$ also form a direct sum, proving transversality.

The second assertion follows by the same argument as in the proof of Theorem~\ref{thm:schubert-transversality}\eqref{item:transversality-closures}, since every Schubert cell in $\overline{S_a}\setminus S_a$ has strictly greater codimension than $S_a$.
\end{proof}

\subsection{From Schubert intersections to pairs of flags}\label{subsec:flag-pairs}
We now use Theorem~\ref{thm:schubert-transversality} to express $c^w_{u,v}$ as the number of pairs of flags satisfying~\eqref{eq:pair} for a general lower triangular matrix $g$.

For $\gamma,\tau\in S_n$ write
\[
 \mathcal R^\circ_{\gamma,\tau}=B^-P_\gamma E_\bullet\cap B^+P_\tau E_\bullet
\]
for the \emph{open Richardson variety}. It is nonempty exactly when $\gamma\le\tau$ in Bruhat order, in which case it is smooth and irreducible of dimension $\ell(\tau)-\ell(\gamma)$~\cite[Lemma~3.1(3) and Corollary~1.5]{Ric92}.

\begin{proposition}\label{prop:flag-pairs}
Let $(u,v;w)$ be a balanced triple. For general $g\in B^-$, the scheme of pairs of flags satisfying
\begin{equation}\label{eq:pair}
 F_\bullet\in\mathcal R^\circ_{w_0w,w_0u},\qquad
 G_\bullet\in\mathcal R^\circ_{w_0w,w_0v},\qquad
 F_\bullet=gG_\bullet
\end{equation}
consists of $c^w_{u,v}$ reduced points. In particular, $c^w_{u,v}=0$ unless $u\le w$ and $v\le w$ in Bruhat order.
\end{proposition}

\begin{proof}
Since $\sigma_{w_0}$ is the class of a point, the intersection pairing in the Schubert basis is also independent of the characteristic. In particular, $\sigma_{w_0w}$ is dual to $\sigma_w$ as over $\mathbb C$~\cite[Proposition~1.3.6(i)]{B05}. We may therefore express the coefficient as the intersection number
\[
 c^w_{u,v}=\int_{\Fl(n)}\sigma_u\,\sigma_v\,\sigma_{w_0w},
\]
where the integral denotes the degree of a zero-cycle. To realize this intersection number geometrically, choose general $h_1,h_2,h_3\in\mathrm{GL}_n(\Bbbk)$. Since $X_{w_0u},X_{w_0v}$ and $X_w$ represent the classes $\sigma_u,\sigma_v$ and $\sigma_{w_0w}$, respectively, we consider the intersection
\begin{equation}\label{eq:general-translates}
 h_1X_{w_0u}\cap h_2X_{w_0v}\cap h_3X_w.
\end{equation}
The corresponding reference flags are $h_1E_\bullet,h_2E_\bullet$ and $h_3E_\bullet$, respectively.

By balance, the codimensions of the three varieties sum to $\ell(u)+\ell(v)+\ell(w_0w)=\binom n2=\dim\Fl(n)$. By Theorem~\ref{thm:schubert-transversality}\eqref{item:transversality-closures}, the intersection~\eqref{eq:general-translates} is therefore finite and reduced, and every point lies in the intersection of the three Schubert cells.

We may view~\eqref{eq:general-translates} as the intersection of the product of the three varieties with the diagonal in $\Fl(n)^3$, identifying each flag $F_\bullet$ with $(F_\bullet,F_\bullet,F_\bullet)$. Both the product and the diagonal are smooth at every point of their intersection, so each reduced point contributes one to the intersection number~\cite[\S8.2]{Ful98}. Consequently,~\eqref{eq:general-translates} consists of $c^w_{u,v}$ distinct points.

A simultaneous change of coordinates gives an isomorphic intersection scheme. We use this freedom to fix two of the three reference flags.

Two complete flags $F_\bullet$ and $G_\bullet$ are \emph{opposite} if $F_i\oplus G_{n-i}=\Bbbk^n$ for every $0\le i\le n$. These maximal-rank conditions define an open subset of $\Fl(n)\times\Fl(n)$ containing $(E_\bullet,P_{w_0}E_\bullet)$. Since the product of flag varieties is irreducible, this nonempty open subset is dense. In particular, since $h_1$ and $h_3$ are general, the flags $h_1E_\bullet$ and $h_3E_\bullet$ are opposite. The group $\mathrm{GL}_n(\Bbbk)$ acts transitively on pairs of opposite flags, so by a simultaneous change of coordinates we may take these flags to be $E_\bullet$ and $P_{w_0}E_\bullet$, respectively.

The second reference flag remains general, since the change of coordinates depends only on the first and third reference flags. As $B^-E_\bullet$ is an open dense cell in $\Fl(n)$, we may write the second reference flag as $gE_\bullet$ for a general $g\in B^-$. In these coordinates,~\eqref{eq:general-translates} becomes
\[
 X_{w_0u}\cap gX_{w_0v}\cap P_{w_0}X_w
 =X_{w_0u}\cap gX_{w_0v}\cap X^{w_0w}.
\]
Since the intersection avoids the three boundaries, passing to the open Schubert cells gives the same scheme, defined by
\begin{equation}\label{eq:cell-intersection}
 F_\bullet\in B^+P_{w_0u}E_\bullet
 \cap gB^+P_{w_0v}E_\bullet
 \cap B^-P_{w_0w}E_\bullet .
\end{equation}

Since $g\in B^-$, it preserves the cell $B^-P_{w_0w}E_\bullet$. The intersection in~\eqref{eq:cell-intersection} is therefore $\mathcal R^\circ_{w_0w,w_0u}\cap g\mathcal R^\circ_{w_0w,w_0v}$. The map $F_\bullet\mapsto(F_\bullet,g^{-1}F_\bullet)$ is an isomorphism from this intersection onto the scheme of pairs in~\eqref{eq:pair}, with inverse given by projection onto the first flag. Finally, both Richardson varieties must be nonempty for $c^w_{u,v}$ to be nonzero. Since left multiplication by $w_0$ reverses Bruhat order, this requires $u\le w$ and $v\le w$.
\end{proof}

\subsection{The incidence map}\label{subsec:incidence-map}
We now turn to the condition $\Fk=g\Gk$ in~\eqref{eq:pair}. To each pair of flags in the two Richardson varieties of~\eqref{eq:pair}, we associate a linear space of lower triangular matrices. We will count the pairs whose associated spaces contain a general matrix $g$.

Both flags in~\eqref{eq:pair} belong to the Schubert cell $B^-P_{w_0w}\Ek$. Every element of $B^-$ factors as a lower unitriangular matrix times a diagonal matrix. Since diagonal matrices stabilize $P_{w_0w}\Ek$, we may write
\[
 \Fk=L_FP_{w_0w}\Ek,\qquad \Gk=L_GP_{w_0w}\Ek
\]
for lower unitriangular matrices $L_F,L_G$.

For a lower triangular matrix $g$, the inclusions $gG_i\subseteq F_i$ hold for every $i$ precisely when $S=L_F^{-1}gL_G$ preserves every subspace of $P_{w_0w}\Ek$. In the ordered basis $e_{(w_0w)(1)},\ldots,e_{(w_0w)(n)}$, this means that $S$ is upper triangular. In the standard basis, the only positions in which $S$ may have nonzero entries are therefore
\[
 I_w=\{(i,j)\mid 1\le j\le i\le n,\ (w_0w)^{-1}(i)\le (w_0w)^{-1}(j)\}.
\]
Put $N=\binom{n+1}{2}$ and $M=N-\ell(w)$. The set $I_w$ contains the $n$ diagonal positions and one position for each inversion of $w_0w$, giving $|I_w|=n+\ell(w_0w)=M$.

For $g\in B^-$, the inclusions $gG_i\subseteq F_i$ are equalities. Thus $\Fk=g\Gk$ is equivalent to the \emph{incidence equation}
\begin{equation}\label{eq:chart}
 g=L_FS L_G^{-1},\qquad S_{ij}=0\text{ for }(i,j)\notin I_w.
\end{equation}

The incidence equation~\eqref{eq:chart} plays a central role in both parts of this paper. Over a field, it allows us to express the Schubert structure constant as a count of solutions. In Section~\ref{sec:span}, we use a tensor rank argument to constrain the valuations of the Deodhar parameters, ensuring that every solution contributes to our weight formula. Crucially, this argument works over valued division rings with abelian value groups. We exploit this generality in Section~\ref{sec:transfer} to introduce noncommuting matrix parameters of arbitrary size without changing which labels are consistent. This freedom underlies our deterministic polynomial-time test for consistency in Sections~\ref{sec:decode}--\ref{sec:solve}. We therefore develop the linear algebra of~\eqref{eq:chart} over a unital associative algebra.

\begin{definition}\label{def:incidence-map}
Let $K$ be a field and let $\mathfrak A$ be a unital associative $K$-algebra. Write $\mathfrak b^-(\mathfrak A)$ for the $K$-vector space of lower triangular matrices in $\Mat_n(\mathfrak A)$. Define the coordinate projection $\operatorname{pr}_w\colon\mathfrak b^-(\mathfrak A)\to\mathfrak b^-(\mathfrak A)$ by
\[
 \bigl(\operatorname{pr}_w(S)\bigr)_{ij}=
 \begin{cases}
 S_{ij}&\text{if }(i,j)\in I_w,\\
 0&\text{otherwise}.
 \end{cases}
\]
For lower unitriangular matrices $L_F,L_G\in\Mat_n(\mathfrak A)$, the \emph{incidence map} is the $K$-linear map
\begin{equation}\label{eq:incidence-map}
 \iota_{L_F,L_G}\colon\operatorname{im}(\operatorname{pr}_w)\longrightarrow\mathfrak b^-(\mathfrak A),
 \qquad S\longmapsto L_FS L_G^{-1}.
\end{equation}
\end{definition}

Listing the lower triangular entries of a matrix in lexicographic order gives the linear isomorphism
\[
 \operatorname{lex}\colon\mathfrak b^-(\mathfrak A)\longrightarrow \mathfrak A^N,
 \qquad g\longmapsto(g_{ij})_{i\ge j}.
\]
For any set $I$ of lower triangular positions, let $\pi_I\colon \mathfrak A^N\to \mathfrak A^{|I|}$ be the coordinate projection retaining the entries indexed by $I$ in lexicographic order. Put
\[
 \operatorname{lex}_I=\pi_I\circ\operatorname{lex}.
\]
When $L_F,L_G$ are understood, write $\iota=\iota_{L_F,L_G}$. Since $\operatorname{lex}_{I_w}$ lists precisely the free entries of $S$, the incidence map $\iota$ induces the $K$-linear map
\[
 \Inc^{\mathfrak A}\colon \mathfrak A^M\longrightarrow \mathfrak A^N,\qquad
 \operatorname{lex}_{I_w}(S)\longmapsto\operatorname{lex}(\iota(S)).
\]
For any set $I$ of lower triangular positions, put $\Inc^{\mathfrak A}_I=\pi_I\circ\Inc^{\mathfrak A}$.

\begin{lemma}\label{lem:incidence-coordinates}
Let $\mathfrak A$ be a unital associative $K$-algebra and let $L_F,L_G\in\Mat_n(\mathfrak A)$ be lower unitriangular.
\begin{enumerate}[label=\textup{(\roman*)},ref=\roman*]
\item\label{item:incidence-injective} The incidence map $\iota$ is injective, and $\Inc^{\mathfrak A}_{I_w}$ is an isomorphism.
\item\label{item:incidence-change} Let $I$ be a set of $M$ lower triangular positions for which $\Inc^{\mathfrak A}_I$ is an isomorphism. For every $t\in\mathfrak A^M$, there is a unique $g\in\operatorname{im}(\iota)$ satisfying $\operatorname{lex}_I(g)=t$.
\end{enumerate}
\end{lemma}

\begin{proof}
The incidence map is injective since both $L_F$ and $L_G$ are invertible. To prove~\eqref{item:incidence-injective}, write $g=\iota(S)$. Since $L_F$ and $L_G^{-1}$ are lower unitriangular, for $i\ge j$ we have
\begin{equation}\label{eq:incidence-entry}
 g_{ij}=\sum_{j\le b\le a\le i}(L_F)_{ia}S_{ab}(L_G^{-1})_{bj}.
\end{equation}
For each $(i,j)\in I_w$, the summand with $(a,b)=(i,j)$ is $S_{ij}$, and every other summand involves an entry $S_{ab}$ with $a-b<i-j$. Thus, given any value of $\operatorname{lex}_{I_w}(g)$, we can solve uniquely for the free entries of $S$ in increasing order of $i-j$.

For~\eqref{item:incidence-change}, the free entries of $S$ are uniquely determined by $\operatorname{lex}_{I_w}(S)=(\Inc^{\mathfrak A}_I)^{-1}(t)$. Taking $g=\iota(S)$ proves the assertion.
\end{proof}

We next describe the incidence map in coordinates when $\mathfrak A$ is finite-dimensional over $K$. Fix an ordered $K$-basis $\mathcal B$ of $\mathfrak A$ and put $r=\dim_K \mathfrak A$. Let $\operatorname{coord}_{\mathcal B}\colon \mathfrak A\to K^r$ send each element of $\mathfrak A$ to its column of coordinates in $\mathcal B$. For each positive integer $m$, define the linear isomorphism
\[
 \operatorname{coord}_{\mathcal B,m}\colon \mathfrak A^m\longrightarrow K^{mr},
 \qquad (a_1,\ldots,a_m)\longmapsto
 \begin{pmatrix}
 \operatorname{coord}_{\mathcal B}(a_1)\\
 \vdots\\
 \operatorname{coord}_{\mathcal B}(a_m)
 \end{pmatrix}.
\]

\begin{definition}\label{def:incidence-matrix}
The \emph{incidence matrix} $\Inc$ is the unique $Nr\times Mr$ matrix over $K$ making the following diagram commute, where the upper left arrow is the isomorphism obtained by restricting $\operatorname{lex}_{I_w}$ to $\operatorname{im}(\operatorname{pr}_w)$.
\[
\begin{tikzcd}[row sep=1.7em,column sep=5em]
 \operatorname{im}(\operatorname{pr}_w)
   \arrow[r,"{\operatorname{lex}_{I_w}}"]
   \arrow[d,"{\iota}"']
   & \mathfrak A^M \arrow[r,"{\operatorname{coord}_{\mathcal B,M}}"] \arrow[d,"{\Inc^{\mathfrak A}}"]
   & K^{Mr} \arrow[d,"{\Inc}"] \\
 \mathfrak b^-(\mathfrak A)
   \arrow[r,"{\operatorname{lex}}"']
   & \mathfrak A^N \arrow[r,"{\operatorname{coord}_{\mathcal B,N}}"']
   & K^{Nr}
\end{tikzcd}
\]
We regard $\Inc$ as an $N\times M$ array of $r\times r$ blocks, with block rows indexed by the lower triangular positions and block columns indexed by $I_w$, both in lexicographic order. For a set $I$ of lower triangular positions, write $\Inc_I$ for the submatrix consisting of the block rows indexed by $I$.
\end{definition}

\begin{lemma}\label{lem:allowed-positions}
Let $\mathfrak A$ be a finite-dimensional unital associative $K$-algebra and let $L_F,L_G\in\Mat_n(\mathfrak A)$ be lower unitriangular. Let $\Inc$ represent the incidence map $S\mapsto L_FS L_G^{-1}$ on matrices with $S_{ij}=0$ for $(i,j)\notin I_w$.
\begin{enumerate}[label=\textup{(\roman*)},ref=\roman*]
\item\label{item:inc-isomorphism} For each lower triangular position $(i,j)$ and each $(a,b)\in I_w$, the block $\Inc_{(i,j),(a,b)}$ is the matrix in the basis $\mathcal B$ of the $K$-linear map
\begin{equation}\label{eq:incidence-block}
 \mathfrak A\longrightarrow \mathfrak A,\qquad s\longmapsto (L_F)_{ia}s(L_G^{-1})_{bj}.
\end{equation}
\item\label{item:stabilizer-basis}\label{item:stabilizer-projection} The $M$ positions in $I_w$ give a square submatrix with $\det\Inc_{I_w}=1$.
\item\label{item:incidence-matrix-change} Let $I$ be a set of $M$ lower triangular positions for which $\Inc_I$ is invertible. Then $g\in\mathfrak b^-(\mathfrak A)$ belongs to $\operatorname{im}(\iota)$ if and only if
\begin{equation}\label{eq:incidence-matrix-change}
 \operatorname{coord}_{\mathcal B,N}\bigl(\operatorname{lex}(g)\bigr)
 =\Inc\,\Inc_I^{-1}\operatorname{coord}_{\mathcal B,M}\bigl(\operatorname{lex}_I(g)\bigr).
\end{equation}
\end{enumerate}
\end{lemma}

\begin{proof}
To prove~\eqref{item:inc-isomorphism}, take $S$ with all entries other than $S_{ab}$ equal to zero. By~\eqref{eq:incidence-entry}, the $(i,j)$ entry of $\iota(S)$ is $(L_F)_{ia}S_{ab}(L_G^{-1})_{bj}$. The assertion follows from Definition~\ref{def:incidence-matrix}.

For~\eqref{item:stabilizer-projection}, order the block rows and block columns of $\Inc_{I_w}$ by increasing distance from the main diagonal of the corresponding positions in $I_w$, breaking ties in the same way for both. By the proof of Lemma~\ref{lem:incidence-coordinates}\eqref{item:incidence-injective}, the resulting matrix is block lower triangular with diagonal blocks $\Id_r$. Simultaneously permuting the block rows and block columns preserves the determinant, proving~\eqref{item:stabilizer-projection}.

Finally, if $g=\iota(S)$, then the coordinates of the free entries of $S$ are given by $\Inc_I^{-1}\operatorname{coord}_{\mathcal B,M}(\operatorname{lex}_I(g))$. Multiplying by $\Inc$ gives~\eqref{eq:incidence-matrix-change}, whose converse is immediate.
\end{proof}

\subsection{The Deodhar decomposition and the Marsh--Rietsch parametrization}\label{subsec:charts}
For the remainder of Section~\ref{sec:labels}, we specialize the construction of Section~\ref{subsec:incidence-map} to $\mathfrak A=K=\Bbbk$ with basis $\mathcal B=(1)$. Thus the coordinate maps $\operatorname{coord}_{\mathcal B,m}$ are identities. Write $\mathfrak b^-=\mathfrak b^-(\Bbbk)$ and identify it with $\Bbbk^N$ via $\operatorname{lex}$. By~\eqref{eq:incidence-block},
\begin{equation}\label{eq:scalar-incidence-entry}
 \Inc_{(i,j),(a,b)}=(L_F)_{ia}(L_G^{-1})_{bj}.
\end{equation}

Let $\Fk=L_FP_{w_0w}\Ek$ and $\Gk=L_GP_{w_0w}\Ek$ be any two flags in $B^-P_{w_0w}\Ek$, with $L_F,L_G$ lower unitriangular. By Lemma~\ref{lem:allowed-positions}\eqref{item:stabilizer-projection}, the incidence matrix has rank $M$. Moreover, by the argument leading to~\eqref{eq:chart},
\[
 \operatorname{im}(\Inc)=\{g\in\mathfrak b^-\mid gG_i\subseteq F_i\text{ for all }i\in[n]\}.
\]
In particular, this linear space depends only on the two flags.

By Proposition~\ref{prop:flag-pairs}, to compute $c^w_{u,v}$ it suffices to count the pairs of flags in the two Richardson varieties of~\eqref{eq:pair} whose associated spaces contain a general matrix $g\in B^-$. We therefore seek parametrizations that give explicit representatives $L_F$ and $L_G$.

We recall how Deodhar decomposes an open Richardson variety into locally closed subvarieties and how Marsh and Rietsch parametrize each of these subvarieties. For the counting problem in Section~\ref{subsec:incidence}, we will need only the open dense component. In Section~\ref{sec:span}, we will need the parametrization of all the components over a division ring.

Fix $\gamma\le\tau$ and a reduced word $\boldsymbol{\tau}=s_{i_1}\cdots s_{i_\ell}$ for $\tau$. Write $\tau_{(0)}=1$ and $\tau_{(j)}=s_{i_1}\cdots s_{i_j}$ for the partial products. Given $\Fk\in\mathcal R^\circ_{\gamma,\tau}$, write $\Fk=AP_\tau\Ek$ with $A\in B^+$. Following Marsh and Rietsch~\cite[\S4.3]{MR04}, we associate to $\Fk$ the sequence of \emph{intermediate flags}
\[
 F_\bullet^{(j)}=AP_{\tau_{(j)}}\Ek,\qquad 0\le j\le\ell.
\]
Since $\boldsymbol{\tau}$ is reduced, these flags are independent of the choice of $A$. We start at $\Ek$ and end at $\Fk$. At step $j$, we exchange columns $i_j,i_j+1$ of $AP_{\tau_{(j-1)}}$, so only the $i_j$-dimensional subspace changes.

By construction, $F_\bullet^{(j)}\in B^+P_{\tau_{(j)}}\Ek$. The Deodhar decomposition groups flags $\Fk$ according to the $B^-$-orbits of their intermediate flags. We describe these sequences using subexpressions of $\boldsymbol{\tau}$.

\begin{definition}\label{def:subexpression}
A \emph{subexpression} of $\boldsymbol{\tau}$ for $\gamma$ is a word $\boldsymbol{\gamma}=\gamma_1\cdots\gamma_\ell$ with
\[
 \gamma_j\in\{1,s_{i_j}\}\quad\text{for all }1\le j\le\ell,
 \qquad \gamma_1\cdots\gamma_\ell=\gamma,
\]
where $1$ denotes the identity permutation. We say that $s_{i_j}$ is \emph{selected} if $\gamma_j=s_{i_j}$ and \emph{omitted} if $\gamma_j=1$. Write $\gamma_{(0)}=1$ and $\gamma_{(j)}=\gamma_1\cdots\gamma_j$ for the partial products.

The subexpression $\boldsymbol{\gamma}$ is \emph{distinguished} if, for every $1\le j\le\ell$,
\[
 \gamma_{(j)}\le\gamma_{(j-1)}s_{i_j}.
\]
Equivalently, a subexpression is distinguished if and only if it selects $s_{i_j}$ whenever right multiplication of $\gamma_{(j-1)}$ by $s_{i_j}$ decreases its length. We call such a position a \emph{descent}.

A distinguished subexpression is \emph{positive distinguished} if it has no descents. Equivalently,
\[
 \gamma_{(j-1)}\le\gamma_{(j)}\le\gamma_{(j-1)}s_{i_j}
 \qquad\text{for all }1\le j\le\ell.
\]
\end{definition}

The \emph{Deodhar component} indexed by $\boldsymbol{\gamma}$ consists of the flags $\Fk\in\mathcal R^\circ_{\gamma,\tau}$ for which
\[
 F_\bullet^{(j)}\in B^-P_{\gamma_{(j)}}\Ek
 \qquad\text{for all }0\le j\le\ell.
\]
In particular, omitting $s_{i_j}$ means that the flag changes at step $j$ but its $B^-$-orbit remains unchanged.

Deodhar~\cite{D85} proved that these components are nonempty precisely for the distinguished subexpressions and give a decomposition of $\mathcal R^\circ_{\gamma,\tau}$ into locally closed subvarieties~\cite[Theorem~4.2]{MR04}.

\begin{example}\label{ex:intermediate-flags}
Take $\gamma=1$ and $\boldsymbol{\tau}=s_1s_2s_1$ in $S_3$. Let $\Fk\in\mathcal R^\circ_{1,w_0}$. The sequence of intermediate flags is
\[
 (E_1\subset E_2)\longrightarrow(E_2\cap F_2\subset E_2)
 \longrightarrow(E_2\cap F_2\subset F_2)\longrightarrow(F_1\subset F_2).
\]
Indeed, the second step changes the plane while preserving the line, so $F_1^{(1)}=F_1^{(2)}=E_2\cap F_2$.

The only distinguished subexpressions for the identity are $1\,1\,1$ and $s_1\,1\,s_1$. Thus the first intermediate flag already determines the Deodhar component containing $\Fk$.

If $E_2\cap F_2=\Bbbk e_2$, the first intermediate flag is $P_{s_1}\Ek$, giving the subexpression $s_1\,1\,s_1$. Otherwise, since $E_2\cap F_2\ne E_1$, we have $E_2\cap F_2=\Bbbk(e_1+te_2)$ for some $t\in\Bbbk^\times$. The first intermediate flag then belongs to $B^-\Ek$, giving the subexpression $1\,1\,1$.
\end{example}

We now describe the Marsh--Rietsch parametrization of each Deodhar component. Write $E_{ij}$ for the matrix with a single $1$ in position $(i,j)$ and zeros elsewhere. For distinct $a,b\in[n]$, the matrices $\Id+tE_{ab}$ with $t\in\Bbbk$ form a root subgroup of $\mathrm{GL}_n(\Bbbk)$. It is positive if $a<b$ and negative if $a>b$. Following Marsh and Rietsch~\cite[\S2]{MR04}, for $1\le i<n$ we write
\[
 \mathsf x_i(t)=\Id+tE_{i,i+1},\qquad
 \mathsf y_i(t)=\Id+tE_{i+1,i}
\]
for the elements of the positive and negative simple root subgroups, respectively.

\begin{construction}\label{con:distinguished}
Fix a distinguished subexpression $\boldsymbol{\gamma}$ of $\boldsymbol{\tau}$ for $\gamma$. Write $J^\circ_{\boldsymbol{\gamma}}$ and $J^-_{\boldsymbol{\gamma}}$ for the sets of omitted positions and descents, respectively.

To construct a flag in the corresponding Deodhar component, we choose a parameter $q_j\in\Bbbk^\times$ at each omitted position and a parameter $c_j\in\Bbbk$ at each descent. We associate to each position $j$ a matrix
\[
 g_j=
 \begin{cases}
  P_{s_{i_j}}&\text{if }\gamma_{(j-1)}<\gamma_{(j)},\\
  \mathsf y_{i_j}(q_j)&\text{if }\gamma_{(j-1)}=\gamma_{(j)},\\
  \mathsf x_{i_j}(c_j)P_{s_{i_j}}&\text{if }\gamma_{(j-1)}>\gamma_{(j)}.
 \end{cases}
\]
Marsh and Rietsch~\cite[Definition~5.1 and Proposition~5.2]{MR04} proved that the map
\[
 \bigl((q_j)_{j\in J^\circ_{\boldsymbol{\gamma}}},(c_j)_{j\in J^-_{\boldsymbol{\gamma}}}\bigr)
 \longmapsto g_1\cdots g_\ell\Ek
\]
is an isomorphism from $(\Bbbk^\times)^{J^\circ_{\boldsymbol{\gamma}}}\times\Bbbk^{J^-_{\boldsymbol{\gamma}}}$ onto the Deodhar component indexed by $\boldsymbol{\gamma}$. Moreover, the intermediate flags of $\Fk=g_1\cdots g_\ell\Ek$ are precisely $F_\bullet^{(j)}=g_1\cdots g_j\Ek$ for $0\le j\le\ell$~\cite[Lemma~7.3]{MR04}.

Here we use ordinary permutation matrices in place of the signed representatives of~\cite{MR04}. Moving the diagonal sign factors to the right, where they fix $\Ek$, changes only the signs of some parameters. Since these sign changes define an automorphism of the parameter space, we obtain an isomorphism onto the same Deodhar component. Applying the same argument to each partial product shows that the description of the intermediate flags is preserved as well.
\end{construction}

\begin{example}\label{ex:intermediate-parameters}
We continue from Example~\ref{ex:intermediate-flags}. The two components are parametrized as follows.
\[
 \begin{aligned}
  1\,1\,1\qquad &(q_1,q_2,q_3)\longmapsto\mathsf y_1(q_1)\mathsf y_2(q_2)\mathsf y_1(q_3)\Ek,\\
  s_1\,1\,s_1\qquad &(q_2,c_3)\longmapsto P_{s_1}\mathsf y_2(q_2)\mathsf x_1(c_3)P_{s_1}\Ek.
 \end{aligned}
\]
In the first case, the first factor gives $E_2\cap F_2=\Bbbk(e_1+q_1e_2)$, while in the second it gives $E_2\cap F_2=\Bbbk e_2$, recovering the two possibilities in Example~\ref{ex:intermediate-flags}. The corresponding Deodhar components are isomorphic to $(\Bbbk^\times)^3$ and $\Bbbk^\times\times\Bbbk$, respectively.
\end{example}

We now specialize to the open Deodhar component. To obtain the matrices $L_F$ and $L_G$ in~\eqref{eq:chart}, we rewrite the product $g_1\cdots g_\ell$ of Construction~\ref{con:distinguished} in the form $LP_\gamma$, with $L$ lower unitriangular.

For each $\gamma\le\tau$, there is a unique positive distinguished subexpression of $\boldsymbol{\tau}$ for $\gamma$~\cite[Lemma~3.5]{MR04}. Since there are no descents, the only factors in the Marsh--Rietsch parametrization are permutation matrices and the matrices $\mathsf y_{i_j}(q_j)$ at omitted positions. Moreover, the selected reflections form a reduced word for $\gamma$, so there are $\ell(\tau)-\ell(\gamma)$ omissions.

For each omitted position $j$ put
\[
 a_j=\gamma_{(j-1)}(i_j+1),\qquad b_j=\gamma_{(j-1)}(i_j).
\]
The inequalities defining a positive distinguished subexpression give $\gamma_{(j-1)}<\gamma_{(j-1)}s_{i_j}$ and hence $a_j>b_j$.

\begin{lemma}\label{lem:deodhar-open}
Fix $\gamma\le\tau$ and a reduced word $\boldsymbol{\tau}$ for $\tau$. For the positive distinguished subexpression $\boldsymbol{\gamma}$ of $\boldsymbol{\tau}$ for $\gamma$, the map
\begin{equation}\label{eq:deodhar-product}
 (q_j)_{j\in J^\circ_{\boldsymbol{\gamma}}}
 \longmapsto
 \left(\prod_{j\in J^\circ_{\boldsymbol{\gamma}}}(\Id+q_jE_{a_jb_j})\right)P_\gamma E_\bullet
\end{equation}
is an isomorphism from $(\Bbbk^\times)^{J^\circ_{\boldsymbol{\gamma}}}$ onto the Deodhar component indexed by $\boldsymbol{\gamma}$, which is open and dense in $\mathcal R^\circ_{\gamma,\tau}$. The factors occur in increasing order of $j$.
\end{lemma}

\begin{proof}
Following Can and Saha~\cite[proof of Theorem~4.7]{CS25}, we move the permutation matrices in $g_1\cdots g_\ell$ to the right. At each omitted position $j$, conjugation by $P_{\gamma_{(j-1)}}$ sends $E_{i_j+1,i_j}$ to $E_{a_jb_j}$. Thus
\[
 P_{\gamma_{(j-1)}}\mathsf y_{i_j}(q_j)
 =(\Id+q_jE_{a_jb_j})P_{\gamma_{(j-1)}}.
\]
Applying this identity at the omitted positions from left to right gives~\eqref{eq:deodhar-product}. By Construction~\ref{con:distinguished}, the resulting map parametrizes the Deodhar component indexed by $\boldsymbol{\gamma}$. The map is regular since the entries of the product are polynomial in the $q_j$. Since $\boldsymbol{\gamma}$ is positive, the generalized Chamber Ansatz~\cite[Theorem~7.1(1) and Remark~7.2]{MR04} expresses each $q_j$, up to the sign changes described in Construction~\ref{con:distinguished}, as a Laurent monomial in the standard chamber minors. These minors are regular and nowhere vanishing on the component~\cite[Remark~6.5]{MR04}, so the inverse is regular as well.

Thus the map is an isomorphism, and the component has dimension $\ell(\tau)-\ell(\gamma)$. Since the component is locally closed in the irreducible variety $\mathcal R^\circ_{\gamma,\tau}$ of the same dimension, it is open and dense.
\end{proof}

We call the $q_j$ in~\eqref{eq:deodhar-product} the \emph{Deodhar parameters}. If $j_r$ is the $r$th smallest element of $J^\circ_{\boldsymbol{\gamma}}$, then $q_{j_r}$ is the parameter of the $r$th factor. Although~\eqref{eq:deodhar-product} holds for any reduced word for $\tau$, the resulting parametrization depends on this choice. This dependence will matter in Section~\ref{subsec:admissibility}, where we introduce labels and define consistency in terms of the valuations of the Deodhar parameters. Throughout the paper, unless otherwise specified, we use the reduced words given by the following construction.

\begin{construction}\label{con:deodhar}
Given $\gamma\le\tau$ in $S_n$, we choose a reduced word for $\tau$ and determine its positive distinguished subexpression for $\gamma$.

\noindent\textbf{Step~1. Choosing a reduced word for $\tau$.} We construct $\boldsymbol{\tau}$ recursively. For $n=1$, we take the empty word. For $n>1$, let $i$ be the position of $n$ in the one-line notation of $\tau$, and let $\tau'\in S_{n-1}$ be the permutation obtained by deleting $n$. If $\boldsymbol{\tau}'$ is our chosen reduced word for $\tau'$, we set
\[
 \boldsymbol{\tau}=\boldsymbol{\tau}'s_{n-1}\cdots s_i,
\]
where the appended word is empty if $i=n$. Viewed as a permutation in $S_n$, the product of the reflections in $\boldsymbol{\tau}'$ has one-line notation $\tau'(1)\cdots\tau'(n-1)n$. The appended reflections move $n$ one position at a time to the left until it reaches position $i$. Each exchange creates exactly one inversion, so $\boldsymbol{\tau}$ is reduced.

\noindent\textbf{Step~2. Determining the positive distinguished subexpression for $\gamma$.} Write $\boldsymbol{\tau}=s_{i_1}\cdots s_{i_\ell}$ for the reduced word chosen in Step~1. Recall that each omitted position $j$ contributes a factor $\Id+q_jE_{a_jb_j}$ to the parametrization, and that the indices $a_j,b_j$ are determined by the partial product $\gamma_{(j-1)}$.

Since we know the final product $\gamma_{(\ell)}=\gamma$, we work from right to left. At each position $j$, the preceding partial product is either $\gamma_{(j)}$ or $\gamma_{(j)}s_{i_j}$. The inequalities defining a positive distinguished subexpression force it to be the smaller of these two permutations in Bruhat order. Thus
\[
 \gamma_{(j-1)}=\min\{\gamma_{(j)},\gamma_{(j)}s_{i_j}\}
 \qquad\text{for }j=\ell,\ldots,1.
\]

Concretely, we begin with the one-line notation of $\gamma$ and read the reduced word $\boldsymbol{\tau}$ from right to left. Upon reaching $s_{i_j}$, we examine the entries in positions $i_j$ and $i_j+1$ of the current permutation $\gamma_{(j)}$. If these entries are in decreasing order, we select $s_{i_j}$ and exchange them. Otherwise, we omit $s_{i_j}$ and leave the permutation unchanged. In either case, the resulting permutation is $\gamma_{(j-1)}$. The scan ends at the identity.

In particular, our choice of reduced word for the longest permutation is
\[
 \boldsymbol{w}_0=s_1(s_2s_1)\cdots(s_{n-1}\cdots s_1).
\]
Given $\gamma\le\tau$ in one-line notation, both steps can be carried out in deterministic polynomial time.
\end{construction}

\begin{example}\label{ex:deodhar}
Take $\tau=2413$ and $\gamma=2143$. Deleting $4$ from $\tau$ gives $\tau'=213$, for which $\boldsymbol{\tau}'=s_1$. Since $4$ occupies the second position in $\tau$, we append $s_3s_2$ to obtain $\boldsymbol{\tau}=s_1s_3s_2$. Reading this word from right to left, starting with $\gamma$, gives
\[
 2143\xrightarrow{\text{omit }s_2}2143
 \xrightarrow{\text{select }s_3}2134
 \xrightarrow{\text{select }s_1}1234.
\]
Writing the factors in their original order gives $\boldsymbol{\gamma}=s_1s_3\,1$. The only omitted position is $j=3$, where $i_3=2$ and $\gamma_{(2)}=2143$. Thus $a_3=\gamma_{(2)}(3)=4$ and $b_3=\gamma_{(2)}(2)=1$, so the flags in the open Deodhar component are $(\Id+q_3E_{41})P_\gamma E_\bullet$ for $q_3\in\Bbbk^\times$. In the Marsh--Rietsch parametrization, the omitted reflection contributes the factor $\mathsf y_2(q_3)$. Indeed,
\[
 P_{s_1}P_{s_3}\mathsf y_2(q_3)=(\Id+q_3E_{41})P_{s_1}P_{s_3}.\qedhere
\]
\end{example}

\subsection{Counting solutions in Deodhar coordinates}\label{subsec:incidence}
For the rest of this section fix a balanced triple $\mathbf w=(u,v;w)$ with $u\le w$ and $v\le w$. We apply Lemma~\ref{lem:deodhar-open} to both Richardson varieties in~\eqref{eq:pair} using the reduced words from Construction~\ref{con:deodhar}. With $\gamma=w_0w$ in~\eqref{eq:deodhar-product}, the choices $\tau=w_0u$ and $\tau=w_0v$ give $L_F$ and $L_G$ in~\eqref{eq:chart}, respectively.

Write $x_r$ for the Deodhar parameter of the $r$th factor in $L_F$ and $y_r$ for that of the $r$th factor in $L_G$. The list $x$ has length $\ell(w_0u)-\ell(w_0w)=\ell(w)-\ell(u)=\ell(v)$, where the last equality uses balance. Similarly, $y$ has length $\ell(u)$. When $\ell(w)=0$ both products are empty.

Put $q=(x,y)$ and write $\Inc(q)$ for the incidence matrix of Definition~\ref{def:incidence-matrix} corresponding to $L_F,L_G$. With $s=\operatorname{lex}_{I_w}(S)$, the incidence equation~\eqref{eq:chart} becomes $g=\Inc(q)s$. By Lemma~\ref{lem:allowed-positions}\eqref{item:stabilizer-projection}, each $\Inc(q)$ has rank $M$. Thus its image has codimension $N-M=\ell(w)$, precisely the dimension of the parameter space.

Let $K$ be a field extension of $\Bbbk$ and fix $g\in B^-(K)$. Solving~\eqref{eq:chart} for $S$ gives $S=L_F^{-1}gL_G$. Thus $g\in\operatorname{im}\Inc(q)$ precisely when the lower triangular entries of $L_F^{-1}gL_G$ outside $I_w$ vanish. These $N-M=\ell(w)$ polynomial equations in the $\ell(w)$ nonzero Deodhar parameters define the \emph{scheme of solutions} $\mathcal X_g$ over $K$.

To count the pairs satisfying~\eqref{eq:pair} in Deodhar coordinates, we must show that for general $g$ every such pair lies in the product of the two open Deodhar components.

\begin{proposition}\label{prop:incidence-count}
Let $\mathbf w=(u,v;w)$ be a balanced triple with $u\le w$ and $v\le w$. There exists a nonempty Zariski open subset $\mathcal U_{\mathbf w}\subseteq B^-$, defined over $\Bbbk$, with the following property.

For every algebraically closed extension $K$ of $\Bbbk$ and every $g\in\mathcal U_{\mathbf w}(K)$, the scheme of pairs of flags satisfying~\eqref{eq:pair} lies in the product of the two open Deodhar components. Moreover, the Deodhar parametrizations induce an isomorphism of $K$-schemes from $\mathcal X_g$ onto this scheme of pairs.

In particular, $\mathcal X_g$ is reduced and
\[
 c^w_{u,v}
 =\bigl|\mathcal X_g(K)\bigr|=\#\bigl\{q\in(K^\times)^{\ell(w)}\mid g\in\operatorname{im}\Inc(q)\bigr\}.
\]
\end{proposition}

\begin{proof}
Consider the complement of the product of the two open Deodhar components in $\mathcal R^\circ_{w_0w,w_0u}\times\mathcal R^\circ_{w_0w,w_0v}$. By Lemma~\ref{lem:deodhar-open}, the product of the components is open and dense in this irreducible variety of dimension $\ell(w)$. Its complement, if nonempty, therefore has dimension at most $\ell(w)-1$.

For each pair in the complement, the construction at the start of Section~\ref{subsec:charts} still gives an $M$-dimensional space of lower triangular matrices $A$ satisfying $AG_i\subseteq F_i$ for all $i$. As the pair and $A$ vary, these conditions cut out the common zero locus of the bundle maps $G_i\to\Bbbk^n/F_i$ induced by $A$. The projection of this locus onto the complement has fibers of dimension $M$, so the set of triples $(F_\bullet,G_\bullet,A)$ has dimension at most
\[
 \ell(w)-1+M=N-1.
\]
Let $\mathcal U_{\mathrm{Deo}}$ be the complement in $B^-$ of the closure in $\mathfrak b^-$ of the projection of these triples onto the matrix coordinate. Since $\dim B^-=N$, the set $\mathcal U_{\mathrm{Deo}}$ is a nonempty open subset of $B^-$ defined over $\Bbbk$.

Let $K$ be an algebraically closed extension of $\Bbbk$. For every $g\in\mathcal U_{\mathrm{Deo}}(K)$, the scheme of pairs in~\eqref{eq:pair} lies in the product of the two open Deodhar components. By Lemma~\ref{lem:deodhar-open}, the Deodhar parametrizations identify this product with the parameter space. In these coordinates, the condition $F_\bullet=gG_\bullet$ says that $L_F^{-1}gL_G$ stabilizes $P_{w_0w}E_\bullet$.

Over any commutative $\Bbbk$-algebra, an invertible matrix stabilizes $P_{w_0w}E_\bullet$ precisely when it is upper triangular in the ordered basis $e_{(w_0w)(1)},\ldots,e_{(w_0w)(n)}$. Thus the entries below the diagonal in this basis cut out the stabilizer in $B^-$ scheme-theoretically. Pulling these equations back along $q\mapsto L_F^{-1}gL_G$ cuts out the scheme of pairs in~\eqref{eq:pair}. In the standard basis, after omitting entries that vanish identically on $B^-$, these are precisely the $\ell(w)$ equations defining $\mathcal X_g$. This proves the asserted isomorphism.

It remains to establish reducedness and the count. Let $\mathcal Z^\times$ be as in the proof of Theorem~\ref{thm:schubert-transversality} with $r=3$. There we showed that $\overline{\operatorname{pr}_1(\mathcal Z^\times)}$ is a proper closed subset of $\Fl(n)^3$. Put
\[
 \mathcal U_{\mathbf w}\coloneqq
 \bigl\{g\in\mathcal U_{\mathrm{Deo}}\mid
 (E_\bullet,gE_\bullet,P_{w_0}E_\bullet)
 \notin\overline{\operatorname{pr}_1(\mathcal Z^\times)}\bigr\}.
\]
This is an open subset of $B^-$ defined over $\Bbbk$.

To see that $\mathcal U_{\mathbf w}$ is nonempty, choose a triple of reference flags outside $\overline{\operatorname{pr}_1(\mathcal Z^\times)}$ whose first and third flags are opposite. Since this closed subset is invariant under simultaneous changes of coordinates, we may take the first and third flags to be $E_\bullet$ and $P_{w_0}E_\bullet$, respectively. The possible second flags therefore form a nonempty open subset of $\Fl(n)$. Since $\mathcal U_{\mathrm{Deo}}E_\bullet$ is dense in $\Fl(n)$, this open subset contains $gE_\bullet$ for some $g\in\mathcal U_{\mathrm{Deo}}$.

Now let $g\in\mathcal U_{\mathbf w}(K)$. The image of the projection of $\mathcal Z^\times$ after extending scalars to $K$ remains contained in the extension of $\overline{\operatorname{pr}_1(\mathcal Z^\times)}$ to $K$. Thus Lemma~\ref{lem:conormal-bound}\eqref{item:conormal-criterion} gives transversality for the triple $(E_\bullet,gE_\bullet,P_{w_0}E_\bullet)$. The argument of Proposition~\ref{prop:flag-pairs} now shows that the scheme of pairs in~\eqref{eq:pair} consists of $c^w_{u,v}$ reduced points.
\end{proof}

Write $g_p=g_{ij}$ for a lower triangular position $p=(i,j)$. We now use~\eqref{eq:incidence-matrix-change} to express the incidence equation in terms of $M$ entries of $g$.

\begin{lemma}\label{lem:inc-coordinates}
Let $I$ be a set of $M$ lower triangular positions. On the open subset of the parameter space where $\Inc_I(q)$ is invertible, $\mathcal X_g$ is defined by
\begin{equation}\label{eq:inc-sum}
 g_p=\sum_{a\in I}\left(\Inc(q)\Inc_I(q)^{-1}\right)_{p,a}g_a
 \qquad\text{for each }p\notin I.
\end{equation}
Write $\Delta(q)=\det\Inc_I(q)$. For $p\notin I$ and $a\in I$, let $\Delta_{p,a}(q)$ be the determinant of the matrix obtained by replacing row $a$ of $\Inc_I(q)$ with row $p$ of $\Inc(q)$, leaving the other rows in place. Then
\[
 \bigl(\Inc(q)\Inc_I(q)^{-1}\bigr)_{p,a}
 =\frac{\Delta_{p,a}(q)}{\Delta(q)}.
\]
Both determinants have degree at most $M$ in each Deodhar parameter.
\end{lemma}

\begin{proof}
Equation~\eqref{eq:inc-sum} is the scalar form of~\eqref{eq:incidence-matrix-change} at the positions outside $I$. To see that these equations define $\mathcal X_g$, observe that adjoining $S=L_F^{-1}gL_G$ does not change this scheme. On the given open subset, the equations indexed by $I$ determine $s=\Inc_I(q)^{-1}\operatorname{lex}_I(g)$. Substituting into the remaining equations gives~\eqref{eq:inc-sum}.

Cramer's rule gives the stated determinant ratios. Each Deodhar parameter occurs in just one factor of $L_F$ or $L_G$, and $(\Id+tE_{ij})^{-1}=\Id-tE_{ij}$ for $i>j$. Thus the entries of $\Inc(q)$ are multiaffine by~\eqref{eq:scalar-incidence-entry}. Since every term in either determinant expansion is a product of $M$ entries, the degree bound follows.
\end{proof}

For fixed $q$ with $\Inc_I(q)$ invertible, the $M$ entries $g_a$ with $a\in I$ thus serve as coordinates on $\operatorname{im}\Inc(q)$. By Lemma~\ref{lem:allowed-positions}\eqref{item:stabilizer-projection}, we may always take $I=I_w$. For the construction of labels in Section~\ref{subsec:admissibility}, however, we will choose $I$ separately for each solution.

To study~\eqref{eq:inc-sum} for a general $g$, we take the $N$ entries on and below the diagonal to be independent indeterminates over $\Bbbk$. Thus $g$ is a matrix over the rational function field
\[
 \Bbbk(g)\coloneqq\operatorname{Frac}\bigl(\Bbbk[g_p:p\text{ a lower triangular position}]\bigr).
\]

The coordinates of the flags solving~\eqref{eq:pair} need not be rational functions of the entries of $g$. We therefore fix an algebraic closure $\overline{\Bbbk(g)}$ of $\Bbbk(g)$ and consider complete flags in $\overline{\Bbbk(g)}^n$. For $q\in(\overline{\Bbbk(g)}^\times)^{\ell(w)}$, the incidence matrix now defines a linear map $\Inc(q)\colon \overline{\Bbbk(g)}^M\to \overline{\Bbbk(g)}^N$. We now regard $\mathcal X_g$ as a scheme over $\Bbbk(g)$ and write
\[
 \Sol_g(\mathbf w)=\mathcal X_g\bigl(\overline{\Bbbk(g)}\bigr)=\bigl\{q\in(\overline{\Bbbk(g)}^\times)^{\ell(w)}\mid g\in\operatorname{im}\Inc(q)\bigr\}.
\]
Since the lower triangular entries of $g$ are algebraically independent over $\Bbbk$ and $\mathcal U_{\mathbf w}$ is a nonempty open subset of $B^-$ defined over $\Bbbk$, we have $g\in\mathcal U_{\mathbf w}(\overline{\Bbbk(g)})$. Proposition~\ref{prop:incidence-count} therefore implies that $\mathcal X_g$ is reduced after extending scalars to $\overline{\Bbbk(g)}$ and
\begin{equation}\label{eq:generic-count}
 c^w_{u,v}=\bigl|\Sol_g(\mathbf w)\bigr|.
\end{equation}

\subsection{Consistent labels and the weight formula}\label{subsec:admissibility}
By~\eqref{eq:generic-count}, our goal is to count the elements of $\Sol_g(\mathbf w)$ without finding them individually. To this end, we use valuations to group the solutions by labels. We give a criterion for determining which labels occur and a formula for the number of solutions carrying each such label.

To associate a label to each solution, we need a way to distinguish one summand in each equation in~\eqref{eq:inc-sum}. We now introduce a valuation for this purpose. For each lower triangular position $p$, choose a vector $\omega_p\in\Q^N$ so that the resulting family $\omega=(\omega_p)_p$ is linearly independent over $\Q$. We write $\omega_{ij}=\omega_p$ whenever $p=(i,j)$. We order $\Q^N$ lexicographically, so that $\alpha<\beta$ if $\alpha_i<\beta_i$ at the first index $i$ for which $\alpha_i\ne\beta_i$.

For a monomial with coefficient $c\in\Bbbk^\times$, define its \emph{valuation} by
\[
 \nu_\omega\left(c\prod_p g_p^{m_p}\right)
 =\sum_p m_p\omega_p.
\]
In particular, $\nu_\omega(g_p)=\omega_p$ and $\nu_\omega(c)=0$ for every $c\in\Bbbk^\times$. By linear independence, distinct exponent vectors give distinct valuations. Thus, after collecting like terms, each nonzero polynomial $f$ has a unique term of least valuation, called its \emph{lowest term}. We define $\nu_\omega(f)$ to be the valuation of this term. For nonzero polynomials $f$ and $h$, we set
\[
 \nu_\omega(f/h)=\nu_\omega(f)-\nu_\omega(h),\qquad \nu_\omega(0)=+\infty.
\]
The lowest term of $f/h$ is the quotient of the lowest terms of $f$ and $h$.

Since the lowest term of a product is the product of the lowest terms, these definitions are independent of the choice of numerator and denominator. The resulting map $\nu_\omega:\Bbbk(g)^\times\to\Q^N$ is a valuation. That is,
\begin{equation}\label{eq:valuation-laws}
 \nu_\omega(fh)=\nu_\omega(f)+\nu_\omega(h),\qquad
 \nu_\omega(f+h)\ge\min\{\nu_\omega(f),\nu_\omega(h)\},
\end{equation}
with equality in the second relation whenever $\nu_\omega(f)\ne\nu_\omega(h)$.

To compare the summands in~\eqref{eq:inc-sum} at a solution, we need the valuations of the Deodhar parameters. We use the following extension theorem for valuations.

\begin{lemma}\label{lem:valuation-extension}
Let $F\subseteq L$ be an algebraic field extension. Every valuation on $F$ extends to a valuation on $L$. For every such extension $\lambda$ and every $h\in L^\times$, some positive integer multiple of $\lambda(h)$ belongs to $\lambda(F^\times)$.
\end{lemma}

\begin{proof}
The first assertion is Lang's extension theorem~\cite[Chapter~XII, \S4, Theorem~4.1]{Lan02}. For the second, restrict $\lambda$ to the finite extension $F\subseteq F(h)$ and apply~\cite[Chapter~XII, \S4, Corollary~4.3]{Lan02}.
\end{proof}

Fix an extension of $\nu_\omega$ to $\overline{\Bbbk(g)}$, which we also denote by $\nu_\omega$. For each $h\in \overline{\Bbbk(g)}^\times$, Lemma~\ref{lem:valuation-extension} lets us identify $\nu_\omega(h)$ with $\nu_\omega(f)/m\in\Q^N$ for some $f\in\Bbbk(g)^\times$ and positive integer $m$. This identification depends only on the valuation ring, since $\nu_\omega(h)=\nu_\omega(f)/m$ precisely when $h^m/f$ is a unit. We use the same convention for algebraic extensions throughout.

\begin{definition}\label{def:label}
A \emph{label} $L=(\mathcal P,\mathcal E)$ for $\mathbf w$ consists of the following data.
\begin{enumerate}[label=\textup{(\roman*)},ref=\roman*]
\item\label{item:label-partition} A set partition $\mathcal P$ of the $N$ lower triangular positions into $M$ nonempty blocks.
\item\label{item:label-exponents} A nonsingular $\ell(w)\times\ell(w)$ integer matrix $\mathcal E$ with entries in $[-M,M]$, called the \emph{exponent matrix}.
\end{enumerate}
The lexicographically least position in each block of $\mathcal P$ is its \emph{anchor}. Write $\mathcal A$ for the set of anchors and $a(p)$ for the anchor of the block containing $p$.

Since $N-M=\ell(w)$, we index the rows of $\mathcal E$ by the nonanchor positions in lexicographic order and its columns by the Deodhar parameters in the order $x_1,\ldots,x_{\ell(v)},y_1,\ldots,y_{\ell(u)}$. For $p\notin\mathcal A$, write $\mathcal E_p$ for the row indexed by $p$. The \emph{weight} of $L$ is $|\det\mathcal E|$. We write $\Lab(\mathbf w)$ for the finite set of all labels for $\mathbf w$.
\end{definition}

For fixed $\omega$, a label is a finite encoding of possible valuations of the Deodhar parameters. For an ordered tuple $(v_i)_{i=1}^m$ of vectors in $\Q^N$, write $[v_i]_{i=1}^m$ for the $m\times N$ matrix whose $i$th row is $v_i$. For scalars $a_1,\ldots,a_m$, we write $[a_i]_{i=1}^m$ for the column vector with $i$th entry $a_i$. We omit the bounds on $i$ when they are clear. In particular, listing the Deodhar parameters $q=(q_1,\ldots,q_{\ell(w)})$ in the order of the columns of $\mathcal E$, we obtain the map
\[
 (\overline{\Bbbk(g)}^\times)^{\ell(w)}\longrightarrow\Mat_{\ell(w)\times N}(\Q),
 \qquad
 q\longmapsto[\nu_\omega(q_i)]_{i=1}^{\ell(w)}=
 \begin{pmatrix}
  \nu_\omega(q_1)\\
  \vdots\\
  \nu_\omega(q_{\ell(w)})
 \end{pmatrix}.
\]
For an integer tuple $\mathbf{k}=(k_1,\ldots,k_{\ell(w)})$, write $q^{\mathbf{k}}=q_1^{k_1}\cdots q_{\ell(w)}^{k_{\ell(w)}}$ for the corresponding Laurent monomial. In particular, $q^{\mathcal E_p}$ denotes the Laurent monomial whose exponents are the entries of the row $\mathcal E_p$.

\begin{definition}\label{def:carries}
Let $L=(\mathcal P,\mathcal E)\in\Lab(\mathbf w)$ have anchor set $\mathcal A$. We say that a solution $q\in\Sol_g(\mathbf w)$ \emph{carries} $L$ if, for every $p\notin\mathcal A$,
\[
 \nu_\omega(g_p)=\nu_\omega\bigl(q^{\mathcal E_p}g_{a(p)}\bigr).
\]
\end{definition}

For each nonanchor position $p$, the partition selects the anchor entry $g_{a(p)}$ and the exponent matrix supplies the factor $q^{\mathcal E_p}$. We now show that these data determine all the parameter valuations. In matrix products, we regard $\mathbf{k}$ as a row vector. Thus, by~\eqref{eq:valuation-laws},
\[
 \nu_\omega(q^{\mathbf{k}})
 =\sum_{i=1}^{\ell(w)}k_i\nu_\omega(q_i)
 =\mathbf{k}\,[\nu_\omega(q_i)]_i.
\]

\begin{lemma}\label{lem:label-valuations}
Fix linearly independent valuations $\omega_p\in\Q^N$ for the $N$ lower triangular positions $p$ and a label $L=(\mathcal P,\mathcal E)\in\Lab(\mathbf w)$ with anchor set $\mathcal A$. There is a unique matrix $Q_{\omega,L}\in\Mat_{\ell(w)\times N}(\Q)$ satisfying
\begin{equation}\label{eq:orders}
 \mathcal E_p\,Q_{\omega,L}=\omega_p-\omega_{a(p)}\qquad\text{for all }p\notin\mathcal A.
\end{equation}
We call $Q_{\omega,L}$ the \emph{matrix of parameter valuations prescribed by $L$}. A solution $q\in\Sol_g(\mathbf w)$ carries $L$ if and only if
\[
 [\nu_\omega(q_i)]_i=Q_{\omega,L}.
\]
Moreover, $Q_{\omega,L}$ has the following properties.
\begin{enumerate}[label=\textup{(\roman*)},ref=\roman*]
\item\label{item:label-basis} The rows of $Q_{\omega,L}$ together with the anchor valuations $\omega_a$ for $a\in\mathcal A$ form a basis of $\Q^N$.
\item\label{item:label-unique} For each $p\notin\mathcal A$, the only $a\in\mathcal A$ and $\mathbf{k}\in\mathbb Z^{\ell(w)}$ satisfying
\[
 \mathbf{k}\,Q_{\omega,L}+\omega_a=\omega_p
\]
are $a=a(p)$ and $\mathbf{k}=\mathcal E_p$.
\end{enumerate}
\end{lemma}

\begin{proof}
Since $\mathcal E$ is nonsingular over $\Q$, the system~\eqref{eq:orders} has a unique solution. For each nonanchor position $p$ we have
\[
 \nu_\omega\bigl(q^{\mathcal E_p}g_{a(p)}\bigr)=\mathcal E_p\,[\nu_\omega(q_i)]_i+\omega_{a(p)}.
\]
Thus the equalities in Definition~\ref{def:carries} hold precisely when $[\nu_\omega(q_i)]_i$ solves~\eqref{eq:orders}.

In each block with anchor $a$, retain $\omega_a$ and replace each other $\omega_p$ by $\omega_p-\omega_a$. This is an invertible change of basis. Multiplying the matrix of differences on the left by $\mathcal E^{-1}$ gives the rows of $Q_{\omega,L}$, proving~\eqref{item:label-basis}.

By~\eqref{eq:orders}, $\omega_p=\mathcal E_p\,Q_{\omega,L}+\omega_{a(p)}$. Uniqueness of coordinates in this basis gives~\eqref{item:label-unique}.
\end{proof}

For $L\in\Lab(\mathbf w)$, define
\[
 \Par_\omega(L)\coloneqq
 \bigl\{q\in(\overline{\Bbbk(g)}^\times)^{\ell(w)}\mid [\nu_\omega(q_i)]_i=Q_{\omega,L}\bigr\}.
\]
We have the following commutative diagram, in which both squares are Cartesian.
\[
\begin{tikzcd}[row sep=2em,column sep=3.5em]
 \Sol_g(\mathbf w)\cap\Par_\omega(L)
   \arrow[r,hook] \arrow[d,hook]
   & \Par_\omega(L) \arrow[r,"{q\mapsto Q_{\omega,L}}"] \arrow[d,hook]
   &[4em] \{Q_{\omega,L}\} \arrow[d,hook] \\
 \Sol_g(\mathbf w) \arrow[r,hook]
   & (\overline{\Bbbk(g)}^\times)^{\ell(w)}
     \arrow[r,"{q\mapsto[\nu_\omega(q_i)]_i}"]
   & \Mat_{\ell(w)\times N}(\Q)
\end{tikzcd}
\]
By Lemma~\ref{lem:label-valuations}, the upper-left corner is precisely the set of solutions carrying $L$. We wish to determine when this set is nonempty and, in that case, how many points it contains.

By definition, the intersection $\Sol_g(\mathbf w)\cap\Par_\omega(L)$ is nonempty precisely when there exists $q\in\Par_\omega(L)$ such that $g\in\operatorname{im}\Inc(q)$. We first consider the weaker requirement that this image contain a matrix whose entries have the same valuations as those of $g$.

\begin{definition}\label{def:admissible}
A label $L\in\Lab(\mathbf w)$ is \emph{consistent} with respect to $\omega$ if there exist $q\in\Par_\omega(L)$ and $h\in\operatorname{im}\Inc(q)$ such that
\[
 \nu_\omega(h_p)=\omega_p
 \qquad\text{for every lower triangular position }p.
\]
We write $\Lab_\omega(\mathbf w)$ for the set of consistent labels.
\end{definition}

Every label carried by a solution is therefore consistent. In Section~\ref{sec:count}, we will prove the converse and show that the number of solutions carrying a consistent label is precisely its weight.

To study consistency, we express the incidence equation in anchor coordinates. Fix a label $L$ with anchor set $\mathcal A$. For any $q\in(\overline{\Bbbk(g)}^\times)^{\ell(w)}$ for which $\Inc_{\mathcal A}(q)$ is invertible, the change of coordinates~\eqref{eq:incidence-matrix-change} with $I=\mathcal A$ gives the matrix
\[
 \hatInc(q)=\Inc(q)\Inc_{\mathcal A}(q)^{-1}.
\]
The $N\times M$ matrix $\hatInc(q)$ has the same image as $\Inc(q)$. Its columns are indexed by $\mathcal A$, and its rows indexed by $\mathcal A$ form the identity matrix.

It follows that every matrix $h\in\operatorname{im}\Inc(q)$ is uniquely determined by its anchor entries. Indeed, by~\eqref{eq:incidence-matrix-change},
\[
 h_p=\sum_{a\in\mathcal A}\hatInc(q)_{p,a}\,h_a
 \qquad\text{for every lower triangular position }p.
\]
In particular, by Lemma~\ref{lem:inc-coordinates}, $q$ belongs to $\Sol_g(\mathbf w)$ if and only if it satisfies the \emph{anchor equations}
\begin{equation}\label{eq:graph}
 g_p=\sum_{a\in\mathcal A}\hatInc(q)_{p,a}\,g_a \qquad\text{for every }p\notin\mathcal A.
\end{equation}
For consistency, however, Definition~\ref{def:admissible} allows the anchor entries $h_a$ to differ from $g_a$, provided that $\nu_\omega(h_a)=\omega_a$. We therefore study how the valuations of the resulting sums depend on the choice of the Deodhar parameters and the anchor entries.

\begin{lemma}\label{lem:valuation-fiber}
Let $L\in\Lab(\mathbf w)$ have anchor set $\mathcal A$. Then $\Par_\omega(L)$ is nonempty. Let $q\in\Par_\omega(L)$ and let $t=(t_a)_{a\in\mathcal A}$ be a tuple of elements of $\overline{\Bbbk(g)}^\times$ satisfying $\nu_\omega(t_a)=\omega_a$ for every $a\in\mathcal A$.

The Deodhar parameters $q_1,\ldots,q_{\ell(w)}$ and the entries $t_a$ are algebraically independent over $\Bbbk$. The valuation of every nonzero polynomial over $\Bbbk$ in these elements is independent of the choice of $q$ and $t$. Moreover, for any coefficients $f_a$ in the subfield $\Bbbk(q)=\Bbbk(q_1,\ldots,q_{\ell(w)})$ of $\overline{\Bbbk(g)}$,
\begin{equation}\label{eq:anchor-combination}
 \nu_\omega\Bigl(\sum_{a\in\mathcal A}f_a t_a\Bigr)
 =\min_{a\in\mathcal A}\bigl\{\nu_\omega(f_a)+\omega_a\bigr\}.
\end{equation}
\end{lemma}

\begin{proof}
Since the $\omega_p$ form a basis of $\Q^N$, we can write each row of $Q_{\omega,L}$ as $\frac{1}{m}\sum_p b_p\omega_p$ for some positive integer $m$ and integers $b_p$. An $m$th root of $\prod_p g_p^{b_p}$ exists in $\overline{\Bbbk(g)}$ and has precisely this valuation. Choosing such a root for each row gives a point of $\Par_\omega(L)$.

By Lemma~\ref{lem:label-valuations}\eqref{item:label-basis}, the valuations of the $q_i$ and the $t_a$ form a basis of $\Q^N$. Thus distinct monomials in these elements have distinct valuations. After collecting like terms in a nonzero polynomial, the same term has least valuation for every choice of $q$ and $t$. By~\eqref{eq:valuation-laws}, the valuation of the polynomial equals that of this term.

In particular, the $q_i$ and the $t_a$ are algebraically independent over $\Bbbk$. Taking quotients, we see that the valuation of every nonzero rational function over $\Bbbk$ in these elements is also independent of the choice of $q$ and $t$. As for $\Bbbk(g)$, its lowest term is the quotient of the lowest terms of the numerator and denominator.

To prove~\eqref{eq:anchor-combination}, multiply $\sum_{a\in\mathcal A}f_a t_a$ by a common denominator of the $f_a$. Every monomial in the summand indexed by $a$ now contains $t_a$ and no other anchor entry. Thus no monomial can cancel between different summands. Since distinct monomials have distinct valuations, the valuation of the sum is the minimum of the valuations of its summands. Dividing by the common denominator gives~\eqref{eq:anchor-combination}.
\end{proof}

We can now characterize consistency using the incidence matrix at any one point of $\Par_\omega(L)$. For a consistent label, the partition and exponent matrix determine the lowest term, up to a nonzero scalar, on the right-hand side of each anchor equation.

\begin{lemma}\label{lem:consistent-terms}
Let $L=(\mathcal P,\mathcal E)\in\Lab(\mathbf w)$ have anchor set $\mathcal A$, and let $q\in\Par_\omega(L)$. Then $L$ is consistent with respect to $\omega$ if and only if $\Inc_{\mathcal A}(q)$ is invertible and
\begin{equation}\label{eq:graphbounds}
 \min_{a\in\mathcal A}\bigl\{\nu_\omega\bigl(\hatInc(q)_{p,a}\bigr)+\omega_a\bigr\}=\omega_p
 \qquad\text{for every lower triangular position }p.
\end{equation}
If $L$ is consistent, then the minimum in~\eqref{eq:graphbounds} is attained uniquely at $a=a(p)$. Moreover, for each nonanchor position $p$, the lowest term of $\hatInc(q)_{p,a(p)}$ is $cq^{\mathcal E_p}$ for some $c\in\Bbbk^\times$.
\end{lemma}

\begin{proof}
Suppose first that $L$ is consistent. By Definition~\ref{def:admissible}, choose $r\in\Par_\omega(L)$ and $h\in\operatorname{im}\Inc(r)$ such that $\nu_\omega(h_p)=\omega_p$ for every lower triangular position $p$.

By Lemma~\ref{lem:valuation-fiber} with $t_a=h_a$ for $a\in\mathcal A$, the anchor entries of $h$ are linearly independent over $\Bbbk(r)$. Since $h\in\operatorname{im}\Inc(r)$, any linear dependence over $\Bbbk(r)$ among the rows of $\Inc_{\mathcal A}(r)$ would give a linear dependence among these entries. Thus $\Inc_{\mathcal A}(r)$ is invertible.

Applying~\eqref{eq:incidence-matrix-change} and~\eqref{eq:anchor-combination} gives
\[
 \omega_p=\nu_\omega(h_p)
 =\nu_\omega\Bigl(\sum_{a\in\mathcal A}\hatInc(r)_{p,a}h_a\Bigr)
 =\min_{a\in\mathcal A}\bigl\{\nu_\omega\bigl(\hatInc(r)_{p,a}\bigr)+\omega_a\bigr\}.
\]
The determinant of $\Inc_{\mathcal A}(r)$ is a polynomial in the parameters, and the entries of $\hatInc(r)$ are rational functions of them. By Lemma~\ref{lem:valuation-fiber}, the determinant remains nonzero and the valuations of these entries are unchanged when we replace $r$ by $q$. Thus $\Inc_{\mathcal A}(q)$ is invertible and \eqref{eq:graphbounds} holds.

For $p\notin\mathcal A$, let $a$ be any anchor attaining the minimum in~\eqref{eq:graphbounds}. Since $\omega_p$ is finite, $\hatInc(q)_{p,a}$ is nonzero. Write its lowest term as $cq^{\mathbf{k}}$ with $c\in\Bbbk^\times$. Then
\[
 \mathbf{k}\,Q_{\omega,L}+\omega_a=\omega_p.
\]
Lemma~\ref{lem:label-valuations}\eqref{item:label-unique} gives both $a=a(p)$ and $\mathbf{k}=\mathcal E_p$. This proves uniqueness of the minimizing anchor and identifies the lowest term for $p\notin\mathcal A$. For $p\in\mathcal A$, the minimum is attained uniquely at $a=p$ since the anchor rows of $\hatInc(q)$ form the identity.

Conversely, suppose that $\Inc_{\mathcal A}(q)$ is invertible and that~\eqref{eq:graphbounds} holds. Then there is a unique $h\in\operatorname{im}\Inc(q)$ satisfying $h_a=g_a$ for every $a\in\mathcal A$. By~\eqref{eq:anchor-combination} and~\eqref{eq:graphbounds}, we have $\nu_\omega(h_p)=\omega_p$ for every lower triangular position $p$. Thus $L$ is consistent by Definition~\ref{def:admissible}.
\end{proof}

\begin{corollary}\label{cor:consistent-anchors}
Let $L\in\Lab_\omega(\mathbf w)$ have anchor set $\mathcal A$. For any $q\in\Par_\omega(L)$ and any tuple $t=(t_a)_{a\in\mathcal A}$ of elements of $\overline{\Bbbk(g)}^\times$ with $\nu_\omega(t_a)=\omega_a$ for every $a\in\mathcal A$, there is a unique matrix $h\in\operatorname{im}\Inc(q)$ satisfying $h_a=t_a$ for every $a\in\mathcal A$. Moreover,
\[
 \nu_\omega(h_p)=\omega_p
 \qquad\text{for every lower triangular position }p.
\]
The set $\Lab_\omega(\mathbf w)$ is independent of the choice of extension of $\nu_\omega$ to $\overline{\Bbbk(g)}$.
\end{corollary}

\begin{proof}
By Lemma~\ref{lem:consistent-terms}, $\Inc_{\mathcal A}(q)$ is invertible. Thus the anchor entries give coordinates on $\operatorname{im}\Inc(q)$, proving the existence and uniqueness of $h$. By~\eqref{eq:incidence-matrix-change}, \eqref{eq:anchor-combination} and~\eqref{eq:graphbounds},
\[
 \nu_\omega(h_p)
 =\nu_\omega\Bigl(\sum_{a\in\mathcal A}\hatInc(q)_{p,a}t_a\Bigr)
 =\min_{a\in\mathcal A}\bigl\{\nu_\omega\bigl(\hatInc(q)_{p,a}\bigr)+\omega_a\bigr\}
 =\omega_p.
\]

Now choose any other extension of $\nu_\omega$ and take $q\in\Par_\omega(L)$ with respect to this extension. Lemma~\ref{lem:valuation-fiber} guarantees that such a tuple exists, and its proof shows that the valuation of any nonzero rational function of the $q_i$ over $\Bbbk$ depends only on $Q_{\omega,L}$. Applying this first to $\det\Inc_{\mathcal A}(q)$ and then to the nonzero entries of $\hatInc(q)$, we see that $\Inc_{\mathcal A}(q)$ remains invertible and~\eqref{eq:graphbounds} still holds. By Lemma~\ref{lem:consistent-terms}, $L$ is consistent for this extension as well.
\end{proof}

\begin{example}\label{ex:label}
Take $\mathbf w=(213,132;231)$ and write $ij$ for the position $(i,j)$. Here $w_0u=231=s_1s_2$, $w_0v=312=s_2s_1$ and $w_0w=213=s_1$. In both words we select $s_1$ and omit $s_2$. At the omission the partial product is $s_1$ in the first word and the identity in the second, giving $L_F=\Id+xE_{31}$ and $L_G=\Id+yE_{32}$. Equation~\eqref{eq:chart} becomes
\[
 g=\begin{pmatrix}
  S_{11}&0&0\\
  S_{21}&S_{22}&0\\
  xS_{11}&-yS_{33}&S_{33}
 \end{pmatrix}.
\]
Here $I_w=\{11,21,22,33\}$, so by Lemma~\ref{lem:allowed-positions}\eqref{item:stabilizer-projection} the entries $g_{11},g_{21},g_{22},g_{33}$ serve as coordinates on $\operatorname{im}\Inc(x,y)$. Since $g_{32}=-yg_{33}$ and $y\ne0$, we may replace $g_{33}$ by $g_{32}$. Taking $\mathcal A=\{11,21,22,32\}$ as our anchor set, the anchor equations~\eqref{eq:graph} become
\[
 g_{31}=xg_{11},\qquad g_{33}=-y^{-1}g_{32}.
\]
Since $\nu_\omega(-1)=0$, Definition~\ref{def:carries} shows that the solution $q=(x,y)=(g_{31}/g_{11},-g_{32}/g_{33})$ carries the label $L$ with blocks $\{11,31\},\{21\},\{22\},\{32,33\}$ and exponent matrix $\mathcal E=\diag(1,-1)$. Thus $L$ is consistent and has weight one.

For any $\lambda\in\Bbbk^\times\setminus\{1\}$, the pair $(\lambda x,y)$ also belongs to $\Par_\omega(L)$ since $\nu_\omega(\lambda)=0$. Let $h$ be the matrix obtained from $g$ by replacing $g_{31}$ with $\lambda g_{31}$. The anchor equations show that
\[
 h\in\operatorname{im}\Inc(\lambda x,y),
 \qquad g\notin\operatorname{im}\Inc(\lambda x,y).
\]
Thus the entries of $h$ have the same valuations as those of $g$, although $(\lambda x,y)$ is not a solution.
\end{example}

To obtain the Schubert coefficient by summing the weights of the consistent labels, we impose one further condition on the valuations $\omega_p$. We say that the family $\omega$ is \emph{strictly Monge} if
\begin{equation}\label{eq:monge}
 \omega_{ij}+\omega_{kl}<\omega_{il}+\omega_{kj}
 \qquad\text{whenever } j<l\le i<k.
\end{equation}
We give an explicit strictly Monge basis of $\Q^N$ in~\eqref{eq:weights}.

In the weight formula~\eqref{eq:formula}, we take the empty determinant to be one and an empty sum to be zero. We prove Theorem~\ref{thm:formula} in Sections~\ref{sec:count} and~\ref{sec:span}. Assuming only linear independence of the valuations $\omega_p$, we show in Section~\ref{sec:count} that the determinant sum in~\eqref{eq:formula} counts precisely those solutions in $\Sol_g(\mathbf w)$ whose Deodhar parameters have linearly independent valuations over $\Q$. In Section~\ref{sec:span} we use the strict Monge inequalities to show that every solution has this property.

\begin{remark}\label{rem:monge}
The Monge inequalities are classical in combinatorial optimization~\cite{BKR96}. Under~\eqref{eq:monge}, the diagonal term of every nonzero minor of $g$ is its unique term of least valuation. To see this, consider an inversion in a nonzero term of the determinant expansion. Replacing $g_{il}g_{kj}$ by $g_{ij}g_{kl}$ for $j<l\le i<k$ preserves the lower triangular support and strictly decreases the valuation. Removing successive inversions gives the diagonal term. Thus, taking the term of least valuation selects the same monomial in each nonzero minor of $g$ as the diagonal term orders used by Knutson, Miller and Yong~\cite[\S1.4]{KMY09} in their study of Gr\"obner degenerations of matrix Schubert varieties. For the connection with tropical total positivity, see~\cite[\S3]{GN18}.
\end{remark}

\section{The points counted by the weight formula}\label{sec:count}

Fix a balanced triple $\mathbf w=(u,v;w)$ with $u\le w$ and $v\le w$, and suppose the valuations $\omega_p$ are linearly independent over $\Q$. In Definition~\ref{def:carries} we specified what it means for a solution to carry a label. A priori, a solution might carry several labels or none at all. We show that the first possibility never occurs and characterize precisely when the second occurs. For each label $L$, we then count the solutions in $\Sol_g(\mathbf w)\cap\Par_\omega(L)$.

\subsection{Recovering a label from a solution}\label{subsec:recover-label}

For $q\in\Sol_g(\mathbf w)$, let
\[
 V=\Span_{\Q}\{\nu_\omega(q_1),\ldots,\nu_\omega(q_{\ell(w)})\}\subseteq\Q^N.
\]
We first group the lower triangular positions $p$ according to the cosets $\omega_p+V$. We will show that this recovers the partition of any label carried by $q$.

\begin{lemma}\label{lem:recover-partition}
Let $q\in\Sol_g(\mathbf w)$ have linearly independent parameter valuations over $\Q$. Let $\mathcal P$ be the partition of the lower triangular positions defined by
\begin{equation}\label{eq:label-blocks}
 p\sim p'\quad\Longleftrightarrow\quad \omega_p-\omega_{p'}\in V.
\end{equation}
Then $\mathcal P$ has exactly $M$ blocks. Moreover, if $\mathcal A$ is the set of anchors of $\mathcal P$, then $\Inc_{\mathcal A}(q)$ is invertible.
\end{lemma}

\begin{proof}
The entries of $\Inc(q)$ belong to the subfield
\[
 \Bbbk(q)=\Bbbk(q_1,\ldots,q_{\ell(w)})\subseteq \overline{\Bbbk(g)}.
\]
As in the proof of Lemma~\ref{lem:valuation-fiber}, linear independence of the parameter valuations implies that distinct monomials in $q$ have distinct valuations. Thus the $q_i$ are algebraically independent over $\Bbbk$, and the valuation of every nonzero polynomial in the $q_i$ over $\Bbbk$ is that of its lowest term. Taking quotients, we obtain $\nu_\omega(f)\in V$ for every $f\in\Bbbk(q)^\times$. For any such $f$ and every lower triangular position $p$, we therefore have
\begin{equation}\label{eq:valuation-coset}
 \nu_\omega(fg_p)=\nu_\omega(f)+\omega_p\in\omega_p+V.
\end{equation}

We establish two bounds on $|\mathcal P|$.
First, since $p\sim a(p)$ by construction,~\eqref{eq:label-blocks} gives $\omega_p-\omega_{a(p)}\in V$ for every nonanchor position $p$. These $N-|\mathcal P|$ differences are linearly independent over $\Q$, since each nonanchor occurs in just one difference and the $\omega_p$ are linearly independent over $\Q$. Hence
\[
 N-|\mathcal P|\le\dim_{\Q}V=\ell(w)=N-M.
\]
Second, we claim that the $|\mathcal P|$ entries $g_a$ with $a\in\mathcal A$ are linearly independent over $\Bbbk(q)$. In any nontrivial linear combination $\sum_{a\in\mathcal A}f_ag_a$ over $\Bbbk(q)$, each nonzero summand $f_ag_a$ has valuation in $\omega_a+V$ by~\eqref{eq:valuation-coset}. These cosets are distinct by~\eqref{eq:label-blocks}, so the summand of least valuation cannot cancel. This proves the claim.

Since $g\in\operatorname{im}\Inc(q)$, any linear dependence over $\Bbbk(q)$ among the rows of $\Inc_{\mathcal A}(q)$ would give a linear dependence among the entries $g_a$, as in the proof of Lemma~\ref{lem:consistent-terms}. Thus $\Inc_{\mathcal A}(q)$ has full row rank. Since it has $M$ columns, we obtain $|\mathcal P|\le M$.

Together these bounds give $|\mathcal P|=M$, and hence $\Inc_{\mathcal A}(q)$ is invertible.
\end{proof}

\begin{proposition}\label{prop:recover-label}
A solution $q\in\Sol_g(\mathbf w)$ carries a label if and only if the vectors
\[
 \nu_\omega(q_1),\ldots,\nu_\omega(q_{\ell(w)})
\]
are linearly independent over $\Q$. In that case, $q$ carries a unique label $L=(\mathcal P,\mathcal E)$, and $L$ is consistent.
\end{proposition}

\begin{proof}
If $q$ carries $L$, then $[\nu_\omega(q_i)]_i=Q_{\omega,L}$ by Lemma~\ref{lem:label-valuations}. The rows of this matrix are linearly independent by part~\eqref{item:label-basis} of the lemma.

Conversely, suppose the parameter valuations are linearly independent over $\Q$. By Lemma~\ref{lem:recover-partition}, the partition $\mathcal P$ defined by~\eqref{eq:label-blocks} has $M$ blocks and the submatrix $\Inc_{\mathcal A}(q)$ on its anchor set $\mathcal A$ is invertible. We now recover the exponent matrix. Fix a nonanchor position $p$. By Lemma~\ref{lem:inc-coordinates} with $I=\mathcal A$, the entry $g_p$ is given by the anchor equation~\eqref{eq:graph}.
The coefficients $\hatInc(q)_{p,a}$ are rational functions of the Deodhar parameters and hence belong to $\Bbbk(q)$. By~\eqref{eq:valuation-coset} and~\eqref{eq:label-blocks}, the nonzero summands on the right-hand side of~\eqref{eq:graph} have valuations in pairwise distinct cosets of $V$. The unique summand of least valuation must therefore have valuation $\omega_p$, and hence must be the summand indexed by $a(p)$.

By Lemma~\ref{lem:inc-coordinates}, the coefficient $\hatInc(q)_{p,a(p)}$ is a ratio of two determinants of degree at most $M$ in each parameter. Both determinants are nonzero, since $\Inc_{\mathcal A}(q)$ is invertible and the coefficient $\hatInc(q)_{p,a(p)}$ is nonzero. After collecting like terms over $\Bbbk$, each determinant has a unique term of least valuation by linear independence of the parameter valuations. The ratio of these two terms is the lowest term of $\hatInc(q)_{p,a(p)}$. Let $\mathcal E_p$ be its exponent row. Hence each entry of $\mathcal E_p$ lies in $[-M,M]$.

Taking valuations in~\eqref{eq:graph} and using the uniqueness of the summand of least valuation gives
\[
 \begin{aligned}
 \omega_p
 &=\nu_\omega\bigl(\hatInc(q)_{p,a(p)}g_{a(p)}\bigr)\\
 &=\mathcal E_p\,[\nu_\omega(q_i)]_i+\omega_{a(p)}.
 \end{aligned}
\]
As in the proof of Lemma~\ref{lem:recover-partition}, the differences $\omega_p-\omega_{a(p)}$ are linearly independent over $\Q$. Thus $\mathcal E$ is nonsingular and $q$ carries the label $L=(\mathcal P,\mathcal E)$. Taking $h=g$ in Definition~\ref{def:admissible} shows that $L$ is consistent.

For uniqueness, let $L'=(\mathcal P',\mathcal E')$ be any label carried by $q$. Writing $a'(p)$ for the anchor of $p$ in $\mathcal P'$, Definition~\ref{def:carries} gives
\[
 \omega_p-\omega_{a'(p)}=\mathcal E'_p\,[\nu_\omega(q_i)]_i\in V
\]
for every nonanchor position $p$ of $\mathcal P'$. Thus $\mathcal P'$ refines $\mathcal P$ by~\eqref{eq:label-blocks}. Since both partitions have exactly $M$ blocks, they coincide. Linear independence of the parameter valuations now gives $\mathcal E'=\mathcal E$.
\end{proof}

In particular, for fixed $\omega$, two solutions carrying labels have the same label precisely when their ordered lists of parameter valuations agree.

\subsection{Counting solutions carrying a fixed label}\label{subsec:branches}

In Section~\ref{subsec:recover-label} we determined when a solution carries a label. We now fix a consistent label $L=(\mathcal P,\mathcal E)$ with anchor set $\mathcal A$ and count the solutions carrying $L$.

For each $q\in\Par_\omega(L)$, Corollary~\ref{cor:consistent-anchors} gives a unique matrix $h\in\operatorname{im}\Inc(q)$ satisfying $h_a=g_a$ for every $a\in\mathcal A$. Moreover, $\nu_\omega(h_p)=\nu_\omega(g_p)$ for every lower triangular position $p$. As Example~\ref{ex:label} illustrates, however, this does not imply that $h=g$. Thus $q\in\Sol_g(\mathbf w)$ precisely when $h=g$, or equivalently, when $q$ satisfies the anchor equations~\eqref{eq:graph}. We show that exactly $|\det\mathcal E|$ points of $\Par_\omega(L)$ satisfy these equations.

We first reduce the incidence equations to a system of binomial equations over the residue field of $\overline{\Bbbk(g)}$. Although $\mathcal X_g$ is reduced after extending scalars to $\overline{\Bbbk(g)}$, the binomial system can have multiple roots. We use the local B{\'e}zout theorem to show that a root of multiplicity $m$ gives rise to $m$ distinct solutions over $\overline{\Bbbk(g)}$. Over an algebraically closed field, the \emph{multiplicity} of an isolated solution is the dimension of its local ring over that field. The \emph{length} of a finite scheme over the same field is the sum of these multiplicities.

For the fixed extension of $\nu_\omega$ to $\overline{\Bbbk(g)}$, write
\[
 \mathcal O_\omega=\{z\in \overline{\Bbbk(g)}\mid \nu_\omega(z)\ge 0\}
 \qquad\text{and}\qquad
 \mathfrak m_\omega=\{z\in \overline{\Bbbk(g)}\mid \nu_\omega(z)>0\}
\]
for its valuation ring and maximal ideal, respectively. The units of $\mathcal O_\omega$ are precisely the elements of valuation zero. For a subfield $F$ of $\overline{\Bbbk(g)}$, the \emph{residue field} of $F$ is $\Res(F)=(F\cap\mathcal O_\omega)/(F\cap\mathfrak m_\omega)$. A bar denotes reduction modulo $\mathfrak m_\omega$, coordinatewise on tuples and coefficientwise on polynomials.

\begin{lemma}\label{lem:residue-lifting}
Reduction modulo $\mathfrak m_\omega$ has the following properties.
\begin{enumerate}[label=\textup{(\roman*)},ref=\roman*]
\item\label{item:residue-field} For every intermediate field $\Bbbk(g)\subseteq F\subseteq \overline{\Bbbk(g)}$ equipped with the restriction of $\nu_\omega$, we have $\Res(F)=\Bbbk$.
\item\label{item:residue-lift} Let $f_1,\ldots,f_d\in\mathcal O_\omega[X_1,\ldots,X_d]$. Suppose $t\in\Bbbk^d$ is an isolated common zero of $\overline f_1,\ldots,\overline f_d$ of multiplicity $m$. Then there are finitely many common zeros of $f_1,\ldots,f_d$ in $\mathcal O_\omega^d$ reducing to $t$, and the sum of their multiplicities over $\overline{\Bbbk(g)}$ is $m$.
\end{enumerate}
\end{lemma}

\begin{proof}
Since $\nu_\omega$ is trivial on $\Bbbk$, distinct elements of $\Bbbk$ have distinct residues. Every nonzero residue of $\Bbbk(g)$ is represented by a fraction $f/h$ of valuation zero with $f,h\in\Bbbk[g]$. The lowest terms of $f$ and $h$ have equal valuations and hence the same exponent vector by linear independence of the $\omega_p$. If their respective coefficients are $c$ and $c'$, these terms cancel in $f-(c/c')h$, so
\[
 \nu_\omega\left(\frac{f}{h}-\frac{c}{c'}\right)>0.
\]
Thus $f/h$ has residue $c/c'$, and the residue field of $\Bbbk(g)$ is $\Bbbk$. Each element of $\Res(F)$ is represented by some $z\in F\cap\mathcal O_\omega$. Since $\Bbbk(g,z)$ is finite over $\Bbbk(g)$, its residue field is finite over $\Bbbk$ by~\cite[Chapter~XII, \S4, Proposition~4.6]{Lan02}. Thus the residue of $z$ belongs to $\Bbbk$ since $\Bbbk$ is algebraically closed, proving~\eqref{item:residue-field}.

To prove~\eqref{item:residue-lift}, we first show that $\mathcal O_\omega$ is henselian. Recall that a local ring $R$ is \emph{henselian} if, for every monic polynomial $f\in R[X]$, every simple root of its reduction in the residue field of $R$ lifts to a root of $f$ in $R$.

Since $\overline{\Bbbk(g)}$ is algebraically closed, every monic polynomial over $\mathcal O_\omega$ splits into linear factors over $\overline{\Bbbk(g)}$. All its roots lie in $\mathcal O_\omega$, since at a root of negative valuation the leading power would be the unique term of least valuation. Reducing the factorization modulo $\mathfrak m_\omega$ shows that every simple root of the reduced polynomial lifts to a root in $\mathcal O_\omega$. Thus $\mathcal O_\omega$ is henselian.

The same argument shows that $\mathcal O_\omega$ is integrally closed in its fraction field $\overline{\Bbbk(g)}$. See also~\cite[Proposition~5.18(iii)]{AM69}. By~\eqref{item:residue-field}, we may regard $t$ as a tuple of constants in $\mathcal O_\omega$. The reductions of the $d$ polynomials $f_i(X+t)$ in $d$ variables have an isolated common zero of multiplicity $m$ at the origin. Since $\mathcal O_\omega$ is a henselian normal local domain with algebraically closed fraction field, the local B{\'e}zout theorem of Alonso and Lombardi~\cite[Theorem~3.7(2)--(3)]{AL17} gives finitely many common zeros of the translated system in $\mathfrak m_\omega^d$, of total multiplicity $m$. More precisely, the coordinate ring of the translated system localized at $(\mathfrak m_\omega,X_1,\ldots,X_d)$ is free of rank $m$ over $\mathcal O_\omega$, and tensoring with $\overline{\Bbbk(g)}$ gives the product of the local $\overline{\Bbbk(g)}$-algebras at these zeros. Translating back gives~\eqref{item:residue-lift}.
\end{proof}

\begin{lemma}\label{lem:monomial-reduction}
Let $r\in(\overline{\Bbbk(g)}^\times)^d$ be such that $\nu_\omega(r_1),\ldots,\nu_\omega(r_d)$ are linearly independent over $\Q$, and let $f$ be a nonzero polynomial over $\Bbbk$ in $d$ variables. Then $f(r)\ne0$ and the polynomial
\[
 \frac{f(rz)}{f(r)},\qquad rz=(r_1z_1,\ldots,r_dz_d),
\]
has coefficients in $\mathcal O_\omega$. Its reduction modulo $\mathfrak m_\omega$ is the single monomial $\bar z^{\boldsymbol{\kappa}}$, where $\boldsymbol{\kappa}$ is the exponent vector of the unique term of least valuation in $f(r)$.
\end{lemma}

\begin{proof}
Writing $c_{\mathbf{k}}$ for the coefficient of the monomial with exponent vector $\mathbf{k}$ in $f$, we have $f(rz)=\sum_{\mathbf{k}}c_{\mathbf{k}}r^{\mathbf{k}}z^{\mathbf{k}}$. Since $\nu_\omega$ is trivial on $\Bbbk$, each nonzero coefficient satisfies
\[
 \nu_\omega(c_{\mathbf{k}}r^{\mathbf{k}})
 =\sum_{i=1}^d k_i\nu_\omega(r_i).
\]
By linear independence, distinct exponent vectors give distinct valuations. Let $\boldsymbol{\kappa}$ index the coefficient of least valuation. Setting each $z_i=1$ gives $f(r)$, and the unique term of least valuation cannot cancel. Thus $f(r)\ne0$ and $\nu_\omega(f(r))=\nu_\omega(c_{\boldsymbol{\kappa}}r^{\boldsymbol{\kappa}})$.

Dividing by $f(r)$ gives a polynomial with coefficients in $\mathcal O_\omega$, exactly one of which has valuation zero. Its reduction is therefore a nonzero multiple of $\bar z^{\boldsymbol{\kappa}}$. The coefficient is one since the normalized polynomial takes the value one at $(1,\ldots,1)$.
\end{proof}

We next count the solutions of a binomial system with multiplicity.

\begin{lemma}\label{lem:binomial-count}
Let $A$ be a nonsingular $d\times d$ integer matrix with rows $\mathbf a_1,\ldots,\mathbf a_d$, and let $b_1,\ldots,b_d\in\Bbbk^\times$. The system of equations
\[
 t^{\mathbf a_i}=b_i,\qquad 1\le i\le d,
\]
defines a finite scheme of length $|\det A|$ in $(\Bbbk^\times)^d$. If $\det A$ is nonzero in $\Bbbk$, every solution is simple.
\end{lemma}

\begin{proof}
Let $\Lambda\subseteq\mathbb Z^d$ be the lattice generated by the rows of $A$. Since these rows form a basis of $\Lambda$, the assignments $\mathbf a_i\mapsto b_i$ define a character of $\Lambda$. By Eisenbud and Sturmfels~\cite[Theorem~2.1(b) and Corollary~2.2]{ES96}, the corresponding Laurent binomial ideal defines a scheme of length $[\mathbb Z^d:\Lambda]=|\det A|$, which is reduced whenever $\det A$ is nonzero in $\Bbbk$.
\end{proof}

\begin{proposition}\label{prop:label-count}
For every label $L=(\mathcal P,\mathcal E)\in\Lab(\mathbf w)$,
\[
 \bigl|\Sol_g(\mathbf w)\cap\Par_\omega(L)\bigr|=
 \begin{cases}
  |\det\mathcal E| & \text{if $L$ is consistent},\\
  0 & \text{otherwise}.
 \end{cases}
\]
\end{proposition}

\begin{proof}
If $q\in\Sol_g(\mathbf w)\cap\Par_\omega(L)$, taking $h=g$ in Definition~\ref{def:admissible} shows that $L$ is consistent. We may therefore assume for the remainder of the proof that $L$ is consistent. If $\ell(w)=0$, then balance forces all three permutations to be the identity. The incidence matrix is the identity, and since $N=M$, the only partition is into singletons. The scheme $\mathcal X_g$ is a single reduced point. It carries the unique label, whose weight is one.\footnote{Yes, dear reader, we have just verified that $1\cdot 1=1$ by means of Schubert calculus.} Henceforth we assume that $\ell(w)>0$.

By Lemma~\ref{lem:valuation-fiber}, $\Par_\omega(L)$ is nonempty. Fix $r\in\Par_\omega(L)$. A tuple $q\in(\overline{\Bbbk(g)}^\times)^{\ell(w)}$ belongs to $\Par_\omega(L)$ precisely when $\nu_\omega(q_i)=\nu_\omega(r_i)$ for every $i$, or equivalently, when each $q_i/r_i$ is a unit of $\mathcal O_\omega$. Thus
\[
 \Par_\omega(L)=\bigl\{rz\mid z\in(\mathcal O_\omega^\times)^{\ell(w)}\bigr\},
 \qquad rz=(r_1z_1,\ldots,r_{\ell(w)}z_{\ell(w)}).
\]

Using the notation of Lemma~\ref{lem:inc-coordinates} with $I=\mathcal A$, we have $\Delta(q)\ne0$ for every $q\in\Par_\omega(L)$ by Lemma~\ref{lem:consistent-terms}. Thus for each $p\notin\mathcal A$ and $a\in\mathcal A$,
\begin{equation}\label{eq:anchor-determinants}
 \hatInc(q)_{p,a}=\frac{\Delta_{p,a}(q)}{\Delta(q)}.
\end{equation}

Substituting $q=rz$ in~\eqref{eq:graph} and using~\eqref{eq:anchor-determinants}, we express each coefficient as a ratio of determinants. Multiplying both sides by $\Delta(rz)/(g_p\Delta(r))$ gives, for each nonanchor position $p$,
\begin{equation}\label{eq:scaled-anchor}
 \frac{\Delta(rz)}{\Delta(r)}
 -\sum_{a\in\mathcal A}\frac{g_a}{g_p}\frac{\Delta_{p,a}(rz)}{\Delta(r)}=0.
\end{equation}
We now reduce~\eqref{eq:scaled-anchor} modulo $\mathfrak m_\omega$. Since $[\nu_\omega(r_i)]_i=Q_{\omega,L}$, Lemma~\ref{lem:label-valuations}\eqref{item:label-basis} implies that the valuations $\nu_\omega(r_1),\ldots,\nu_\omega(r_{\ell(w)})$ are linearly independent over $\Q$.

Applying Lemma~\ref{lem:monomial-reduction} with $f=\Delta$, we see that the first term of~\eqref{eq:scaled-anchor} has coefficients in $\mathcal O_\omega$ and reduces to $\bar z^{\boldsymbol{\kappa}}$, where $\boldsymbol{\kappa}$ is the exponent vector of the lowest term of $\Delta(r)$.

For each $a\in\mathcal A$ with $\Delta_{p,a}\ne0$, applying Lemma~\ref{lem:monomial-reduction} with $f=\Delta_{p,a}$ gives $\Delta_{p,a}(r)\ne0$. Using~\eqref{eq:anchor-determinants} with $q=r$, we can therefore write the summand indexed by $a$ in~\eqref{eq:scaled-anchor} as
\begin{equation}\label{eq:anchor-summand}
 \left(\frac{g_a}{g_p}\hatInc(r)_{p,a}\right)
 \frac{\Delta_{p,a}(rz)}{\Delta_{p,a}(r)}.
\end{equation}
By Lemma~\ref{lem:monomial-reduction}, the second factor in~\eqref{eq:anchor-summand} has coefficients in $\mathcal O_\omega$ and reduces to a single monomial. The first factor in~\eqref{eq:anchor-summand} has valuation $\omega_a-\omega_p+\nu_\omega\bigl(\hatInc(r)_{p,a}\bigr)$. Since $L$ is consistent, Lemma~\ref{lem:consistent-terms} implies that this valuation is nonnegative and vanishes exactly when $a=a(p)$. Thus the first factor belongs to $\mathfrak m_\omega$ whenever $a\ne a(p)$, and only the summand indexed by $a(p)$ survives reduction.

We now compute the reduction of~\eqref{eq:anchor-summand} for $a=a(p)$. The first factor is a unit of $\mathcal O_\omega$, so let $b_p\in\Bbbk^\times$ be the residue of its inverse. To reduce the second factor, recall from~\eqref{eq:anchor-determinants} that $\Delta_{p,a(p)}(r)=\Delta(r)\hatInc(r)_{p,a(p)}$. The lowest term of $\Delta(r)$ has exponent vector $\boldsymbol{\kappa}$, while that of $\hatInc(r)_{p,a(p)}$ has exponent vector $\mathcal E_p$ by Lemma~\ref{lem:consistent-terms}. Thus the lowest term of $\Delta_{p,a(p)}(r)$ has exponent vector $\boldsymbol{\kappa}+\mathcal E_p$. By Lemma~\ref{lem:monomial-reduction}, the second factor in~\eqref{eq:anchor-summand} therefore reduces to $\bar z^{\boldsymbol{\kappa}+\mathcal E_p}$.

Consequently, writing $t=\bar z\in(\Bbbk^\times)^{\ell(w)}$, the reduction of the left-hand side of~\eqref{eq:scaled-anchor} is
\[
 t^{\boldsymbol{\kappa}}-b_p^{-1}t^{\boldsymbol{\kappa}+\mathcal E_p}
 =-b_p^{-1}t^{\boldsymbol{\kappa}}(t^{\mathcal E_p}-b_p).
\]
Since $-b_p^{-1}t^{\boldsymbol{\kappa}}$ is a unit in the Laurent polynomial ring, the reduction of~\eqref{eq:scaled-anchor} defines the same scheme on $(\Bbbk^\times)^{\ell(w)}$ as the binomial system
\begin{equation}\label{eq:residue-binomial}
 t^{\mathcal E_p}=b_p,\qquad b_p\in\Bbbk^\times
 \qquad\text{for each }p\notin\mathcal A.
\end{equation}
By Lemma~\ref{lem:binomial-count}, this scheme is finite of length $|\det\mathcal E|$. We now show that each solution $t$ of~\eqref{eq:residue-binomial} of multiplicity $m$ arises from exactly $m$ distinct solutions $q=rz$ with $\bar z=t$.

Let $t$ be a solution of~\eqref{eq:residue-binomial} of multiplicity $m$. Since $(\Bbbk^\times)^{\ell(w)}$ is open in $\Bbbk^{\ell(w)}$, the reduction of~\eqref{eq:scaled-anchor} has an isolated zero at $t$ of the same multiplicity. The system~\eqref{eq:scaled-anchor} consists of $\ell(w)$ polynomial equations in $\ell(w)$ variables with coefficients in $\mathcal O_\omega$. By Lemma~\ref{lem:residue-lifting}\eqref{item:residue-lift}, it has finitely many solutions $z\in\mathcal O_\omega^{\ell(w)}$ with $\bar z=t$, and their multiplicities sum to $m$.

For each such $z$, every coordinate is a unit since its residue is nonzero. Thus $q=rz$ belongs to $\Par_\omega(L)$, so $\Delta(q)\ne0$ by Lemma~\ref{lem:consistent-terms}. The change of coordinates $q=rz$ is invertible over $\overline{\Bbbk(g)}$, and the factor $\Delta(rz)/(g_p\Delta(r))$ used to pass from~\eqref{eq:graph} to~\eqref{eq:scaled-anchor} is a unit in the local ring of $\overline{\Bbbk(g)}^{\ell(w)}$ at $z$. Hence the two systems define isomorphic local schemes at $q$ and $z$, respectively. By Lemma~\ref{lem:inc-coordinates}, $q\in\Sol_g(\mathbf w)$ and the local scheme at $q$ is that of $\mathcal X_g$ after extending scalars to $\overline{\Bbbk(g)}$. By Proposition~\ref{prop:incidence-count}, this local scheme is reduced, so each such $z$ has multiplicity one.

It follows that there are exactly $m$ distinct solutions $q=rz$ with $\bar z=t$. Summing over the roots of~\eqref{eq:residue-binomial} and applying Lemma~\ref{lem:binomial-count} gives
\[
 \bigl|\Sol_g(\mathbf w)\cap\Par_\omega(L)\bigr|=|\det\mathcal E|.
\]
If $\det\mathcal E$ is nonzero in $\Bbbk$, every solution of~\eqref{eq:residue-binomial} is simple by Lemma~\ref{lem:binomial-count}, so each has a unique lift and the map $rz\mapsto\bar z$ is a bijection.
\end{proof}

We can now identify the solutions counted by the determinant sum in~\eqref{eq:formula} for any linearly independent family of valuations $\omega=(\omega_p)_p$. By Proposition~\ref{prop:recover-label}, a solution carries a label precisely when its Deodhar parameters have linearly independent valuations over $\Q$. Each such solution carries a unique label, and that label is consistent.

By Lemma~\ref{lem:label-valuations}, the solutions carrying a fixed label $L$ are exactly the points of $\Sol_g(\mathbf w)\cap\Par_\omega(L)$.

\begin{samepage}
Grouping the solutions by the label they carry therefore gives the disjoint union
\[
 \bigl\{q\in\Sol_g(\mathbf w)\mid\rank_{\Q}\bigl[\nu_\omega(q_i)\bigr]_i=\ell(w)\bigr\}
 =\bigsqcup_{L\in\Lab_\omega(\mathbf w)}
 \bigl(\Sol_g(\mathbf w)\cap\Par_\omega(L)\bigr).
\]
Taking cardinalities and applying Proposition~\ref{prop:label-count} to each set on the right gives
\begin{equation}\label{eq:independent-count}
 \sum_{(\mathcal P,\mathcal E)\in\Lab_\omega(\mathbf w)}|\det\mathcal E|
 =\#\bigl\{q\in\Sol_g(\mathbf w)\mid\rank_{\Q}\bigl[\nu_\omega(q_i)\bigr]_i=\ell(w)\bigr\}.
\end{equation}
\end{samepage}
By~\eqref{eq:generic-count}, the sum in~\eqref{eq:independent-count} is at most $c^w_{u,v}$ and can be smaller if $\omega$ is not strictly Monge.

\begin{example}\label{ex:missing-point}
Take $(u,v;w)=(123,321;321)$, so $c^w_{u,v}=1$. Here $L_G=\Id$, $S=\diag g$ and the reduced word $s_1s_2s_1$ from Construction~\ref{con:deodhar} gives $L_F=(\Id+x_1E_{21})(\Id+x_2E_{32})(\Id+x_3E_{21})$. Comparing entries in~\eqref{eq:chart} gives
\[
 x_2=\frac{g_{32}}{g_{22}},\qquad
 x_3=\frac{g_{31}g_{22}}{g_{11}g_{32}},\qquad
 x_1=\frac{g_{21}}{g_{11}}-x_3.
\]
If we reverse the strict Monge inequality and take $\omega_{21}+\omega_{32}>\omega_{31}+\omega_{22}$, then $x_3$ has strictly smaller valuation than $g_{21}/g_{11}$. Thus $\nu_\omega(x_1)=\nu_\omega(x_3)$, and the unique intersection point carries no label.

Under~\eqref{eq:monge}, we have $\nu_\omega(x_1)=\omega_{21}-\omega_{11}$. The three parameter valuations are now linearly independent. In any relation among them, comparing the coefficients of $\omega_{21}$, $\omega_{31}$ and $\omega_{32}$ successively forces the coefficients of $\nu_\omega(x_1)$, $\nu_\omega(x_3)$ and $\nu_\omega(x_2)$ to vanish.
\end{example}

\section{The third flag and independence of valuations}\label{sec:span}

By~\eqref{eq:generic-count} and~\eqref{eq:independent-count}, to prove that the determinant sum in Theorem~\ref{thm:formula} equals $c^w_{u,v}$, it remains to show that under the strict Monge inequalities~\eqref{eq:monge}, the Deodhar parameters of every solution $q\in\Sol_g(\mathbf w)$ have linearly independent valuations over $\Q$. To do so, we return to the geometric interpretation of the Schubert structure constant.

By Proposition~\ref{prop:incidence-count}, each solution $q=(x,y)\in\Sol_g(\mathbf w)$ corresponds to a unique pair of flags $\Fk,\Gk$ satisfying~\eqref{eq:pair}, with Deodhar parameters $x$ and $y$, respectively. As we saw in Section~\ref{subsec:flag-pairs}, these flags describe the same point of the intersection~\eqref{eq:general-translates} in two different coordinate systems. Putting the first and third reference flags in standard opposite position gives $\Fk$, while doing the same for the second and third gives $\Gk=g^{-1}\Fk$. There is, however, a third choice. Putting the first and second reference flags in standard opposite position gives a third description $\Hk$ of the same intersection point. We will show that the valuations of the Deodhar parameters of these three flags, together with the valuations of the diagonal entries in a triangular factorization of $g$, form a basis of the rational span of the $\omega_p$.

\subsection{Three descriptions of a solution}\label{subsec:three-descriptions}

For the proof of Theorem~\ref{thm:formula}, it suffices to work over $\overline{\Bbbk(g)}$. In Section~\ref{subsec:real-values}, however, we will apply Theorem~\ref{thm:span} to solutions of the incidence equation~\eqref{eq:chart} over a division ring as we vary the valuation. We therefore prove Theorem~\ref{thm:span} over valued division rings with abelian value groups.

Let $D$ be a \emph{division ring}, that is, a ring with identity in which every nonzero element is invertible. Multiplication in $D$ need not be commutative. Let $\nu\colon D^\times\to\Gamma_\nu$ be a valuation with \emph{value group} $\Gamma_\nu=\nu(D^\times)$, a totally ordered abelian group. Set $\nu(0)=+\infty$. As in~\eqref{eq:valuation-laws}, for all $s,t\in D$ we have
\[
 \nu(st)=\nu(s)+\nu(t),\qquad
 \nu(s+t)\ge\min\{\nu(s),\nu(t)\}.
\]
The elements of nonnegative valuation form the valuation ring of $D$, whose maximal ideal consists of the elements of positive valuation. We call elements of the valuation ring \emph{integral} and take residues modulo its maximal ideal. Write $\Gamma=\Gamma_\nu\otimes_{\mathbb Z}\Q$. All spans and tensor products of valuations are taken over $\Q$.

\setcitestyle{notesep={,~}}
The linear-algebraic definitions of Section~\ref{subsec:transversality} carry over to $D$, with $D^n$ regarded as a right vector space~\cite[\S3.1]{BRX20}. In particular, a complete flag $\Fk$ in $D^n$ is a chain of right $D$-subspaces with $\dim_D F_i=i$,
\[
 0=F_0\subset F_1\subset\cdots\subset F_n=D^n.
\]
We represent such a flag by an invertible matrix whose first $i$ columns span $F_i$. This matrix is unique up to right multiplication by an invertible upper triangular matrix.

We retain the notation $\Ek,B^+,B^-$ of Section~\ref{subsec:transversality} and write
\[
 \mathcal R^\circ_{\gamma,\tau}=B^-P_\gamma\Ek\cap B^+P_\tau\Ek.
\]
The Bruhat decomposition determines the permutations $\gamma$ and $\tau$ uniquely from any flag in~$\mathcal R^\circ_{\gamma,\tau}$~\cite[\S19]{Dra83}. For any such flag $\Fk$ and any $k,j\in[n]$, the subspaces $F_k\cap P_{w_0}E_{n-j}$ and $F_k\cap E_j$ have zero intersection. Since $B^-$ preserves $P_{w_0}E_{n-j}$ and $B^+$ preserves $E_j$, their dimensions are $\#\{1\le r\le k\mid\gamma(r)>j\}$ and $\#\{1\le r\le k\mid\tau(r)\le j\}$, respectively. These dimensions sum to at most $k$, so $\gamma\le\tau$ by~\eqref{eq:bruhat-rank}.
\setcitestyle{notesep={, }}

We now specialize the construction of Section~\ref{subsec:incidence-map} to $\mathfrak A=D$, taking $K$ to be the center of $D$. Since $D$ need not be finite-dimensional over $K$, we use only the left-hand square of the diagram in Definition~\ref{def:incidence-matrix}. Thus $\operatorname{lex}$ identifies $\mathfrak b^-(D)$ with $D^N$, and $\operatorname{lex}_{I_w}$ identifies $\operatorname{im}(\operatorname{pr}_w)$ with $D^M$. In these coordinates, the incidence map $\iota_{L_F,L_G}$ induces the $K$-linear map $\Inc^D\colon D^M\to D^N$.

Let $\Fk=L_FP_{w_0w}\Ek$ and $\Gk=L_GP_{w_0w}\Ek$ be flags in $B^-P_{w_0w}\Ek$, with $L_F,L_G$ lower unitriangular. For every $g\in B^-$, we have
\begin{equation}\label{eq:division-incidence}
 \Fk=g\Gk
 \quad\Longleftrightarrow\quad
 g\in\operatorname{im}(\iota_{L_F,L_G})
 \quad\Longleftrightarrow\quad
 \operatorname{lex}(g)\in\operatorname{im}(\Inc^D).
\end{equation}
Indeed, as in Section~\ref{subsec:incidence-map}, $L_F^{-1}gL_G$ stabilizes $P_{w_0w}\Ek$ precisely when its entries outside $I_w$ vanish.

To obtain our third description of a solution of~\eqref{eq:pair}, we put the reference flags $\Ek$ and $g\Ek$ in standard opposite position.

\begin{lemma}\label{lem:third-flag}
Let $(u,v;w)$ be a balanced triple and let $g\in B^-$ be such that $\Ek$ and $g\Ek$ are opposite. Then $g$ admits a unique factorization
\begin{equation}\label{eq:opposite}
 g=UP_{w_0}\Lambda V,
\end{equation}
where $U$ and $V$ are upper unitriangular and $\Lambda$ is invertible diagonal. For every solution $(\Fk,\Gk)$ of~\eqref{eq:pair}, the flag
\begin{equation}\label{eq:third-flag}
 \Hk=U^{-1}\Fk=P_{w_0}\Lambda V\Gk
\end{equation}
belongs to $\mathcal R^\circ_{v,w_0u}$.
\end{lemma}

\begin{proof}
Since $\Ek$ and $g\Ek$ are opposite, projection onto the last $i$ coordinates restricts to an isomorphism $gE_i\to D^i$ for each $1\le i\le n$. Thus the submatrix of $g$ consisting of its last $i$ rows and first $i$ columns is invertible. Up to reversal of the rows, these are the leading principal submatrices of $P_{w_0}g$. Gaussian elimination without row exchanges therefore gives a unique factorization of $P_{w_0}g$ into a lower unitriangular matrix, an invertible diagonal matrix and an upper unitriangular matrix. Conjugating the lower unitriangular factor by $P_{w_0}$ gives~\eqref{eq:opposite}.

The change of coordinates given by $U^{-1}$ fixes $\Ek$ and sends $g\Ek$ to $P_{w_0}\Ek$. Since $U^{-1}\in B^+$ and $\Fk\in B^+P_{w_0u}\Ek$, we have $\Hk\in B^+P_{w_0u}\Ek$. On the other hand, since $\Lambda V\in B^+$ and $\Gk\in B^+P_{w_0v}\Ek$, we have $\Hk\in P_{w_0}B^+P_{w_0v}\Ek=B^-P_v\Ek$. Thus $\Hk\in\mathcal R^\circ_{v,w_0u}$.
\end{proof}

For the three flags $\Fk,\Gk$ and $\Hk$ of Lemma~\ref{lem:third-flag}, we use the reduced words from Construction~\ref{con:deodhar}. Over $D$, we call the image of~\eqref{eq:deodhar-product} with parameters in $D^\times$ the \emph{open Deodhar component}. We will see in Lemma~\ref{lem:chart}\eqref{item:chart-parametrization} that each flag in this component has a unique tuple of Deodhar parameters. The numbers of Deodhar parameters for $\Fk$, $\Gk$ and $\Hk$ are $\ell(v)$, $\ell(u)$ and $\ell(w_0w)$, respectively. By balance, $\ell(v)+\ell(u)+\ell(w_0w)=\binom n2=N-n$. Whenever the three flags lie in their respective open Deodhar components, write
\[
 x=(x_1,\ldots,x_{\ell(v)}),\qquad
 y=(y_1,\ldots,y_{\ell(u)}),\qquad
 \zeta=(\zeta_1,\ldots,\zeta_{\ell(w_0w)})
\]
for the tuples of Deodhar parameters of $\Fk$, $\Gk$ and $\Hk$, respectively. Together with the $n$ diagonal entries of $\Lambda$, these parameters give precisely $N$ elements of $D^\times$.

We say that a matrix $g\in B^-$ is \emph{Monge-generic} if $g_{ij}\ne 0$ whenever $i>j$ and the valuations $\omega_p=\nu(g_p)$, indexed by the lower triangular positions $p$, are linearly independent over $\Q$ and satisfy the strict Monge inequalities~\eqref{eq:monge}.

\begin{theorem}\label{thm:span}
Let $D$ be a division ring equipped with a valuation $\nu$ whose value group is totally ordered and abelian. Let $(u,v;w)$ be a balanced triple and let $g\in B^-$ be Monge-generic. Then $\Ek$ and $g\Ek$ are opposite. For every solution $(\Fk,\Gk)$ of~\eqref{eq:pair}, let $\Hk$ be the flag defined by~\eqref{eq:third-flag}. The following hold.
\begin{enumerate}[label=\textup{(\roman*)},ref=\roman*]
\item\label{item:span-open} The flags $\Fk$, $\Gk$ and $\Hk$ lie in their respective open Deodhar components.
\item\label{item:span-basis} The $N$ valuations
\[
 \nu(x_1),\ldots,\nu(x_{\ell(v)}),\quad
 \nu(y_1),\ldots,\nu(y_{\ell(u)}),\quad
 \nu(\zeta_1),\ldots,\nu(\zeta_{\ell(w_0w)}),\quad
 \nu(\Lambda_{11}),\ldots,\nu(\Lambda_{nn})
\]
form a basis of $\Span_{\Q}\{\omega_p\mid p\text{ a lower triangular position}\}$.
\end{enumerate}
\end{theorem}

For general reference flags over an algebraically closed field, assertion~\eqref{item:span-open} follows from the argument of Proposition~\ref{prop:incidence-count} by permuting the reference flags. Over an arbitrary valued division ring, we replace this geometric dimension count with a tensor rank argument that establishes both~\eqref{item:span-open} and~\eqref{item:span-basis}.

We give the proof in Sections~\ref{subsec:row-reversal} and~\ref{subsec:compare-flags}. As Example~\ref{ex:missing-point} illustrates, cancellation can obscure the relationship between the valuations of the entries of $g$ and those of the Deodhar parameters.

We construct a tensor of rank $N$ from the valuations of the entries of $g$. Each solution $(\Fk,\Gk)$ gives a second decomposition of this tensor, obtained from the three flags $\Fk,\Gk,\Hk$. This decomposition has at most $N$ terms, with equality only if all three flags lie in their respective open Deodhar components. The rank of the tensor therefore forces all three flags to lie in these components and, moreover, forces the valuations of their Deodhar parameters to be linearly independent.

\subsection{A tensor of rank \texorpdfstring{$N$}{N} from the entries of \texorpdfstring{$g$}{g}}\label{subsec:row-reversal}

Our goal is to construct a tensor of rank $N$ from the pivot valuations of matrices obtained by permuting the rows of $g$. Since $g$ is lower triangular, Gaussian elimination on $g$ gives only its diagonal entries as pivots. We will see that if the valuations of its entries satisfy the strict Monge inequalities, reversing the rows by successive adjacent exchanges reveals the valuations of all $N$ entries on and below the diagonal.

Throughout this section, we specify a row order by a permutation $\pi\in S_n$ in one-line notation. The corresponding matrix is $P_\pi^{-1}g$, whose $k$th row is row $\pi(k)$ of $g$.

\begin{example}\label{ex:pivot-reversal}
For $n=3$, consider a Monge-generic matrix
\[
 g=\begin{pmatrix}
 g_{11}&0&0\\
 g_{21}&g_{22}&0\\
 g_{31}&g_{32}&g_{33}
 \end{pmatrix}
\]
and the sequence of permutations $123\longrightarrow213\longrightarrow231\longrightarrow321$. For instance, $231$ lists rows $2,3,1$ of $g$ from top to bottom.

For each permutation $\pi$, we perform Gaussian elimination on $P_\pi^{-1}g$. In each successive row, we take the leftmost nonzero entry as pivot and use it to clear the entries below it in its column. In the order $123$ the pivot valuations are $\omega_{11},\omega_{22},\omega_{33}$. In the order $213$ elimination gives
\[
 \begin{pmatrix}
 g_{21}&g_{22}&0\\
 g_{11}&0&0\\
 g_{31}&g_{32}&g_{33}
 \end{pmatrix}
 \longrightarrow
 \begin{pmatrix}
 g_{21}&g_{22}&0\\
 0&-g_{11}g_{21}^{-1}g_{22}&0\\
 0&0&g_{33}
 \end{pmatrix}.
\]
Row $2$ now has pivot valuation $\omega_{21}$, while that of row $1$ has changed to $\omega_{11}-\omega_{21}+\omega_{22}$. The sum of the two pivot valuations is unchanged.

In the order $231$, row $3$ immediately follows row $2$. Its pivot is $g_{32}-g_{31}g_{21}^{-1}g_{22}$, of valuation $\omega_{32}$ since~\eqref{eq:monge} gives $\omega_{32}<\omega_{31}-\omega_{21}+\omega_{22}$. Finally, in the order $321$, row $3$ comes first and its pivot is $g_{31}$. Each elimination has three pivots. The three initial pivot valuations, together with the new pivot valuation of the row moving forward at each exchange, give all six $\omega_p$.
\end{example}

We use Bruhat normal form to define the pivots and their positions. This will let us compare the pivots of different matrices representing the same flag.

\begin{definition}\label{def:pivot-valuations}
Let $A\in\mathrm{GL}_n(D)$ and $\pi\in S_n$. Following Draxl~\cite[\S19, Definition~2]{Dra83}, we write $P_\pi^{-1}A$ in \emph{Bruhat normal form} as
\begin{equation}\label{eq:bruhat-pivots}
 P_\pi^{-1}A=LP_\rho B,
\end{equation}
where $L$ is lower unitriangular, $\rho\in S_n$ and $B$ is invertible upper triangular. Here we have moved Draxl's diagonal factor past $P_\rho$ and absorbed it into $B$. Such a factorization always exists. The factors $L$ and $B$ need not be unique, but the permutation $\rho$ and the diagonal entries of $B$ are uniquely determined by $A$ and $\pi$~\cite[\S19, Theorems~1 and~2]{Dra83}. We call $B_{jj}$ the \emph{pivot} in column $j$. It belongs to row $\rho(j)$ of $P_\pi^{-1}A$, hence to row $\pi(\rho(j))$ of $A$. We index the vector of \emph{pivot valuations} by the original row labels, so
\begin{equation}\label{eq:pivot-vector}
 d_\pi(A)=P_\pi P_\rho
 \begin{pmatrix}
  \nu(B_{11})\\
  \vdots\\
  \nu(B_{nn})
 \end{pmatrix}
 \in\Gamma^n.
\end{equation}
\end{definition}

For instance, in Example~\ref{ex:pivot-reversal} we have $d_{213}(g)=(\omega_{11}-\omega_{21}+\omega_{22},\omega_{21},\omega_{33})^{\mathsf T}$. The valuation of the first pivot appears in the second coordinate because the first row of the permuted matrix is row $2$ of $g$.

Throughout this section, we perform Gaussian elimination in the prescribed row order, without interchanging or rescaling rows. The procedure terminates once we have chosen the pivot in the last row. For an invertible matrix, the resulting matrix has exactly one pivot in each row and each column. Each pivot is the leftmost nonzero entry in its row, and all entries below it in its column vanish. However, the pivot columns need not increase from top to bottom, so the resulting matrix need not be in row echelon form.

\begin{lemma}\label{lem:read-pivots}
Write $P_\pi^{-1}A=LP_\rho B$ in Bruhat normal form, as in~\eqref{eq:bruhat-pivots}. Perform Gaussian elimination on $P_\pi^{-1}A$ from top to bottom. At step $k$, take the leftmost nonzero entry of the current $k$th row as pivot and use it to clear all entries below it in its column.

Then, for each $1\le j\le n$, the pivot in column $j$ is $B_{jj}$ and occurs in row $\rho(j)$.
\end{lemma}

\begin{proof}
At step $k$, the current $k$th row $r$ is nonzero since the row operations preserve left linear independence over $D$. If its pivot is in column $c$, we replace each row $s$ below it by $s-s_c r_c^{-1}r$. This clears column $c$ below the pivot and preserves the zeros in all earlier pivot columns. Thus the $n$ pivots lie in distinct columns.

Let $\sigma(j)$ be the row in which elimination chose the pivot in column $j$. Since later steps leave this row unchanged, its leftmost nonzero entry is still the pivot in column $j$. Moving row $\sigma(j)$ of the final matrix to row $j$ for each $j$ therefore gives an upper triangular matrix $B'$ with the pivots on its diagonal.

The elimination steps before this permutation amount to left multiplication by a lower unitriangular matrix $(L')^{-1}$. Thus $P_\pi^{-1}A=L'P_\sigma B'$ is in Bruhat normal form. By the uniqueness of the permutation and diagonal entries in Definition~\ref{def:pivot-valuations}, we have $\sigma=\rho$ and $B'_{jj}=B_{jj}$ for every $j$.
\end{proof}

By Lemma~\ref{lem:read-pivots}, if $A$ is invertible and triangular, then $d_{\id}(A)$ is the column vector of valuations of its diagonal entries. If $A$ is upper triangular, the leftmost nonzero entries of its rows lie in distinct columns, so each row has the same pivot in every row order. Thus $d_\pi(A)=d_{\id}(A)$ for every $\pi\in S_n$ in this case. Since $\nu(1)=\nu(1\cdot1)=2\nu(1)$, we have $\nu(1)=0$. Moreover, every pivot of a permutation matrix is $1$. Consequently, for every upper unitriangular matrix $U$ and every $\pi,\sigma\in S_n$,
\begin{equation}\label{eq:zero-pivots}
 d_\pi(U)=d_\pi(P_\sigma)=0.
\end{equation}

\begin{lemma}\label{lem:triangular-pivots}
Let $A\in\mathrm{GL}_n(D)$, let $L$ and $B$ be invertible lower and upper triangular matrices, respectively, and let $U$ be upper unitriangular. Then
\begin{subequations}\label{eq:triangular-pivots}
\begin{align}
 d_{\id}(LA)&=d_{\id}(L)+d_{\id}(A),\label{eq:pivots-lower}\\
 d_{w_0}(BA)&=d_{w_0}(B)+d_{w_0}(A),\label{eq:pivots-upper}
\end{align}
and for all $\pi,\sigma\in S_n$,
\begin{align}
 d_\sigma(P_\pi^{-1}A)&=P_\pi^{-1}d_{\pi\sigma}(A),\label{eq:pivots-permutation}\\
 d_\pi(AU)&=d_\pi(A).\label{eq:pivots-right}
\end{align}
\end{subequations}
\end{lemma}

\begin{proof}
We first prove~\eqref{eq:pivots-lower}. Taking $\pi=\id$ in~\eqref{eq:bruhat-pivots}, write $A=L_0P_\rho B_0$ in Bruhat normal form. Then $LA=LL_0P_\rho B_0$. Since $L_0$ is lower unitriangular, the diagonal entries of $LL_0$ are precisely those of $L$. Thus $LL_0\diag(L)^{-1}$ is lower unitriangular. Moving the diagonal factor past $P_\rho$ gives
\[
 LA=\bigl(LL_0\diag(L)^{-1}\bigr)P_\rho
       \bigl(P_\rho^{-1}\diag(L)P_\rho B_0\bigr).
\]
Since $P_\rho^{-1}\diag(L)P_\rho$ is diagonal, this factorization of $LA$ is in Bruhat normal form. By Definition~\ref{def:pivot-valuations}, the pivot of $LA$ in column $j$ is $\bigl(P_\rho^{-1}\diag(L)P_\rho B_0\bigr)_{jj}=L_{\rho(j),\rho(j)}(B_0)_{jj}$. Thus the pivot belonging to row $\rho(j)$ of $LA$ is obtained by multiplying the corresponding pivot of $A$ on the left by $L_{\rho(j),\rho(j)}$. Taking valuations gives~\eqref{eq:pivots-lower}.

We next prove~\eqref{eq:pivots-permutation}. Since $P_\sigma^{-1}P_\pi^{-1}A=P_{\pi\sigma}^{-1}A$, we compute both $d_\sigma(P_\pi^{-1}A)$ and $d_{\pi\sigma}(A)$ by Gaussian elimination on the same matrix (Lemma~\ref{lem:read-pivots}). Row $k$ of $P_\pi^{-1}A$ is row $\pi(k)$ of $A$. Thus, for each $1\le k\le n$, $\bigl(d_\sigma(P_\pi^{-1}A)\bigr)_k=\nobreak\bigl(d_{\pi\sigma}(A)\bigr)_{\pi(k)}$, proving~\eqref{eq:pivots-permutation}.

To prove~\eqref{eq:pivots-upper}, observe that $P_{w_0}BP_{w_0}$ is lower triangular, with the diagonal entries of $B$ in reverse order. Since $B$ is upper triangular, its pivots are its diagonal entries in every row order. Hence $d_{\id}(P_{w_0}BP_{w_0})=\nobreak P_{w_0}d_{w_0}(B)$. Taking $\pi=w_0$ and $\sigma=\id$ in~\eqref{eq:pivots-permutation} and using~\eqref{eq:pivots-lower}, we obtain
\[
 P_{w_0}d_{w_0}(BA)
 =d_{\id}(P_{w_0}BA)
 =d_{\id}(P_{w_0}BP_{w_0})+d_{\id}(P_{w_0}A)
 =P_{w_0}d_{w_0}(B)+P_{w_0}d_{w_0}(A).
\]
Multiplying both sides by $P_{w_0}$ gives~\eqref{eq:pivots-upper}.

Finally, fix $\pi\in S_n$ and write $P_\pi^{-1}A=L_1P_{\rho_1} B_1$ in Bruhat normal form. Then $P_\pi^{-1}AU=L_1P_{\rho_1}(B_1U)$. Since $U$ is upper unitriangular, $B_1U$ is upper triangular with the same diagonal entries as $B_1$. Thus the permutation and diagonal entries in~\eqref{eq:pivot-vector} are unchanged, proving~\eqref{eq:pivots-right}.
\end{proof}

We now determine how exchanging two adjacent rows affects the pivot valuations. The permutations $\pi$ and $\pi s_i$ differ by exchanging the rows of $A$ labeled $\pi(i)$ and $\pi(i+1)$. These are precisely rows $i$ and $i+1$ of $P_\pi^{-1}A$. By~\eqref{eq:pivots-permutation}, for each $1\le k\le n$, the pivot valuation of row $\pi(k)$ of $A$ agrees with that of row $k$ of $P_\pi^{-1}A$, both before and after the exchange. Thus a description of how the pivot valuations change under the exchange $\id\to s_i$ for an arbitrary matrix applies to $\pi\to\pi s_i$ by taking that matrix to be $P_\pi^{-1}A$.

Recall that in Example~\ref{ex:pivot-reversal}, exchanging the first two rows of $g$ changed their pivot valuations from $(\omega_{11},\omega_{22})$ to $(\omega_{22}-\alpha,\omega_{11}+\alpha)$, where $\alpha=\omega_{21}-\omega_{11}$. The next lemma generalizes this calculation.

For each $\alpha\in\Gamma$, define the affine reflection $R_\alpha\colon\Gamma^2\to\Gamma^2$ by
\begin{equation}\label{eq:pivot-reflection}
 R_\alpha(a_1,a_2)=(a_2-\alpha,a_1+\alpha).
\end{equation}
In the coordinates $(a_1,a_2-\alpha)$, this map simply exchanges the two entries. To accommodate the convention $\nu(0)=+\infty$, we also define $R_{+\infty}$ to be the identity on $\Gamma^2$.

\begin{lemma}\label{lem:row-exchange}
Write $A=LP_\rho B$ in Bruhat normal form. The vectors $d_{\id}(A)$ and $d_{s_i}(A)$ agree outside positions $i,i+1$. If $\rho^{-1}(i)<\rho^{-1}(i+1)$, the pair in these positions changes by $R_{\nu(L_{i+1,i})}$. Otherwise it is unchanged. In either case the sum of the two valuations is preserved.
\end{lemma}

\begin{proof}
We first reduce the comparison of $d_{\id}(A)$ and $d_{s_i}(A)$ to a $2\times2$ calculation. We use the root subgroup notation of Section~\ref{subsec:charts}, now with parameters in $D$. Put $z=L_{i+1,i}$ and $L_0=L\mathsf y_i(-z)$. Then $L_0$ is lower unitriangular and $(L_0)_{i+1,i}=L_{i+1,i}-L_{i+1,i+1}z=z-z=0$. Conjugation by $P_{s_i}$ simultaneously exchanges rows $i,i+1$ and columns $i,i+1$. The only position below the diagonal that moves above it is $(i+1,i)$. Since the corresponding entry of $L_0$ vanishes, $P_{s_i}L_0P_{s_i}$ is also lower unitriangular.

Thus, for either $\pi\in\{\id,s_i\}$, the matrix $P_\pi^{-1}L_0P_\pi$ is lower unitriangular. Writing $L=L_0\mathsf y_i(z)$ and $B=\diag(B)U$ with $U$ upper unitriangular, we obtain
\[
\begin{aligned}
 d_\pi(A)
 &=P_\pi d_{\id}(P_\pi^{-1}A)
 &&\text{by~\eqref{eq:pivots-permutation}}\\
 &=P_\pi d_{\id}\bigl((P_\pi^{-1}L_0P_\pi)P_\pi^{-1}\mathsf y_i(z)P_\rho B\bigr)\\
 &=P_\pi d_{\id}\bigl(P_\pi^{-1}\mathsf y_i(z)P_\rho B\bigr)
 &&\text{by~\eqref{eq:pivots-lower}}\\
 &=d_\pi\bigl(\mathsf y_i(z)P_\rho B\bigr)
 &&\text{by~\eqref{eq:pivots-permutation}}\\
 &=d_\pi\bigl(\mathsf y_i(z)P_\rho\diag(B)\bigr)
 &&\text{by~\eqref{eq:pivots-right}.}
\end{aligned}
\]
It therefore suffices to prove the lemma for $A=\mathsf y_i(z)P_\rho\diag(B)$.

The matrix $P_\rho\diag(B)$ has exactly one nonzero entry in each row and each column. Let $p_1$ and $p_2$ be its nonzero entries in rows $i$ and $i+1$, respectively. These lie in columns $\rho^{-1}(i)$ and $\rho^{-1}(i+1)$. Left multiplication by $\mathsf y_i(z)$ adds $z$ times row $i$ to row $i+1$. Thus, listing the columns in increasing order, the corresponding submatrix of $A$ is
\[
 \begin{pmatrix}0&p_1\\p_2&zp_1\end{pmatrix}
 \qquad\text{or}\qquad
 \begin{pmatrix}p_1&0\\zp_1&p_2\end{pmatrix}.
\]
If $\rho^{-1}(i)>\rho^{-1}(i+1)$, we obtain the first matrix. Its rows have different leftmost nonzero columns, so their pivots do not change when the rows are exchanged. If $\rho^{-1}(i)<\rho^{-1}(i+1)$, we obtain the second matrix. Again, the pivots remain unchanged if $z=0$. Otherwise, the first pivot after the exchange is $zp_1$. Clearing the entry $p_1$ below it gives the second pivot $-p_1(zp_1)^{-1}p_2=-z^{-1}p_2$. Since the rows have been exchanged, these pivots belong to rows $i+1$ and $i$ of $A$, respectively. The new pivot valuations of rows $i$ and $i+1$ of $A$ are therefore $(\nu(p_2)-\nu(z),\nu(p_1)+\nu(z))$.
\end{proof}

\begin{construction}\label{con:pivot-tensor}
Let $A\in\mathrm{GL}_n(D)$. Recall from Construction~\ref{con:deodhar} that our chosen reduced word for the longest permutation is
\[
 \boldsymbol{w}_0=s_1(s_2s_1)\cdots(s_{n-1}\cdots s_1).
\]
Starting with $\pi=\id$, read $\boldsymbol{w}_0$ from right to left, replacing $\pi$ by $\pi s_k$ upon encountering $s_k$. This gives a sequence of row orders from $\id$ to $w_0$, generalizing the sequence in Example~\ref{ex:pivot-reversal}. The first $n-1$ exchanges move row $1$ past rows $2,\ldots,n$, the next $n-2$ exchanges move row $2$ past rows $3,\ldots,n$, and so on. In particular, each pair of rows is exchanged exactly once.

Fix $1\le i<j\le n$, and let $\pi\mapsto\pi s_k$ be the unique step that exchanges rows $i$ and $j$ of $A$. Define
\[
\begin{aligned}
 \mathbf a=(a_1,a_2)&=\bigl(d_\pi(A)_i,d_\pi(A)_j\bigr),\\
 \mathbf b=(b_1,b_2)&=\bigl(d_{\pi s_k}(A)_i,d_{\pi s_k}(A)_j\bigr).
\end{aligned}
\]
Thus $\mathbf a$ and $\mathbf b$ record the pivot valuations of rows $i$ and $j$ before and after the exchange, respectively.
We define two increments
\[
 \xi=b_2-a_1,\qquad \eta=b_2-a_2.
\]
By Lemma~\ref{lem:row-exchange}, $a_1+a_2=b_1+b_2$, so
\begin{equation}\label{eq:two-directions}
 \mathbf b=(a_2-\xi,a_1+\xi)=(a_1-\eta,a_2+\eta).
\end{equation}
Given either increment, $\mathbf a$ and $\mathbf b$ determine one another. For each $i<j$, write $\xi_{ij}$ and $\eta_{ij}$ for the increments at the exchange of rows $i$ and $j$. We define the \emph{exchange tensor} of $A$ by
\begin{equation}\label{eq:pivot-tensor}
 \Theta_{\mathrm{ex}}(A)=\sum_{1\le i<j\le n}\xi_{ij}\otimes\eta_{ij}\in\Gamma\otimes\Gamma.\qedhere
\end{equation}
\end{construction}

Let $g\in B^-$ be Monge-generic. Its initial pivot vector is $\delta=d_{\id}(g)=(\omega_{11},\ldots,\omega_{nn})^{\mathsf T}$. To incorporate these initial pivot valuations, we define
\begin{equation}\label{eq:tensor}
 \Theta=\Theta_{\mathrm{ex}}(g)+\sum_{i=1}^n\delta_i\otimes\delta_i.
\end{equation}
Expanding $\Theta_{\mathrm{ex}}(g)$ using~\eqref{eq:pivot-tensor}, we see that~\eqref{eq:tensor} is a sum of $N$ simple tensors. The first factors of these summands are the $\xi_{ij}$ and the $\delta_i$, while the second factors are the $\eta_{ij}$ and the $\delta_i$.

\begin{example}\label{ex:pivot-increments}
We continue from Example~\ref{ex:pivot-reversal}.
In the sequence $123\to213\to231\to321$, the pairs of rows exchanged are $(1,2)$, $(1,3)$ and $(2,3)$, in that order. The corresponding values of $b_2$ are $\omega_{21}$, $\omega_{32}$ and $\omega_{31}$. Since row $1$ has pivot valuation $\omega_{11}-\omega_{21}+\omega_{22}$ after the first exchange, we obtain
\[
\begin{aligned}
 \xi_{12}&=\omega_{21}-\omega_{11},&
 \eta_{12}&=\omega_{21}-\omega_{22},\\
 \xi_{13}&=\omega_{32}-(\omega_{11}-\omega_{21}+\omega_{22}),&
 \eta_{13}&=\omega_{32}-\omega_{33},\\
 \xi_{23}&=\omega_{31}-\omega_{21},&
 \eta_{23}&=\omega_{31}-\omega_{32}.
\end{aligned}
\]
From the diagonal valuations and either column of increments we recover $\omega_{21}$, $\omega_{32}$ and $\omega_{31}$ in that order.
\end{example}

Write $\Gamma_0=\sum_p\mathbb Z\omega_p$ for the lattice generated by the valuations of the lower triangular entries of $g$.

\begin{lemma}\label{lem:target-rank}
Let $g\in B^-$ be Monge-generic. Then the flags $\Ek$ and $g\Ek$ are opposite. The two lists of tensor factors in~\eqref{eq:tensor} are $\mathbb Z$-bases of $\Gamma_0$. In particular, $\Theta$ has rank $N$.
\end{lemma}

\begin{proof}
We will show that the exchanges in Construction~\ref{con:pivot-tensor} recover the valuations of the entries of $g$ one diagonal at a time. For $0\le i<n$, let $g^{(i)}$ be the square matrix obtained from $g$ by deleting its first $i$ rows and last $i$ columns. Its diagonal entries are $g_{i+1,1},g_{i+2,2},\ldots,g_{n,n-i}$. We claim that Gaussian elimination on $g^{(i)}$ produces a pivot in each diagonal position, with the valuation of the original entry in that position.

At each step of Gaussian elimination, we discard the pivot row and column after clearing the entries below the pivot. We prove by induction on the number of pivot columns discarded that the remaining submatrix has the same zero pattern as the corresponding submatrix of $g^{(i)}$, and that every nonzero entry retains its original valuation.

The base case is immediate, since before any elimination the remaining submatrix is $g^{(i)}$ itself. For the induction step, suppose that both assertions hold after $k$ pivot columns have been discarded, where $0\leq k<n-i$. The upper left entry $p$ of the remaining submatrix occupies a diagonal position of $g^{(i)}$ and is therefore nonzero by the induction hypothesis. Let $z$ be any entry below and to the right of $p$. Clearing the entries below $p$ has the following effect on the $2\times 2$ submatrix with $p$ and $z$ in opposite corners.
\[
 \begin{pmatrix}p&x\\y&z\end{pmatrix}
 \longmapsto
 \begin{pmatrix}p&x\\0&z-yp^{-1}x\end{pmatrix}.
\]
If $x=0$, then $z$ is unchanged. Otherwise, since every entry below a nonzero entry of $g$ is nonzero, the induction hypothesis implies that $y$ and $z$ are also nonzero. Moreover, by the induction hypothesis, all four entries retain their original valuations. Applying the strict Monge inequalities~\eqref{eq:monge} to the corresponding entries of $g$ therefore gives $\nu(p)+\nu(z)<\nu(x)+\nu(y)$, so $\nu(yp^{-1}x)>\nu(z)$. Consequently, $\nu(z-yp^{-1}x)=\nu(z)$. Thus every entry remaining after we discard the pivot row and column retains its original valuation. This completes the induction and proves the claim.

It follows that each $g^{(i)}$ is invertible. Its columns are the images of $ge_1,\ldots,ge_{n-i}$ under projection onto the last $n-i$ coordinates. Thus this projection restricts to an isomorphism $gE_{n-i}\to D^{n-i}$. Since its kernel on $D^n$ is $E_i$, we obtain $E_i\oplus gE_{n-i}=D^n$, proving that $\Ek$ and $g\Ek$ are opposite.

We now determine the value of $b_2$ at each exchange in Construction~\ref{con:pivot-tensor}. For each row order $\pi$, we perform Gaussian elimination on $P_\pi^{-1}g$.

Recall that reading our chosen reduced word for $w_0$ from right to left moves row $1$ past rows $2,\ldots,n$, then row $2$ past rows $3,\ldots,n$, and so on. Fix $1\leq i<j\leq n$. Immediately after row $i$ passes row $j$, the row order is therefore $i+1,\ldots,j,\;i,\;j+1,\ldots,n,\;i-1,\ldots,1$. Consequently, the permuted matrix and $g^{(i)}$ have identical upper left $(j-i)\times(j-i)$ submatrices. By the claim, Gaussian elimination on $g^{(i)}$ produces pivots along the diagonal. Since the computation of its first $j-i$ pivots involves only entries of this common submatrix, Gaussian elimination on the permuted matrix produces the same first $j-i$ pivots.

Row $j$ now occupies position $j-i$. Its pivot therefore has valuation
\begin{equation}\label{eq:exchange-pivot-valuation}
 b_2=\omega_{j,j-i}.
\end{equation}

Begin with the list of diagonal valuations $\delta_1,\ldots,\delta_n$. At each exchange in Construction~\ref{con:pivot-tensor}, append $b_2$ to the list. By~\eqref{eq:exchange-pivot-valuation}, the completed list contains each $\omega_p$ exactly once.

To compare this list with the two lists of tensor factors in~\eqref{eq:tensor}, we prove by induction on the number of exchanges that every entry of the current pivot valuation vector $d_\pi(g)$ is an integer linear combination of the entries recorded so far.

The base case follows from $d_{\id}(g)=(\delta_1,\ldots,\delta_n)^{\mathsf T}$. Suppose the assertion holds just before an exchange. By Lemma~\ref{lem:row-exchange}, only the pivot valuations of the exchanged rows can change, from $a_1,a_2$ to $b_1,b_2$, with $b_1=a_1+a_2-b_2$. By the induction hypothesis, $a_1$ and $a_2$ are integer linear combinations of the entries already recorded. Hence, after appending $b_2$, the same is true of $b_1$ and $b_2$. This completes the induction.

In particular, at each exchange, $a_1$ and $a_2$ are integer linear combinations of the entries preceding $b_2$ in the completed list. Thus replacing each $b_2$ by $\xi_{ij}=b_2-a_1$ gives a unitriangular change of basis over $\mathbb Z$. The same holds if we instead replace each $b_2$ by $\eta_{ij}=b_2-a_2$. Up to a common reordering, the resulting lists are precisely the two lists of tensor factors in~\eqref{eq:tensor}. They form bases of the rational span of the $\omega_p$, in which the coefficient matrix of $\Theta$ is the $N\times N$ identity. Thus $\Theta$ has rank $N$.
\end{proof}

\subsection{The tensor in terms of the three flags}\label{subsec:compare-flags}

By Lemma~\ref{lem:target-rank}, the tensor $\Theta$ of~\eqref{eq:tensor} has rank $N$. Our goal is to show that every solution of~\eqref{eq:pair} gives a second decomposition of $\Theta$, with $n$ diagonal summands and one summand for each omitted position in the distinguished subexpressions of $\Fk,\Gk,\Hk$. If these subexpressions have $h$ descents in total, balance gives $N-2h$ summands. Thus even a single descent would contradict the rank of $\Theta$. We will then use the first factors of these summands to establish the basis assertion in Theorem~\ref{thm:span}\eqref{item:span-basis}.

Recall from Section~\ref{subsec:charts} that we pass from one intermediate flag to the next by exchanging adjacent columns. To relate these exchanges to a tensor defined by exchanging rows, we first determine how a column exchange affects the exchange tensor. We use the resulting identity in Lemma~\ref{lem:column-change} twice. Applying it simultaneously to representatives of the three flags gives~\eqref{eq:triangle}, while applying it to each representative separately gives~\eqref{eq:omission-tensor}. Combining these two identities yields the desired decomposition in~\eqref{eq:three-decompositions}.

\subsubsection{The effect of a column exchange}\label{subsubsec:column-exchange}

We begin by determining how an adjacent column exchange affects the pivot valuations. In Lemma~\ref{lem:row-exchange}, we compared $d_{\id}(A)$ and $d_{s_i}(A)$ by exchanging two adjacent rows. We now fix the row order and compare $d_{\id}(A)$ and $d_{\id}(AP_{s_j})$ by exchanging columns $j$ and $j+1$.

Since exchanging columns need not preserve upper triangularity, we consider an arbitrary $A\in\mathrm{GL}_n(D)$. Write $A=LP_\rho B$ in Bruhat normal form. Then $AP_{s_j}=LP_\rho(BP_{s_j})$. Exchanging columns $j$ and $j+1$ of $B$ introduces exactly one nonzero entry below the diagonal, in position $(j+1,j)$. To put $AP_{s_j}$ in Bruhat normal form, we therefore examine the $2\times2$ diagonal block of $B$ on rows and columns $j,j+1$.

\begin{lemma}\label{lem:column-exchange}
Let $A=LP_\rho B$ be in Bruhat normal form. Exchanging columns $j$ and $j+1$ of $A$ affects only the pivot valuations belonging to rows $\rho(j)$ and $\rho(j+1)$. More precisely, the following hold.
\begin{enumerate}[label=\textup{(\roman*)},ref=\roman*]
\item\label{item:column-omission}
If $\rho(j)<\rho(j+1)$ and $B_{j,j+1}\ne0$, put $t_-=B_{j+1,j+1}B_{j,j+1}^{-1}$. The pair in positions $\rho(j),\rho(j+1)$ of $d_{\id}(A)$ changes by $R_{\nu(t_-)}$. Moreover,
\[
 AP_{s_j}=LP_\rho\mathsf y_j(t_-)B'=L(\Id+t_-E_{\rho(j+1),\rho(j)})P_\rho B'.
\]
\item\label{item:column-selection}
Otherwise, $d_{\id}(AP_{s_j})=d_{\id}(A)$. Putting $t_+=B_{j,j+1}B_{j+1,j+1}^{-1}$, we have
\[
 AP_{s_j}=LP_\rho\mathsf x_j(t_+)P_{s_j}B'=L(\Id+t_+E_{\rho(j),\rho(j+1)})P_{\rho s_j}B'.
\]
\end{enumerate}
In both cases, $B'$ is invertible upper triangular and the final factorization is in Bruhat normal form.
\end{lemma}

\begin{proof}
Exchanging columns $j$ and $j+1$ of $B$ has the following effect on the diagonal block on rows and columns $j,j+1$.
\[
 \begin{pmatrix}
 B_{jj}&B_{j,j+1}\\
 0&B_{j+1,j+1}
 \end{pmatrix}
 \longmapsto
 \begin{pmatrix}
 B_{j,j+1}&B_{jj}\\
 B_{j+1,j+1}&0
 \end{pmatrix}.
\]
In both cases, we restore upper triangularity by performing row operations on rows $j$ and $j+1$. These operations preserve all zeros below the diagonal outside the indicated block and leave the other diagonal entries unchanged. We will use the identity
\begin{equation}\label{eq:column-permutation}
 P_\rho(\Id+tE_{ab})=(\Id+tE_{\rho(a),\rho(b)})P_\rho.
\end{equation}

\begin{subequations}\label{eq:column-blocks}
\noindent\textbf{Case~(\ref{item:column-omission}).} Suppose that $\rho(j)<\rho(j+1)$ and $B_{j,j+1}\ne0$. We use $B_{j,j+1}$ as the pivot. Since $t_-B_{j,j+1}=B_{j+1,j+1}$, subtracting $t_-$ times row $j$ from row $j+1$ clears the entry below the pivot. Thus $B'=\mathsf y_j(-t_-)BP_{s_j}$ is invertible upper triangular, with diagonal block
\begin{equation}\label{eq:column-block-omission}
 \begin{pmatrix}
 B_{j,j+1}&B_{jj}\\
 0&-t_-B_{jj}
 \end{pmatrix}.
\end{equation}

Solving for $BP_{s_j}$ gives $BP_{s_j}=\mathsf y_j(t_-)B'$. Consequently, by~\eqref{eq:column-permutation}, $AP_{s_j}=LP_\rho\mathsf y_j(t_-)B'=L(\Id+\nobreak t_-E_{\rho(j+1),\rho(j)})P_\rho B'$. Since $\rho(j)<\rho(j+1)$, the factor multiplying $L$ is lower unitriangular. Thus the final factorization is in Bruhat normal form.

The permutation $\rho$ is unchanged. Since $B_{j,j+1}=t_-^{-1}B_{j+1,j+1}$, equations~\eqref{eq:pivot-vector} and~\eqref{eq:column-block-omission} give the new pivot valuations in rows $\rho(j)$ and $\rho(j+1)$ as $\bigl(\nu(B_{j+1,j+1})-\nu(t_-),\,\nu(B_{jj})+\nu(t_-)\bigr)$. This is precisely the image of the original pair under $R_{\nu(t_-)}$ by~\eqref{eq:pivot-reflection}. All other pivot valuations remain unchanged.

\noindent\textbf{Case~(\ref{item:column-selection}).} Suppose that $\rho(j)>\rho(j+1)$ or $B_{j,j+1}=0$. We use $B_{j+1,j+1}$ as the pivot. Since $t_+B_{j+1,j+1}=B_{j,j+1}$, we subtract $t_+$ times row $j+1$ from row $j$ and then exchange the two rows. Thus $B'=P_{s_j}\mathsf x_j(-t_+)BP_{s_j}$ is invertible upper triangular, with diagonal block
\begin{equation}\label{eq:column-block-selection}
 \begin{pmatrix}
 B_{j+1,j+1}&0\\
 0&B_{jj}
 \end{pmatrix}.
\end{equation}
\end{subequations}

Solving for $BP_{s_j}$ gives $BP_{s_j}=\mathsf x_j(t_+)P_{s_j}B'$. Consequently, by~\eqref{eq:column-permutation}, $AP_{s_j}=LP_\rho\mathsf x_j(t_+)P_{s_j}B'=L(\Id+\nobreak t_+E_{\rho(j),\rho(j+1)})P_{\rho s_j}B'$. Since either $\rho(j)>\rho(j+1)$ or $t_+=0$, the factor multiplying $L$ is lower unitriangular. Thus the final factorization is in Bruhat normal form.

By~\eqref{eq:column-block-selection}, the two diagonal entries are exchanged, but the permutation changes from $\rho$ to $\rho s_j$. Consequently, each pivot still belongs to its original row. By~\eqref{eq:pivot-vector}, $d_{\id}(AP_{s_j})=d_{\id}(A)$.
\end{proof}

To compare $\Theta_{\mathrm{ex}}(A)$ and $\Theta_{\mathrm{ex}}(AP_{s_j})$, we apply the sequence of row exchanges in Construction~\ref{con:pivot-tensor} to both matrices. We will show that the difference between their exchange tensors depends only on the pivot valuations before the first and after the last row exchange.

In Construction~\ref{con:pivot-tensor}, the exchange of rows $i$ and $j$ contributes the summand $\xi_{ij}\otimes\eta_{ij}$ to the exchange tensor $\Theta_{\mathrm{ex}}(A)$. We now express this summand in terms of the pivot valuations before and after the exchange, in a form that applies equally well to column exchanges.

For two lists $\mathbf a,\mathbf b$ of the same length with entries in $\Gamma$, put
\begin{equation}\label{eq:midpoint}
 \theta(\mathbf a,\mathbf b)=\sum_i\frac{a_i+b_i}{2}\otimes(b_i-a_i).
\end{equation}
Interchanging the two lists changes the sign, so $\theta(\mathbf b,\mathbf a)=-\theta(\mathbf a,\mathbf b)$. For the pairs $\mathbf a,\mathbf b$ of Construction~\ref{con:pivot-tensor},
\[
 \theta(\mathbf a,\mathbf b)
 =\frac{a_1+b_1}{2}\otimes(-\eta_{ij})+\frac{a_2+b_2}{2}\otimes\eta_{ij}
 =\frac{a_2+b_2-a_1-b_1}{2}\otimes\eta_{ij}
 =\xi_{ij}\otimes\eta_{ij},
\]
where the first equality follows from~\eqref{eq:two-directions}, the second from bilinearity, and the third from $a_1+a_2=b_1+b_2$ and the definition of $\xi_{ij}$.

Consider first the exchange of rows $i$ and $i+1$, starting from the identity row order. Recall from Construction~\ref{con:pivot-tensor} that $\mathbf a$ and $\mathbf b$ record the pivot valuations of these rows of $A$ before and after the exchange, respectively. For the same row exchange in $AP_{s_j}$, define
\[
\begin{aligned}
 \mathbf a^{(j)}&=\bigl(d_{\id}(AP_{s_j})_i,d_{\id}(AP_{s_j})_{i+1}\bigr),\\
 \mathbf b^{(j)}&=\bigl(d_{s_i}(AP_{s_j})_i,d_{s_i}(AP_{s_j})_{i+1}\bigr).
\end{aligned}
\]

Since left multiplication by $P_{s_i}^{-1}$ commutes with right multiplication by $P_{s_j}$, we obtain the commutative square on the left below. Performing Gaussian elimination on the matrix at each vertex and recording the pivot valuations belonging to the original rows $i,i+1$, in that order, gives the square on the right.
\begin{equation}\label{eq:exchange-square}
\begin{array}{ccc}
 A &\longrightarrow& P_{s_i}^{-1}A\\[2pt]
 \big\downarrow && \big\downarrow\\[3pt]
 AP_{s_j} &\longrightarrow& P_{s_i}^{-1}AP_{s_j}
\end{array}
\qquad\longmapsto\qquad
\begin{array}{ccc}
 \mathbf a &\longrightarrow& \mathbf b\\[2pt]
 \big\downarrow && \big\downarrow\\[3pt]
 \mathbf a^{(j)} &\longrightarrow& \mathbf b^{(j)}
\end{array}
\end{equation}

Our aim is to show that summing $\theta$ along either path from $\mathbf a$ to $\mathbf b^{(j)}$ in the right-hand square gives the same result. Summing this equality over all row exchanges will then cancel the contributions from the intermediate row orders, leaving only those at $\id$ and $w_0$. The following lemma describes the possible configurations of the four vertices.

\begin{lemma}\label{lem:compatible-exchanges}
In the right-hand square of~\eqref{eq:exchange-square}, at least one of the following alternatives must hold.
\begin{enumerate}[label=\textup{(\roman*)},ref=\roman*]
\item\label{item:common-horizontal-map} There is an $\alpha\in\Gamma\cup\{+\infty\}$ such that $\mathbf b=R_\alpha \mathbf a$ and $\mathbf b^{(j)}=R_\alpha \mathbf a^{(j)}$.
\item We have $\mathbf b=\mathbf a^{(j)}$ or $\mathbf a=\mathbf b^{(j)}$.
\end{enumerate}
\end{lemma}

\begin{proof}
Write $A=LP_\rho B$ in Bruhat normal form and use the factorization $AP_{s_j}=L'P_{\rho'}B'$ of Lemma~\ref{lem:column-exchange}. By Lemma~\ref{lem:row-exchange}, the top arrow $\mathbf a\longrightarrow\mathbf b$ in the right-hand square of~\eqref{eq:exchange-square} acts by $R_{\nu(L_{i+1,i})}$ if $\rho^{-1}(i)<\rho^{-1}(i+1)$ and by the identity otherwise. The same lemma describes the bottom arrow $\mathbf a^{(j)}\longrightarrow\mathbf b^{(j)}$, with $\rho'$ and $L'$ in place of $\rho$ and $L$.

Suppose first that $\{\rho(j),\rho(j+1)\}\ne\{i,i+1\}$. By Lemma~\ref{lem:column-exchange}, exchanging columns $j,j+1$ of $A$ gives either $\rho'=\rho$ or $\rho'=\rho s_j$. Since $i$ and $i+1$ do not occupy the two positions $j,j+1$ in the one-line notation of $\rho$, their relative order is unchanged. Thus $\rho^{-1}(i)<\rho^{-1}(i+1)\Longleftrightarrow(\rho')^{-1}(i)<(\rho')^{-1}(i+1)$. Moreover, the lower unitriangular matrix multiplying $L$ on the right in Lemma~\ref{lem:column-exchange} has its only possible nonzero off-diagonal entry in position $(\rho(j),\rho(j+1))$ or $(\rho(j+1),\rho(j))$. Neither position is $(i+1,i)$. Since multiplication of lower unitriangular matrices adds their entries immediately below the diagonal, we obtain $L'_{i+1,i}=L_{i+1,i}$. Thus, by Lemma~\ref{lem:row-exchange}, the two horizontal arrows act by the same map, proving alternative~\eqref{item:common-horizontal-map}.

Now suppose $\{\rho(j),\rho(j+1)\}=\{i,i+1\}$. If $\rho'=\rho s_j$, then $\mathbf a^{(j)}=\mathbf a$ by Lemma~\ref{lem:column-exchange}\eqref{item:column-selection}. If $i+1$ precedes $i$ in $\rho$, then the top arrow is the identity by Lemma~\ref{lem:row-exchange}, giving $\mathbf b=\mathbf a=\mathbf a^{(j)}$. Otherwise, $i+1$ precedes $i$ in $\rho'$, so the bottom arrow is the identity by the same lemma, giving $\mathbf b^{(j)}=\mathbf a^{(j)}=\mathbf a$.

It remains to consider the case $\rho'=\rho$. By Lemma~\ref{lem:column-exchange}\eqref{item:column-omission}, we have $\rho(j)<\rho(j+1)$, so $\rho(j)=i$ and $\rho(j+1)=i+1$. Moreover, $L'_{i+1,i}=L_{i+1,i}+t_-$. By Lemmas~\ref{lem:row-exchange} and~\ref{lem:column-exchange}, the top, left and bottom arrows act as follows.
\begin{equation}\label{eq:exchange-arrows}
 \mathbf b=R_{\nu(L_{i+1,i})}\mathbf a,\qquad
 \mathbf a^{(j)}=R_{\nu(t_-)}\mathbf a,\qquad
 \mathbf b^{(j)}=R_{\nu(L'_{i+1,i})}\mathbf a^{(j)}.
\end{equation}
Recall that $L'_{i+1,i}=L_{i+1,i}+t_-$. If $\nu(L_{i+1,i})\ne\nu(t_-)$, then the valuation of their sum equals the smaller of their valuations. Consequently, at least two of the three valuations $\nu(L_{i+1,i})$, $\nu(t_-)$, $\nu(L'_{i+1,i})$ are equal.

We consider the three possible equalities in turn. If $\nu(L_{i+1,i})=\nu(L'_{i+1,i})$, then~\eqref{eq:exchange-arrows} shows that the two horizontal arrows act by the same map, so alternative~\eqref{item:common-horizontal-map} holds. If $\nu(L_{i+1,i})=\nu(t_-)$, then the first two identities in~\eqref{eq:exchange-arrows} give $\mathbf b=\mathbf a^{(j)}$. Finally, if $\nu(t_-)=\nu(L'_{i+1,i})$, then the last two identities in~\eqref{eq:exchange-arrows} give $\mathbf b^{(j)}=\mathbf a$, since $R_{\nu(t_-)}$ is an involution.
\end{proof}

For $\mathbf a,\mathbf b,\mathbf h\in\Gamma^m$, translating $\mathbf a$ and $\mathbf b$ by $\mathbf h$ changes only the average in~\eqref{eq:midpoint}, so
\begin{equation}\label{eq:edge-translation}
 \theta(\mathbf a+\mathbf h,\mathbf b+\mathbf h)
 =\theta(\mathbf a,\mathbf b)+\sum_i h_i\otimes(b_i-a_i).
\end{equation}

\begin{lemma}\label{lem:column-change}
Exchanging columns $j$ and $j+1$ of $A$ changes the exchange tensor by
\begin{equation}\label{eq:column-change}
 \Theta_{\mathrm{ex}}(AP_{s_j})-\Theta_{\mathrm{ex}}(A)=\theta(d_{w_0}(A),d_{w_0}(AP_{s_j}))-\theta(d_{\id}(A),d_{\id}(AP_{s_j})).
\end{equation}
\end{lemma}

\begin{proof}
We first show that summing $\theta$ along either path from $\mathbf a$ to $\mathbf b^{(j)}$ in the right-hand square of~\eqref{eq:exchange-square} gives the same result,
\begin{equation}\label{eq:local-change}
 \theta(\mathbf a,\mathbf b)+\theta(\mathbf b,\mathbf b^{(j)})=\theta(\mathbf a,\mathbf a^{(j)})+\theta(\mathbf a^{(j)},\mathbf b^{(j)}).
\end{equation}
If $\mathbf b=\mathbf a^{(j)}$, the two sides of~\eqref{eq:local-change} agree term by term. If $\mathbf a=\mathbf b^{(j)}$, both sides vanish by the antisymmetry of $\theta$. By Lemma~\ref{lem:compatible-exchanges}, it remains to consider the case where both horizontal arrows act by the same map. If this map is the identity, then $\mathbf a=\mathbf b$ and $\mathbf a^{(j)}=\mathbf b^{(j)}$, so both sides of~\eqref{eq:local-change} reduce to $\theta(\mathbf a,\mathbf a^{(j)})$.

Suppose both horizontal arrows act by $R_\alpha$ with $\alpha\in\Gamma$. We first reduce to the case $\alpha=0$. Indeed, by~\eqref{eq:edge-translation}, translating all four vertices by $\mathbf h$ adds the same term $\sum_{k=1}^2 h_k\otimes(b_k^{(j)}-a_k)$ to both sides of~\eqref{eq:local-change}. Taking $\mathbf h=(0,-\alpha)$, we may therefore assume by~\eqref{eq:pivot-reflection} that both horizontal arrows act by $R_0$.

Since $R_0$ simply interchanges the two coordinates, we have
\[
 \theta(\mathbf a,\mathbf b)+\theta(\mathbf b,\mathbf b^{(j)})
 =\theta(\mathbf b,\mathbf b^{(j)})
 =\theta(\mathbf a,\mathbf a^{(j)})
 =\theta(\mathbf a,\mathbf a^{(j)})+\theta(\mathbf a^{(j)},\mathbf b^{(j)}),
\]
where the first and third equalities follow from $\theta((x,y),(y,x))=0$, and the second from the invariance of $\theta$ under simultaneous permutation of the coordinates of both arguments. Both properties follow immediately from~\eqref{eq:midpoint}. This proves~\eqref{eq:local-change}.

Apply~\eqref{eq:local-change} at each step $\pi\mapsto\pi s_i$ of Construction~\ref{con:pivot-tensor}, starting with $P_\pi^{-1}A$. By~\eqref{eq:pivots-permutation}, the endpoints of the top edge are the restrictions of $d_\pi(A)$ and $d_{\pi s_i}(A)$ to positions $\pi(i),\pi(i+1)$ in that order. The same holds for $AP_{s_j}$ on the bottom edge. By Lemma~\ref{lem:row-exchange}, each of the remaining $n-2$ coordinates contributes zero on both horizontal edges and equally on the two vertical edges. By~\eqref{eq:midpoint}, we may therefore replace each pair in~\eqref{eq:local-change} by the full vector of pivot valuations from which it was taken.

We now sum~\eqref{eq:local-change} over all steps of Construction~\ref{con:pivot-tensor}. For each intermediate row order $\pi$, the term $\theta(d_\pi(A),d_\pi(AP_{s_j}))$ occurs on the left-hand side of~\eqref{eq:local-change} in the step ending at $\pi$ and on the right-hand side in the next step, which begins at $\pi$. Thus the vertical contributions telescope, leaving only the contribution at $w_0$ on the left and that at $\id$ on the right. Summing the horizontal contributions using~\eqref{eq:pivot-tensor}, we obtain
\[
 \Theta_{\mathrm{ex}}(A)+\theta(d_{w_0}(A),d_{w_0}(AP_{s_j}))
 =\Theta_{\mathrm{ex}}(AP_{s_j})+\theta(d_{\id}(A),d_{\id}(AP_{s_j})).
\]
Rearranging gives~\eqref{eq:column-change}.
\end{proof}

\subsubsection{The three flags and their Deodhar parameters}\label{subsubsec:three-exchange-tensors}

We first apply~\eqref{eq:column-change} to three matrices simultaneously. We seek a combination of their exchange tensors and $n$ diagonal summands that is invariant under exchanging the same two adjacent columns in all three matrices. For this first application, we need only the condition $\Fk=g\Gk$ in~\eqref{eq:pair}. Let $g\in B^-$ be Monge-generic, with $U$ as in~\eqref{eq:opposite}, and let $\Fk,\Gk$ be arbitrary complete flags satisfying this condition. Put $\Hk=U^{-1}\Fk$.

Every complete flag admits a representative obtained by permuting the columns of an upper unitriangular matrix. Indeed, by the Bruhat decomposition, we may write $\Gk=BP_\tau\Ek$ with $B\in B^+$ and $\tau\in S_n$. Writing $B=A\Delta$ with $A$ upper unitriangular and $\Delta$ diagonal, we have
\[
 \Gk=BP_\tau\Ek=AP_\tau(P_\tau^{-1}\Delta P_\tau)\Ek=AP_\tau\Ek,
\]
since diagonal matrices stabilize $\Ek$. We therefore take $X_G=AP_\tau$ as our representative of $\Gk$. Setting $X_F=gX_G$ and $X_H=U^{-1}X_F$ then gives $\Fk=X_F\Ek$ and $\Hk=X_H\Ek$.

\begin{lemma}\label{lem:three-matrix}
Let $g\in B^-$ be Monge-generic, with $U$ as in~\eqref{eq:opposite} and $\delta=d_{\id}(g)$. Let $X_G$ be obtained by permuting the columns of an upper unitriangular matrix, and put $X_F=gX_G$ and $X_H=U^{-1}X_F$. Then
\begin{equation}\label{eq:shared-orders}
 d_{w_0}(X_G)=0,\quad d_{w_0}(X_F)=d_{w_0}(X_H),\quad d_{\id}(X_H)=d_{w_0}(g),\quad d_{\id}(X_F)=\delta+d_{\id}(X_G).
\end{equation}
Moreover,
\begin{equation}\label{eq:triangle}
 \Theta=\Theta_{\mathrm{ex}}(X_F)-\Theta_{\mathrm{ex}}(X_G)-\Theta_{\mathrm{ex}}(X_H)+\sum_{i=1}^n\delta_i\otimes d_{\id}(X_F)_i.
\end{equation}
\end{lemma}

\begin{proof}
By Lemma~\ref{lem:target-rank}, $\Ek$ and $g\Ek$ are opposite. Hence we may apply Lemma~\ref{lem:third-flag} and write $g=UP_{w_0}\Lambda V$ as in~\eqref{eq:opposite}. Write $X_G=AP_\tau$ with $A$ upper unitriangular and $\tau\in S_n$. By~\eqref{eq:zero-pivots}, $d_{w_0}(A)=d_{w_0}(P_\tau)=d_{w_0}(U)=0$. Applying~\eqref{eq:pivots-upper} to $X_G=AP_\tau$ and $X_F=UX_H$ therefore gives the first two equalities in~\eqref{eq:shared-orders}. The last equality in~\eqref{eq:shared-orders} follows from~\eqref{eq:pivots-lower} applied to $X_F=gX_G$.

For the third equality in~\eqref{eq:shared-orders}, we use $X_H=P_{w_0}\Lambda VX_G$ to obtain
\[
 d_{\id}(X_H)=P_{w_0}d_{w_0}(\Lambda VX_G)=P_{w_0}d_{\id}(\Lambda)=d_{w_0}(P_{w_0}\Lambda)=d_{w_0}(g),
\]
where the first equality follows from~\eqref{eq:pivots-permutation}. The second follows from~\eqref{eq:pivots-upper}, since $d_{w_0}(X_G)=0$ and $\Lambda V$ is upper triangular with diagonal $\Lambda$. The third is another application of~\eqref{eq:pivots-permutation}, and the fourth follows from~\eqref{eq:pivots-upper} and~\eqref{eq:pivots-right}, since $U$ and $V$ are upper unitriangular.

We show that replacing $X_G$ by $X_GP_{s_j}$ leaves the right-hand side of~\eqref{eq:triangle} unchanged. Since $X_F=gX_G$ and $X_H=U^{-1}X_F$, this replaces $X_F$ and $X_H$ by $X_FP_{s_j}$ and $X_HP_{s_j}$, respectively. Subtracting the right-hand side of~\eqref{eq:triangle} before the column exchange from that after the exchange gives
\[
\setlength{\jot}{3pt}\medmuskip=3mu
\begin{aligned}
 &\phantom{{}={}}[\Theta_{\mathrm{ex}}(X_FP_{s_j})-\Theta_{\mathrm{ex}}(X_F)]-[\Theta_{\mathrm{ex}}(X_GP_{s_j})-\Theta_{\mathrm{ex}}(X_G)]-[\Theta_{\mathrm{ex}}(X_HP_{s_j})-\Theta_{\mathrm{ex}}(X_H)]\\
 &\qquad{}+\textstyle\sum_{i=1}^n\delta_i\otimes[d_{\id}(X_FP_{s_j})_i-d_{\id}(X_F)_i]\\[3pt]
 &={}\theta(d_{w_0}(X_F),d_{w_0}(X_FP_{s_j}))-\theta(d_{w_0}(X_G),d_{w_0}(X_GP_{s_j}))-\theta(d_{w_0}(X_H),d_{w_0}(X_HP_{s_j}))\\
 &\qquad{}-\theta(d_{\id}(X_F),d_{\id}(X_FP_{s_j}))+\theta(d_{\id}(X_G),d_{\id}(X_GP_{s_j}))+\theta(d_{\id}(X_H),d_{\id}(X_HP_{s_j}))\\
 &\qquad{}+\textstyle\sum_{i=1}^n\delta_i\otimes[d_{\id}(X_FP_{s_j})_i-d_{\id}(X_F)_i]\\[3pt]
 &={}-\theta(\delta+d_{\id}(X_G),\delta+d_{\id}(X_GP_{s_j}))+\theta(d_{\id}(X_G),d_{\id}(X_GP_{s_j}))+\textstyle\sum_{i=1}^n\delta_i\otimes[d_{\id}(X_GP_{s_j})_i-d_{\id}(X_G)_i]=0.
\end{aligned}
\]
The first equality follows by applying~\eqref{eq:column-change} to each of $X_F,X_G,X_H$. The second follows from~\eqref{eq:shared-orders}, applied both before and after the column exchange, and the fact that $\theta$ vanishes whenever its two arguments coincide. The final equality follows from~\eqref{eq:edge-translation}.

We now exploit this invariance to make two of the three exchange tensors in~\eqref{eq:triangle} vanish. Indeed, we may make the following two successive replacements without changing the right-hand side of~\eqref{eq:triangle},
\[
 (X_F,X_G,X_H)\longmapsto(gA,A,P_{w_0}\Lambda VA)\longmapsto(g,\Id,P_{w_0}\Lambda).
\]
For the first replacement, recall that $X_G=AP_\tau$. Since adjacent transpositions generate $S_n$, the preceding calculation allows us to multiply all three matrices on the right by $P_\tau^{-1}$. For the second replacement, right multiplication by an upper unitriangular matrix preserves all pivot valuations by~\eqref{eq:pivots-right}. We may therefore remove the factors $A$ and $V$.

Each of $\Id$ and $P_{w_0}\Lambda$ has exactly one nonzero entry in each row and column. Thus, in every row order, the pivot belonging to each row is its unique nonzero entry. Consequently, all the increments $\eta_{ij}$ vanish, and hence so do both exchange tensors by~\eqref{eq:pivot-tensor}. The right-hand side of~\eqref{eq:triangle} therefore reduces to
\[
 \Theta_{\mathrm{ex}}(g)+\sum_{i=1}^n\delta_i\otimes\delta_i=\Theta
\]
by~\eqref{eq:tensor}.
\end{proof}

Equation~\eqref{eq:triangle} accounts for the $n$ diagonal summands. It remains to express each of the three exchange tensors as a sum with one term for each omitted position in the corresponding distinguished subexpression. In Proposition~\ref{prop:incidence-count} we showed that, for general $g$ over an algebraically closed field, every pair of flags satisfying~\eqref{eq:pair} lies in the product of the two open Deodhar components. Over $D$, we cannot yet make this restriction, since establishing that all three flags lie in their respective open Deodhar components is precisely the content of Theorem~\ref{thm:span}\eqref{item:span-open}.

We therefore return to Construction~\ref{con:distinguished} for arbitrary distinguished subexpressions. We show that the parametrization and the description of the intermediate flags remain valid over $D$. In doing so, we will see how the factors $g_j$ arise from the column exchanges of Lemma~\ref{lem:column-exchange}.

Recall from Section~\ref{subsec:charts} that a reduced word $\boldsymbol{\tau}=s_{i_1}\cdots s_{i_\ell}$ for $\tau$ and a flag $\Fk=AP_\tau\Ek$ with $A\in B^+$ give a sequence of intermediate flags $F_\bullet^{(j)}=AP_{\tau_{(j)}}\Ek$. This sequence starts at $\Ek$ and ends at $\Fk$. At step $j$, exchanging columns $i_j$ and $i_j+1$ of $AP_{\tau_{(j-1)}}$ changes only the $i_j$-dimensional subspace. We call a flag in $B^+P_{\tau_{(j-1)}}\Ek$ a \emph{predecessor} of a flag in $B^+P_{\tau_{(j)}}\Ek$ at step $j$ if the two flags differ only in dimension $i_j$.

\begin{lemma}\label{lem:predecessor}
Fix a reduced word $\boldsymbol{\tau}=s_{i_1}\cdots s_{i_\ell}$ for $\tau$ and let $1\le j\le\ell$.
\begin{enumerate}[label=\textup{(\roman*)},ref=\roman*]
\item\label{item:predecessor-replacements}
Let $\Fk=X\Ek\in B^+P_{\tau_{(j-1)}}\Ek$. The flags obtained by replacing $F_{i_j}$ by a different subspace while keeping all other subspaces fixed are precisely
\[
 X\mathsf x_{i_j}(r)P_{s_{i_j}}\Ek,\qquad r\in D,
\]
each occurring exactly once. All such flags belong to $B^+P_{\tau_{(j)}}\Ek$.
\item\label{item:predecessor-unique}
Every flag $AP_{\tau_{(j)}}\Ek$ with $A\in B^+$ has a unique predecessor in $B^+P_{\tau_{(j-1)}}\Ek$, namely $AP_{\tau_{(j-1)}}\Ek$.
\end{enumerate}
\end{lemma}

\begin{proof}
To prove~\eqref{item:predecessor-replacements}, first consider an arbitrary dimension $1\le i<n$. Fix a representative $X=(f_1\ \cdots\ f_n)$ of a flag $\Fk$, so that $F_i=\Span_D\{f_1,\ldots,f_i\}$. Replacing $F_i$ amounts to replacing the line $F_i/F_{i-1}$ in $F_{i+1}/F_{i-1}$ by a different line. In the basis given by the images of $f_i,f_{i+1}$, the original line is spanned by $(1,0)^{\mathsf T}$. Each other line contains a unique vector of the form $(r,1)^{\mathsf T}$, obtained by multiplying a nonzero vector on the right by the inverse of its second coordinate. Both $\mathsf x_i(r)$ and $P_{s_i}$ agree with the identity outside the principal $2\times 2$ block indexed by $i,i+1$. Thus right multiplication by their product affects only columns $i,i+1$ of $X$, on which we have
\[
 \begin{pmatrix}f_i&f_{i+1}\end{pmatrix}
 \begin{pmatrix}1&r\\0&1\end{pmatrix}
 \begin{pmatrix}0&1\\1&0\end{pmatrix}
 =
 \begin{pmatrix}f_i r+f_{i+1}&f_i\end{pmatrix}.
\]
Consequently, the resulting flags are precisely $X\mathsf x_i(r)P_{s_i}\Ek$, each occurring once as $r$ varies over $D$.

Now let $\Fk=CP_{\tau_{(j-1)}}\Ek$ with $C\in B^+$. Applying the preceding calculation in dimension $i_j$ with $X=CP_{\tau_{(j-1)}}$, we see that each replacement of $F_{i_j}$ gives a flag represented by a matrix of the form
\[
 CP_{\tau_{(j-1)}}\mathsf x_{i_j}(r)P_{s_{i_j}}
 =C\bigl(\Id+rE_{\tau_{(j-1)}(i_j),\tau_{(j-1)}(i_j+1)}\bigr)P_{\tau_{(j)}},
\]
where the equality follows from~\eqref{eq:column-permutation}. Since $\boldsymbol{\tau}$ is reduced, we have $\tau_{(j-1)}(i_j)<\tau_{(j-1)}(i_j+1)$, so the matrix multiplying $P_{\tau_{(j)}}$ is upper triangular. Thus every such replacement gives a flag in $B^+P_{\tau_{(j)}}\Ek$.

To prove~\eqref{item:predecessor-unique}, let $A\in B^+$. Exchanging columns $i_j$ and $i_j+1$ of $AP_{\tau_{(j-1)}}$ gives $AP_{\tau_{(j)}}$, so $AP_{\tau_{(j-1)}}\Ek$ is a predecessor of $AP_{\tau_{(j)}}\Ek$. If $AP_{\tau_{(j)}}\Ek$ had two distinct predecessors, they would differ only in dimension $i_j$. We could therefore pass from one to the other by changing its $i_j$-dimensional subspace. By~\eqref{item:predecessor-replacements}, the latter would then belong to both $B^+P_{\tau_{(j-1)}}\Ek$ and $B^+P_{\tau_{(j)}}\Ek$, contradicting the Bruhat decomposition.
\end{proof}

\begin{lemma}\label{lem:chart}
Let $\gamma\le\tau$ and fix a reduced word $\boldsymbol{\tau}=s_{i_1}\cdots s_{i_\ell}$ for $\tau$. For each distinguished subexpression $\boldsymbol{\gamma}$ of $\boldsymbol{\tau}$ for $\gamma$, take the factors $g_j$ of Construction~\ref{con:distinguished} with $q_j\in D^\times$ at omissions and $c_j\in D$ at descents. Put $G_0=\Id$ and $G_j=g_1\cdots g_j$ for $1\le j\le\ell$.
\begin{enumerate}[label=\textup{(\roman*)},ref=\roman*]
\item\label{item:chart-parametrization}
The map sending each such choice of distinguished subexpression and parameters to the flag $G_\ell\Ek$ is a bijection onto $\mathcal R^\circ_{\gamma,\tau}$.
\item\label{item:chart-compatibility}
Let $A$ be an invertible upper triangular matrix such that $G_\ell\Ek=AP_\tau\Ek$, and put $B_0=A$. For $1\le j\le\ell$, exchanging columns $i_j$ and $i_j+1$ of $AP_{\tau_{(j-1)}}$ and restoring Bruhat normal form by Lemma~\ref{lem:column-exchange} gives
\begin{equation}\label{eq:chart-step}
 B_{j-1}P_{s_{i_j}}=g_jB_j,
\end{equation}
where $B_j$ is invertible upper triangular. Moreover, Lemma~\ref{lem:column-exchange}\eqref{item:column-omission} applies precisely at the omitted positions, with $t_-=q_j$.
\item\label{item:chart-intermediate}
Let $A,B_0,\ldots,B_\ell$ be as in~\eqref{item:chart-compatibility}. For each $0\le j\le\ell$, we have the Bruhat normal form
\begin{equation}\label{eq:prefix-chart}
 AP_{\tau_{(j)}}=G_jB_j=L_jP_{\gamma_{(j)}}B_j,
\end{equation}
where $L_j$ is lower unitriangular. In particular, the $j$th intermediate flag is $G_j\Ek$.
\end{enumerate}
\end{lemma}

\begin{proof}
We adapt the proof of Marsh and Rietsch~\cite[Proposition~5.2]{MR04} to the division ring $D$. By Lemma~\ref{lem:predecessor}\eqref{item:predecessor-unique}, the final flag uniquely determines all intermediate flags. To prove injectivity in~\eqref{item:chart-parametrization}, it therefore suffices to recover the distinguished subexpression and its parameters from these flags.

We prove all three assertions simultaneously by induction on $j$. For~\eqref{item:chart-parametrization}, we first parametrize the entire Schubert cell $B^+P_\tau\Ek$, allowing distinguished subexpressions of $\boldsymbol{\tau}$ with arbitrary product. We will then use~\eqref{item:chart-intermediate} to restrict this parametrization to $\mathcal R^\circ_{\gamma,\tau}$. More precisely, we show that every flag in $B^+P_{\tau_{(j)}}\Ek$ arises from a unique choice of distinguished subexpression and parameters through step $j$, and that~\eqref{item:chart-compatibility} and~\eqref{item:chart-intermediate} hold through this step. In the base case $j=0$, the only flag is $\Ek$, with $G_0=L_0=\Id$ and $B_0=A$.

Fix $1\le j\le\ell$ and assume inductively that all three assertions hold through step $j-1$. By Lemma~\ref{lem:predecessor}\eqref{item:predecessor-unique}, each flag at step $j$ has a unique predecessor. Thus, to prove~\eqref{item:chart-parametrization} at step $j$, it suffices to show that, for a fixed predecessor, the possible replacements of its $i_j$-dimensional subspace are in bijection with the permitted choices at step $j$ in Construction~\ref{con:distinguished}. We establish this bijection in the course of proving~\eqref{item:chart-compatibility}.

Fix $\Fk\in B^+P_{\tau_{(j-1)}}\Ek$. By the induction hypothesis, the unique preceding choices give a representative $G_{j-1}=L_{j-1}P_\rho$, where $\rho=\gamma_{(j-1)}$. Applying Lemma~\ref{lem:predecessor}\eqref{item:predecessor-replacements} with $X=G_{j-1}$, we obtain a unique coordinate $r\in D$ for each possible replacement of $F_{i_j}$.

Let $A\in B^+$ be any matrix for which the resulting flag is $AP_{\tau_{(j)}}\Ek$. By Lemma~\ref{lem:predecessor}\eqref{item:predecessor-unique}, $AP_{\tau_{(j-1)}}\Ek=\Fk$. By~\eqref{eq:prefix-chart} at step $j-1$, we have $AP_{\tau_{(j-1)}}=G_{j-1}B_{j-1}$. Exchanging columns $i_j$ and $i_j+1$ of $AP_{\tau_{(j-1)}}$ gives $AP_{\tau_{(j)}}$, whose column $i_j$ is column $i_j+1$ of $G_{j-1}B_{j-1}$. Consider the coordinates of this column modulo $F_{i_j-1}$ in the basis given by $G_{j-1}$. Multiplying the resulting vector on the right by the inverse of its second coordinate gives $(r,1)^{\mathsf T}$, where $r=(B_{j-1})_{i_j,i_j+1}(B_{j-1})_{i_j+1,i_j+1}^{-1}$.

To prove~\eqref{item:chart-compatibility} at step $j$, we apply Lemma~\ref{lem:column-exchange} to $AP_{\tau_{(j-1)}}=G_{j-1}B_{j-1}$. Suppose first that $\rho(i_j)<\rho(i_j+1)$, so that we may either select or omit $s_{i_j}$. If $r=0$, Lemma~\ref{lem:column-exchange}\eqref{item:column-selection} gives $t_+=0$ and hence $g_j=P_{s_{i_j}}$, corresponding to a selection. If $r\ne0$, Lemma~\ref{lem:column-exchange}\eqref{item:column-omission} gives $t_-=r^{-1}$ and hence $g_j=\mathsf y_{i_j}(r^{-1})$, corresponding to an omission with $q_j=r^{-1}$.

If $\rho(i_j)>\rho(i_j+1)$, the distinguished subexpression condition forces us to select $s_{i_j}$. For every $r\in D$, Lemma~\ref{lem:column-exchange}\eqref{item:column-selection} gives $t_+=r$ and $g_j=\mathsf x_{i_j}(r)P_{s_{i_j}}$, corresponding to a descent with $c_j=r$.

Thus the new line determines $g_j$ independently of $A$, and each permitted choice in Construction~\ref{con:distinguished} occurs exactly once as $r$ varies over $D$. This establishes the required bijection. In all three cases, Lemma~\ref{lem:column-exchange} gives~\eqref{eq:chart-step} with $B_j$ invertible upper triangular, proving~\eqref{item:chart-compatibility}. It also gives $G_j=G_{j-1}g_j=L_jP_{\gamma_{(j)}}$ with $L_j$ lower unitriangular.

To obtain~\eqref{item:chart-intermediate}, we use~\eqref{eq:prefix-chart} at step $j-1$ and then~\eqref{eq:chart-step} at step $j$ to write
\[
 AP_{\tau_{(j)}}=AP_{\tau_{(j-1)}}P_{s_{i_j}}
 =G_{j-1}B_{j-1}P_{s_{i_j}}=G_{j-1}g_jB_j=G_jB_j.
\]
This proves~\eqref{eq:prefix-chart} at step $j$. Since $B_j$ fixes $\Ek$, the $j$th intermediate flag is $AP_{\tau_{(j)}}\Ek=G_j\Ek$. This completes the induction.

To complete the proof of~\eqref{item:chart-parametrization}, we now restrict our parametrization to $\mathcal R^\circ_{\gamma,\tau}$. By~\eqref{item:chart-intermediate}, $G_\ell\Ek$ belongs to $B^-P_{\gamma_{(\ell)}}\Ek$. Since the $B^-$-orbits are disjoint, $G_\ell\Ek$ belongs to $\mathcal R^\circ_{\gamma,\tau}$ if and only if $\gamma_{(\ell)}=\gamma$. Restricting the bijection established above to distinguished subexpressions with product $\gamma$ proves~\eqref{item:chart-parametrization}.
\end{proof}

For a positive distinguished subexpression, moving the permutation matrices in $G_\ell$ to the right as in the proof of Lemma~\ref{lem:deodhar-open} recovers the parametrization~\eqref{eq:deodhar-product} over $D$.

We can now apply~\eqref{eq:column-change} a second time, following the successive column exchanges of Lemma~\ref{lem:chart}\eqref{item:chart-compatibility} for a single flag. These exchanges leave $d_{w_0}$ fixed. Only the exchanges at omitted positions can change $d_{\id}$, and each does so by the same rule as a row exchange.

\begin{lemma}\label{lem:omission-tensor}
Fix a reduced word $\boldsymbol{\tau}=s_{i_1}\cdots s_{i_\ell}$ for $\tau$. Let $X\Ek\in\mathcal R^\circ_{\gamma,\tau}$ have distinguished subexpression $\boldsymbol{\gamma}$ and parameters $q_j$ at the omitted positions $j\in J^\circ_{\boldsymbol{\gamma}}$.

Starting with $d_{w_0}(X)$, consider the omitted positions in increasing order. At each such position $j$, let $a_1,a_2$ be the current entries in positions $\gamma_{(j-1)}(i_j)$ and $\gamma_{(j-1)}(i_j+1)$, respectively. Replace these entries by
\[
 (b_1,b_2)=R_{\nu(q_j)}(a_1,a_2)=\bigl(a_2-\nu(q_j),a_1+\nu(q_j)\bigr),
\]
leaving all other entries unchanged, and put $\eta_j=b_2-a_2$.

The full sequence of reflections takes $d_{w_0}(X)$ to $d_{\id}(X)$, and
\begin{equation}\label{eq:omission-tensor}
 \Theta_{\mathrm{ex}}(X)=-\sum_{j\in J^\circ_{\boldsymbol{\gamma}}}\nu(q_j)\otimes\eta_j.
\end{equation}
Starting instead with $d_{\id}(X)$ and applying the same reflections in reverse order recovers $d_{w_0}(X)$, with the change in the second entry at each omitted position $j$ now equal to $-\eta_j$.
\end{lemma}

\begin{proof}
Write $X=A P_\tau U_+$ with $A$ upper triangular and $U_+$ upper unitriangular, moving the diagonal of the right factor through $P_\tau$ into $A$. Put $X_j=A P_{\tau_{(j)}}$ for $0\le j\le\ell$. By~\eqref{eq:pivots-right}, $X_\ell$ and $X$ have the same pivot valuations in every row order and hence the same exchange tensor.

The row orders $w_0$ and $\id$ give the respective sequences of pivot valuations
\[
 \bigl(d_{w_0}(X_0),d_{w_0}(X_1),\ldots,d_{w_0}(X_\ell)\bigr)
 \qquad\text{and}\qquad
 \bigl(d_{\id}(X_0),d_{\id}(X_1),\ldots,d_{\id}(X_\ell)\bigr).
\]

By~\eqref{eq:pivots-upper} and~\eqref{eq:zero-pivots}, we have $d_{w_0}(X_j)=d_{w_0}(A)+d_{w_0}(P_{\tau_{(j)}})=d_{w_0}(A)$ for every $j$. Thus the first sequence is constant, with common value $d_{w_0}(X_\ell)=d_{w_0}(X)$.

Now compare the first terms of the two sequences. Since $X_0=A$ is upper triangular, $d_\pi(A)=d_{\id}(A)$ for every row order $\pi$, as observed after Lemma~\ref{lem:read-pivots}. Consequently, $d_{\id}(X_0)=d_{w_0}(X_0)=d_{w_0}(X_\ell)=d_{w_0}(X)$. Thus the second sequence starts at $d_{w_0}(X)$ and ends at $d_{\id}(X_\ell)=d_{\id}(X)$.

We now compare successive terms of the second sequence. To pass from $X_{j-1}$ to $X_j$, we exchange columns $i_j$ and $i_j+1$. By~\eqref{eq:prefix-chart}, the permutation in the Bruhat normal form of $X_{j-1}$ is $\gamma_{(j-1)}$.

If $s_{i_j}$ is selected in $\boldsymbol{\gamma}$, Lemmas~\ref{lem:chart}\eqref{item:chart-compatibility} and~\ref{lem:column-exchange}\eqref{item:column-selection} give $d_{\id}(X_j)=d_{\id}(X_{j-1})$. If $s_{i_j}$ is omitted, Lemma~\ref{lem:chart}\eqref{item:chart-compatibility} tells us that Lemma~\ref{lem:column-exchange}\eqref{item:column-omission} applies with $t_-=q_j$. Thus the pair in positions $\gamma_{(j-1)}(i_j)$ and $\gamma_{(j-1)}(i_j+1)$ changes by $R_{\nu(q_j)}$ and all other entries remain fixed. This proves that the full sequence of reflections takes $d_{w_0}(X)$ to $d_{\id}(X)$.

We now compute the exchange tensor of $X$. Since $X_j=X_{j-1}P_{s_{i_j}}$, applying~\eqref{eq:column-change} to the $j$th column exchange gives
\begin{equation}\label{eq:step-change}
 \Theta_{\mathrm{ex}}(X_j)-\Theta_{\mathrm{ex}}(X_{j-1})
 =\theta\bigl(d_{w_0}(X_{j-1}),d_{w_0}(X_j)\bigr)
   -\theta\bigl(d_{\id}(X_{j-1}),d_{\id}(X_j)\bigr)
 =-\theta\bigl(d_{\id}(X_{j-1}),d_{\id}(X_j)\bigr),
\end{equation}
where the second equality follows from~\eqref{eq:midpoint} since the first sequence is constant.

If $s_{i_j}$ is selected in $\boldsymbol{\gamma}$, then $d_{\id}(X_{j-1})=d_{\id}(X_j)$, so the right-hand side of~\eqref{eq:step-change} vanishes. If $s_{i_j}$ is omitted, only the two entries in the statement contribute to~\eqref{eq:midpoint}. The two increments of~\eqref{eq:two-directions} are $b_2-a_1=\nu(q_j)$ and $b_2-a_2=\eta_j$. Thus, by the calculation following~\eqref{eq:midpoint}, equation~\eqref{eq:step-change} becomes
\begin{equation}\label{eq:omission-change}
 \Theta_{\mathrm{ex}}(X_j)-\Theta_{\mathrm{ex}}(X_{j-1})=-\nu(q_j)\otimes\eta_j.
\end{equation}

Since the pivot valuations of $A$ are independent of the row order, $\eta_{ij}=0$ at every row exchange, so $\Theta_{\mathrm{ex}}(X_0)=\Theta_{\mathrm{ex}}(A)=0$ by~\eqref{eq:pivot-tensor}. Recalling that $X_\ell$ and $X$ have the same exchange tensor, we obtain
\[
 \Theta_{\mathrm{ex}}(X)
 =\Theta_{\mathrm{ex}}(X_\ell)-\Theta_{\mathrm{ex}}(X_0)
 =\sum_{j=1}^{\ell}\bigl(\Theta_{\mathrm{ex}}(X_j)-\Theta_{\mathrm{ex}}(X_{j-1})\bigr)
 =-\sum_{j\in J^\circ_{\boldsymbol{\gamma}}}\nu(q_j)\otimes\eta_j,
\]
where the last equality follows from~\eqref{eq:omission-change} and the vanishing of the summands at selected positions. This proves~\eqref{eq:omission-tensor}.

Finally, each reflection is an involution by~\eqref{eq:pivot-reflection}. Applying the reflections in reverse order therefore retraces the same sequence of vectors, with the second entry of each pair changing by $a_2-b_2=-\eta_j$.
\end{proof}

For instance, in Example~\ref{ex:intermediate-parameters}, the sum in~\eqref{eq:omission-tensor} has three summands for the distinguished subexpression $1\,1\,1$, but only one for $s_1\,1\,s_1$. The descent parameter $c_3$ contributes no summand of its own.

\subsubsection{Comparing the two decompositions of \texorpdfstring{$\Theta$}{Θ}}\label{subsubsec:comparing-decompositions}

To prove the main result of this section, we now substitute~\eqref{eq:omission-tensor} into~\eqref{eq:triangle} and compare the resulting decomposition of $\Theta$ with~\eqref{eq:tensor}.

\begin{proof}[Proof of Theorem~\ref{thm:span}]
By Lemma~\ref{lem:target-rank}, $\Ek$ and $g\Ek$ are opposite. Fix a solution $(\Fk,\Gk)$ of~\eqref{eq:pair} and let $\Hk$ be as in~\eqref{eq:third-flag}. Since $\Gk\in B^+P_{w_0v}\Ek$ by~\eqref{eq:pair}, we may write $\Gk=X_G\Ek$ with $X_G=AP_{w_0v}$ and $A$ upper unitriangular. As in Lemma~\ref{lem:three-matrix}, put $X_F=gX_G$ and $X_H=U^{-1}X_F$.

Apply Lemma~\ref{lem:omission-tensor} to $X_F,X_G,X_H$, using the reduced words fixed in Section~\ref{subsec:three-descriptions}. Write $J_F^\circ$ for the set of omitted positions in the distinguished subexpression corresponding to $\Fk$, and $q_{F,j}$ and $\eta_{F,j}$ for the parameter and second increment at each such position $j$. We use analogous notation for $\Gk$ and $\Hk$. We obtain
\begin{equation}\label{eq:three-decompositions}
\begin{aligned}
 \Theta
 &=\sum_{1\le i<j\le n}\xi_{ij}\otimes\eta_{ij}+\sum_{i=1}^n\delta_i\otimes\delta_i\\
 &=\Theta_{\mathrm{ex}}(X_F)-\Theta_{\mathrm{ex}}(X_G)-\Theta_{\mathrm{ex}}(X_H)
   +\sum_{i=1}^n\delta_i\otimes d_{\id}(X_F)_i\\
 &=-\sum_{j\in J_F^\circ}\nu(q_{F,j})\otimes\eta_{F,j}
   +\sum_{j\in J_G^\circ}\nu(q_{G,j})\otimes\eta_{G,j}
   +\sum_{j\in J_H^\circ}\nu(q_{H,j})\otimes\eta_{H,j}
   +\sum_{i=1}^n\delta_i\otimes d_{\id}(X_F)_i,
\end{aligned}
\end{equation}
where the first equality follows from~\eqref{eq:pivot-tensor} and~\eqref{eq:tensor}, the second from~\eqref{eq:triangle}, and the third from~\eqref{eq:omission-tensor}.

Recall from Lemma~\ref{lem:target-rank} that the two lists of tensor factors in~\eqref{eq:tensor} are $\mathbb Z$-bases of $\Gamma_0$, so $\Theta$ has rank $N$. The decomposition of $\Theta$ in terms of the three flags in~\eqref{eq:three-decompositions} contains one summand for each omitted position, together with $n$ additional summands.

A distinguished subexpression of $\boldsymbol{\tau}$ for $\gamma$ with $d$ descents has $\ell(\gamma)+d$ selected positions at which the length increases, hence $\ell(\tau)-\ell(\gamma)-2d$ omitted positions. Thus, if the three distinguished subexpressions have $h$ descents in total, we obtain
\[
 N=\operatorname{rank}(\Theta)\le |J_F^\circ|+|J_G^\circ|+|J_H^\circ|+n=\ell(v)+\ell(u)+\ell(w_0w)-2h+n=N-2h,
\]
where the inequality follows since the decomposition of $\Theta$ in terms of the three flags in~\eqref{eq:three-decompositions} must contain at least $\operatorname{rank}(\Theta)$ simple tensors, the next equality uses the lengths in Section~\ref{subsec:three-descriptions}, and the last uses balance. Thus $h=0$, so all three flags lie in their respective open Deodhar components, proving~\eqref{item:span-open}.

To prove~\eqref{item:span-basis}, we first establish the basis assertion with $\nu(g_{ii})$ in place of $\nu(\Lambda_{ii})$ for $1\le i\le n$. We will then use the following diagram to pass from the diagonal valuations of $g$ to those of $\Lambda$.

For $X_F,X_G,X_H$, Lemma~\ref{lem:omission-tensor} gives sequences of reflections $\mathbf R_F,\mathbf R_G,\mathbf R_H$ taking $d_{w_0}(X_F)$ to $d_{\id}(X_F)$, $d_{w_0}(X_G)$ to $d_{\id}(X_G)$, and $d_{w_0}(X_H)$ to $d_{\id}(X_H)$, respectively. Let $T_\delta\colon\Gamma^n\to\Gamma^n$ denote the translation $t\mapsto t+\delta$. The identities in~\eqref{eq:shared-orders} allow us to concatenate these three sequences and $T_\delta$ as follows.
\[
\begin{tikzcd}[row sep=1.6em, column sep=7em]
 \mathllap{0={}}d_{w_0}(X_G) \arrow[r,"\mathbf R_G"]
   & d_{\id}(X_G) \arrow[d,"T_\delta"] \\
 d_{w_0}(X_F) \arrow[d,equal]
   & d_{\id}(X_F) \arrow[l,"\operatorname{rev}\mathbf R_F"'] \\
 d_{w_0}(X_H) \arrow[r,"\mathbf R_H"]
   & d_{\id}(X_H)\mathrlap{{}=d_{w_0}(g)}
\end{tikzcd}
\]
Here $\operatorname{rev}$ reverses the order of a sequence. Starting at zero, we follow $\mathbf R_G$, apply $T_\delta$, follow $\mathbf R_F$ in reverse order, and finally follow $\mathbf R_H$. We regard $T_\delta$ as $n$ successive operations, adding $\delta_i$ to the $i$th coordinate in increasing order of $i$. We order the $N$ summands in the last line of~\eqref{eq:three-decompositions} according to this sequence.

By~\eqref{item:span-open}, the parameters in~\eqref{eq:three-decompositions} are the Deodhar parameters of Section~\ref{subsec:three-descriptions}. Explicitly,
\[
 x=(q_{F,j})_{j\in J_F^\circ},\qquad
 y=(q_{G,j})_{j\in J_G^\circ},\qquad
 \zeta=(q_{H,j})_{j\in J_H^\circ},
\]
where the omitted positions in each tuple occur in increasing order. Similarly, write
\[
 \eta_F=(\eta_{F,j})_{j\in J_F^\circ},\qquad
 \eta_G=(\eta_{G,j})_{j\in J_G^\circ},\qquad
 \eta_H=(\eta_{H,j})_{j\in J_H^\circ}.
\]

Following the order specified by the diagram, write
\[
 \Theta=\sum_{r=1}^N\alpha_r\otimes\beta_r.
\]
By~\eqref{eq:three-decompositions}, we obtain the lists of first and second factors by concatenating the following sequences
\[
\begin{aligned}
 (\alpha_1,\ldots,\alpha_N)&=\Bigl((\nu(y_i))_i,\delta,\operatorname{rev}\bigl((\nu(x_i))_i\bigr),(\nu(\zeta_i))_i\Bigr),\\
 (\beta_1,\ldots,\beta_N)&=\bigl(\eta_G,d_{\id}(X_F),-\operatorname{rev}\eta_F,\eta_H\bigr).
\end{aligned}
\]
By Lemma~\ref{lem:omission-tensor}, the list of second increments along $\operatorname{rev}\mathbf R_F$ is $-\operatorname{rev}\eta_F$.

By Lemma~\ref{lem:target-rank}, the two lists of tensor factors in~\eqref{eq:tensor} are $\mathbb Z$-bases of $\Gamma_0$. Extend these lists to bases of the first and second copies of $\Gamma$ in $\Gamma\otimes\Gamma$, respectively. In these bases, the matrix of $\Theta$ has an $N\times N$ identity block and zeros elsewhere. Its column space is therefore precisely ${\Span_{\Q}\{\omega_p\mid p\text{ a lower triangular position}\}}$.

On the other hand, each column of the matrix representing $\alpha_r\otimes\beta_r$ in these bases is a scalar multiple of the coordinate vector of $\alpha_r$. Thus the column space of $\Theta$ is contained in the span of $\alpha_1,\ldots,\alpha_N$. Since this column space has dimension $N$, it follows that $\alpha_1,\ldots,\alpha_N$ form a basis of ${\Span_{\Q}\{\omega_p\mid p\text{ a lower triangular position}\}}$.

It remains to replace the entries of $\delta$ by the valuations of the diagonal entries of $\Lambda$. Return to the diagram and consider its operations modulo the lattice generated by the valuations $\nu(x_i)$, $\nu(y_j)$ and $\nu(\zeta_k)$ of the Deodhar parameters. By Lemma~\ref{lem:omission-tensor}, each reflection acts by
\[
 (t_1,t_2)\longmapsto(t_2-\nu(q_j),t_1+\nu(q_j))\equiv(t_2,t_1)
\]
modulo this lattice. Thus $\mathbf R_G$ leaves the initial zero vector unchanged, $T_\delta$ takes it to $\delta$, and $\operatorname{rev}\mathbf R_F$ and $\mathbf R_H$ merely permute its entries.

As we saw in the proof of Lemma~\ref{lem:three-matrix}, $d_{w_0}(g)=P_{w_0}d_{\id}(\Lambda)$. Consequently, after reordering, each entry of $d_{\id}(\Lambda)$ differs from the corresponding entry of $\delta$ by an integer linear combination of the Deodhar parameter valuations. Replacing $\delta$ by $d_{\id}(\Lambda)$ therefore preserves the lattice generated by $\alpha_1,\ldots,\alpha_N$. Up to reordering, the resulting list consists precisely of the $N$ valuations in~\eqref{item:span-basis}, which therefore form a basis of ${\Span_{\Q}\{\omega_p\mid p\text{ a lower triangular position}\}}$.
\end{proof}

Theorem~\ref{thm:span}\eqref{item:span-basis} shows that the valuations of the Deodhar parameters and the diagonal entries of $\Lambda$ have the same rational span as the $\omega_p$. We use the first and last lines of~\eqref{eq:three-decompositions} to compare their integer spans.

\begin{corollary}\label{cor:lattice-indices}
Let $(u,v;w)$ be a balanced triple and let $g\in B^-$ be Monge-generic. Fix a solution $(\Fk,\Gk)$ of~\eqref{eq:pair}, with Deodhar parameters $x,y,\zeta$ as in Section~\ref{subsec:three-descriptions}. Recall that $\Gamma_0=\sum_{1\le j\le i\le n}\mathbb Z\omega_{ij}$, and put
\begin{equation}\label{eq:triangle-lattice}
 \Gamma_\triangle\coloneqq
 \sum_{i=1}^{\ell(v)}\mathbb Z\nu(x_i)
 +\sum_{i=1}^{\ell(u)}\mathbb Z\nu(y_i)
 +\sum_{i=1}^{\ell(w_0w)}\mathbb Z\nu(\zeta_i)
 +\sum_{i=1}^n\mathbb Z\nu(\Lambda_{ii}).
\end{equation}
Then
\[
 [\Gamma_0+\Gamma_\triangle:\Gamma_0]
 =
 [\Gamma_0+\Gamma_\triangle:\Gamma_\triangle].
\]
\end{corollary}

\begin{proof}
Consider the decomposition $\Theta=\sum_{r=1}^N\alpha_r\otimes\beta_r$ from the proof of Theorem~\ref{thm:span}, with the summands ordered according to the operations in the diagram. We saw there that $\alpha_1,\ldots,\alpha_N$ form a $\mathbb Z$-basis of $\Gamma_\triangle$. To show that $\beta_1,\ldots,\beta_N$ do as well, we prove that
\[
 \beta_r-\alpha_r\in\sum_{s<r}\mathbb Z\alpha_s
 \qquad\text{for every }1\le r\le N.
\]

Suppose first that the $r$th operation is a reflection, and let $t_1,t_2$ be the two entries on which it acts, immediately before the reflection. Since $R_{\alpha_r}$ is an involution by~\eqref{eq:pivot-reflection}, in either direction we have ${(t_1,t_2)\longmapsto(t_2-\alpha_r,t_1+\alpha_r)}$. By Lemma~\ref{lem:omission-tensor}, $\beta_r$ is the change in the second entry. Hence $\beta_r=\alpha_r+t_1-t_2$.

If instead the $r$th operation adds $\delta_i$ to the $i$th coordinate $d_{\id}(X_G)_i$, then $\alpha_r=\delta_i$ and, by~\eqref{eq:shared-orders}, ${\beta_r=d_{\id}(X_F)_i=\alpha_r+d_{\id}(X_G)_i}$.

Since we start at zero and each operation merely permutes coordinates and adds or subtracts its corresponding first factor, every entry immediately before the $r$th operation is an integer linear combination of $\alpha_1,\ldots,\alpha_{r-1}$. In either case, the same is therefore true of $\beta_r-\alpha_r$. Thus the change of basis is unitriangular over $\mathbb Z$, so $\beta_1,\ldots,\beta_N$ also form a $\mathbb Z$-basis of $\Gamma_\triangle$.

We now compare the first and last lines of~\eqref{eq:three-decompositions}. By Lemma~\ref{lem:target-rank}, both lists of tensor factors in the first line are $\mathbb Z$-bases of $\Gamma_0$, and we have just shown that both lists in the last line are $\mathbb Z$-bases of $\Gamma_\triangle$.

By Theorem~\ref{thm:span}\eqref{item:span-basis}, the two lattices have the same rational span. Their sum is therefore a lattice of rank $N$ containing each with finite index. Fix a $\mathbb Z$-basis of $\Gamma_0+\Gamma_\triangle$. For each decomposition, let $B_1$ and $B_2$ be the $N\times N$ matrices whose columns are the coordinates of the first and second factors, respectively, in the chosen basis. The matrix of $\Theta$ is $B_1B_2^{\mathsf T}$. For each $i$, the absolute value of $\det B_i$ is the index of the lattice generated by its columns in $\Gamma_0+\Gamma_\triangle$~\cite[Chapter~I, \S2.2, Lemma~1]{Cas97}. Thus the first and last lines of~\eqref{eq:three-decompositions} give $[\Gamma_0+\Gamma_\triangle:\Gamma_0]^2$ and $[\Gamma_0+\Gamma_\triangle:\Gamma_\triangle]^2$, respectively, for the absolute value of the same determinant. The indices are therefore equal.
\end{proof}

\begin{remark}\label{rem:pivot-splines}
The pivot valuations admit an interpretation in terms of splines on the permutohedral graph. For $A\in\mathrm{GL}_n(D)$, associate to each $\pi\in S_n$ the linear form
\[
 \rho_A(\pi)=\sum_{r=1}^n d_\pi(A)_r\,t_r.
\]
For $\pi'=\pi s_k$ with $i=\pi(k)<\pi(k+1)=j$, let $\xi$ and $\eta$ be the increments of Construction~\ref{con:pivot-tensor} associated with the exchange $\pi\mapsto\pi'$. By~\eqref{eq:two-directions}, ${\rho_A(\pi)-\rho_A(\pi')=\eta(t_i-t_j)}$. Thus $\rho_A$ is a degree-one spline with coefficients in $\Gamma$ on the permutohedral graph~\cite[Definition~2.6]{Les25}.

Recall from~\cite[Definition~2.12]{Les25} that the dot action is given by $(\sigma\cdot\rho)(\pi)=\sigma(\rho(\sigma^{-1}\pi))$, where $\sigma(t_r)=t_{\sigma(r)}$. By~\eqref{eq:pivots-permutation}, we have $\rho_{P_\sigma A}=\sigma\cdot\rho_A$. Writing $s_{ij}$ for the transposition of $i$ and $j$, we obtain
\[
 \xi=\frac{(s_{ij}\cdot\rho_A)(\pi)-\rho_A(\pi)}{t_i-t_j},
 \qquad
 \eta=\frac{\rho_A(\pi)-\rho_A(\pi')}{t_i-t_j}.
\]
In particular, $\xi$ depends only on the class of $\rho_A$ in the right quotient of the spline module, and $\eta$ only on its class in the left quotient, as defined in~\cite[(2.5) and (2.6)]{Les25}.

Since $t_i-t_j$ is the root labeling the edge $\pi\mapsto\pi s_k$ and $s_{ij}$ is the corresponding reflection, the above description of the increments suggests a possible approach to extending the tensor rank argument of Theorem~\ref{thm:span} to other Lie types, as a step toward a uniform counting rule for Schubert structure constants in arbitrary Lie type.
\end{remark}

\subsection{The weight formula and ramification}\label{subsec:ramification}

We return to the field $\overline{\Bbbk(g)}$ and the valuation $\nu_\omega$ fixed in Section~\ref{subsec:admissibility}. Every nonzero element of $\Bbbk(g)$ has the valuation of a Laurent monomial in the $g_p$. The valuations of these monomials are precisely the integer combinations of the $\omega_p$, so the value group of $\Bbbk(g)$ is the lattice $\Gamma_0=\sum_p\mathbb Z\omega_p$ of Section~\ref{subsec:row-reversal}.

Given a solution $q\in\Sol_g(\mathbf w)$, write $\Gamma_q=\nu_\omega(\Bbbk(g,q)^\times)$ for the value group of $\Bbbk(g,q)$. Since both fields inherit their valuations from $\overline{\Bbbk(g)}$, the inclusion $\Bbbk(g)\subseteq\Bbbk(g,q)$ induces inclusions of their value groups and residue fields. Following Lang~\cite[Chapter~XII, \S4, p.~483]{Lan02}, we define the \emph{ramification index} and \emph{residue degree} of this extension to be, respectively,
\[
 [\Gamma_q:\Gamma_0]
 \qquad\text{and}\qquad
 \bigl[\Res(\Bbbk(g,q)):\Res(\Bbbk(g))\bigr].
\]

\begin{lemma}\label{lem:label-ramification}
Let $\mathbf w=(u,v;w)$ be a balanced triple with $u\le w$ and $v\le w$, and let the valuations $\omega_p$ be linearly independent over $\Q$. If $q\in\Sol_g(\mathbf w)$ carries the label $L=(\mathcal P,\mathcal E)$, then
\[
 [\Gamma_q:\Gamma_0]=|\det\mathcal E|
 \qquad\text{and}\qquad
 \bigl[\Res(\Bbbk(g,q)):\Res(\Bbbk(g))\bigr]=1.
\]
\end{lemma}

\begin{proof}
By Lemma~\ref{lem:residue-lifting}\eqref{item:residue-field}, both $\Bbbk(g)$ and $\Bbbk(g,q)$ have residue field $\Bbbk$, so the residue degree is one.

Let $\mathcal A$ be the anchor set of $L$. By Proposition~\ref{prop:recover-label}, $L$ is consistent, so $\Inc_{\mathcal A}(q)$ is invertible by Lemma~\ref{lem:consistent-terms}. Thus~\eqref{eq:graph} gives $\Bbbk(g,q)=\Bbbk(q,\operatorname{lex}_{\mathcal A}(g))$. The valuations of these generators are the rows of $Q_{\omega,L}$ together with the anchor valuations, which form a basis of $\Q^N$ by Lemma~\ref{lem:label-valuations}\eqref{item:label-basis}. Since every nonzero rational function in the generators has the valuation of its lowest term, these valuations form a $\mathbb Z$-basis of $\Gamma_q$. Likewise, the $\omega_p$ form a $\mathbb Z$-basis of $\Gamma_0$.

In the basis of $\Gamma_0$, retain the anchor valuations and, for each nonanchor position $p$, replace $\omega_p$ by $\omega_p-\omega_{a(p)}$. By~\eqref{eq:orders}, the resulting differences are the rows of $\mathcal E Q_{\omega,L}$. Ordering both bases with the anchor valuations first, we obtain the coordinate matrix
\[
 \begin{pmatrix}
 \Id_M & 0\\
 0 & \mathcal E
 \end{pmatrix}
\]
whose rows give the new basis vectors of $\Gamma_0$ in the basis of $\Gamma_q$. By the lattice index formula~\cite[Chapter~I, \S2.2, Lemma~1]{Cas97}, the ramification index $[\Gamma_q:\Gamma_0]$ is the absolute value of the determinant of this matrix, namely $|\det\mathcal E|$.
\end{proof}

\begin{proof}[Proof of Theorem~\ref{thm:formula}]
The valuations $\nu_\omega(g_p)=\omega_p$ form a strictly Monge basis of $\Q^N$, so $g$ is Monge-generic over $\overline{\Bbbk(g)}$. By Theorem~\ref{thm:span}\eqref{item:span-basis}, the Deodhar parameters of every $q\in\Sol_g(\mathbf w)$ have linearly independent valuations over $\Q$. Thus the right-hand side of~\eqref{eq:independent-count} counts every solution and equals $c^w_{u,v}$ by~\eqref{eq:generic-count}. For each consistent label $L=(\mathcal P,\mathcal E)$, Proposition~\ref{prop:label-count} shows that exactly $|\det\mathcal E|$ solutions carry $L$. By Lemma~\ref{lem:label-ramification}, every such solution gives the same ramification index $e_L=|\det\mathcal E|$ and residue degree $f_L=1$. Thus the two sums in~\eqref{eq:formula} agree term by term.
\end{proof}

\begin{corollary}\label{cor:three-lattices}
Let $\mathbf w=(u,v;w)$ be a balanced triple with $u\le w$ and $v\le w$ in Bruhat order. Let $\omega=(\omega_p)_p$ be a basis of $\Q^N$ indexed by the lower triangular positions and satisfying the strict Monge inequalities. Suppose that $q=(x,y)\in\Sol_g(\mathbf w)$ carries the label $L=(\mathcal P,\mathcal E)$. With $\Gamma_\triangle$ as defined in~\eqref{eq:triangle-lattice}, we have
\[
 \Gamma_q=\Gamma_0+\Gamma_\triangle,\qquad
 [\Gamma_q:\Gamma_0]=[\Gamma_q:\Gamma_\triangle]=|\det\mathcal E|.
\]
Thus $\Gamma_0=\Gamma_\triangle$ if and only if $L$ has weight one. Otherwise neither lattice contains the other.
\end{corollary}

\begin{proof}
By Proposition~\ref{prop:incidence-count}, the Deodhar parameters $x$ and $y$ of $q$ determine a pair of flags $\Fk,\Gk$ satisfying~\eqref{eq:pair}. Recall from Lemma~\ref{lem:third-flag} that we obtain the third flag $\Hk$ by writing $g=UP_{w_0}\Lambda V$ as in~\eqref{eq:opposite} and setting $\Hk=U^{-1}\Fk$.

We first show that $\Gamma_\triangle\subseteq\Gamma_q$. By~\eqref{eq:triangle-lattice}, it suffices to show that the diagonal entries of $\Lambda$ and the Deodhar parameters $\zeta$ of $\Hk$ belong to $\Bbbk(g,q)$. Since the factorization~\eqref{eq:opposite} is obtained by Gaussian elimination on $P_{w_0}g$, both $U$ and $\Lambda$ have entries in $\Bbbk(g)$. By~\eqref{eq:deodhar-product}, $\Fk$ is defined over $\Bbbk(x)$, so $\Hk=U^{-1}\Fk$ is defined over $\Bbbk(g,q)$. Hence its Deodhar parameters belong to $\Bbbk(g,q)$ by Lemma~\ref{lem:chart}\eqref{item:chart-parametrization}.

Since $\Gamma_0\subseteq\Gamma_q$, we have $\Gamma_0+\Gamma_\triangle\subseteq\Gamma_q$. Conversely, by the proof of Lemma~\ref{lem:label-ramification}, the anchor valuations and the valuations of the entries of $q$ generate $\Gamma_q$. The former belong to $\Gamma_0$ and the latter to $\Gamma_\triangle$ by~\eqref{eq:triangle-lattice}. Thus $\Gamma_q=\Gamma_0+\Gamma_\triangle$.

Lemma~\ref{lem:label-ramification} gives $[\Gamma_q:\Gamma_0]=|\det\mathcal E|$. Since $\Gamma_q=\Gamma_0+\Gamma_\triangle$, Corollary~\ref{cor:lattice-indices} gives $[\Gamma_q:\Gamma_\triangle]=[\Gamma_q:\Gamma_0]$. If either lattice contains the other, their sum is the larger lattice, whose index is therefore one. Conversely, at weight one both equal $\Gamma_q$.
\end{proof}

The index $[\Gamma_q:\Gamma_0]$ gives the number of solutions carrying the same label as $q$. The quotient group $\Gamma_q/\Gamma_0$ itself is determined directly by the exponent matrix $\mathcal E$.

\begin{corollary}\label{cor:label-torsor}
Let $\mathbf w=(u,v;w)$ be a balanced triple with $u\le w$ and $v\le w$ in Bruhat order, and put $d=\ell(w)$. Let $\omega=(\omega_p)_p$ be a basis of $\Q^N$ indexed by the lower triangular positions, and set $\Gamma_0=\sum_p\mathbb Z\omega_p$. Fix a consistent label $L=(\mathcal P,\mathcal E)\in\Lab_\omega(\mathbf w)$. Then the value group $\Gamma_q=\nu_\omega(\Bbbk(g,q)^\times)$ is the same for all solutions $q\in\Sol_g(\mathbf w)$ carrying $L$. For each such $q$, we have an isomorphism
\[
 \mathbb Z^d/\mathbb Z^d\mathcal E\xrightarrow{\ \sim\ }\Gamma_q/\Gamma_0,
 \qquad [\mathbf k]\longmapsto\mathbf k Q_{\omega,L}+\Gamma_0.
\]
\end{corollary}

\begin{proof}
Fix a solution $q$ carrying $L$, which exists by Proposition~\ref{prop:label-count}. By the proof of Lemma~\ref{lem:label-ramification}, the anchor valuations and the rows of $Q_{\omega,L}$ form a $\mathbb Z$-basis of $\Gamma_q$. These vectors depend only on $L$ by Lemma~\ref{lem:label-valuations}, so $\Gamma_q$ is independent of the choice of $q$.

In this basis, the block matrix in the proof of Lemma~\ref{lem:label-ramification} identifies $\Gamma_0$ with $\mathbb Z^M\oplus\mathbb Z^d\mathcal E$ inside $\mathbb Z^M\oplus\mathbb Z^d$. Taking the quotient gives the claimed isomorphism.
\end{proof}

So far we have fixed the valuation on $\overline{\Bbbk(g)}$ and varied $q$. We now fix a solution $q_0$ and vary the extension of $\nu_\omega$ to $\Bbbk(g,q_0)$. We first identify the solutions with the $\Bbbk(g)$-embeddings of this field into $\overline{\Bbbk(g)}$.

\begin{lemma}\label{lem:solution-embeddings}
Let $\mathbf w=(u,v;w)$ be a balanced triple with $u\le w$ and $v\le w$, and fix $q_0=(q_{0,i})_{i=1}^{\ell(w)}\in\Sol_g(\mathbf w)$. The map
\[
 \operatorname{Hom}_{\Bbbk(g)}\bigl(\Bbbk(g,q_0),\overline{\Bbbk(g)}\bigr)
 \longrightarrow\Sol_g(\mathbf w),
 \qquad \varphi\longmapsto(\varphi(q_{0,i}))_i
\]
is a bijection, and the extension $\Bbbk(g)\subseteq\Bbbk(g,q_0)$ is separable of degree $c^w_{u,v}$.
\end{lemma}

\begin{proof}
We first show that $\Bbbk(g)[\mathcal X_g]$ is a domain. By Lemma~\ref{lem:allowed-positions}\eqref{item:stabilizer-projection}, we have $\det\Inc_{I_w}(q)=1$ identically. Thus, by Lemma~\ref{lem:inc-coordinates}, the equations~\eqref{eq:inc-sum} with $I=I_w$ define $\mathcal X_g$.

Consider the equations~\eqref{eq:inc-sum} over $\Bbbk[g]$. Each expresses one entry $g_p$ with $p\notin I_w$ as a polynomial in the Deodhar parameters and the entries $g_a$ with $a\in I_w$. Eliminating all such $g_p$ therefore gives the ring
\[
 \Bbbk[g_a:a\in I_w][q_1^{\pm1},\ldots,q_{\ell(w)}^{\pm1}].
\]
Passing to $\Bbbk(g)$ amounts to inverting the images of all nonzero elements of $\Bbbk[g]$. Since $q_0$ is a geometric point of $\mathcal X_g$, this localization is nonzero. Thus $\Bbbk(g)[\mathcal X_g]$ is a domain.

By Proposition~\ref{prop:incidence-count}, extending scalars to $\overline{\Bbbk(g)}$ gives a scheme consisting of $c^w_{u,v}$ reduced points. Hence
\[
 \dim_{\Bbbk(g)}\Bbbk(g)[\mathcal X_g]
 =\dim_{\overline{\Bbbk(g)}}\bigl(\Bbbk(g)[\mathcal X_g]\otimes_{\Bbbk(g)}\overline{\Bbbk(g)}\bigr)
 =c^w_{u,v}.
\]
Being a finite-dimensional domain over a field, $\Bbbk(g)[\mathcal X_g]$ is itself a field.

Evaluation at $q_0$ therefore embeds $\Bbbk(g)[\mathcal X_g]$ into $\overline{\Bbbk(g)}$ with image $\Bbbk(g,q_0)$. Thus the $\overline{\Bbbk(g)}$-points of $\mathcal X_g$ correspond to the $\Bbbk(g)$-embeddings of $\Bbbk(g,q_0)$ into $\overline{\Bbbk(g)}$, proving the asserted bijection.

It remains to prove separability. A finite extension is separable if and only if its degree equals the number of embeddings into an algebraic closure of the base field that fix the base field pointwise~\cite[Chapter~V, \S4]{Lan02}. In our case,
\[
 \bigl|\operatorname{Hom}_{\Bbbk(g)}(\Bbbk(g,q_0),\overline{\Bbbk(g)})\bigr|
 =|\Sol_g(\mathbf w)|
 =c^w_{u,v}
 =[\Bbbk(g,q_0):\Bbbk(g)],
\]
where the first equality follows from the bijection just proved, the second from~\eqref{eq:generic-count}, and the third from our computation of the dimension of $\Bbbk(g)[\mathcal X_g]$. Thus the extension is separable.
\end{proof}

We now use the embeddings in Lemma~\ref{lem:solution-embeddings} to describe all extensions of $\nu_\omega$ to $\Bbbk(g,q_0)$.

\begin{corollary}\label{cor:label-extensions}
Let $\mathbf w=(u,v;w)$ be a balanced triple with $u\le w$ and $v\le w$ in Bruhat order. Let $\omega=(\omega_p)_p$ be a basis of $\Q^N$ indexed by the lower triangular positions and satisfying the strict Monge inequalities. Fix any $q_0=(q_{0,i})_{i=1}^{\ell(w)}\in\Sol_g(\mathbf w)$. The consistent labels $L$ are in bijection with the extensions $\nu_L$ of $\nu_\omega$ from $\Bbbk(g)$ to $\Bbbk(g,q_0)$. This bijection is characterized by
\[
 [\nu_L(q_{0,i})]_i=Q_{\omega,L}.
\]
The ramification index and residue degree of $\nu_L$ are $e_L$ and $f_L$, respectively.
\end{corollary}

\begin{proof}
For each consistent label $L$, Proposition~\ref{prop:label-count} gives a solution $q$ carrying $L$. Let $\varphi$ be the embedding of Lemma~\ref{lem:solution-embeddings} sending $q_{0,i}$ to $q_i$ for each $i$. Then $\nu_L=\nu_\omega\circ\varphi$ extends $\nu_\omega$ on $\Bbbk(g)$, and Lemma~\ref{lem:label-valuations} gives
\[
 [\nu_L(q_{0,i})]_i=[\nu_\omega(q_i)]_i=Q_{\omega,L}.
\]
Since the image of $\varphi$ is $\Bbbk(g,q)$, $\nu_L$ has ramification index $e_L$ and residue degree $f_L$.

If two consistent labels prescribed the same parameter valuations, the solution chosen for either would carry both by Lemma~\ref{lem:label-valuations}, contrary to Proposition~\ref{prop:recover-label}. Thus the extensions $\nu_L$ are distinct.

For each extension $\nu$ of $\nu_\omega$ to $\Bbbk(g,q_0)$, we write $\nu\mid\nu_\omega$ and denote its ramification index and residue degree by $e_\nu$ and $f_\nu$, respectively. The fundamental inequality~\cite[\S1, (1.2)]{Kuh11} states that the sum of the products $e_\nu f_\nu$ over all such extensions is at most the degree of $\Bbbk(g,q_0)$ over $\Bbbk(g)$. Since the $\nu_L$ are distinct, the sum over consistent labels includes each extension at most once. Thus
\[
 c^w_{u,v}
 =\sum_{L\in\Lab_\omega(\mathbf w)}e_L f_L
 \le \sum_{\nu\mid\nu_\omega} e_\nu f_\nu
 \le [\Bbbk(g,q_0):\Bbbk(g)]
 =c^w_{u,v},
\]
where the first equality follows from Theorem~\ref{thm:formula} and the last from Lemma~\ref{lem:solution-embeddings}. Since every $e_\nu f_\nu$ is positive, the $\nu_L$ exhaust all extensions. Thus $\nu_L$ is the unique extension with $[\nu_L(q_{0,i})]_i=Q_{\omega,L}$, independently of the solution chosen.

In positive residue characteristic, the fundamental inequality can be strict, a phenomenon known as \emph{defect}~\cite[\S3]{Kuh11}. Since both ends of the preceding display equal $c^w_{u,v}$, our extension satisfies the \emph{fundamental equality} $[\Bbbk(g,q_0):\Bbbk(g)]=\sum_{\nu\mid\nu_\omega}e_\nu f_\nu$. Under the bijection $L\mapsto\nu_L$, this is the first equality in~\eqref{eq:formula}.
\end{proof}

\begin{remark}\label{rem:nonunit-weights}
Consistent labels can have arbitrarily large weight, even for the strictly Monge basis in~\eqref{eq:weights}. For the triple $\mathbf w=(3\,9\,5\,2\,14\,4\,1\,13\,12\,11\,10\,8\,7\,6,\;4\,2\,1\,8\,5\,3\,11\,10\,6\,7\,9\,12\,13\,14;\;13\,14\,3\,11\,12\,2\,9\,10\,1\,4\,5\,8\,7\,6)$ in $S_{14}^3$, the computation in~\cite[\texttt{verify\_labels.py}]{SchubertCounting} shows that there are exactly two consistent labels, of weights one and two.

Taking the direct sum of $k$ copies of each permutation gives a consistent label of weight $2^k$. Indeed, the three opposite permutations have the same sequence of block indices, so the backward scan in Construction~\ref{con:deodhar} selects every crossing between distinct blocks and repeats the original scan within each block. Thus $L_F$ and $L_G$ are block diagonal. The strictly lower blocks of $S$ are unrestricted. On each such block, multiplication on the left and right by the corresponding diagonal blocks of $L_F$ and $L_G^{-1}$ is a bijection, so the entries of $g$ there can be prescribed independently. On each diagonal block,~\eqref{eq:weights} induces the original order. Taking the label of weight two on each diagonal block and making every remaining position a singleton gives, up to row and column permutations, the direct sum of $k$ copies of the original exponent matrix.
\end{remark}

\part{Polynomial-time verification}\label{part:test}

\section{Testing consistency in characteristic two}\label{sec:transfer}

In Part~\ref{part:count} we expressed Schubert structure constants as sums of weights of consistent labels. We now turn to the problem of deciding in deterministic polynomial time whether a given label is consistent.

In this section we establish two results that make the algorithm of Section~\ref{sec:decode} possible. In Section~\ref{subsec:real-values} we show that, for a fixed strictly Monge basis, the set of consistent labels is independent of the ground field. In Section~\ref{subsec:matrix-multipliers} we give an equivalent criterion for consistency using generic matrices of arbitrary size. Together, these results allow us to work over $\F_2$ and to choose the matrix size required by the algorithm.

Lemma~\ref{lem:constant-output} plays a central role in both arguments. In each case, we vary the valuation while keeping the valuations of the Deodhar parameters and anchor entries fixed. The lemma shows that if the remaining entries have the required valuations at one point in the family, they do so throughout.

\subsection{Consistency in anchor coordinates}\label{subsec:anchor-test}

Fix a label $L$ with anchor set $\mathcal A$ and take $q\in\Par_\omega(L)$. By Lemma~\ref{lem:consistent-terms}, to determine whether $L$ is consistent, it suffices to check that $\Inc_{\mathcal A}(q)$ is invertible and to compute the minima in~\eqref{eq:graphbounds}. This requires computing the valuations of the coefficients $\hatInc(q)_{p,a}$ in the anchor equations~\eqref{eq:graph}. Lemma~\ref{lem:inc-coordinates} expresses each such coefficient as a ratio of determinants. A tempting way to compute the valuation of a determinant is to take the minimum of the valuations of the products in its expansion. However, this can give the wrong answer even for a consistent label of weight one.

\begin{example}\label{ex:minor-cancellation}
Take $\mathbf w=(3142,2134;4132)$ and write $ij$ for the position $(i,j)$. Let $\omega=(\omega_{ij})_{i\ge j}$ be any basis of $\Q^{10}$ satisfying the strict Monge inequalities. Construction~\ref{con:deodhar} gives
\[
 L_F=\Id+xE_{21},\qquad L_G=(\Id+y_1E_{21})(\Id+y_2E_{32})(\Id+y_3E_{21}).
\]
Here $I_w=\{11,22,33,42,43,44\}$, so
\[
 S=\begin{pmatrix}
 S_{11}&0&0&0\\
 0&S_{22}&0&0\\
 0&0&S_{33}&0\\
 0&S_{42}&S_{43}&S_{44}
 \end{pmatrix}.
\]
Thus the incidence equation~\eqref{eq:chart} becomes
\[
 g=\begin{pmatrix}
 S_{11}&0&0&0\\
 xS_{11}-(y_1+y_3)S_{22}&S_{22}&0&0\\
 y_1y_2S_{33}&-y_2S_{33}&S_{33}&0\\
 -(y_1+y_3)S_{42}+y_1y_2S_{43}&S_{42}-y_2S_{43}&S_{43}&S_{44}
 \end{pmatrix}.
\]

Consider the label $L=(\mathcal P,\mathcal E)$ whose nonsingleton blocks are $\{11,21\},\{31,32,33\}$ and $\{42,43\}$, with exponent matrix
\[
 \mathcal E=\begin{pmatrix}
  1&0&0&0\\
  0&-1&0&0\\
  0&-1&-1&0\\
  0&1&-1&-1
 \end{pmatrix}.
\]
Here the rows are indexed by $21,32,33,43$ and the columns by $x,y_1,y_2,y_3$, respectively. Since $\det\mathcal E=-1$, this label has weight one. We wish to determine whether $L$ is consistent.

The anchor set of $L$ is $\mathcal A=\{11,22,31,41,42,44\}$. We first express the free entries of $S$ in terms of the anchor entries of $g$. Immediately, we have
\[
 S_{11}=g_{11},\qquad S_{22}=g_{22},\qquad S_{33}=g_{31}/(y_1y_2),\qquad S_{44}=g_{44}.
\]
The remaining two anchor entries satisfy
\[
 \begin{pmatrix}g_{41}\\g_{42}\end{pmatrix}
 =\begin{pmatrix}-(y_1+y_3)&y_1y_2\\ 1&-y_2\end{pmatrix}
 \begin{pmatrix}S_{42}\\S_{43}\end{pmatrix}.
\]
Consequently,
\[
 \Delta(q)=\det\Inc_{\mathcal A}(q)
 =y_1y_2\det\begin{pmatrix}-(y_1+y_3)&y_1y_2\\ 1&-y_2\end{pmatrix}
 =y_1y_2\bigl((y_1+y_3)y_2-y_1y_2\bigr)
 =y_1y_2^2y_3.
\]

Solving for the free entries of $S$ in terms of the anchor entries and substituting into the four remaining entries of $g$ gives the anchor equations~\eqref{eq:graph}
\[
 \begin{aligned}
 g_{21}&=xg_{11}-(y_1+y_3)g_{22},&
 g_{32}&=-g_{31}/y_1,\\
 g_{43}&=-\bigl(g_{41}+(y_1+y_3)g_{42}\bigr)/(y_2y_3),&
 g_{33}&=g_{31}/(y_1y_2).
 \end{aligned}
\]
By Lemma~\ref{lem:inc-coordinates}, each coefficient in these equations is a ratio of determinants. For instance, the coefficient of $g_{42}$ in the equation for $g_{43}$ is
\[
 \hatInc(q)_{43,42}
 =\frac{\Delta_{43,42}(q)}{\Delta(q)}
 =\frac{-y_1y_2(y_1+y_3)}{y_1y_2^2y_3}
 =-\frac{y_1+y_3}{y_2y_3}.
\]

Fix $q=(x,y_1,y_2,y_3)\in\Par_\omega(L)$, which is nonempty by Lemma~\ref{lem:valuation-fiber}. Solving~\eqref{eq:orders} for the rows of $Q_{\omega,L}=[\nu_\omega(q_i)]_i$ gives
\[
 \begin{aligned}
  \nu_\omega(x)&=\omega_{21}-\omega_{11}, & \nu_\omega(y_1)&=\omega_{31}-\omega_{32},\\
  \nu_\omega(y_2)&=\omega_{32}-\omega_{33}, & \nu_\omega(y_3)&=\nu_\omega(y_1)-\nu_\omega(y_2)+\omega_{42}-\omega_{43}.
 \end{aligned}
\]
By~\eqref{eq:monge}, we have
$\nu_\omega(y_3)-\nu_\omega(y_1)=\omega_{42}-\omega_{43}-\omega_{32}+\omega_{33}>0$.
The same inequalities on rows $2,3$ and $3,4$ in columns $1,2$ give $\omega_{21}<\nu_\omega(y_1)+\omega_{22}$ and $\nu_\omega(y_1)+\omega_{42}<\omega_{41}$. Hence in the equations for $g_{21}$ and $g_{43}$ the unique lowest terms are $xg_{11}$ and $-y_1g_{42}/(y_2y_3)$, respectively. The other two equations have only one term each. In each of the four equations for $g_p$, the least valuation on the right is $\omega_p$. Thus~\eqref{eq:graphbounds} holds, and $L$ is consistent by Lemma~\ref{lem:consistent-terms}.

In verifying the consistency of $L$, we first computed the coefficients in the anchor equations explicitly and then determined their valuations. In general, however, the numerators and denominators of these coefficients can have exponentially many monomials. To verify consistency in polynomial time, we therefore need a way to compute the valuations of these coefficients without fully expanding the determinants in Lemma~\ref{lem:inc-coordinates}.

Consider, for instance, the anchor equation for $g_{43}$. To compute the valuations of the two coefficients in the equation for $g_{43}$, we might try to compute the valuation of each determinant by minimizing over the products in its expansion. However, in the $2\times 2$ determinant appearing in the common denominator $\Delta(q)$, the two terms of least valuation are $y_1y_2$ and $-y_1y_2$, since $\nu_\omega(y_1)<\nu_\omega(y_3)$. Thus this procedure assigns $\Delta(q)$ the valuation $\nu_\omega(y_1^2y_2^2)$. The two terms cancel, so the actual valuation of $\Delta(q)$ is $\nu_\omega(y_1y_2^2y_3)$.

No such cancellation occurs in either numerator $\Delta_{43,41}(q)=-y_1y_2$ or $\Delta_{43,42}(q)=-y_1y_2(y_1+y_3)$. Consequently, this procedure overestimates the valuations of both coefficients by $\nu_\omega(y_3)-\nu_\omega(y_1)$. The resulting estimate for the minimum is therefore
\[
 \omega_{43}+\nu_\omega(y_3)-\nu_\omega(y_1)>\omega_{43},
\]
incorrectly rejecting the consistent label $L$. We need another way to compute this minimum.
\end{example}

The cancellation in Example~\ref{ex:minor-cancellation} occurs within a determinant defining a coefficient of an anchor equation. For $q\in\Par_\omega(L)$ with $\Inc_{\mathcal A}(q)$ invertible, \eqref{eq:anchor-combination} shows that there is no cancellation among the nonzero summands of the anchor equation itself. Thus the minimum in~\eqref{eq:graphbounds} is precisely the valuation of the right-hand side of~\eqref{eq:graph} at each nonanchor position $p$. In other words, consistency asks whether the two sides of each anchor equation have the same valuation.

For the remainder of Section~\ref{sec:transfer}, fix a balanced triple $\mathbf w=(u,v;w)$ with $u\le w$ and $v\le w$ and any basis $\omega=(\omega_p)_p$ of $\Q^N$ satisfying the strict Monge inequalities~\eqref{eq:monge}.

In Lemma~\ref{lem:consistent-terms} we computed the valuations of the coefficients of the anchor equations at a point of $\Par_\omega(L)$. We now show that these valuations can be computed directly in the function field of the Deodhar parameter space. To do so, we first recall the construction of a Gauss valuation. For the case of a single indeterminate, see Cohn~\cite[\S9.1, pp.~425--426]{Coh95}.

\begin{definition}\label{def:gauss-valuation}
Let $\Gamma$ be a totally ordered abelian group and let $D$ be a division ring equipped with a valuation $\nu\colon D\to\Gamma\cup\{+\infty\}$. Let $z_1,\ldots,z_m$ be commuting indeterminates over $D$, each commuting with every element of $D$. Given $\gamma=(\gamma_1,\ldots,\gamma_m)\in\Gamma^m$, we extend $\nu$ to $D[z_1,\ldots,z_m]$ so that $\nu(z_i)=\gamma_i$ for each $i$. More precisely, the \emph{Gauss valuation} associated to $\gamma$ is given by $\nu(0)=+\infty$ and, for each nonzero polynomial,
\begin{equation}\label{eq:gauss-valuation}
 \nu\Bigl(\sum_\alpha c_\alpha z^\alpha\Bigr)
 =\min_{\alpha:\,c_\alpha\ne 0}\bigl\{\nu(c_\alpha)+\alpha\cdot\gamma\bigr\},
\end{equation}
where, for $\alpha\in\mathbb Z_{\ge 0}^m$, we write $z^\alpha=z_1^{\alpha_1}\cdots z_m^{\alpha_m}$ and $\alpha\cdot\gamma=\sum_{i=1}^m\alpha_i\gamma_i$. In other words, after collecting like terms, the Gauss valuation of a nonzero polynomial is the minimum of the valuations of its nonzero monomial terms.
\end{definition}

\begin{lemma}\label{lem:gauss-valuation}
Let $D$ be a division ring with valuation $\nu\colon D\to\Gamma\cup\{+\infty\}$, where $\Gamma$ is a totally ordered abelian group. Let $z_1,\ldots,z_m$ be central indeterminates over $D$. For $\gamma\in\Gamma^m$, extend $\nu$ to $D[z_1,\ldots,z_m]$ by~\eqref{eq:gauss-valuation}.
\begin{enumerate}[label=\textup{(\roman*)},ref=\roman*]
\item\label{item:gauss-multiplicative} For all $f,g\in D[z_1,\ldots,z_m]$, we have
\[
 \nu(fg)=\nu(f)+\nu(g).
\]
\item\label{item:gauss-fractions} The polynomial ring $D[z_1,\ldots,z_m]$ embeds in a division ring of right fractions to which $\nu$ extends uniquely, with $\nu(ab^{-1})=\nu(a)-\nu(b)$ for $a,b\in D[z_1,\ldots,z_m]$ and $b\ne 0$.
\end{enumerate}
\end{lemma}

\begin{proof}
We first prove~\eqref{item:gauss-multiplicative}. If $f=0$ or $g=0$, both sides equal $+\infty$. Otherwise, write
\[
 f=\sum_{\alpha\in\mathbb Z_{\ge 0}^m} a_\alpha z^\alpha,
 \qquad
 g=\sum_{\beta\in\mathbb Z_{\ge 0}^m} b_\beta z^\beta,
\]
where $a_\alpha,b_\beta\in D$. Hence $fg=\sum_{\delta\in\mathbb Z_{\ge 0}^m} d_\delta z^\delta$, where $d_\delta=\sum_{\alpha+\beta=\delta}a_\alpha b_\beta$ and $\alpha+\beta$ denotes coordinatewise addition in $\mathbb Z_{\ge 0}^m$. For every $\alpha,\beta\in\mathbb Z_{\ge 0}^m$ with $\alpha+\beta=\delta$, we obtain that
\[
 \nu(a_\alpha b_\beta)+\delta\cdot\gamma
 =\bigl(\nu(a_\alpha)+\alpha\cdot\gamma\bigr)+\bigl(\nu(b_\beta)+\beta\cdot\gamma\bigr)
 \ge\nu(f)+\nu(g).
\]
Hence $\nu(d_\delta)+\delta\cdot\gamma\ge\nu(f)+\nu(g)$ for all $\delta$, which implies $\nu(fg)\ge\nu(f)+\nu(g)$.

For the other direction, let $\alpha^*,\beta^*\in\mathbb Z_{\ge 0}^m$ be the lexicographically least exponent vectors such that
\[
 \nu(a_{\alpha^*})+\alpha^*\cdot\gamma=\nu(f),
 \qquad
 \nu(b_{\beta^*})+\beta^*\cdot\gamma=\nu(g),
\]
and set $\delta^*=\alpha^*+\beta^*$. Consider any other pair $(\alpha,\beta)$ with $\alpha+\beta=\delta^*$. If both $\alpha\ge_{\mathrm{lex}}\alpha^*$ and $\beta\ge_{\mathrm{lex}}\beta^*$ held, at least one inequality would be strict, giving $\alpha+\beta>_{\mathrm{lex}}\delta^*$. Thus $\alpha<_{\mathrm{lex}}\alpha^*$ or $\beta<_{\mathrm{lex}}\beta^*$. By our choice of $\alpha^*$ and $\beta^*$, either $\nu(a_\alpha)+\alpha\cdot\gamma>\nu(f)$ or $\nu(b_\beta)+\beta\cdot\gamma>\nu(g)$. Since the sums of the exponents agree, $\nu(a_\alpha b_\beta)>\nu(a_{\alpha^*}b_{\beta^*})$. The product $a_{\alpha^*}b_{\beta^*}$ is nonzero because $D$ is a division ring. As the unique term of least valuation in $d_{\delta^*}$, it cannot cancel. Hence $\nu(d_{\delta^*})=\nu(a_{\alpha^*}b_{\beta^*})$ and
\[
 \nu(fg) = \min_{\delta\in\mathbb Z_{\ge 0}^m}\bigl\{\nu(d_\delta)+\delta\cdot\gamma\bigr\}\le\nu(d_{\delta^*})+\delta^*\cdot\gamma=\nu(f)+\nu(g).
\]

We now prove~\eqref{item:gauss-fractions}. For nonzero $f,g\in D[z_1,\ldots,z_m]$, \eqref{item:gauss-multiplicative} gives $\nu(fg)=\nu(f)+\nu(g)<+\infty$. Thus $D[z_1,\ldots,z_m]$ has no zero divisors. Recall that a \emph{right $D$-space} is a vector space over the division ring $D$ in which each scalar $c\in D$ acts on the right by $f\mapsto fc$. As over a field, these spaces have bases, and their dimensions $\dim_D$ satisfy the usual subspace dimension formula.

\looseness=-1
Let $V_l$ be the right $D$-space of polynomials of total degree at most $l$. Counting monomials gives $\dim_D V_l=\binom{l+m}{m}$. For nonzero polynomials $a,b$ of total degree at most $d$, the subspaces $aV_l$ and $bV_l$ of $V_{l+d}$ both have dimension $\dim_D V_l$. Since $2\dim_D V_l>\dim_D V_{l+d}$ for all sufficiently large $l$, these subspaces have nonzero intersection. Hence there exist nonzero polynomials $f,h$ with $af=bh$. Thus $D[z_1,\ldots,z_m]$ is a right Ore domain. By Ore's theorem~\cite[Corollary~1.3.3]{Coh95}, it embeds in a division ring of right fractions $ab^{-1}$ with $b\ne 0$.

Suppose $a_1b_1^{-1}=a_2b_2^{-1}$. Choose a common right multiple $b_1f=b_2h\ne 0$. Then $a_1f=a_2h$. By~\eqref{item:gauss-multiplicative}, we have $\nu(a_1)+\nu(f)=\nu(a_2)+\nu(h)$ and $\nu(b_1)+\nu(f)=\nu(b_2)+\nu(h)$. Subtracting gives $\nu(a_1)-\nu(b_1)=\nu(a_2)-\nu(b_2)$. Thus $\nu(ab^{-1})=\nu(a)-\nu(b)$ is well defined. Part~\eqref{item:gauss-multiplicative} and the existence of common right denominators give the valuation laws on fractions. Any extension of $\nu$ must satisfy this formula, so the extension is unique.
\end{proof}

Let $K$ be an arbitrary field. We regard the Deodhar parameters $q_1,\ldots,q_{\ell(w)}$ as the coordinate functions on the open subset of $\mathbb A_K^{\ell(w)}$ where all coordinates are nonzero. Its function field is $K(q)$. Since the entries of $\Inc(q)$ are polynomials with integer coefficients, we may regard $\Inc(q)$ as a matrix over $K(q)$.

Given a label $L\in\Lab(\mathbf w)$, equip this field with the Gauss valuation
\[
 \nu\colon K(q)^\times\longrightarrow\Q^N,
 \qquad [\nu(q_i)]_i=Q_{\omega,L},
\]
trivial on $K$.

\begin{proposition}\label{prop:graphbounds}
Let $K$ be a field with algebraic closure $\overline K$, and let $L\in\Lab(\mathbf w)$ have anchor set $\mathcal A$. Then $L$ is consistent over $\overline K$ if and only if $\Inc_{\mathcal A}(q)$ is invertible over $K(q)$ and
\begin{equation}\label{eq:anchor-valuation}
 \min_{a\in\mathcal A}\bigl\{\nu\bigl(\hatInc(q)_{p,a}\bigr)+\omega_a\bigr\}=\omega_p
 \qquad\text{for every lower triangular position }p.
\end{equation}
Moreover, if $K\subseteq F$ is a field extension and $\overline F$ is an algebraic closure of $F$, then $L$ is consistent over $\overline K$ if and only if it is consistent over $\overline F$.
\end{proposition}

\begin{proof}
Take $\Bbbk=\overline K$ in Section~\ref{subsec:admissibility} and choose $r\in\Par_\omega(L)$ by Lemma~\ref{lem:valuation-fiber}. By the same lemma, the entries of $r$ are algebraically independent over $\Bbbk$. Thus evaluation at $r$ gives a field isomorphism
\[
 K(q)\longrightarrow K(r)\subseteq\overline{\Bbbk(g)},
 \qquad q_i\longmapsto r_i.
\]
By Lemma~\ref{lem:label-valuations}\eqref{item:label-basis}, the rows of $Q_{\omega,L}$ are linearly independent over $\Q$. Since $[\nu_\omega(r_i)]_i=Q_{\omega,L}$, distinct monomials in the $r_i$ have distinct valuations. Thus the valuation of any nonzero polynomial in the $r_i$ over $K$ is the minimum of the valuations of its monomial terms. Taking quotients, we see that the above isomorphism identifies $\nu$ with the restriction of $\nu_\omega$ to $K(r)$.

Under this isomorphism, $\Inc_{\mathcal A}(q)$ maps to $\Inc_{\mathcal A}(r)$. Hence the former is invertible if and only if the latter is, in which case $\hatInc(q)$ maps to $\hatInc(r)$. Consequently,~\eqref{eq:anchor-valuation} is equivalent to~\eqref{eq:graphbounds} at $r$, proving the first assertion by Lemma~\ref{lem:consistent-terms}.

Finally, let $K\subseteq F$ be a field extension. The matrix $\Inc_{\mathcal A}(q)$ is invertible over $K(q)$ if and only if it is invertible over $F(q)$. Moreover, the Gauss valuation on $F(q)$ restricts to the one on $K(q)$, since extending the field of constants preserves the monomials occurring in each polynomial and their valuations. Thus the criterion holds over $K$ if and only if it holds over $F$, proving the final assertion.
\end{proof}

For an arbitrary field $K$, we say that a label $L$ with anchor set $\mathcal A$ is \emph{consistent over $K$} if $\Inc_{\mathcal A}(q)$ is invertible over $K(q)$ and the equalities in~\eqref{eq:anchor-valuation} hold. By Proposition~\ref{prop:graphbounds}, this is equivalent to consistency over $\overline K$ and agrees with Definition~\ref{def:admissible} when $K$ is algebraically closed.

\subsection{Specialization of the anchor equations}\label{subsec:real-values}

In this subsection we study how specialization affects the invertibility of the anchor matrix and the minima in~\eqref{eq:anchor-valuation}. Our first application is to reduction modulo a prime $l$, where we show that a label is consistent over $\Q$ if and only if it is consistent over $\F_l$. In Section~\ref{subsec:matrix-multipliers} we apply the same method to the specialization of generic matrices to the identity.

To vary a valuation continuously along a real interval, we first replace the lexicographically ordered valuation vectors $\omega_p\in\Q^N$ by real numbers in a way that preserves any given finite set of comparisons.

For each positive real number $\delta$, define the $\Q$-linear map $\varphi_\delta\colon\Q^N\to\R$ by
\[
 \varphi_\delta(v_1,\ldots,v_N)=\sum_{i=1}^N v_i\delta^{i-1}.
\]

\begin{lemma}\label{lem:real-specialization}
The maps $\varphi_\delta$ have the following properties.
\begin{enumerate}[label=\textup{(\roman*)},ref=\roman*]
\item\label{item:real-injective} If $\delta$ is transcendental, then $\varphi_\delta$ is injective.
\item\label{item:real-order} For every finite set $\mathcal F\subseteq\Q^N$, there exists an $\varepsilon>0$ such that, for every $\delta\in(0,\varepsilon)$ and every $v,w\in\mathcal F$ satisfying $v<_{\mathrm{lex}}w$, we have $\varphi_\delta(v)<\varphi_\delta(w)$.
\end{enumerate}
\end{lemma}

\begin{proof}
For~\eqref{item:real-injective}, suppose that $\delta$ is transcendental. Then the numbers $1,\delta,\ldots,\delta^{N-1}$ are linearly independent over $\Q$, so $\varphi_\delta$ is injective.

For~\eqref{item:real-order}, suppose $v,w\in\mathcal F$ satisfy $v<_{\mathrm{lex}}w$, and let $k$ be the smallest index for which $v_k\ne w_k$. Then, as $\delta\to0^+$,
\[
 \frac{\varphi_\delta(w)-\varphi_\delta(v)}{\delta^{k-1}}
 =w_k-v_k+\sum_{i=k+1}^N(w_i-v_i)\delta^{i-k}
 \longrightarrow w_k-v_k>0.
\]
Thus there exists an $\varepsilon_{v,w}>0$ such that $\varphi_\delta(v)<\varphi_\delta(w)$ whenever $0<\delta<\varepsilon_{v,w}$. Since $\mathcal F$ is finite, we may choose a single $\varepsilon>0$ for which this holds simultaneously for all such pairs.
\end{proof}

\begin{corollary}\label{cor:gauss-specialization}
Let $K$ be a field and let
\[
 \nu\colon K(z_1,\ldots,z_m)^\times\longrightarrow\Q^N
\]
be a Gauss valuation trivial on $K$. For each positive real number $\delta$, let $\nu^\delta\colon K(z_1,\ldots,z_m)^\times\to\mathbb R$ be the Gauss valuation trivial on $K$ determined by
\[
 \nu^\delta(z_i)=\varphi_\delta(\nu(z_i))\qquad\text{for }1\le i\le m.
\]
Let $\mathcal F\subseteq\Q^N$ and $\mathcal R\subseteq K(z_1,\ldots,z_m)^\times$ be finite. There exists an $\varepsilon>0$ such that, for every transcendental $\delta\in(0,\varepsilon)$, the map $\varphi_\delta$ preserves the lexicographic order on $\mathcal F$ and
\[
 \nu^\delta(f)=\varphi_\delta(\nu(f))\qquad\text{for every }f\in\mathcal R.
\]
For any finite collection of such Gauss valuations and sets, possibly over different ground fields, we may choose a common $\varepsilon>0$.
\end{corollary}

\begin{proof}
Write each $f\in\mathcal R$ as a quotient of polynomials. Enlarge $\mathcal F$ to include the valuations of all nonzero monomials appearing in their numerators and denominators, and let $\varepsilon>0$ be the bound given by Lemma~\ref{lem:real-specialization}\eqref{item:real-order} for this enlarged set. Since the transcendental numbers are dense in $\R$, we may fix a transcendental $\delta\in(0,\varepsilon)$.

Since $\varphi_\delta$ is linear, the $\nu^\delta$-valuation of each such monomial is the image under $\varphi_\delta$ of its $\nu$-valuation. Since $\varphi_\delta$ preserves the order of these valuations, it also preserves their minima. The assertion therefore follows from~\eqref{eq:gauss-valuation} and the additivity of valuations on quotients.

For the final assertion, take the union of the finitely many enlarged sets and apply Lemma~\ref{lem:real-specialization}\eqref{item:real-order}.
\end{proof}

Write $\omega_p^\delta=\varphi_\delta(\omega_p)$ and $\omega^\delta=(\omega_p^\delta)_p$. For $L=(\mathcal P,\mathcal E)\in\Lab(\mathbf w)$, applying $\varphi_\delta$ to each row of $Q_{\omega,L}$ gives the column vector
\[
 Q_{\omega^\delta,L}
 =Q_{\omega,L}
 \begin{pmatrix}1\\ \delta\\ \vdots\\ \delta^{N-1}\end{pmatrix}
 \in\Mat_{\ell(w)\times 1}(\R).
\]
By~\eqref{eq:orders}, $\mathcal E_p\,Q_{\omega^\delta,L}=\omega_p^\delta-\omega_{a(p)}^\delta$ for every nonanchor position $p$. These equalities determine the column vector uniquely since $\mathcal E$ is nonsingular.

We now fix a solution of the incidence equation and vary the valuation, keeping the valuations of the Deodhar parameters and anchor entries fixed. The following lemma gives conditions under which the valuations of all the remaining entries of $g$ must also stay fixed.

\begin{lemma}\label{lem:constant-output}
Let $L\in\Lab(\mathbf w)$ have anchor set $\mathcal A$, and fix $\delta>0$ such that the real numbers $\omega_p^\delta=\varphi_\delta(\omega_p)$ are linearly independent over $\Q$ and satisfy the strict Monge inequalities~\eqref{eq:monge}.

Let $D$ be a division ring and let $g=L_F S L_G^{-1}$ be a solution of the incidence equation~\eqref{eq:chart} over $D$, with Deodhar parameters $q=(x,y)$. Suppose that every lower triangular entry of $g$ is nonzero.

Let $I\subseteq\mathbb R$ be an interval. For each $\tau\in I$, let $\nu_\tau\colon D^\times\to\mathbb R$ be a valuation satisfying
\[
 [\nu_\tau(q_i)]_i=Q_{\omega^\delta,L},
 \qquad
 \nu_\tau(g_a)=\omega_a^\delta\quad\text{for all }a\in\mathcal A.
\]
Suppose that the function
\[
 \mathbf d\colon I\longrightarrow\mathbb R^N,\qquad
 \tau\longmapsto\bigl(\nu_\tau(g_p)\bigr)_p
\]
is continuous and piecewise affine with finitely many pieces.

If $\mathbf d(\tau_0)=\omega^\delta$ for some $\tau_0\in I$, then
\begin{equation}\label{eq:line}
 \mathbf d(\tau)=\omega^\delta \qquad\text{for all } \tau\in I.
\end{equation}
\end{lemma}

\begin{proof}
If $I=\{\tau_0\}$, the conclusion is immediate. Otherwise, let $J\subseteq I$ be a nondegenerate affine piece adjoining $\tau_0$. Since each coordinate $d_p(\tau)$ is affine on $J$ and $d_p(\tau_0)=\omega_p^\delta$, we may write
\begin{equation}\label{eq:affine-coordinate}
 d_p(\tau)=\omega_p^\delta+a_p(\tau-\tau_0)
\end{equation}
for some $a_p\in\mathbb R$. Our goal is to show that $a_p=0$ for every lower triangular position $p$.

We first show that the strict Monge inequalities persist in a neighborhood of $\tau_0$. For each $j<\ell\le i<k$, consider the continuous function $f_{i,j,k,\ell}(\tau)=d_{i\ell}(\tau)+d_{kj}(\tau)-d_{ij}(\tau)-d_{k\ell}(\tau)$. Since $\mathbf d(\tau_0)=\omega^\delta$ and $\omega^\delta$ is strictly Monge, we have $f_{i,j,k,\ell}(\tau_0)=\omega_{i\ell}^\delta+\omega_{kj}^\delta-\omega_{ij}^\delta-\omega_{k\ell}^\delta>0$. By continuity, this inequality persists in a neighborhood of $\tau_0$. Since there are only finitely many strict Monge inequalities, there exists $\varepsilon>0$ such that $\mathbf d(\tau)$ is strictly Monge for every $\tau\in J_0:=J\cap(\tau_0-\varepsilon,\tau_0+\varepsilon)$.

We next show that the coordinates of $\mathbf d(\tau)$ are linearly independent over $\Q$ at uncountably many points of $J_0$. Fix a nonzero vector $c=(c_p)_p\in\Q^N$ and consider $f_c(\tau)=\sum_p c_p d_p(\tau)$. Substituting~\eqref{eq:affine-coordinate} gives
\[
 f_c(\tau) =\sum_p c_p\bigl(\omega_p^\delta+a_p(\tau-\tau_0)\bigr) =\sum_p c_p\omega_p^\delta+\biggl(\sum_p c_p a_p\biggr)(\tau-\tau_0).
\]
Since the coordinates of $\omega^\delta$ are linearly independent over $\Q$, we have $f_c(\tau_0)=\sum_p c_p\omega_p^\delta\ne 0$. Thus $f_c$ is an affine function which is not identically zero. In particular, the equation $f_c(\tau)=0$ has at most one solution on $J_0$.
Define
\[
 Z_c=\biggl\{\tau\in J_0 : \sum_p c_p d_p(\tau)=0\biggr\}
 \quad\text{for }c\in\Q^N\setminus\{0\},\qquad
 Z=\bigcup_{c\in\Q^N\setminus\{0\}} Z_c.
\]
Since $\Q^N$ is countable and each $Z_c$ contains at most one element, the set $Z$ is countable. Since $J_0$ is uncountable, the set $J_0\setminus Z$ is uncountable. Hence, for every $\tau\in J_0\setminus Z$, the coordinates of $\mathbf d(\tau)$ are linearly independent over $\Q$ and satisfy the strict Monge inequalities.

Fix $\tau\in J_0\setminus Z$. Since every lower triangular entry of $g$ is nonzero and the coordinates of $\mathbf d(\tau)$ are linearly independent over $\Q$ and strictly Monge, $g$ is Monge-generic with respect to $\nu_\tau$. Put $\Fk=L_FP_{w_0w}\Ek$ and $\Gk=L_GP_{w_0w}\Ek$. By~\eqref{eq:chart}, $g\in\operatorname{im}(\iota_{L_F,L_G})$, so $\Fk=g\Gk$ by~\eqref{eq:division-incidence}. Define
\[
 V_\tau=\Span_\Q\{d_p(\tau) : p\text{ is a lower triangular position}\},\quad
 \Gamma_{\omega^\delta}=\Span_\Q\{\omega_p^\delta : p\text{ is a lower triangular position}\}.
\]
By Lemma~\ref{lem:chart}\eqref{item:chart-parametrization}, the Deodhar parameters in~\eqref{eq:chart} are precisely those of the corresponding two flags. Theorem~\ref{thm:span}\eqref{item:span-basis} therefore implies that the valuations of all the Deodhar parameters belong to $V_\tau$. Furthermore, since the anchor valuations are fixed, we have $\omega_a^\delta=d_a(\tau)\in V_\tau$ for every $a\in\mathcal A$.
Applying $\varphi_\delta$ to the basis in Lemma~\ref{lem:label-valuations}\eqref{item:label-basis}, we see that the entries of $Q_{\omega^\delta,L}$ together with the $\omega_a^\delta$ for $a\in\mathcal A$ span $\varphi_\delta(\Q^N)=\Gamma_{\omega^\delta}$ over $\Q$. Thus $\Gamma_{\omega^\delta}\subseteq V_\tau$.
Since the coordinates of both $\omega^\delta$ and $\mathbf d(\tau)$ are linearly independent over $\Q$, we have $\dim_\Q\Gamma_{\omega^\delta}=\dim_\Q V_\tau=N$. Hence, $\Gamma_{\omega^\delta}=V_\tau$, which implies that, for every lower triangular position $p$, we have $d_p(\tau)\in\Gamma_{\omega^\delta}$ for every $\tau\in J_0\setminus Z$.
Since $\Gamma_{\omega^\delta}$ is a finite-dimensional vector space over the countable field $\Q$, it is countable. On the other hand, $J_0\setminus Z$ is uncountable.

Suppose that $a_p\ne 0$ for some lower triangular position $p$. Then~\eqref{eq:affine-coordinate} shows that $d_p$ is injective on $J$. In particular, the image $d_p(J_0\setminus Z)$ is uncountable, contradicting $d_p(J_0\setminus Z)\subseteq\Gamma_{\omega^\delta}$. Therefore, $a_p=0$ for every lower triangular position $p$, and~\eqref{eq:affine-coordinate} gives $\mathbf d(\tau)=\omega^\delta$ for every $\tau\in J$.

By continuity, the equality $\mathbf d(\tau)=\omega^\delta$ holds at each endpoint of $J$ belonging to $I$. We may therefore repeat the preceding argument on each adjacent affine piece, using the common endpoint as the new starting point. Since there are only finitely many affine pieces and $I$ is an interval, repeating this argument in both directions gives~\eqref{eq:line}.
\end{proof}

We now explain how to use a family of valuations to study a specialization of coefficients. Let $\mathbb I$ be an integral domain with field of fractions $K_{\mathrm{gen}}=\operatorname{Frac}(\mathbb I)$, and let $\operatorname{sp}\colon\mathbb I\to K_{\mathrm{sp}}$ be a ring homomorphism to a field. Let $q=(q_1,\ldots,q_m)$ be indeterminates. Applying $\operatorname{sp}$ to the coefficients gives a ring homomorphism $\operatorname{sp}\colon\mathbb I[q]\to K_{\mathrm{sp}}[q]$ fixing each $q_i$. Put
\[
 \mathcal O_{\mathrm{sp}}=
 \{f_1/f_2\mid f_1,f_2\in\mathbb I[q],\ \operatorname{sp}(f_2)\ne0\}
 \subseteq K_{\mathrm{gen}}(q)
\]
and extend $\operatorname{sp}$ to the \emph{specialization map}
\[
 \operatorname{sp}\colon\mathcal O_{\mathrm{sp}}\longrightarrow K_{\mathrm{sp}}(q),
 \qquad f_1/f_2\longmapsto\operatorname{sp}(f_1)/\operatorname{sp}(f_2).
\]
Cross multiplication shows that this map is well defined. The usual rules for adding and multiplying fractions show that $\mathcal O_{\mathrm{sp}}$ is a subring of $K_{\mathrm{gen}}(q)$ and that $\operatorname{sp}$ is a ring homomorphism.

For a matrix $P=(p_{ij})$ over $\mathcal O_{\mathrm{sp}}$, write $\operatorname{sp}_*(P)=\bigl(\operatorname{sp}(p_{ij})\bigr)_{i,j}$. Since matrix multiplication and determinants involve only sums, differences and products, we have
\begin{equation}\label{eq:matrix-specialization}
 \operatorname{sp}_*(P_1P_2)=\operatorname{sp}_*(P_1)\operatorname{sp}_*(P_2),
 \qquad
 \operatorname{sp}(\det P)=\det\operatorname{sp}_*(P),
\end{equation}
where the first equality holds for matrices $P_1,P_2$ over $\mathcal O_{\mathrm{sp}}$ of compatible sizes and the second whenever~$P$~is~square.

Consider a polynomial $f$ over $\mathbb I$ with nonzero specialization $\operatorname{sp}(f)$. In computing the Gauss valuation of $\operatorname{sp}(f)$, the terms of $f$ whose coefficients specialize to zero no longer contribute to the minimum in~\eqref{eq:gauss-valuation}. The idea is to achieve the same effect over $K_{\mathrm{gen}}$ by increasing the valuations of these coefficients while keeping the valuations of the remaining coefficients and the indeterminates fixed.

Our first application will be to reduction modulo a prime $l$, with $\mathbb I=\mathbb Z$, $K_{\mathrm{gen}}=\Q$ and $K_{\mathrm{sp}}=\F_l$. We give a second application in Section~\ref{subsec:matrix-multipliers}.

\begin{lemma}\label{lem:coefficient-specialization}
Let $\mathbb I$ be an integral domain with field of fractions $K_{\mathrm{gen}}$, and let $\operatorname{sp}\colon\mathbb I\to K_{\mathrm{sp}}$ be a ring homomorphism to a field. Suppose that $\ord\colon K_{\mathrm{gen}}^\times\to\R$ is a valuation such that, for every nonzero $c\in\mathbb I$,
\[
 \ord(c)=0\quad\text{if }\operatorname{sp}(c)\ne0,
 \qquad
 \ord(c)>0\quad\text{if }\operatorname{sp}(c)=0.
\]
Let $q=(q_1,\ldots,q_m)$ be indeterminates and fix a column vector $\gamma=[\gamma_i]_{i=1}^m\in\Mat_{m\times 1}(\R)$. For each $\tau\ge0$, give $K_{\mathrm{gen}}$ the valuation $\nu_\tau(c)=\tau\ord(c)$ for $c\ne0$ and extend it to the Gauss valuation $\nu_\tau\colon K_{\mathrm{gen}}(q)^\times\to\R$ with $[\nu_\tau(q_i)]_i=\gamma$. Let $\nu_{\mathrm{sp}}\colon K_{\mathrm{sp}}(q)^\times\to\R$ be the Gauss valuation trivial on $K_{\mathrm{sp}}$ with $[\nu_{\mathrm{sp}}(q_i)]_i=\gamma$.
\begin{enumerate}[label=\textup{(\roman*)},ref=\roman*]
\item\label{item:coefficient-affine} For every nonzero $f\in K_{\mathrm{gen}}(q)$, the function $\tau\mapsto\nu_\tau(f)$ is continuous and piecewise affine with finitely many pieces.
\item\label{item:coefficient-limit} Let $f\in\mathcal O_{\mathrm{sp}}$. If $\operatorname{sp}(f)\ne0$, then $\nu_\tau(f)=\nu_{\mathrm{sp}}(\operatorname{sp}(f))$ for all sufficiently large $\tau$. If $\operatorname{sp}(f)=0$, then $\nu_\tau(f)\to+\infty$ as $\tau\to+\infty$.
\end{enumerate}
Taking the limit as $\tau\to+\infty$ in both cases of~\eqref{item:coefficient-limit}, we obtain the following commutative diagram.
\[
\begin{tikzcd}[row sep=2em, column sep=5em]
 f\in\mathcal O_{\mathrm{sp}}\subseteq K_{\mathrm{gen}}(q)
   \arrow[r,"{(\nu_\tau)_{\tau\ge0}}"] \arrow[d,"{\operatorname{sp}}"']
   & \bigl(\nu_\tau(f)\bigr)_{\tau\ge0} \arrow[d,"{\lim\limits_{\tau\to+\infty}}"] \\
 \operatorname{sp}(f)\in K_{\mathrm{sp}}(q) \arrow[r,"{\nu_{\mathrm{sp}}}"']
   & \nu_{\mathrm{sp}}(\operatorname{sp}(f)).
\end{tikzcd}
\]
\end{lemma}

\begin{proof}
For a nonzero polynomial $f(q)=\sum_\alpha c_\alpha q^\alpha\in\mathbb I[q]$, we regard each exponent tuple $\alpha$ as a row vector in the product $\alpha\,\gamma$. By Definition~\ref{def:gauss-valuation},
\[
 \nu_\tau(f)=\min_{c_\alpha\ne0}\bigl\{\tau\ord(c_\alpha)+\alpha\,\gamma\bigr\}.
\]
Thus $\tau\mapsto\nu_\tau(f)$ is the minimum of finitely many affine functions, so it is continuous and piecewise affine with finitely many pieces. Since $K_{\mathrm{gen}}(q)=\operatorname{Frac}(\mathbb I[q])$, taking differences proves~\eqref{item:coefficient-affine}.

To prove~\eqref{item:coefficient-limit}, we first treat the polynomial case. Consider again a nonzero polynomial $f\in\mathbb I[q]$. If $\operatorname{sp}(c_\alpha)\ne0$, then $\nu_\tau(c_\alpha q^\alpha)=\alpha\,\gamma$ independently of $\tau$. If $c_\alpha\ne0$ but $\operatorname{sp}(c_\alpha)=0$, then $\ord(c_\alpha)>0$, so~${\nu_\tau(c_\alpha q^\alpha)\to+\infty}$~as~${\tau\to+\infty}$.

If $\operatorname{sp}(f)\ne0$, then for all sufficiently large $\tau$, the minimum is attained among the terms with $\operatorname{sp}(c_\alpha)\ne0$. If $\operatorname{sp}(f)=0$, every term tends to $+\infty$, so their minimum does as well. Thus, with the convention that $\min\varnothing=+\infty$, we obtain for every $f\in\mathbb I[q]$, including $f=0$,
\[
 \lim_{\tau\to+\infty}\nu_\tau(f)
 =\min_{\operatorname{sp}(c_\alpha)\ne0}\{\alpha\,\gamma\}
 =\nu_{\mathrm{sp}}(\operatorname{sp}(f)).
\]

Now let $f\in\mathcal O_{\mathrm{sp}}$ and write $f=f_1/f_2$ with $f_1,f_2\in\mathbb I[q]$ and $\operatorname{sp}(f_2)\ne0$. By definition, $\operatorname{sp}(f)=\operatorname{sp}(f_1)/\operatorname{sp}(f_2)$. Applying the polynomial case to $f_2$ gives $\nu_\tau(f_2)=\nu_{\mathrm{sp}}(\operatorname{sp}(f_2))<+\infty$ for all sufficiently large $\tau$. Applying it to $f_1$ and subtracting this constant gives both assertions in~\eqref{item:coefficient-limit}.
\end{proof}

We now return to the minima in~\eqref{eq:anchor-valuation}. Although the entries of $\Inc(q)$ are polynomials, the coefficients appearing in these minima are entries of $\hatInc(q)=\Inc(q)\Inc_{\mathcal A}(q)^{-1}$. To specialize these coefficients, we must therefore ensure that the anchor matrix remains invertible after specialization. The following lemma shows that we can deduce this invertibility from the values of the minima before specialization.

To accommodate the application in Section~\ref{subsec:matrix-multipliers}, we allow the entries of the incidence matrix to be replaced by $r\times r$ blocks that specialize to scalar multiples of the identity. The case $r=1$ suffices for reduction modulo a prime. In place of the valuation of a scalar coefficient, we use the minimum of the valuations of the entries of a block. In particular, $\min_{i,j}\nu((c\,\Id_r)_{ij})=\nu(c)$.

Following Definition~\ref{def:incidence-matrix}, we index the block rows of an $N\times M$ array $P$ of $r\times r$ blocks by the lower triangular positions in lexicographic order. For a set $I$ of such positions, write $P_I$ for the submatrix consisting of the corresponding block rows, taken in that order. In particular,
\begin{equation}\label{eq:incidence-block-rows}
 (\Inc(q)\otimes\Id_r)_I=\Inc_I(q)\otimes\Id_r.
\end{equation}

\begin{lemma}\label{lem:anchor-specialization}
Let $\mathbb I$ be an integral domain with field of fractions $K_{\mathrm{gen}}$, and let $\operatorname{sp}\colon\mathbb I\to K_{\mathrm{sp}}$ be a ring homomorphism to a field. Suppose that $\ord\colon K_{\mathrm{gen}}^\times\to\R$ is a valuation such that, for every nonzero $c\in\mathbb I$,
\[
 \ord(c)=0\quad\text{if }\operatorname{sp}(c)\ne0,
 \qquad
 \ord(c)>0\quad\text{if }\operatorname{sp}(c)=0.
\]

Let $L\in\Lab(\mathbf w)$ have anchor set $\mathcal A$, and let $q=(q_1,\ldots,q_{\ell(w)})$ be the Deodhar parameters. Let $P$ be an $N\times M$ array of $r\times r$ blocks over $\mathbb I[q]$, for some $r\ge1$, whose specialization satisfies $\operatorname{sp}_*(P)=\Inc(q)\otimes\Id_r$.

Suppose that $P_{\mathcal A}$ is invertible over $K_{\mathrm{gen}}(q)$. We index the block rows of $PP_{\mathcal A}^{-1}$ by lower triangular positions and its block columns by anchors.

For $\delta>0$ and $\tau\ge0$, let $\nu_\tau\colon K_{\mathrm{gen}}(q)^\times\to\R$ be the Gauss valuation determined by
\[
 \nu_\tau(c)=\tau\ord(c)
 \quad\text{for }c\in K_{\mathrm{gen}}^\times,
 \qquad
 [\nu_\tau(q_i)]_i=Q_{\omega^\delta,L}.
\]
For each lower triangular position $p$, put
\begin{equation}\label{eq:anchor-specialization-min}
 d_p(\tau)=\min_{a\in\mathcal A}
 \Bigl\{\min_{i,j}\nu_\tau\bigl([(PP_{\mathcal A}^{-1})_{p,a}]_{ij}\bigr)+\omega_a^\delta\Bigr\}.
\end{equation}
There exists an $\varepsilon>0$ such that, for every transcendental $\delta\in(0,\varepsilon)$, the following are equivalent.
\begin{enumerate}[label=\textup{(\roman*)},ref=\roman*]
\item\label{item:anchor-eventual} For all sufficiently large $\tau$, we have $d_p(\tau)=\omega_p^\delta$ for every lower triangular position $p$.
\item\label{item:anchor-specialized} The label $L$ is consistent over $K_{\mathrm{sp}}$.
\end{enumerate}
\end{lemma}

\begin{proof}
By the definition following Proposition~\ref{prop:graphbounds}, \eqref{item:anchor-specialized} holds if and only if $\Inc_{\mathcal A}(q)$ is invertible over $K_{\mathrm{sp}}(q)$ and the equalities in~\eqref{eq:anchor-valuation} hold over $K_{\mathrm{sp}}$. We first show that~\eqref{item:anchor-eventual} implies this invertibility for every $\delta>0$. Assuming invertibility, we then express~\eqref{item:anchor-specialized} in terms of real valuations and compare the resulting minima with those in~\eqref{eq:anchor-specialization-min}.

For each $\delta>0$, let $\nu$ and $\nu^\delta$ be the Gauss valuations trivial on $K_{\mathrm{sp}}$ determined by
\[
\begin{aligned}
 \nu&\colon K_{\mathrm{sp}}(q)^\times\to\Q^N,
 &[\nu(q_i)]_i&=Q_{\omega,L},\\
 \nu^\delta&\colon K_{\mathrm{sp}}(q)^\times\to\R,
 &[\nu^\delta(q_i)]_i&=Q_{\omega^\delta,L}.
\end{aligned}
\]
Throughout the proof, we apply Lemma~\ref{lem:coefficient-specialization} with $\gamma=Q_{\omega^\delta,L}$, so that the valuation denoted there by~$\nu_{\mathrm{sp}}$~is~$\nu^\delta$.

Suppose that~\eqref{item:anchor-eventual} holds. By~\eqref{eq:anchor-specialization-min}, for every lower triangular position $p$ and every anchor $a$ we have
\[
 \min_{i,j}\nu_\tau\bigl([(PP_{\mathcal A}^{-1})_{p,a}]_{ij}\bigr)\ge\omega_p^\delta-\omega_a^\delta>-\infty
\]
for all sufficiently large $\tau$. Let $b_{\min}$ be the minimum of the finitely many differences $\omega_p^\delta-\omega_a^\delta$. Then $b_{\min}$ is independent of $\tau$ and is a lower bound for the valuations of all entries of $PP_{\mathcal A}^{-1}$ for all sufficiently large $\tau$.

By Lemma~\ref{lem:allowed-positions}\eqref{item:stabilizer-projection}, $\det\Inc_{I_w}(q)=1$. Thus, by~\eqref{eq:matrix-specialization} and~\eqref{eq:incidence-block-rows}, $\operatorname{sp}(\det P_{I_w})=\det\operatorname{sp}_*(P_{I_w})=\det(\Inc_{I_w}(q)\otimes\Id_r)=\det(\Inc_{I_w}(q))^r=1$. This calculation shows that ${f=\det P_{I_w}\in\mathbb I[q]}$ has nonzero specialization $\operatorname{sp}(f)=1$. Lemma~\ref{lem:coefficient-specialization}\eqref{item:coefficient-limit} therefore gives $\nu_\tau(\det P_{I_w})=\nu^\delta(1)=0$ for all sufficiently large $\tau$. For such $\tau$, multiplicativity of the determinant gives
\begin{equation}\label{eq:anchor-determinant-valuation}
 \nu_\tau\bigl(\det(P_{I_w}P_{\mathcal A}^{-1})\bigr)
 =\nu_\tau(\det P_{I_w}/\det P_{\mathcal A})
 =\nu_\tau(\det P_{I_w})-\nu_\tau(\det P_{\mathcal A})
 =-\nu_\tau(\det P_{\mathcal A}).
\end{equation}
Since right multiplication acts on each row separately, $P_{I_w}P_{\mathcal A}^{-1}=(PP_{\mathcal A}^{-1})_{I_w}$. Thus every entry of $P_{I_w}P_{\mathcal A}^{-1}$ has valuation at least $b_{\min}$ for all sufficiently large $\tau$. Since $P_{I_w}P_{\mathcal A}^{-1}$ is an $Mr\times Mr$ matrix, each term in its determinant expansion is a product of $Mr$ entries and therefore has valuation at least $Mr\,b_{\min}$. By the valuation inequality for sums and~\eqref{eq:anchor-determinant-valuation},
\begin{equation}\label{eq:anchor-determinant-upper-bound}
 \nu_\tau(\det P_{\mathcal A})
 =-\nu_\tau\bigl(\det(P_{I_w}P_{\mathcal A}^{-1})\bigr)
 \le -Mr\,b_{\min}.
\end{equation}
If $\operatorname{sp}_*(P_{\mathcal A})$ were singular, then $f=\det P_{\mathcal A}$ would have specialization $\operatorname{sp}(f)=\det\operatorname{sp}_*(P_{\mathcal A})=0$. Lemma~\ref{lem:coefficient-specialization}\eqref{item:coefficient-limit} would therefore give $\nu_\tau(\det P_{\mathcal A})\to+\infty$ as $\tau\to+\infty$, contradicting~\eqref{eq:anchor-determinant-upper-bound}. Hence $\operatorname{sp}_*(P_{\mathcal A})=\Inc_{\mathcal A}(q)\otimes\Id_r$ is invertible, as is $\Inc_{\mathcal A}(q)$.

Thus, if $\Inc_{\mathcal A}(q)$ is singular over $K_{\mathrm{sp}}(q)$, neither~\eqref{item:anchor-eventual} nor~\eqref{item:anchor-specialized} holds. We may therefore assume that it is invertible, in which case~\eqref{item:anchor-specialized} reduces to the equalities in~\eqref{eq:anchor-valuation} over $K_{\mathrm{sp}}$.
Up to this point, $\delta>0$ has been arbitrary. To express~\eqref{item:anchor-specialized} in terms of $\nu^\delta$, we now apply Corollary~\ref{cor:gauss-specialization} to the nonzero entries of $\hatInc(q)$, including in $\mathcal F$ all finite terms in the minima in~\eqref{eq:anchor-valuation} and all $\omega_p$. Let $\varepsilon>0$ be the bound given by the corollary and fix a transcendental $\delta\in(0,\varepsilon)$. Then $\varphi_\delta$ preserves the order of these values and sends each finite term $\nu\bigl(\hatInc(q)_{p,a}\bigr)+\omega_a$ to $\nu^\delta\bigl(\hatInc(q)_{p,a}\bigr)+\omega_a^\delta$. Zero entries have valuation $+\infty$ in both cases. Since $\varphi_\delta$ is injective by Lemma~\ref{lem:real-specialization}\eqref{item:real-injective}, condition~\eqref{item:anchor-specialized} is equivalent to
\begin{equation}\label{eq:anchor-real-min}
 \min_{a\in\mathcal A}\Bigl\{\nu^\delta\bigl(\hatInc(q)_{p,a}\bigr)+\omega_a^\delta\Bigr\}
 =\omega_p^\delta
 \qquad\text{for every lower triangular position }p.
\end{equation}

To compare the minima in~\eqref{eq:anchor-specialization-min} and~\eqref{eq:anchor-real-min}, we specialize $PP_{\mathcal A}^{-1}$. By Cramer's rule, each entry of $PP_{\mathcal A}^{-1}$ is a quotient of polynomials in $\mathbb I[q]$ with denominator $\det P_{\mathcal A}$, which has nonzero specialization. Thus every entry of $PP_{\mathcal A}^{-1}$ belongs to $\mathcal O_{\mathrm{sp}}$. Applying~\eqref{eq:matrix-specialization} to the identity $(PP_{\mathcal A}^{-1})P_{\mathcal A}=P$ gives $\operatorname{sp}_*(PP_{\mathcal A}^{-1})\operatorname{sp}_*(P_{\mathcal A})=\operatorname{sp}_*(P)$. Since $\operatorname{sp}_*(P_{\mathcal A})$ is invertible, we obtain
\begin{equation}\label{eq:specialized-anchor-product}
 \begin{aligned}
  \operatorname{sp}_*(PP_{\mathcal A}^{-1})
  &=\operatorname{sp}_*(P)\operatorname{sp}_*(P_{\mathcal A})^{-1}
   =(\Inc(q)\otimes\Id_r)(\Inc_{\mathcal A}(q)\otimes\Id_r)^{-1}\\
  &=(\Inc(q)\Inc_{\mathcal A}(q)^{-1})\otimes\Id_r
   =\hatInc(q)\otimes\Id_r,
 \end{aligned}
\end{equation}
where the second equality follows from~\eqref{eq:incidence-block-rows} with $I=\mathcal A$, and the last from the definition of $\hatInc(q)$.

Fix a lower triangular position $p$ and an anchor $a$. Comparing the $(p,a)$-blocks on both sides of~\eqref{eq:specialized-anchor-product} gives $\operatorname{sp}_*\bigl((PP_{\mathcal A}^{-1})_{p,a}\bigr)=\hatInc(q)_{p,a}\Id_r$. By Lemma~\ref{lem:coefficient-specialization}\eqref{item:coefficient-limit}, the valuations under $\nu_\tau$ of the diagonal entries of $(PP_{\mathcal A}^{-1})_{p,a}$ tend to $\nu^\delta\bigl(\hatInc(q)_{p,a}\bigr)$, while those of the off-diagonal entries tend to $+\infty$. Taking the minimum over the finitely many entries of this block gives
\[
 \lim_{\tau\to+\infty}\min_{i,j}\nu_\tau\bigl([(PP_{\mathcal A}^{-1})_{p,a}]_{ij}\bigr)
 =\nu^\delta\bigl(\hatInc(q)_{p,a}\bigr).
\]
Since $\mathcal A$ is finite and each $\omega_a^\delta$ is independent of $\tau$, we may pass the limit through the minimum in~\eqref{eq:anchor-specialization-min}. Applying the preceding identity for each anchor $a\in\mathcal A$ then gives
\begin{equation}\label{eq:anchor-specialized-min}
\begin{aligned}
 \lim_{\tau\to+\infty}d_p(\tau)
 &=\lim_{\tau\to+\infty}\min_{a\in\mathcal A}
 \Bigl\{\min_{i,j}\nu_\tau\bigl([(PP_{\mathcal A}^{-1})_{p,a}]_{ij}\bigr)+\omega_a^\delta\Bigr\}\\
 &=\min_{a\in\mathcal A}
 \Bigl\{\lim_{\tau\to+\infty}\min_{i,j}\nu_\tau\bigl([(PP_{\mathcal A}^{-1})_{p,a}]_{ij}\bigr)+\omega_a^\delta\Bigr\}\\
 &=\min_{a\in\mathcal A}
 \Bigl\{\nu^\delta\bigl(\hatInc(q)_{p,a}\bigr)+\omega_a^\delta\Bigr\}.
\end{aligned}
\end{equation}
By~\eqref{eq:anchor-specialized-min}, condition~\eqref{item:anchor-eventual} implies~\eqref{eq:anchor-real-min}. Conversely, if~\eqref{eq:anchor-real-min} holds, then~\eqref{eq:anchor-specialized-min} gives $\lim_{\tau\to+\infty}d_p(\tau)=\omega_p^\delta<+\infty$ for every lower triangular position $p$. It remains to show that $d_p(\tau)$ equals its limit for all sufficiently~large~$\tau$.

Recall from~\eqref{eq:anchor-specialization-min} that $d_p(\tau)$ is the minimum of the quantities $\nu_\tau(f)+\omega_a^\delta$ over all anchors $a$ and all entries $f$ of the block $(PP_{\mathcal A}^{-1})_{p,a}$. By Lemma~\ref{lem:coefficient-specialization}\eqref{item:coefficient-limit}, if $\operatorname{sp}(f)\ne0$, then $\nu_\tau(f)=\nu^\delta(\operatorname{sp}(f))$ for all sufficiently large $\tau$. If $\operatorname{sp}(f)=0$, then $\nu_\tau(f)\to+\infty$. Since there are only finitely many terms and the limit of $d_p(\tau)$ is finite, for all sufficiently large $\tau$ the minimum is taken among terms that are constant. Thus $d_p(\tau)=\omega_p^\delta$ for all sufficiently large $\tau$. Since there are only finitely many positions $p$, these equalities hold simultaneously for all sufficiently large $\tau$, proving~\eqref{item:anchor-eventual}.
\end{proof}

We first apply Lemma~\ref{lem:anchor-specialization} to the reduction map $\operatorname{sp}\colon\mathbb Z\to\F_l$ modulo a prime $l$. We use the $l$-adic valuation $\ord_l$ on $\Q$. For $c\in\Q^\times$, $\ord_l(c)$ is the unique integer $m$ such that $c=l^m a/b$ for integers $a,b$ neither of which is divisible by $l$. Thus for every nonzero integer $c$, $\ord_l(c)$ is positive if $l$ divides $c$ and zero otherwise.

\begin{lemma}\label{lem:prime}
For a fixed strictly Monge basis $\omega$ of $\Q^N$, the set of consistent labels in $\Lab(\mathbf w)$ is independent of the ground field.
\end{lemma}

\begin{proof}
Every field of characteristic zero contains a copy of $\Q$, and every field of positive characteristic $l$ contains a copy of $\F_l$. Since consistency is preserved under field extensions by Proposition~\ref{prop:graphbounds} and the definition following it, it suffices to show that, for every prime $l$, a label $L\in\Lab(\mathbf w)$ is consistent over $\Q$ if and only if it is consistent over $\F_l$.

Write $\mathcal A$ for the anchor set of $L$ and take $P=\Inc(q)$ over $\mathbb Z[q]$. If $\det P_{\mathcal A}$ is the zero polynomial over $\Q$, it also vanishes modulo $l$, so $L$ is inconsistent over both fields by the definition following Proposition~\ref{prop:graphbounds}. We may therefore assume that $P_{\mathcal A}$ is invertible over $\Q(q)$.

We first choose a single $\delta$ that will allow us to compare consistency over $\F_l$ and over $\Q$. Apply Lemma~\ref{lem:anchor-specialization} with $r=1$, $\mathbb I=\mathbb Z$, $K_{\mathrm{gen}}=\Q$, $K_{\mathrm{sp}}=\F_l$ and $\ord=\ord_l$, and let $\varepsilon_1>0$ be the bound given by the lemma. Let $\nu\colon\Q(q)^\times\to\Q^N$ be the Gauss valuation trivial on $\Q$ with $[\nu(q_i)]_i=Q_{\omega,L}$. Apply Corollary~\ref{cor:gauss-specialization} to the nonzero entries of $\hatInc(q)$, including in $\mathcal F$ all finite terms in the minima in~\eqref{eq:anchor-valuation}, all $\omega_p$ and the sums in the strict Monge inequalities~\eqref{eq:monge}. Let $\varepsilon_2>0$ be the bound given by Corollary~\ref{cor:gauss-specialization}.

Fix a transcendental $\delta\in(0,\min\{\varepsilon_1,\varepsilon_2\})$. Then $\omega^\delta$ is strictly Monge, and its entries are linearly independent over $\Q$ by Lemma~\ref{lem:real-specialization}\eqref{item:real-injective}. Write $\mathbf d(\tau)=(d_p(\tau))_p$ for the vector in~\eqref{eq:anchor-specialization-min}. Since $\delta<\varepsilon_1$, the equivalence of~\eqref{item:anchor-eventual} and~\eqref{item:anchor-specialized} in Lemma~\ref{lem:anchor-specialization} gives
\begin{equation}\label{eq:prime-criteria-finite}
 L\text{ is consistent over }\F_l
 \quad\Longleftrightarrow\quad
 \mathbf d(\tau)=\omega^\delta\text{ for all sufficiently large }\tau.
\end{equation}

We now characterize consistency over $\Q$. Recall that for each $\tau\ge0$, the Gauss valuation $\nu_\tau\colon\Q(q)^\times\to\R$ of Lemma~\ref{lem:anchor-specialization} is determined by $\nu_\tau(c)=\tau\ord_l(c)$ for $c\in\Q^\times$ and $[\nu_\tau(q_i)]_i=Q_{\omega^\delta,L}$. In particular, $\nu_0$ is precisely the valuation $\nu^\delta$ associated to $\nu$ in Corollary~\ref{cor:gauss-specialization}.

Since $\delta<\varepsilon_2$, Corollary~\ref{cor:gauss-specialization} shows that $\varphi_\delta$ preserves the order of the finite terms in the minima in~\eqref{eq:anchor-valuation} and sends each such term $\nu(\hatInc(q)_{p,a})+\omega_a$ to $\nu_0(\hatInc(q)_{p,a})+\omega_a^\delta$. Zero entries have valuation $+\infty$ in both cases. Since $r=1$ and $PP_{\mathcal A}^{-1}=\hatInc(q)$, the resulting minima are precisely the $d_p(0)$ of~\eqref{eq:anchor-specialization-min}. Thus, by~\eqref{eq:anchor-valuation} and the injectivity of $\varphi_\delta$,
\begin{equation}\label{eq:prime-criteria-rational}
 L\text{ is consistent over }\Q
 \quad\Longleftrightarrow\quad
 \mathbf d(0)=\omega^\delta.
\end{equation}

To show that the right-hand sides of~\eqref{eq:prime-criteria-finite} and~\eqref{eq:prime-criteria-rational} are equivalent, we wish to apply Lemma~\ref{lem:constant-output}. We must therefore realize the functions $d_p(\tau)$ as the valuations of the entries of a single solution of the incidence equation~\eqref{eq:chart}.

Let $t=(t_a)_{a\in\mathcal A}$ be the coordinate functions on the affine space of anchor entries over $\Q(q)$, with function field $\Q(q,t)$. Since $\Inc_{\mathcal A}(q)$ is invertible, Lemma~\ref{lem:allowed-positions}\eqref{item:incidence-matrix-change} gives a unique $g\in\mathfrak b^-(\Q(q,t))$ in the image of the incidence map $\iota_{L_F,L_G}$ with $g_a=t_a$ for every $a\in\mathcal A$. Extend each $\nu_\tau$ to the Gauss valuation $\nu_\tau\colon\Q(q,t)^\times\to\R$ with $\nu_\tau(t_a)=\omega_a^\delta$ for every $a\in\mathcal A$. Thus
\begin{equation}\label{eq:prime-valuation-path}
 \nu_\tau(g_p)
 =\nu_\tau\Bigl(\sum_{a\in\mathcal A}\hatInc(q)_{p,a}t_a\Bigr)
 =\min_{a\in\mathcal A}\bigl\{\nu_\tau(\hatInc(q)_{p,a})+\omega_a^\delta\bigr\}
 =d_p(\tau),
\end{equation}
where the first equality follows from~\eqref{eq:incidence-matrix-change} with $I=\mathcal A$, the second from the definition of the Gauss valuation~\eqref{eq:gauss-valuation}, since the $t_a$ are distinct indeterminates over $\Q(q)$, and the third from~\eqref{eq:anchor-specialization-min}.

Suppose that $L$ is consistent over either field. By~\eqref{eq:prime-criteria-finite} or~\eqref{eq:prime-criteria-rational}, we have $\mathbf d(\tau_0)=\omega^\delta$ for some $\tau_0\ge0$. In particular, every lower triangular entry of $g$ is nonzero by~\eqref{eq:prime-valuation-path}. By Lemma~\ref{lem:coefficient-specialization}\eqref{item:coefficient-affine} applied to the rational functions $g_p$ in the indeterminates $q,t$, each $d_p$ is continuous and piecewise affine with finitely many pieces. Since $[\nu_\tau(q_i)]_i=Q_{\omega^\delta,L}$ and $\nu_\tau(g_a)=\omega_a^\delta$ for every anchor $a$, Lemma~\ref{lem:constant-output} with $D=\Q(q,t)$ and $I=[0,\infty)$ gives $\mathbf d(\tau)=\omega^\delta$ for every $\tau\ge0$. Thus $L$ is consistent over both fields by~\eqref{eq:prime-criteria-finite} and~\eqref{eq:prime-criteria-rational}.
\end{proof}

\begin{remark}\label{rem:basis-dependence}
Even the number of consistent labels can depend on the choice of strictly Monge basis. For $\mathbf w=(2154376,1432765;4571263)$, the basis in~\eqref{eq:weights} gives three consistent labels, each of weight one. Another strictly Monge basis gives two, of weights one and two. We work out both cases in Appendix~\ref{app:rank-seven}.
\end{remark}

\subsection{Generic matrices and division algebras}\label{subsec:generic-matrices}

In the proof of Lemma~\ref{lem:prime}, we applied Lemma~\ref{lem:constant-output} by realizing the functions $d_p(\tau)$ as the valuations of the entries of a single solution of the incidence equation~\eqref{eq:chart}. In Section~\ref{subsec:matrix-multipliers} we will apply the incidence construction of Section~\ref{subsec:incidence-map} over a matrix algebra. Each entry of the resulting solution will itself be an $h\times h$ matrix, and the analogue of~\eqref{eq:prime-valuation-path} will express $d_p(\tau)$ as the minimum of the valuations of the entries of this matrix.

For $h>1$, however, a matrix algebra is not a division ring, and taking the minimum of the valuations of the entries does not define a valuation on it. To apply Lemma~\ref{lem:constant-output}, we therefore show how to realize a finite collection of generic matrices in a single division algebra equipped with a valuation that agrees with this minimum on the matrices of interest.

In Section~\ref{sec:solve} we will also use Proposition~\ref{prop:generic-realization}\eqref{item:realization-extension}, which shows that this algebra remains a division algebra after any finite extension of the ground field.

Let $K$ be a field and $h$ a positive integer. Let $\mathbf c=(c_1,\ldots,c_h)$, where $c_1,\ldots,c_h,s$ are algebraically independent indeterminates over $K$. Let $\sigma$ be the $K$-automorphism of $K(\mathbf c,s)$ that cyclically permutes $c_1,\ldots,c_h$ in that order and fixes $s$. Write $F=K(\mathbf c,s)^\sigma$ for its fixed field. For each $f\in K(\mathbf c,s)$, define
\[
    \diag_\sigma(f)=\diag\bigl(f,\sigma(f),\ldots,\sigma^{h-1}(f)\bigr).
\]
Let $J_s\in\Mat_h(K(\mathbf c,s))$ act on the standard basis $e_1,\ldots,e_h$ of $K(\mathbf c,s)^h$ by
\[
    J_s e_i=e_{i+1}\quad\text{for }1\leq i<h,
    \qquad J_s e_h=s e_1,
\]
and consider the $F$-subspace
\[
    \mathcal D=
    \left\{
        \sum_{j=0}^{h-1}\diag_\sigma(f_j)J_s^j
        \mid f_j\in K(\mathbf c,s)
    \right\}
    \subseteq \Mat_h(K(\mathbf c,s)).
\]

\begin{lemma}\label{lem:cyclic-division}
The algebra $\mathcal D$ is a central division algebra of degree $h$ over $F$. Moreover, the matrices
\[
    \mathcal B=\bigl\{\diag_\sigma(c_1^i)J_s^j:0\leq i,j<h\bigr\}
\]
form both an $F$-basis of $\mathcal D$ and a $K(\mathbf c,s)$-basis of $\Mat_h(K(\mathbf c,s))$. In particular, the natural map
\[
    \mathcal D\otimes_F K(\mathbf c,s)\longrightarrow\Mat_h(K(\mathbf c,s)),
    \qquad A\otimes d\longmapsto dA,
\]
is an isomorphism of $K(\mathbf c,s)$-algebras.
\end{lemma}

\begin{proof}
By Artin's fixed field theorem~\cite[Chapter~VI, \S1, Theorem~1.8]{Lan02}, $K(\mathbf c)$ is a cyclic extension of degree $h$ of its fixed field under $\sigma$. Since $s$ is transcendental over $K(\mathbf c)$, we have $F=K(\mathbf c)^\sigma(s)$. We apply the general construction in~\cite[\S14, example preceding~(14.15)]{Lam01} to the cyclic extension $K(\mathbf c)^\sigma\subseteq K(\mathbf c)$, with generator $\sigma^{-1}$ and indeterminate $s$. It follows that the cyclic $F$-algebra obtained by adjoining to $K(\mathbf c,s)$ an element $J$ subject to the relations
\[
    J^h=s,\qquad Jf=\sigma^{-1}(f)J
    \quad\text{for every }f\in K(\mathbf c,s)
\]
is a central division algebra of degree $h$. See also~\cite[Example~2.7]{Wad02} for a valuation-theoretic proof.

The map $f\mapsto\diag_\sigma(f)$ is an $F$-algebra embedding of $K(\mathbf c,s)$ into $\Mat_h(K(\mathbf c,s))$. By construction, $J_s^h=s\Id_h$, and conjugation by $J_s$ cyclically permutes the diagonal entries, giving
\[
    J_s\diag_\sigma(f)J_s^{-1}=\diag_\sigma(\sigma^{-1}(f)).
\]
Thus the assignments $f\mapsto\diag_\sigma(f)$ and $J\mapsto J_s$ define a unital homomorphism from this division algebra onto $\mathcal D$. Since its domain is a division algebra, this homomorphism is injective.

It remains to prove the assertions about $\mathcal B$. The diagonal entries of the matrices $\diag_\sigma(c_1^i)$, for $0\leq i<h$, form the columns of the Vandermonde matrix associated with $c_1,\ldots,c_h$. Since these indeterminates are distinct, these matrices form a basis of the diagonal matrices over $K(\mathbf c,s)$.

For each $0\leq j<h$, right multiplication by $J_s^j$ takes the space of diagonal matrices isomorphically onto the space of matrices supported on the nonzero positions of $J_s^j$. Since the supports of $\Id_h,J_s,\ldots,J_s^{h-1}$ partition the $h^2$ matrix positions, $\mathcal B$ is a $K(\mathbf c,s)$-basis of $\Mat_h(K(\mathbf c,s))$.

In particular, the elements of $\mathcal B$ are linearly independent over $F$. Since $\dim_F\mathcal D=h^2$, they also form an $F$-basis of $\mathcal D$. The asserted isomorphism follows.
\end{proof}

To realize several generic matrices in the same division algebra, we first show that we can adjoin independent central coordinates without changing the degree.

\begin{lemma}\label{lem:transcendental-extension}
Let $\mathcal D$ be a central division algebra of degree $h$ over $F$ with splitting field $F_{\mathrm{spl}}$, and let $T$ be a finite set of algebraically independent indeterminates over $F_{\mathrm{spl}}$, central over $\mathcal D$. Then
\[
    \mathcal D_T=\mathcal D\otimes_F F(T)
\]
is a central division algebra of degree $h$ over $F(T)$ with splitting field $F_{\mathrm{spl}}(T)$. Moreover, $\mathcal D_T$ is the division ring of fractions of $\mathcal D[T]$, and every element has the form $P/f$ with $P\in\mathcal D[T]$ and $0\ne f\in F[T]$.
\end{lemma}

\begin{proof}
Fix a monomial order on $T$. The leading coefficient of a product of two nonzero polynomials in $\mathcal D[T]$ is the product of their leading coefficients, which is nonzero. Localizing at the nonzero elements of $F[T]$ therefore gives an algebra
\[
    \mathcal D_T=\{P/f:P\in\mathcal D[T],\ 0\ne f\in F[T]\}
\]
without zero divisors. Since $\dim_{F(T)}\mathcal D_T=\dim_F\mathcal D=h^2$, left multiplication by any nonzero element is injective and hence surjective. Thus $\mathcal D_T$ is a division algebra. As every element is already a fraction of polynomials, it is the division ring of fractions of $\mathcal D[T]$.

If $P/f$ is central, then $P$ commutes with every element of $\mathcal D$. Comparing coefficients shows that every coefficient of $P$ lies in $\operatorname{Cent}(\mathcal D)=F$. Hence the center is exactly $F(T)$, and the degree is $h$. Finally, extending the splitting isomorphism gives
\[
    \mathcal D_T\otimes_{F(T)}F_{\mathrm{spl}}(T)
    \cong (\mathcal D\otimes_F F_{\mathrm{spl}})\otimes_{F_{\mathrm{spl}}} F_{\mathrm{spl}}(T)
    \cong \Mat_h(F_{\mathrm{spl}}(T)). \qedhere
\]
\end{proof}

Let $\mathcal D$ be a central division algebra of degree $h$ over $F$, and let $F_{\mathrm{spl}}$ be a splitting field of $\mathcal D$. Fix a splitting isomorphism $\mathcal D\otimes_F F_{\mathrm{spl}}\cong\Mat_h(F_{\mathrm{spl}})$. Let $z=(z_1,\ldots,z_m)$ be a tuple of commuting indeterminates algebraically independent over $F_{\mathrm{spl}}$ and central over $\mathcal D$. Write $\mathcal D(z)$ for the division ring of fractions of $\mathcal D[z]$. Let $\Gamma$ be a totally ordered abelian group and fix $\gamma=(\gamma_1,\ldots,\gamma_m)\in\Gamma^m$. By Lemma~\ref{lem:gauss-valuation}\eqref{item:gauss-fractions}, we have Gauss valuations
\[
 \mu\colon\mathcal D(z)^\times\longrightarrow\Gamma,
 \qquad
 \nu\colon F_{\mathrm{spl}}(z)^\times\longrightarrow\Gamma,
\]
trivial on $\mathcal D$ and $F_{\mathrm{spl}}$, respectively, and determined by $\mu(z_i)=\nu(z_i)=\gamma_i$ for $1\leq i\leq m$.

For $A\in\mathcal D(z)$, write $(A_{ij})$ for its image under the embedding
\[
    \mathcal D(z)\hookrightarrow\Mat_h(F_{\mathrm{spl}}(z))
\]
obtained by extending the fixed splitting isomorphism as in Lemma~\ref{lem:transcendental-extension}.

\begin{proposition}\label{prop:generic}
For every nonzero $A\in\mathcal D(z)$, the following
hold.
\begin{enumerate}[label=\textup{(\roman*)},ref=\roman*]
    \item\label{item:generic-min}
    The valuation of $A$ is the minimum valuation of
    its matrix entries,
    \[
        \mu(A)=\min_{1\leq i,j\leq h}\nu(A_{ij}).
    \]

    \item\label{item:generic-det}
    The valuation of its determinant satisfies
    \[
        \nu(\det(A_{ij}))=h\mu(A).
    \]
\end{enumerate}
\end{proposition}

\begin{proof}
By Lemma~\ref{lem:transcendental-extension}, write $A=P/f$, where $P\in\mathcal D[z]$ and $0\ne f\in F[z]$. Since every monomial appearing in an entry $P_{ij}$ also appears in $P$, and the valuations on $\mathcal D$ and $F_{\mathrm{spl}}$ are trivial, \eqref{eq:gauss-valuation} gives $\nu(P_{ij})\geq\mu(P)$. Both valuations restrict to the same Gauss valuation on $F(z)$, so $\nu(f)=\mu(f)$. Since $f$ is central, $A_{ij}=P_{ij}/f$ and hence
\[
 \nu(A_{ij})=\nu(P_{ij})-\nu(f)\geq\mu(P)-\mu(f)=\mu(A).
\]

Every product in the determinant expansion contains $h$ matrix entries. Consequently,
\begin{equation}\label{eq:generic-det-bound}
    \nu(\det(A_{ij}))
    \geq h\min_{1\leq i,j\leq h}\nu(A_{ij})
    \geq h\mu(A).
\end{equation}

Since the embedding takes $A^{-1}$ to $(A_{ij})^{-1}$, applying~\eqref{eq:generic-det-bound} to $A^{-1}$ gives
\[
    -\nu(\det(A_{ij}))
    =\nu(\det((A_{ij})^{-1}))
    \geq h\mu(A^{-1})
    =-h\mu(A).
\]
Thus both inequalities in~\eqref{eq:generic-det-bound} are equalities, proving~\eqref{item:generic-min} and~\eqref{item:generic-det}.
\end{proof}

We now combine these results to realize a given collection of generic matrices in a single division algebra. Crucially, we can choose this algebra independently of the valuation, allowing us to vary the valuation while keeping the solution of the incidence equation fixed, as required by Lemma~\ref{lem:constant-output}.

\begin{proposition}\label{prop:generic-realization}
Let $K$ be a field and $h$ a positive integer. Let $Z=(Z_1,\ldots,Z_r)$ be a tuple of $h\times h$ matrices and $q=(q_1,\ldots,q_m)$ a possibly empty tuple of scalars, with the entries of the $Z_i$ and the coordinates of $q$ jointly algebraically independent over $K$.

There exist a field extension $K(q,Z)\subseteq\Omega$ and a division algebra $D\subseteq\Mat_h(\Omega)$ of dimension $h^2$ over its center satisfying the following properties.
\begin{enumerate}[label=\textup{(\roman*)},ref=\roman*]
    \item\label{item:realization-matrices}
    $D$ contains $K(q)\Id_h$ and the matrices $Z_1,\ldots,Z_r$. Moreover, $\Omega$ is a splitting field of $D$.

    \item\label{item:realization-valuation}
    Let $\nu\colon K(q,Z)^\times\to\R$ be a Gauss valuation trivial on $K$ such that, for each $i$, all entries of $Z_i$ have the same valuation. Then there exists a valuation $\mu\colon D^\times\to\R$ such that
    \[
        \mu(A)=\min_{1\leq i,j\leq h}\nu(A_{ij})
    \]
    for every nonzero $A\in D$ whose entries belong to $K(q,Z)$.

    \item\label{item:realization-extension}
    For every finite field extension $K\subseteq K_1$, the algebra $D\otimes_K K_1$ is a division algebra of dimension $h^2$ over its center.
\end{enumerate}
\end{proposition}

\begin{proof}
Choose $\mathbf c=(c_1,\ldots,c_h)$ and $s$ algebraically independent over $K(q,Z)$, and put $\Omega=K(\mathbf c,s,q,Z)$. Let $\mathcal D$ be the cyclic division algebra of Lemma~\ref{lem:cyclic-division}, with center $F=K(\mathbf c,s)^\sigma$. By that lemma, the matrices $B_1,\ldots,B_{h^2}$ of $\mathcal B$ form both an $F$-basis of $\mathcal D$ and a $K(\mathbf c,s)$-basis of $\Mat_h(K(\mathbf c,s))$. After extending scalars to $\Omega$, we may therefore write uniquely
\begin{equation}\label{eq:generic-matrix-coordinates}
    Z_i=\sum_{k=1}^{h^2}z_{i,k}B_k
    \qquad\text{for }1\leq i\leq r.
\end{equation}
Write $z$ for the tuple of all $z_{i,k}$. Passing from the entries of the $Z_i$ to their coordinates in this basis is an invertible linear change of coordinates over $K(\mathbf c,s)$. Since this change leaves $q$ fixed, the elements of $q,z$ are jointly algebraically independent over $K(\mathbf c,s)$, and
\[
    \Omega=K(\mathbf c,s,q,Z)=K(\mathbf c,s,q,z).
\]

By Lemma~\ref{lem:transcendental-extension}, $\mathcal D(q,z)$ is a division algebra of dimension $h^2$ over its center $F(q,z)$, with splitting field $\Omega$. The inclusion $\mathcal D\hookrightarrow\Mat_h(K(\mathbf c,s))$ extends to an embedding
\[
    \mathcal D(q,z)\hookrightarrow\Mat_h(\Omega).
\]
Let $D$ be its image. The embedding sends each $f\in K(q)$ to $f\Id_h$, and~\eqref{eq:generic-matrix-coordinates} shows that $Z_1,\ldots,Z_r$ belong to $D$. This proves~\eqref{item:realization-matrices}.

For~\eqref{item:realization-valuation}, equip $D$ and $\Omega$ with the Gauss valuations
\[
    \mu\colon D^\times\to\R,\qquad
    \widetilde\nu\colon\Omega^\times\to\R
\]
of Lemma~\ref{lem:gauss-valuation}\eqref{item:gauss-fractions}, trivial on $\mathcal D$ and $K(\mathbf c,s)$, respectively. For both valuations, assign to each $q_j$ the value $\nu(q_j)$ and to each $z_{i,k}$ the common valuation of the entries of $Z_i$.

We claim that the restriction of $\widetilde\nu$ to $K(q,Z)$ coincides with $\nu$. Indeed, by~\eqref{eq:generic-matrix-coordinates}, each entry of $Z_i$ is a linear combination over $K(\mathbf c,s)$ of the $z_{i,k}$, all of which have the same valuation. Thus each monomial in $q,Z$ expands into a sum of monomials in $q,z$ of the same valuation. Consequently, the change of coordinates cannot decrease the Gauss valuation of a polynomial. The same argument applies to the inverse change of coordinates, so the Gauss valuation is preserved. This proves the claim for polynomials and hence for rational functions.

For every nonzero $A\in D$ whose entries belong to $K(q,Z)$, we therefore have
\[
    \mu(A)=\min_{i,j}\widetilde\nu(A_{ij})=\min_{i,j}\nu(A_{ij}),
\]
where the first equality follows from Proposition~\ref{prop:generic}\eqref{item:generic-min} and the second from the claim.

For~\eqref{item:realization-extension}, extend $\sigma$ to $K_1(\mathbf c,s)$ by fixing $K_1$ pointwise. Since $K(\mathbf c,s)$ is purely transcendental over $K$, a $K$-basis $e_1,\ldots,e_d$ of $K_1$ is also a $K(\mathbf c,s)$-basis of $K_1(\mathbf c,s)$. Thus for $f=\sum_{i=1}^d e_if_i$ with $f_i\in K(\mathbf c,s)$,
\[
    \sigma(f)=f
    \quad\Longleftrightarrow\quad
    \sigma(f_i)=f_i\quad\text{for all }i.
\]
It follows that $K_1(\mathbf c,s)^\sigma=K_1F$. The $e_i$ remain linearly independent over $\Omega$, so multiplication identifies $F(q,z)\otimes_K K_1$ with $K_1F(q,z)$. Hence
\[
    D\otimes_K K_1\cong D\otimes_{F(q,z)}K_1F(q,z).
\]
By Lemma~\ref{lem:cyclic-division} applied over $K_1$, the same matrices $B_1,\ldots,B_{h^2}$ form a basis of the cyclic division algebra over $K_1F$. Thus the right-hand side is precisely the algebra obtained by carrying out our construction over $K_1$, which is a division algebra of dimension $h^2$ over its center $K_1F(q,z)$ by Lemma~\ref{lem:transcendental-extension}.
\end{proof}

\subsection{The incidence map with matrix parameters}\label{subsec:matrix-multipliers}

Let $K$ be a field and $h$ a positive integer. We specialize the incidence construction of Section~\ref{subsec:incidence-map} to $\mathfrak A=\Mat_h(K)$.

Fix $q=(x,y)\in(K^\times)^{\ell(w)}$ and two lists of elements of $\mathfrak A$,
\[
 \X=(\X_1,\ldots,\X_{\ell(v)}),\qquad
 \Y=(\Y_1,\ldots,\Y_{\ell(u)}).
\]
Define lower unitriangular matrices $L_F^{\#},L_G^{\#}\in\Mat_n(\mathfrak A)$ by the same ordered products as $L_F,L_G$ in Section~\ref{subsec:incidence}, replacing the Deodhar parameters in their respective factors according to
\begin{equation}\label{eq:matrix-parameters}
 x_i\longmapsto x_i\X_i,\qquad
 y_j\longmapsto y_j\Y_j^{\mathsf T}.
\end{equation}
Thus, for instance, the factor $\Id_n+x_iE_{ab}$ in $L_F$ becomes the identity matrix over $\mathfrak A$ with its $(a,b)$ entry replaced by $x_i\X_i$.

Take the ordered basis $\mathcal B$ of $\mathfrak A$ consisting of the matrix units $E_{ij}$ in lexicographic order. Thus $r=h^2$, and $\operatorname{coord}_{\mathcal B}$ is the map
\[
 \operatorname{vec}\colon\Mat_h(K)\longrightarrow K^{h^2}
\]
obtained by listing the entries of a matrix row by row in a single column.

Write $\Mk$ for the incidence matrix of Definition~\ref{def:incidence-matrix} associated to $L_F^{\#}$ and $L_G^{\#}$ in the basis $\mathcal B$. It is an $N\times M$ array of $h^2\times h^2$ blocks.

By Lemma~\ref{lem:allowed-positions}\eqref{item:inc-isomorphism}, for each lower triangular position $(i,j)$ and each $(a,b)\in I_w$, the block $\Mk_{(i,j),(a,b)}$ represents the linear map
\[
 \Mat_h(K)\longrightarrow\Mat_h(K),\qquad
 S_{ab}\longmapsto(L_F^{\#})_{ia}S_{ab}[(L_G^{\#})^{-1}]_{bj}.
\]
Since $\operatorname{vec}(AS_{ab}B)=(A\otimes B^{\mathsf T})\operatorname{vec}(S_{ab})$ for any $A,B\in\Mat_h(K)$, we obtain
\begin{equation}\label{eq:operator-incidence-block}
 \Mk_{(i,j),(a,b)}
 =(L_F^{\#})_{ia}\otimes\bigl([(L_G^{\#})^{-1}]_{bj}\bigr)^{\mathsf T}.
\end{equation}
Setting all $\X_i,\Y_j$ equal to $\Id_h$ recovers $L_F$ and $L_G$ under the scalar embedding $K\hookrightarrow\mathfrak A$, $c\mapsto c\Id_h$. The block in~\eqref{eq:operator-incidence-block} then becomes
\[
 \bigl((L_F)_{ia}\Id_h\bigr)\otimes\bigl((L_G^{-1})_{bj}\Id_h\bigr)
 =(L_F)_{ia}(L_G^{-1})_{bj}\Id_{h^2}
 =\Inc(q)_{(i,j),(a,b)}\Id_{h^2},
\]
by~\eqref{eq:scalar-incidence-entry}. Thus $\Mk$ specializes to $\Inc(q)\otimes\Id_{h^2}$, as required in Lemma~\ref{lem:anchor-specialization} with $r=h^2$.

Fix a label $L$ with anchor set $\mathcal A$. The submatrix $\Mk_{\mathcal A}$ consisting of the block rows indexed by $\mathcal A$ is a square matrix of size $Mh^2$, which we call the \emph{operator anchor matrix}.

When $\Mk_{\mathcal A}$ is invertible, Lemma~\ref{lem:allowed-positions}\eqref{item:incidence-matrix-change} expresses each entry of a solution $g=L_F^{\#}S(L_G^{\#})^{-1}$ of the incidence equation in terms of its anchor entries. Explicitly, taking the block row indexed by $p$ in~\eqref{eq:incidence-matrix-change} with $I=\mathcal A$ gives
\begin{equation}\label{eq:generic-anchors}
 \operatorname{vec}(g_p)
 =\sum_{a\in\mathcal A}\bigl(\Mk(\Mk_{\mathcal A})^{-1}\bigr)_{p,a}
 \operatorname{vec}(g_a).
\end{equation}

We now apply this construction over $K(\X,\Y)(q)$, where the coordinates of $q$ and the entries of the matrices in $\X,\Y$ are jointly algebraically independent over $K$. Consider the specialization $\operatorname{sp}\colon K[\X,\Y]\to K$ obtained by setting all $\X_i,\Y_j$ equal to $\Id_h$. In the notation of Section~\ref{subsec:real-values}, the preceding calculation gives $\operatorname{sp}_*(\Mk)=\Inc(q)\otimes\Id_{h^2}$.

Let
\[
 \nu\colon K(\X,\Y)(q)^\times\longrightarrow\Q^N,
 \qquad [\nu(q_i)]_i=Q_{\omega,L},
\]
be the Gauss valuation trivial on $K(\X,\Y)$. The following analogue of Proposition~\ref{prop:graphbounds} holds for every $h\geq1$.

\begin{proposition}\label{prop:transfer}
Let $\mathbf w=(u,v;w)$ be a balanced triple with $u\le w$ and $v\le w$ in Bruhat order. Let $\omega=(\omega_p)_p$ be a basis of $\Q^N$ satisfying the strict Monge inequalities~\eqref{eq:monge}. Let $K$ be a field, let $h$ be a positive integer and let $L\in\Lab(\mathbf w)$ have anchor set $\mathcal A$. Put $P=\Mk$. Then $L$ is consistent over $K$ if and only if $P_{\mathcal A}$ is invertible over $K(\X,\Y)(q)$ and
\begin{equation}\label{eq:operator-criterion}
 \min_{a\in\mathcal A}\Bigl\{
 \min_{1\le i,j\le h^2}\nu\bigl([(PP_{\mathcal A}^{-1})_{p,a}]_{ij}\bigr)
 +\omega_a\Bigr\}=\omega_p
 \qquad\text{for every lower triangular position }p.
\end{equation}
\end{proposition}

\begin{proof}
Suppose that $P_{\mathcal A}$ is singular. By~\eqref{eq:incidence-block-rows},
\[
 \operatorname{sp}_*(P_{\mathcal A})
 =\bigl(\Inc(q)\otimes\Id_{h^2}\bigr)_{\mathcal A}
 =\Inc_{\mathcal A}(q)\otimes\Id_{h^2}.
\]
Since specialization commutes with determinants by~\eqref{eq:matrix-specialization},
\[
 0=\operatorname{sp}(\det P_{\mathcal A})
 =\det\bigl(\Inc_{\mathcal A}(q)\otimes\Id_{h^2}\bigr)
 =\det(\Inc_{\mathcal A}(q))^{h^2}.
\]
Thus $\Inc_{\mathcal A}(q)$ is singular and $L$ is inconsistent over $K$ by the definition following Proposition~\ref{prop:graphbounds}. We may therefore assume that $P_{\mathcal A}$ is invertible.

To apply Lemma~\ref{lem:anchor-specialization}, we need an analogue of the $l$-adic valuation used in the proof of Lemma~\ref{lem:prime}. For our specialization, we use the order of vanishing at the point where all $\X_i,\Y_j$ equal $\Id_h$. Put
\[
 H_i=\X_i-\Id_h\quad\text{for }1\le i\le\ell(v),\qquad
 H_{\ell(v)+j}=\Y_j^{\mathsf T}-\Id_h\quad\text{for }1\le j\le\ell(u).
\]
Write $H=(H_1,\ldots,H_{\ell(v)+\ell(u)})$. Then $K[\X,\Y]=K[H]$, the polynomial ring in the entries of the $H_i$, and our specialization is evaluation at $H=0$. For $0\ne f\in K[H]$, write $f=f_0+\cdots+f_d$ with $f_j$ homogeneous of degree $j$ and set $\ord_0(f)=\min\{j\mid f_j\ne0\}$. The lowest-degree nonzero homogeneous parts multiply, so $\ord_0$ extends to a valuation $\ord_0\colon K(H)^\times\to\R$ by $\ord_0(f/g)=\ord_0(f)-\ord_0(g)$. Since $\operatorname{sp}(f)=f(0)=f_0$, we have $\ord_0(f)=0$ if $\operatorname{sp}(f)\ne0$ and $\ord_0(f)>0$ if $\operatorname{sp}(f)=0$.

We wish to express both the consistency of $L$ over $K$ and the equalities in~\eqref{eq:operator-criterion} in terms of the functions $d_p$ defined in~\eqref{eq:anchor-specialization-min}, using a single choice of $\delta$. Apply Lemma~\ref{lem:anchor-specialization} with $P=\Mk$, $r=h^2$, $\mathbb I=K[H]$, $K_{\mathrm{gen}}=K(H)$, $K_{\mathrm{sp}}=K$ and $\ord=\ord_0$, and let $\varepsilon_1>0$ be the bound given by the lemma. Since $K(H)=K(\X,\Y)$, the valuation in~\eqref{eq:operator-criterion} is the Gauss valuation $\nu\colon K(H)(q)^\times\to\Q^N$ trivial on $K(H)$ with $[\nu(q_i)]_i=Q_{\omega,L}$. Apply Corollary~\ref{cor:gauss-specialization} to the nonzero entries of $PP_{\mathcal A}^{-1}$, including in $\mathcal F$ all finite values $\nu([(PP_{\mathcal A}^{-1})_{p,a}]_{ij})+\omega_a$ appearing in~\eqref{eq:operator-criterion}, all $\omega_p$ and the sums in the strict Monge inequalities~\eqref{eq:monge}. Let $\varepsilon_2>0$ be the bound given by Corollary~\ref{cor:gauss-specialization}.

Fix a transcendental $\delta\in(0,\min\{\varepsilon_1,\varepsilon_2\})$. Then $\omega^\delta$ is strictly Monge, and its entries are linearly independent over $\Q$ by Lemma~\ref{lem:real-specialization}\eqref{item:real-injective}. Write $\mathbf d(\tau)=(d_p(\tau))_p$ for the vector in~\eqref{eq:anchor-specialization-min}. Since $\delta<\varepsilon_1$, the equivalence of~\eqref{item:anchor-eventual} and~\eqref{item:anchor-specialized} in Lemma~\ref{lem:anchor-specialization} gives
\begin{equation}\label{eq:operator-ordinary}
 L\text{ is consistent over }K
 \quad\Longleftrightarrow\quad
 \mathbf d(\tau)=\omega^\delta\text{ for all sufficiently large }\tau.
\end{equation}

We now express~\eqref{eq:operator-criterion} in terms of $\mathbf d(0)$. Recall that for each $\tau\ge0$, the Gauss valuation $\nu_\tau\colon K(H)(q)^\times\to\R$ of Lemma~\ref{lem:anchor-specialization} restricts to $\tau\ord_0$ on $K(H)^\times$ and satisfies $[\nu_\tau(q_i)]_i=Q_{\omega^\delta,L}$. In particular, $\nu_0$ is precisely the valuation $\nu^\delta$ associated to $\nu$ in Corollary~\ref{cor:gauss-specialization}.

Since $\delta<\varepsilon_2$, Corollary~\ref{cor:gauss-specialization} shows that $\varphi_\delta$ preserves the order of the finite terms in the minima in~\eqref{eq:operator-criterion} and sends each such term to the corresponding term in~\eqref{eq:anchor-specialization-min} at $\tau=0$. Zero entries have valuation $+\infty$ in both cases. Thus, by the injectivity of $\varphi_\delta$,
\begin{equation}\label{eq:operator-generic}
 \text{The equalities in~\eqref{eq:operator-criterion} hold}
 \quad\Longleftrightarrow\quad
 \mathbf d(0)=\omega^\delta.
\end{equation}

To show that the right-hand sides of~\eqref{eq:operator-ordinary} and~\eqref{eq:operator-generic} are equivalent, we wish to apply Lemma~\ref{lem:constant-output}. As in the proof of Lemma~\ref{lem:prime}, we must therefore realize the functions $d_p(\tau)$ as the valuations of the entries of a single solution of the incidence equation~\eqref{eq:chart}.

Let $T=(T_a)_{a\in\mathcal A}$ be the coordinate matrices on the affine space of $M$ anchor matrices of size $h\times h$ over $K(H)(q)$, with function field $K(H)(q,T)$. Apply Proposition~\ref{prop:generic-realization} with $q$ as above and $Z$ consisting of the matrices $H_i$ and $T_a$ for $a\in\mathcal A$. By~\eqref{item:realization-matrices}, we obtain a field extension $K(H)(q,T)\subseteq\Omega$ and a division algebra $D\subseteq\Mat_h(\Omega)$ containing $K(q)\Id_h$ and all the matrices $H_i,T_a$.

We consider the incidence equation~\eqref{eq:chart} over $D$, replacing each Deodhar parameter $q_i$ by $q_i(1+H_i)$. Since
\[
 x_i(1+H_i)=x_i\X_i,\qquad
 y_j(1+H_{\ell(v)+j})=y_j\Y_j^{\mathsf T},
\]
the resulting lower unitriangular matrices over $D$ are precisely $L_F^{\#}$ and $L_G^{\#}$.

The map $\Inc^D_{\mathcal A}\colon D^M\to D^M$ of Section~\ref{subsec:incidence-map} is the restriction of the corresponding map over $\Mat_h(\Omega)$. The latter has coordinate matrix $P_{\mathcal A}$, which is invertible over $\Omega$. Thus $\Inc^D_{\mathcal A}$ is injective. Since it is linear over the center of $D$ and $D^M$ is finite-dimensional over this center, it is also surjective.

By Lemma~\ref{lem:incidence-coordinates}\eqref{item:incidence-change}, there is therefore a unique solution $g\in\mathfrak b^-(D)$ of~\eqref{eq:chart} with $g_a=T_a$ for every anchor $a$. Under the inclusion $D\hookrightarrow\Mat_h(\Omega)$, this is also the unique solution over $\Mat_h(\Omega)$ with these anchor entries, since $P_{\mathcal A}$ is invertible.

We may thus apply~\eqref{eq:generic-anchors} to $g$. Indexing the rows and columns of each block of $PP_{\mathcal A}^{-1}$ by pairs in lexicographic order, as in the definition of $\operatorname{vec}$, we obtain
\[
 \operatorname{vec}(g_p)
 =\sum_{a\in\mathcal A}(PP_{\mathcal A}^{-1})_{p,a}\operatorname{vec}(T_a),
 \quad\text{or equivalently}\quad
 (g_p)_{ij}=\sum_{a\in\mathcal A}\sum_{b,c=1}^h
 \bigl[(PP_{\mathcal A}^{-1})_{p,a}\bigr]_{ij,bc}(T_a)_{bc}.
\]
Thus each entry of $g_p$ is a linear form in the distinct indeterminates $(T_a)_{bc}$ over $K(H)(q)$. In particular, all these entries belong to $K(H)(q,T)$.

For each $\tau\ge0$, extend $\nu_\tau$ to the Gauss valuation $\nu_\tau\colon K(H)(q,T)^\times\to\R$ with $\nu_\tau((T_a)_{bc})=\omega_a^\delta$ for every $a\in\mathcal A$ and $1\le b,c\le h$. Consequently,
\begin{equation}\label{eq:matrix-valuation-path}
\begin{aligned}
 \min_{i,j}\nu_\tau((g_p)_{ij})
 &=\min_{i,j}\min_{a\in\mathcal A}
 \Bigl\{\min_{b,c}\nu_\tau\bigl([(PP_{\mathcal A}^{-1})_{p,a}]_{ij,bc}\bigr)+\omega_a^\delta\Bigr\}\\
 &=\min_{a\in\mathcal A}
 \Bigl\{\min_{i,j,b,c}\nu_\tau\bigl([(PP_{\mathcal A}^{-1})_{p,a}]_{ij,bc}\bigr)+\omega_a^\delta\Bigr\}\\
 &=d_p(\tau),
\end{aligned}
\end{equation}
where the first equality follows from the definition of the Gauss valuation~\eqref{eq:gauss-valuation}, since $\nu_\tau((T_a)_{bc})=\omega_a^\delta$. The second follows by interchanging the minima and the last from~\eqref{eq:anchor-specialization-min}, since the pairs $(i,j)$ and $(b,c)$ index the rows and columns of the block $(PP_{\mathcal A}^{-1})_{p,a}$.

Recall that $\nu_\tau$ restricts to $\tau\ord_0$ on $K(H)^\times$. Since $\ord_0$ is the least total degree in the entries of the $H_i$, $\nu_\tau$ is precisely the Gauss valuation in $q,H,T$ over $K$ assigning to each $q_i$ the $i$th entry of $Q_{\omega^\delta,L}$, to each entry of $H_i$ the value $\tau$ and to each entry of $T_a$ the value $\omega_a^\delta$.

Proposition~\ref{prop:generic-realization}\eqref{item:realization-valuation} therefore gives a valuation $\mu_\tau\colon D^\times\to\R$ satisfying
\[
 \mu_\tau(A)=\min_{i,j}\nu_\tau(A_{ij})
\]
for every nonzero $A\in D$ whose entries belong to $K(H)(q,T)$. In particular, $\mu_\tau(1+H_i)=\min\{0,\tau\}=0$ by the definition of the Gauss valuation. Since $\mu_\tau(q_i\Id_h)=\nu_\tau(q_i)$, the Deodhar parameters and anchor entries satisfy
\[
 \bigl[\mu_\tau(q_i(1+H_i))\bigr]_i=Q_{\omega^\delta,L},
 \qquad \mu_\tau(g_a)=\omega_a^\delta\quad\text{for every }a\in\mathcal A.
\]

For every lower triangular position $p$, we therefore have
\begin{equation}\label{eq:transfer-output}
 \mu_\tau(g_p)=\min_{i,j}\nu_\tau((g_p)_{ij})=d_p(\tau),
\end{equation}
where the last equality follows from~\eqref{eq:matrix-valuation-path}. If $g_p=0$, all three quantities equal $+\infty$.

Suppose $L$ is consistent over $K$ or~\eqref{eq:operator-criterion} holds. Then~\eqref{eq:operator-ordinary} or~\eqref{eq:operator-generic} gives $\mathbf d(\tau_0)=\omega^\delta$ for some $\tau_0\ge0$, so every lower triangular entry of $g$ is nonzero by~\eqref{eq:transfer-output}. By Lemma~\ref{lem:coefficient-specialization}\eqref{item:coefficient-affine}, the valuation of each nonzero entry of $PP_{\mathcal A}^{-1}$ is continuous and piecewise affine in $\tau$ with finitely many pieces. By~\eqref{eq:anchor-specialization-min}, the same holds for each $d_p$. Applying Lemma~\ref{lem:constant-output} to $g$ with the valuations $\mu_\tau$ on $[0,\infty)$ now gives $\mathbf d(\tau)=\omega^\delta$ for every $\tau\ge0$. Thus $L$ is consistent over $K$ and~\eqref{eq:operator-criterion} holds by~\eqref{eq:operator-ordinary} and~\eqref{eq:operator-generic}.
\end{proof}

\section{Testing a proposed label}\label{sec:decode}

In this section we show how to decide in deterministic polynomial time whether a given label is consistent and use this result to prove Theorem~\ref{thm:main}.

We are given a balanced triple $\mathbf w=(u,v;w)$ with $u\le w$ and $v\le w$, a label $L=(\mathcal P,\mathcal E)\in\Lab(\mathbf w)$ and a strictly Monge basis $\omega$ of $\Q^N$. The partition $\mathcal P$ determines the anchor set $\mathcal A$. By Lemma~\ref{lem:prime}, we may test consistency over $\F_2$.

Write $P=\Mk$ for the incidence matrix of Section~\ref{subsec:matrix-multipliers} with generic matrices of size $h\ge1$. By Proposition~\ref{prop:transfer}, we must determine whether $P_{\mathcal A}$ is invertible and, if so, compute the minimum entry valuation of each block $(PP_{\mathcal A}^{-1})_{p,a}$ in~\eqref{eq:operator-criterion} with $p\notin\mathcal A$. When $P_{\mathcal A}$ is invertible, these blocks are precisely the coefficients expressing the nonanchor blocks of $g$ in terms of its anchor blocks in~\eqref{eq:generic-anchors}.

We will realize each of these blocks as a single block of a matrix inverse. To do so, we first linearize the incidence equation over an arbitrary unital associative algebra. We then apply this construction to the matrix algebra of Section~\ref{subsec:matrix-multipliers}. Since Proposition~\ref{prop:transfer} holds for every positive integer $h$, we can choose the size required by the algorithm of Section~\ref{sec:solve}.

\subsection{Linearizing the incidence equation}\label{subsec:linearizing-incidence}

We return to the general setting of Section~\ref{subsec:incidence-map}. Let $K$ be a field and let $\mathfrak A$ be a unital associative $K$-algebra. Consider two lower unitriangular matrices $L_F,L_G\in\Mat_n(\mathfrak A)$ given together with ordered factorizations
\begin{equation}\label{eq:ordered-factorizations}
 L_F=\prod_{i=1}^{m_F}(\Id+x_iE_{a_i b_i}),\qquad
 L_G=\prod_{j=1}^{m_G}(\Id+y_jE_{c_j d_j}),
\end{equation}
where $a_i>b_i$, $c_j>d_j$ and $x_i,y_j\in\mathfrak A$. Both products are taken in increasing order of the indices.

Recall from Definition~\ref{def:incidence-map} that the incidence map is
\[
 \iota_{L_F,L_G}\colon
 \operatorname{im}(\operatorname{pr}_w)\longrightarrow\mathfrak b^-(\mathfrak A),
 \qquad S\longmapsto g=L_FS L_G^{-1}.
\]
We wish to reverse this construction. Given the $M$ anchor entries of $g$, we use the $\ell(w)$ prescribed zeros of $S$ to recover the remaining $\ell(w)$ lower triangular entries of $g$.

More precisely, let $T=(T_a)_{a\in\mathcal A}\in\mathfrak A^M$ be arbitrary. We seek a matrix $g\in\mathfrak b^-(\mathfrak A)$ in the image of the incidence map with $g_a=T_a$ for every $a\in\mathcal A$. Since $g$ uniquely determines $S=L_F^{-1}gL_G$, this amounts to solving the following linear system $\Sigma$
\begin{equation}\label{eq:reverse-incidence}
 g_a=T_a\quad\text{for }a\in\mathcal A,\qquad
 (L_F^{-1}gL_G)_p=0_{\mathfrak A}
 \quad\text{for lower triangular }p\notin I_w.
\end{equation}
The system $\Sigma$ is $K$-linear in the entries of $g$. However, expanding $L_F^{-1}gL_G$ can produce terms involving products of several of the parameters $x_i$ and $y_j$. The following example illustrates how to enlarge the system so that each term involves at most one of these parameters.

\begin{example}\label{ex:anchor-pencil}
Return to Example~\ref{ex:minor-cancellation} with $\mathfrak A=K(q)$, where $q=(x,y_1,y_2,y_3)$, and consider the first three entries of the fourth row of $g$. The positions $41$ and $42$ are anchors, and we wish to recover $g_{43}$. Recall that
\[
 L_G=(\Id+y_1E_{21})(\Id+y_2E_{32})(\Id+y_3E_{21}).
\]
Since left multiplication by $L_F^{-1}$ leaves the fourth row unchanged and $41\notin I_w$, equation~\eqref{eq:reverse-incidence} gives
\[
 0=S_{41}=g_{41}+(y_1+y_3)g_{42}+y_2y_3g_{43}.
\]
Although this equation is linear in the entries of $g$, the coefficient of $g_{43}$ is quadratic in the Deodhar parameters. We can avoid this quadratic coefficient by retaining the intermediate entries in the computation of $L_F^{-1}gL_G$ as additional unknowns. Let $H$ denote the entry in position $41$ after multiplication by the first factor of $L_G$. Multiplication by the second factor gives the final entry $S_{42}$ in position $42$, and multiplication by the third gives $S_{41}$. Thus
\[
 H=g_{41}+g_{42}y_1,\qquad S_{42}=g_{42}+g_{43}y_2,\qquad S_{41}=H+S_{42}y_3.
\]
With $g_{41}=T_{41}$, $g_{42}=T_{42}$ and the prescribed zero $S_{41}=0$, we obtain the subsystem
\[
 \begin{pmatrix}
  1&0&0&0&0&0\\
  0&1&0&0&0&0\\
  -1&-y_1&0&1&0&0\\
  0&-1&-y_2&0&1&0\\
  0&0&0&-1&-y_3&1\\
  0&0&0&0&0&1
 \end{pmatrix}
 \begin{pmatrix}
  g_{41}\\g_{42}\\g_{43}\\H\\S_{42}\\S_{41}
 \end{pmatrix}
 =
 \begin{pmatrix}
  T_{41}\\T_{42}\\0\\0\\0\\0
 \end{pmatrix}.
\]
Every entry of the coefficient matrix is now affine linear in the Deodhar parameters. Moreover, the $(3,2)$ entry of its inverse is the coefficient of $T_{42}$ in the expression for $g_{43}$, namely $\hatInc(q)_{43,42}=-(y_1+y_3)/(y_2y_3)$, as computed in Example~\ref{ex:minor-cancellation}.
\end{example}

\begin{construction}\label{con:linearize-incidence}
Given the ordered factorizations~\eqref{eq:ordered-factorizations} of $L_F$ and $L_G$, we construct a linearization $\operatorname{Lin}(\Sigma)$ of the system $\Sigma$ in~\eqref{eq:reverse-incidence} by introducing additional unknowns for the intermediate entries in the computation of $S=L_F^{-1}gL_G$. For the general framework of noncommutative rational realizations, see~\cite{PV}.

Initialize $\operatorname{Lin}(\Sigma)$ with the $N$ lower triangular entries of $g$ as unknowns in $\mathfrak A$ and the $M$ anchor equations $g_a=T_a$ for $a\in\mathcal A$. To keep track of the intermediate entries, we maintain a lower triangular array $r$ of symbols, initially given by $r_{ab}=g_{ab}$.

In the procedure below, an instruction $r_{ab}\gets f$, where $f$ is an expression in the symbols currently appearing in $r$, introduces a new unknown $H\in\mathfrak A$ and adds the equation $H=f$ to $\operatorname{Lin}(\Sigma)$. We then replace the symbol in position $(a,b)$ of $r$ by $H$.

We perform the following operations in order.
\begin{enumerate}[label=\textup{(\roman*)},beginpenalty=10000]
\item For $i=1,\ldots,m_F$, perform the updates
\[
 r_{a_i k}\gets r_{a_i k}-x_i r_{b_i k}
 \qquad\text{for }k=1,\ldots,b_i.
\]
\item For $j=1,\ldots,m_G$, perform the updates
\[
 r_{k d_j}\gets r_{k d_j}+r_{k c_j}y_j
 \qquad\text{for }k=c_j,\ldots,n.
\]
\item For every lower triangular position $(a,b)\notin I_w$, add the equation $r_{ab}=0_{\mathfrak A}$ to $\operatorname{Lin}(\Sigma)$.\qedhere
\end{enumerate}
\end{construction}

List the unknowns and equations of $\operatorname{Lin}(\Sigma)$ in the order in which they were introduced. There are equally many of each, say $t$, since $M+\ell(w)=N$ and each update introduces one unknown and one equation.

After moving all unknowns to the left, each equation of $\operatorname{Lin}(\Sigma)$ has one of the four forms
\begin{equation}\label{eq:linearized-forms}
 \begin{aligned}
  g_a&=T_a,\\
  H-r_{ab}+x_i s&=0_{\mathfrak A},\\
  H-r_{ab}-s y_j&=0_{\mathfrak A},\\
  r_{ab}&=0_{\mathfrak A}.
 \end{aligned}
\end{equation}
In the two update equations, $H$ denotes the new unknown, $r_{ab}$ the symbol it replaces, and $s$ the other symbol used in the update. Evaluating the left-hand sides of the equations at a tuple of values of the unknowns defines a $K$-linear map $\mathfrak A^t\to\mathfrak A^t$. This map is represented by a matrix in $\Mat_t(\operatorname{End}_K(\mathfrak A))$, whose $(i,j)$ entry is the $K$-linear map $\mathfrak A\to\mathfrak A$ describing the contribution of the $j$th unknown to the left-hand side of~the~$i$th~equation.

Let $t\ge 1$ and $m\ge 0$ be integers. An \emph{affine linear pencil} $A$ of size $t$ in $m$ variables over $K$ is specified by a tuple of matrices $A_0,\ldots,A_m\in\Mat_t(K)$. Given a unital associative $K$-algebra $\mathfrak B$ and $Z=(Z_1,\ldots,Z_m)\in\mathfrak B^m$, the \emph{evaluation} of $A$ at $Z$ is the matrix $A(Z)\in\Mat_t(\mathfrak B)$ defined by
\[
 A(Z)_{ij}=(A_0)_{ij}1_{\mathfrak B}+\sum_{k=1}^m(A_k)_{ij}Z_k.
\]

Since $\mathfrak A$ need not be commutative, we must distinguish between left and right multiplication by its elements. We encode these two types of $K$-linear maps using separate sets of variables.

For the system $\operatorname{Lin}(\Sigma)$, we take $m=m_F+m_G$, with one variable for each factor in~\eqref{eq:ordered-factorizations}. We associate to $\operatorname{Lin}(\Sigma)$ an affine linear pencil $A$ of size $t$ over $K$ as follows. For any $Z\in\mathfrak B^m$, index the rows and columns of $A(Z)$ by the equations and unknowns of $\operatorname{Lin}(\Sigma)$, respectively. The rows corresponding to the anchor equations and prescribed zeros in~\eqref{eq:linearized-forms} are the coordinate rows selecting $g_a$ and $r_{ab}$, respectively. For the two update equations in~\eqref{eq:linearized-forms}, the entries in columns $H,r_{ab},s$ are, respectively,
\[
 (1_{\mathfrak B},-1_{\mathfrak B},Z_i)
 \qquad\text{and}\qquad
 (1_{\mathfrak B},-1_{\mathfrak B},-Z_{m_F+j}).
\]
All other entries are zero.

\begin{lemma}\label{lem:linearized-anchors}
Let $\mathfrak A$ be a unital associative $K$-algebra and let $L_F,L_G\in\Mat_n(\mathfrak A)$ be given together with ordered factorizations as in~\eqref{eq:ordered-factorizations}. Let $\mathcal A$ be a set of $M$ lower triangular positions. The system $\operatorname{Lin}(\Sigma)$ of Construction~\ref{con:linearize-incidence} consists of $t$ $K$-linear equations in $t$ unknowns in $\mathfrak A$, where
\[
 t\le N+(n-1)(m_F+m_G).
\]
Put $\mathfrak B=\operatorname{End}_K(\mathfrak A)$ and define $Z_1,\ldots,Z_m\in\mathfrak B$ by
\[
 Z_i(s)=x_i s\quad\text{for }1\le i\le m_F,\qquad
 Z_{m_F+j}(s)=s y_j\quad\text{for }1\le j\le m_G.
\]
Then $A(Z)$ is the matrix of the $K$-linear map $\mathfrak A^t\to\mathfrak A^t$ defined by the left-hand sides of~\eqref{eq:linearized-forms}.

\begin{samepage}
Moreover, the following are equivalent.
\begin{enumerate}[label=\textup{(\roman*)}]
\item The map $\Inc^{\mathfrak A}_{\mathcal A}\colon\mathfrak A^M\longrightarrow\mathfrak A^M$ is an isomorphism.
\item For every $T\in\mathfrak A^M$, the system $\operatorname{Lin}(\Sigma)$ has a unique solution.
\end{enumerate}
\end{samepage}
When these conditions hold, restricting the unique solution of $\operatorname{Lin}(\Sigma)$ to the original unknowns $g_{ab}$ gives the unique solution $g$ of $\Sigma$, which satisfies
\[
 \operatorname{lex}(g)=\bigl(\Inc^{\mathfrak A}\circ(\Inc^{\mathfrak A}_{\mathcal A})^{-1}\bigr)(T).
\]
\end{lemma}

\begin{proof}
Fix arbitrary values in $\mathfrak A$ for the lower triangular entries of $g$. The equations introduced in steps \textup{(i)} and \textup{(ii)} of Construction~\ref{con:linearize-incidence} uniquely determine the values of the auxiliary unknowns in the order in which they are introduced. For each $i$, the updates in step \textup{(i)} record precisely the row operation corresponding to left multiplication by $(\Id+x_iE_{a_i b_i})^{-1}=\Id-x_iE_{a_i b_i}$. Thus, after step \textup{(i)}, the values of the symbols in $r$ are the entries of $L_F^{-1}g$. Similarly, the updates in step \textup{(ii)} record the column operations corresponding to successive right multiplication by the factors of $L_G$. Hence, after step \textup{(ii)}, the values of the symbols in $r$ are the entries of $S=L_F^{-1}gL_G$.

Each factor requires at most $n-1$ updates, each adding one unknown and one equation. Together with the $N$ original unknowns, this gives the stated bound on $t$. The assertion about $A(Z)$ follows directly from~\eqref{eq:linearized-forms} and the definition of the pencil.

The zero conditions in step \textup{(iii)} say precisely that $S\in\operatorname{im}(\operatorname{pr}_w)$. Thus sending a solution to $s=\operatorname{lex}_{I_w}(S)$ gives a bijection with the solutions $s\in\mathfrak A^M$ of $\Inc^{\mathfrak A}_{\mathcal A}(s)=T$. Indeed, given such an $s$, we recover $S$ from its free entries, set $g=L_FS L_G^{-1}$ and compute the intermediate entries as in Construction~\ref{con:linearize-incidence}. This proves the equivalence. When these conditions hold, Lemma~\ref{lem:incidence-coordinates}\eqref{item:incidence-change} with $I=\mathcal A$ shows that $g$ is the unique solution of $\Sigma$. Since $s=(\Inc^{\mathfrak A}_{\mathcal A})^{-1}(T)$ and $\operatorname{lex}(g)=\Inc^{\mathfrak A}(s)$ by definition, the claimed identity follows.
\end{proof}

\subsection{The incidence pencil over a matrix algebra}\label{subsec:affine-linear-pencils}

We now apply Construction~\ref{con:linearize-incidence} to the incidence equation of Section~\ref{subsec:matrix-multipliers}. Let $h\ge1$ and let $\X=(\X_1,\ldots,\X_{\ell(v)})$ and $\Y=(\Y_1,\ldots,\Y_{\ell(u)})$ be the two lists of generic $h\times h$ matrices over $K$. Regard the Deodhar parameters $q=(x,y)$ as algebraically independent over $K(\X,\Y)$. We work over the field~$K(\X,\Y)(q)$~with
\[
 \mathfrak A=\Mat_h\bigl(K(\X,\Y)(q)\bigr),\qquad L_F^{\#},L_G^{\#}\in\Mat_n(\mathfrak A).
\]
Recall from~\eqref{eq:matrix-parameters} that $L_F^{\#}$ and $L_G^{\#}$ are obtained from the ordered factorizations of $L_F$ and $L_G$ by replacing $x_i$ with $x_i\X_i$ and $y_j$ with $y_j\Y_j^{\mathsf T}$, respectively. Thus $m_F=\ell(v)$, $m_G=\ell(u)$ and $m=\ell(w)$.

Let $A$ be the affine linear pencil of size $t$ in $m$ variables associated to $\operatorname{Lin}(\Sigma)$ in Section~\ref{subsec:linearizing-incidence}. By Lemma~\ref{lem:linearized-anchors}, to represent the linear map defined by~\eqref{eq:linearized-forms}, we evaluate $A$ at the elements of $\mathfrak B=\operatorname{End}_{K(\X,\Y)(q)}(\mathfrak A)$ given by
\begin{equation}\label{eq:incidence-endomorphisms}
 \begin{aligned}
  s&\longmapsto x_i\X_i s &&\text{for }1\le i\le m_F,\\
  s&\longmapsto s y_j\Y_j^{\mathsf T} &&\text{for }1\le j\le m_G.
 \end{aligned}
\end{equation}
By associativity, each left multiplication commutes with each right multiplication, although two left multiplications or two right multiplications need not commute.

We now pass to coordinates in the basis of matrix units of Section~\ref{subsec:matrix-multipliers}. Write $P=\Mk$ for the incidence matrix in this basis. Under the coordinate isomorphism $\operatorname{vec}\colon\mathfrak A\to K(\X,\Y)(q)^{h^2}$, the endomorphisms in~\eqref{eq:incidence-endomorphisms} are represented by $h^2\times h^2$ matrices. Explicitly, for every $s\in\mathfrak A$,
\begin{equation}\label{eq:vectorized-products}
 \begin{aligned}
  \operatorname{vec}(x_i\X_i s)&=x_i Z_i\operatorname{vec}(s),
  & Z_i&=\X_i\otimes\Id_h,\\
  \operatorname{vec}(s y_j\Y_j^{\mathsf T})&=y_j Z_{m_F+j}\operatorname{vec}(s),
  & Z_{m_F+j}&=\Id_h\otimes\Y_j.
 \end{aligned}
\end{equation}
Put $Z=(Z_1,\ldots,Z_m)\in\Mat_{h^2}(K(\X,\Y))^m$ and $qZ=(q_1Z_1,\ldots,q_mZ_m)\in\Mat_{h^2}(K(\X,\Y)(q))^m$. By~\eqref{eq:vectorized-products}, the evaluation of $A$ at the endomorphisms in~\eqref{eq:incidence-endomorphisms} is represented in these coordinates by
\begin{equation}\label{eq:incidence-pencil-evaluation}
 A(qZ)=A_0\otimes\Id_{h^2}+\sum_{i=1}^m A_i\otimes q_i Z_i
 \in\Mat_{th^2}(K(\X,\Y)(q)).
\end{equation}

We say that a pencil $A$ is \emph{invertible at} $Z$ if $A(Z)$ is invertible. When $A(qZ)$ is invertible, the block rows of $A(qZ)^{-1}$ are indexed by the unknowns of $\operatorname{Lin}(\Sigma)$ and its block columns by the equations.

\begin{lemma}\label{lem:anchor-pencil}
The affine linear pencil $A$ associated to $\operatorname{Lin}(\Sigma)$ has size at most $M+n\ell(w)$ and can be constructed from $\mathbf w$ and $\mathcal A$ in deterministic polynomial time. For every $h\ge1$, the matrix $A(qZ)$ is invertible if and only if $P_{\mathcal A}$ is invertible. In that case,
\begin{equation}\label{eq:anchor-input}
 (PP_{\mathcal A}^{-1})_{p,a}=A(qZ)^{-1}_{g_p,\,g_a=T_a}
 \qquad\text{for every }p\notin\mathcal A\text{ and }a\in\mathcal A.
\end{equation}
\end{lemma}

\begin{proof}
The pencil associated to $\operatorname{Lin}(\Sigma)$ depends only on the anchor set $\mathcal A$, the set $I_w$ and the positions of the factors in the ordered factorizations of $L_F^{\#}$ and $L_G^{\#}$. We obtain the latter from Construction~\ref{con:deodhar} and~\eqref{eq:deodhar-product} and compute $I_w$ directly from $w$. By Lemma~\ref{lem:linearized-anchors}, the pencil has size at most $N+(n-1)\ell(w)=M+n\ell(w)$. Thus it can be constructed in deterministic polynomial time independently of $h$.

By Definition~\ref{def:incidence-matrix}, $P_{\mathcal A}$ represents $\Inc^{\mathfrak A}_{\mathcal A}$ in the basis of matrix units. Hence, by Lemma~\ref{lem:linearized-anchors}, $P_{\mathcal A}$ is invertible if and only if $\operatorname{Lin}(\Sigma)$ has a unique solution for every choice of the anchor blocks.

If $A(qZ)$ is invertible, then $\operatorname{Lin}(\Sigma)$ has a unique solution for every choice of the anchor blocks. Conversely, suppose that $\operatorname{Lin}(\Sigma)$ has a unique solution for every choice of the anchor blocks. Taking $T_a=0_{h\times h}$ for every $a\in\mathcal A$ makes all the right-hand sides in~\eqref{eq:linearized-forms} zero. Thus the homogeneous system has only the trivial solution. Since $A(qZ)$ is square, it is invertible.

Since only the anchor equations have possibly nonzero right-hand sides, the block $A(qZ)^{-1}_{g_p,\,g_a=T_a}$ represents the contribution of $T_a$ to $g_p$. By the final assertion of Lemma~\ref{lem:linearized-anchors} and Definition~\ref{def:incidence-matrix}, this is precisely $(PP_{\mathcal A}^{-1})_{p,a}$, proving~\eqref{eq:anchor-input}.
\end{proof}

\subsection{From integer orders to vector valuations}\label{subsec:label-test}

By~\eqref{eq:anchor-input}, to verify the equalities in~\eqref{eq:operator-criterion}, we must compute the minimum of the valuations of the entries of certain blocks of $A(qZ)^{-1}$. In this subsection we show how to recover each of these valuation vectors from a single integer by replacing the parameters $q_i$ with suitably chosen powers of an indeterminate $\pi$.

Let $\pi$ be an indeterminate over $K(\X,\Y)$. We work in the field $K(\X,\Y)((\pi))$ of formal Laurent series in $\pi$. The $\pi$-adic valuation
\[
 \ord_\pi\colon K(\X,\Y)((\pi))^\times\longrightarrow\mathbb Z
\]
assigns to each nonzero series $f$ the least exponent of $\pi$ with nonzero coefficient. We call $\ord_\pi(f)$ the \emph{order} of $f$ and set $\ord_\pi(0)=+\infty$.

\begin{theorem}\label{thm:scalar}
Let $K$ be a finite field of characteristic two, specified by the multiplication table of a basis over $\F_2$. Let $m_F,m_G\ge0$ and $s\ge1$ be integers given in unary, and put $m=m_F+m_G$.

Given these data alone, one can compute a positive integer $h_0$ for which the following assertions hold. Both the value of $h_0$ and the deterministic running time required to compute it are bounded by a polynomial in the total bit length of these data.

Put $h=h_0$. Let $\X=(\X_1,\ldots,\X_{m_F})$ and $\Y=(\Y_1,\ldots,\Y_{m_G})$ be lists of $h\times h$ matrices whose entries are jointly algebraically independent over $K$. Form $Z=(Z_1,\ldots,Z_m)$ as in~\eqref{eq:vectorized-products}.

Given in addition an affine linear pencil $A$ of size $t\le s$ in $m$ variables over $K$, specified by its coefficient matrices $A_0,\ldots,A_m$, and integers $a_1,\ldots,a_m$ given in binary, one can test whether $A(Z)$ is invertible and, if so, compute
\[
 \min_{1\le i,j\le h^2}\ord_\pi\Bigl(\bigl[A(\pi^{a_1}Z_1,\ldots,\pi^{a_m}Z_m)^{-1}_{r,c}\bigr]_{ij}\Bigr)
\]
for every pair of block indices $1\le r,c\le t$. These computations take deterministic time polynomial in the total bit length of the field description, $m_F,m_G,s$, the coefficient matrices and the exponents.

Moreover, replacing $h_0$ by any positive multiple of $h_0$ changes neither the invertibility of $A(Z)$ nor, when it is invertible, any of the above minima.
\end{theorem}

We prove Theorem~\ref{thm:scalar} in Section~\ref{sec:solve}. Assuming this result, we now derive a corollary that will allow us to complete the proof of Theorem~\ref{thm:main} in Section~\ref{subsec:verifier}.

Theorem~\ref{thm:scalar} allows us to compute the minimum entry valuation of each block of the inverse of an affine linear pencil with respect to the $\pi$-adic valuation. To verify~\eqref{eq:operator-criterion}, we require an analogous result for Gauss valuations taking values in $\Q^N$ with the lexicographic order.

\begin{corollary}\label{cor:vector-valuations}
Let $K$ be a finite field of characteristic two, specified by the multiplication table of a basis over $\F_2$. Let $m_F,m_G\ge0$ and $s\ge1$ be integers given in unary, and put $m=m_F+m_G$.

Given these data alone, one can compute a positive integer $h$ for which the following assertion holds. Both the value of $h$ and the deterministic running time required to compute it are bounded by a polynomial in the total bit length of these data.

Let $\X=(\X_1,\ldots,\X_{m_F})$ and $\Y=(\Y_1,\ldots,\Y_{m_G})$ be lists of $h\times h$ matrices whose entries are jointly algebraically independent over $K$. Form $Z=(Z_1,\ldots,Z_m)$ as in~\eqref{eq:vectorized-products}. Let $q=(q_1,\ldots,q_m)$ be algebraically independent over $K(\X,\Y)$, and let
\[
 \nu\colon K(\X,\Y)(q)^\times\longrightarrow\Q^k
\]
be a Gauss valuation trivial on $K(\X,\Y)$.

Given in addition an affine linear pencil $A$ of size $t\le s$ in $m$ variables over $K$, specified by its coefficient matrices $A_0,\ldots,A_m$, an integer $k\ge1$ in unary and the rational coordinates of $\nu(q_1),\ldots,\nu(q_m)$ in binary, one can test whether $A(qZ)$ is invertible and, if so, compute
\[
 \min_{1\le i,j\le h^2}\nu\Bigl(\bigl[A(qZ)^{-1}_{r,c}\bigr]_{ij}\Bigr)
\]
for every pair of block indices $1\le r,c\le t$. These computations take deterministic time polynomial in the total bit length of all the input data.
\end{corollary}

\begin{proof}
Given $K,m_F,m_G$ and $s$, first use Theorem~\ref{thm:scalar} to compute $h_0$ and set $h=h_0$. This gives the required matrix size with the stated polynomial bounds. We now show how to perform the remaining computations for this choice of $h$.

Since $A(Z)$ has at most $sh^2$ rows, its determinant and the entries of its adjugate are polynomials of total degree at most $sh^2$ in the entries of the matrices in $\X,\Y$.

Collect like terms in $\det A(Z)$ and in each entry of $\operatorname{adj}(A(Z))$. For any monomial occurring with nonzero coefficient in one of these polynomials, let $\alpha_i$ be its degree in the entries of $\X_i$ for $1\le i\le m_F$ and $\alpha_{m_F+j}$ its degree in the entries of $\Y_j$ for $1\le j\le m_G$. The sum of these degrees is the total degree of the monomial, so
\begin{equation}\label{eq:monomial-degree-bound}
 \sum_{i=1}^m\alpha_i\le sh^2.
\end{equation}
By~\eqref{eq:vectorized-products}, replacing each $Z_i$ by $q_iZ_i$ in $A(Z)$ multiplies the coefficient of this monomial by $q^\alpha$. Write $\gamma=\sum_i\alpha_i\nu(q_i)$ for the valuation of $q^\alpha$. Similarly, replacing each $Z_i$ by $\pi^{a_i}Z_i$ multiplies its coefficient by $\pi^{\sum_i\alpha_i a_i}$.

Let $d_\nu$ be the product of the denominators of all coordinates of $\nu(q_1),\ldots,\nu(q_m)$. Let $R$ be the least positive integer such that
\[
 2sh^2d_\nu\,\nu(q_i)\in[-R,R]^k
 \qquad\text{for all }1\le i\le m.
\]
By the choice of $d_\nu$ and $R$, each $d_\nu\nu(q_i)$ is an integer vector whose coordinates have absolute value at most $R/(2sh^2)$. By~\eqref{eq:monomial-degree-bound}, $d_\nu\gamma$ is a sum of at most $sh^2$ such integer vectors, counted with multiplicity, so $d_\nu\gamma\in\mathbb Z^k\cap[-R/2,R/2]^k$.

Since the monomial was arbitrary, for any two such valuations $\gamma_1,\gamma_2$ we have
\begin{equation}\label{eq:monomial-valuation-difference}
 \gamma_1-\gamma_2\in d_\nu^{-1}[-R,R]^k.
\end{equation}
Moreover, under either substitution, the distinct monomials in the entries of $\X,\Y$ remain distinct and their coefficients remain nonzero. Thus even terms of equal valuation cannot cancel. Applying this observation to $\det A(Z)$, we conclude that both substitutions preserve invertibility.

Put $\beta=2R+1$. Using the map $\varphi_\delta$ of Section~\ref{subsec:real-values} with $k$ in place of $N$ and $\delta=1/\beta$, define
\[
 \operatorname{enc}\colon d_\nu^{-1}\mathbb Z^k\longrightarrow\mathbb Z,\qquad
 \operatorname{enc}(\gamma)=d_\nu\beta^{k-1}\varphi_{1/\beta}(\gamma)
 =\sum_{j=1}^k d_\nu\gamma_j\beta^{k-j}.
\]
Suppose $d_\nu\gamma\in[-R,R]^k$. Since $2R=\beta-1$, each $d_\nu\gamma_j+R$ is an integer between $0$ and $\beta-1$, and hence a base-$\beta$ digit. Moreover,
\[
 \operatorname{enc}(\gamma)+\frac{\beta^k-1}{2}=\sum_{j=1}^k (d_\nu\gamma_j+R)\beta^{k-j}.
\]
The shift is the same for every $\gamma$, so $\operatorname{enc}$ preserves lexicographic order on this range. To recover $\gamma$, read the $k$ digits of the shifted integer, including leading zeros, subtract $R$ from each and divide by $d_\nu$. We use the shift only for comparison and decoding, keeping $\operatorname{enc}$ additive so that it preserves differences of valuations.

By Cramer's rule, whenever $A(qZ)$ is invertible, we have
\[
 A(qZ)^{-1}_{r,c}=\frac{\operatorname{adj}(A(qZ))_{r,c}}{\det A(qZ)}.
\]
Suppose the $(r,c)$ block of $A(qZ)^{-1}$ is nonzero. Let $\gamma_1$ be the least monomial valuation among all entries of $\operatorname{adj}(A(qZ))_{r,c}$ and $\gamma_2$ the least monomial valuation in $\det A(qZ)$. By the noncancellation argument above, the minimum entry valuation of $\operatorname{adj}(A(qZ))_{r,c}$ is $\gamma_1$, and $\nu(\det A(qZ))=\gamma_2$. Since dividing by $\det A(qZ)$ subtracts $\gamma_2$ from the valuation of each entry, the minimum entry valuation of $A(qZ)^{-1}_{r,c}$ is $\gamma_1-\gamma_2$.

For the matrix size $h$ computed at the start of the proof, we now apply Theorem~\ref{thm:scalar} to the pencil $A$ with $a_i=\operatorname{enc}(\nu(q_i))$ for $1\le i\le m$. This determines whether $A(Z)$ is invertible, which is equivalent to the invertibility of $A(qZ)$. If so, for every $1\le r,c\le t$, the theorem returns
\[
 \min_{1\le i,j\le h^2}\ord_\pi\Bigl(\bigl[A(\pi^{a_1}Z_1,\ldots,\pi^{a_m}Z_m)^{-1}_{r,c}\bigr]_{ij}\Bigr).
\]
A monomial of valuation $\gamma=\sum_i\alpha_i\nu(q_i)$ under the substitution $Z_i\mapsto q_iZ_i$ has order $\sum_i\alpha_i a_i=\sum_i\alpha_i\operatorname{enc}(\nu(q_i))=\operatorname{enc}(\gamma)$ under the substitution $Z_i\mapsto\pi^{a_i}Z_i$. Since $\operatorname{enc}$ preserves lexicographic order, the minimum returned for a nonzero block is therefore $\operatorname{enc}(\gamma_1)-\operatorname{enc}(\gamma_2)=\operatorname{enc}(\gamma_1-\gamma_2)$. By~\eqref{eq:monomial-valuation-difference}, we can recover $\gamma_1-\gamma_2$ by decoding this integer. An order of $+\infty$ identifies a zero block.

The same exponents $a_i$ work for all $t^2$ blocks, since the degree bound $sh^2$ is independent of $r,c$. Since $h$ is polynomially bounded and $k$ is given in unary, $d_\nu$, $R$ and $\beta^k$ have polynomial bit length. Encoding and decoding therefore take polynomial bit time without expanding any determinant.
\end{proof}

\subsection{Testing consistency and verifying witnesses}\label{subsec:verifier}

We now turn the weight formula of Theorem~\ref{thm:formula} into the polynomial-time verifier of Theorem~\ref{thm:main}. Each consistent label $L=(\mathcal P,\mathcal E)$ contributes $|\det\mathcal E|$ to the Schubert structure constant. We realize this multiplicity by pairing $L$ with each integer $j$ satisfying $1\le j\le|\det\mathcal E|$. Since the weight of a label can be computed in polynomial time, the main task is to decide whether a given label is consistent. We first use Corollary~\ref{cor:vector-valuations} to do so in deterministic polynomial time for an arbitrary strictly Monge basis supplied as part of the input.

\begin{theorem}\label{thm:admissibility}
There is a deterministic algorithm, independent of the algebraically closed ground field $\Bbbk$, with the following property. Given a balanced triple $\mathbf w=(u,v;w)\in S_n^3$ in one-line notation satisfying $u\le w$ and $v\le w$, a label $L=(\mathcal P,\mathcal E)\in\Lab(\mathbf w)$ and a strictly Monge basis $\omega=(\omega_p)_p$ of $\Q^N$ with rational coordinates given in binary, the algorithm decides whether $L\in\Lab_\omega(\mathbf w)$ in time polynomial in the total bit length of $\mathbf w$, $L$ and $\omega$.
\end{theorem}

\begin{proof}
First use Corollary~\ref{cor:vector-valuations} with $K=\F_2$, $m_F=\ell(v)$, $m_G=\ell(u)$ and $s=M+n\ell(w)$ to compute the matrix size $h$. Then construct the pencil $A$ of Lemma~\ref{lem:anchor-pencil} over $\F_2$ and compute $Q_{\omega,L}$ by solving~\eqref{eq:orders} over $\Q$ for the given basis $\omega$. For the matrix size $h$ just computed, apply Corollary~\ref{cor:vector-valuations} to $A$ with $k=N$ and $[\nu(q_i)]_i=Q_{\omega,L}$. Reject if $A(qZ)$ is singular, which by Lemma~\ref{lem:anchor-pencil} is equivalent to $P_{\mathcal A}$ being singular. Otherwise the corollary gives the minimum entry valuation of every block of $A(qZ)^{-1}$. By~\eqref{eq:anchor-input}, the block in row $g_p$ and column $g_a=T_a$ is precisely $(PP_{\mathcal A}^{-1})_{p,a}$ for every $p\notin\mathcal A$ and $a\in\mathcal A$. Accept precisely when~\eqref{eq:operator-criterion} holds at every nonanchor position. At the anchors it holds automatically, since the block rows of $PP_{\mathcal A}^{-1}$ indexed by $\mathcal A$ form the identity matrix. By Proposition~\ref{prop:transfer} and Lemma~\ref{lem:prime}, this decides consistency.

The coefficients and right-hand sides of~\eqref{eq:orders} have bit length polynomial in the total bit length of $\mathbf w$, $L$ and $\omega$. Thus exact rational elimination computes $Q_{\omega,L}$ in polynomial bit time, and its entries have polynomial bit length. Both list lengths and the size bound $s$ are polynomially bounded in $n$. Thus the entire test takes deterministic polynomial bit time.
\end{proof}

To prove Theorem~\ref{thm:main}, we may choose any family of strictly Monge bases of $\Q^N$ that can be constructed in deterministic polynomial time in $n$. Different choices may yield different sets of accepting witnesses, as illustrated in Remark~\ref{rem:basis-dependence}. By Theorem~\ref{thm:formula}, however, their number is independent of this choice. We make the following explicit choice.

\begin{construction}\label{con:monge-basis}
We index the coordinates of $\mathbb Q^N$ by the lower triangular positions. First list the strictly lower triangular positions column by column from left to right, reading each column from bottom to top. Then append the diagonal positions $(1,1),\ldots,(n,n)$ in that order. Let $e_{ij}$ be the standard basis vector corresponding to the position $(i,j)$ and set
\begin{equation}\label{eq:weights}
 \omega_{ij}=\sum_{r=j}^{i}e_{rj}\qquad\text{for all }1\le j\le i\le n.
\end{equation}
These $N$ vectors span $\mathbb Q^N$, since
\[
 e_{jj}=\omega_{jj},\qquad
 e_{ij}=\omega_{ij}-\omega_{i-1,j}\quad\text{for }i>j.
\]
They are therefore linearly independent. To verify~\eqref{eq:monge}, suppose $j<l\le i<k$. Then
\[
 \omega_{kj}-\omega_{ij}=\sum_{r=i+1}^{k}e_{rj}
 \qquad\text{and}\qquad
 \omega_{kl}-\omega_{il}=\sum_{r=i+1}^{k}e_{rl}.
\]
Since $j<l$, every basis vector in the first sum precedes every basis vector in the second. Thus $\omega_{kj}-\omega_{ij}>\omega_{kl}-\omega_{il}$ in lexicographic order, as required.
\end{construction}

The basis in~\eqref{eq:weights} can be constructed in polynomial time in $n$, since each coordinate is zero or one and can be read off from its indices. With this choice of basis, an accepting witness encodes a pair $(L,j)$, where $L=(\mathcal P,\mathcal E)$ is a consistent label and $j$ is an integer satisfying $1\le j\le|\det\mathcal E|$.

We use the following convention for encoding positive integers in both inputs and witnesses. A positive integer with $b$ binary digits is encoded by $1^b0$ followed by its $b$ binary digits, with no leading zero.

The binary encoding of a permutation triple $\mathbf w=(u,v;w)\in S_n^3$ is the concatenation of the encodings of the entries of $u,v,w$, in that order, each written in one-line notation. We set $\Schubert(x)=0$ whenever $x$ does not encode a permutation triple.

\begin{proof}[Proof of Theorem~\ref{thm:main}]
The verifier $V$ receives two binary strings $x$ and $\eta$. It first checks that $x$ encodes a list of $3n$ positive integers for some $n\ge1$ and that each of the three consecutive groups of $n$ integers is a permutation of $\{1,\ldots,n\}$. If either check fails, it rejects $\eta$. Otherwise, write $\mathbf w=(u,v;w)$ for the resulting permutation triple. The verifier checks balance by counting inversions and tests $u\le w$ and $v\le w$ by~\eqref{eq:bruhat-rank}. If any of these checks fails, it rejects $\eta$, since the coefficient is zero by grading or Proposition~\ref{prop:flag-pairs}.

It remains to determine whether $\eta$ encodes one of the pairs $(L,j)$ described in Theorem~\ref{thm:main}. We first specify the binary encoding of such a pair.

Number the $N$ lower triangular positions in lexicographic order, starting at one. The encoding of a pair $(L,j)$, before padding, consists of a list of positive integers encoded in the same manner as the input. The first $N$ integers give, for each position in order, the index of its anchor. The next $\ell(w)^2$ integers give the entries of $\mathcal E$ row by row in the order of Definition~\ref{def:label}, with $M+1$ added to each. The final integer is $j$.

The first $N$ integers are at most $N$. By Definition~\ref{def:label}, the entries of $\mathcal E$ lie in $[-M,M]$, so adding $M+1$ places each of the next $\ell(w)^2$ integers in $[1,2M+1]$. The final integer is at most $|\det\mathcal E|$, and the determinant expansion gives $|\det\mathcal E|\le\ell(w)!\,M^{\ell(w)}$. As $\ell(w)\le N\le n^2$, the entire list requires $O((N+\ell(w)^2)\log(n+1))=O(n^4\log(n+1))$ bits. Since $n\le |x|$, we may fix a polynomial $p_{\mathrm{wit}}$ such that the encoding of every pair $(L,j)$ requires at most $p_{\mathrm{wit}}(|x|)$ bits. We pad each encoding with zeros to length $p_{\mathrm{wit}}(|x|)$.

We now describe how the verifier checks whether the given string $\eta$ has the prescribed form. It first verifies that $\eta$ encodes a list of $N+\ell(w)^2+1$ positive integers followed by the prescribed padding. If the first $N$ integers are $a_1,\ldots,a_N$, it groups positions with equal anchor indices into blocks. It checks that there are $M$ blocks and that $a=\min\{i:a_i=a\}$ for each recorded anchor $a$. It recovers $\mathcal E$ by subtracting $M+1$ from each of the next $\ell(w)^2$ integers and checks that $\mathcal E$ is nonsingular with entries in $[-M,M]$. For the final integer $j$, it checks $1\le j\le|\det\mathcal E|$. Finally, it constructs the basis~\eqref{eq:weights} and tests consistency by Theorem~\ref{thm:admissibility}. These steps take deterministic time polynomial in $|x|+|\eta|$, hence in $|x|$ since $|\eta|=p_{\mathrm{wit}}(|x|)$.

Since the code of each integer determines its own length and the padding is prescribed, every pair $(L,j)$ has exactly one encoding. Thus each consistent label $L=(\mathcal P,\mathcal E)$ contributes precisely $|\det\mathcal E|$ accepting witnesses. When $\ell(w)=0$, the exponent matrix $\mathcal E$ is empty and has determinant one by convention, so $j=1$ is the only choice. By Theorem~\ref{thm:formula}, the total number of accepting witnesses is therefore $c^w_{u,v}$, as required.
\end{proof}

\section{Substitutions preserving invertibility and orders}\label{sec:rank}

To complete the proof of Theorem~\ref{thm:main}, it remains to prove Theorem~\ref{thm:scalar}. Recall that, given an affine linear pencil $A$ and integers $a_1,\ldots,a_m$, we wish to determine whether $A(Z)$ is invertible and, if so, to compute the minimum $\pi$-adic valuation of the entries of each block of $A(\pi^{a_1}Z_1,\ldots,\pi^{a_m}Z_m)^{-1}$.

We treat the two lists of variables $\X$ and $\Y$ one at a time. For a single list, we construct a tuple of matrices over $K$ that preserves invertibility and the minimum valuations we seek. The tuple depends neither on the pencil nor on the exponents. In Section~\ref{sec:solve} we combine two such substitutions and compute the minimum valuations by reading the exponents one bit at a time.

In proving Theorem~\ref{thm:scalar}, we may assume that both lists $\X$ and $\Y$ are nonempty. Indeed, when computing $h_0$, we replace each zero among $m_F,m_G$ by one. For any positive multiple $h$ of $h_0$, we then append a single $h\times h$ matrix to each originally empty list, choosing the entries so that all matrix entries in the two lists are jointly algebraically independent over $K$. For each new variable of the pencil, we take the zero coefficient matrix $A_i=0_{t\times t}$ and set the corresponding exponent $a_i=0$. This leaves both evaluated pencils in Theorem~\ref{thm:scalar} unchanged.

Let $K$ be a finite field of characteristic two and let $\mathfrak B$ be a division algebra over $K$, finite-dimensional over its center $\operatorname{Cent}(\mathfrak B)$. We assume that $\mathfrak B_{K_1}=\mathfrak B\otimes_K K_1$ is a division algebra for every finite field extension $K\subseteq K_1$. We work under these hypotheses throughout this section and Section~\ref{subsec:bit-update}.

Given the field $K$, a number of variables and a size bound $s$, we seek a tuple $T$ of $h_*\times h_*$ matrices over $K$ with the following property. For every affine linear pencil $A$ of size at most $s$ in these variables with coefficients in $\mathfrak B$, $A(T)$ is invertible if and only if $A$ is invertible when evaluated at $h\times h$ matrices whose entries are independent central indeterminates over $\mathfrak B$, for every positive multiple $h$ of $h_*$.

The idea is to first homogenize the pencil and substitute rectangular matrices having slightly more rows than columns. We construct these matrices so that injectivity of the resulting rectangular matrix detects invertibility of the original pencil. We then show how to obtain a corresponding test using square matrices. Our approach is inspired by the folded evaluation test in~\cite[Section~5]{CGGRT} and the passage from rectangular injectivity tests to square invertibility tests in~\cite[Sections~2--3]{OAI26}. Neither construction directly provides the result we need in the present generality, so we give a self-contained argument.

\subsection{A rectangular test}\label{subsubsec:rectangular-test}

Fix a positive integer $s$. Let $A$ be an affine linear pencil of size $a\le s$ in $m_0-1$ variables with coefficient matrices $A_0,\ldots,A_{m_0-1}\in\Mat_a(\mathfrak B)$. As in~\eqref{eq:incidence-pencil-evaluation}, evaluating $A$ at square matrices pairs the constant coefficient $A_0$ with an identity matrix. To allow rectangular substitutions, we replace this identity matrix by an additional variable $Z_0$, called the \emph{homogenizing variable}.

Let $H=(H_0,\ldots,H_{m_0-1})$ be a tuple of $b_{\mathrm r}\times b_{\mathrm c}$ matrices with entries in $\operatorname{Cent}(\mathfrak B)$. Substituting $H_i$ for $Z_i$ gives the matrix
\[
 A_{\mathrm{rect}}(H)=\sum_{i=0}^{m_0-1}A_i\otimes H_i
 \in\Mat_{ab_{\mathrm r}\times ab_{\mathrm c}}(\mathfrak B).
\]

Each coefficient matrix $A_i$ defines a right $\mathfrak B$-linear map from $\mathfrak B^a$ to itself. For a right subspace $\mathcal U\subseteq\mathfrak B^a$, write $A_i\mathcal U=\{A_iv\mid v\in \mathcal U\}$ for its image under $A_i$. Following the noncommutative rank literature~\cite{IQS18}, we say that $\mathcal U$ is a \emph{shrunk subspace} of $A_0,\ldots,A_{m_0-1}$ if the sum of these images satisfies
\begin{equation}\label{eq:shrunk-subspace}
 \dim_{\mathfrak B}\left(\sum_{i=0}^{m_0-1}A_i\mathcal U\right)<\dim_{\mathfrak B}\mathcal U.
\end{equation}

Our goal is to construct a single tuple $H$, independent of the coefficient matrices, such that $A_{\mathrm{rect}}(H)$ is injective if and only if $A_0,\ldots,A_{m_0-1}$ admit no shrunk subspace. Allowing the matrices $H_i$ to have more rows than columns gives us additional freedom in their construction. However, if we allow too many additional rows, a shrunk subspace may no longer obstruct injectivity. The following lemma quantifies how many additional rows we can allow.

\begin{lemma}\label{lem:rectangular-obstruction}
Let $A$ be an affine linear pencil of size $a\le s$ with coefficient matrices $A_0,\ldots,A_{m_0-1}\in\Mat_a(\mathfrak B)$. Let $b_{\mathrm r},b_{\mathrm c}$ be positive integers and let $H=(H_0,\ldots,H_{m_0-1})$ be a tuple of $b_{\mathrm r}\times b_{\mathrm c}$ matrices over $\operatorname{Cent}(\mathfrak B)$. For every right subspace $\mathcal U\subseteq\mathfrak B^a$, we have
\begin{equation}\label{eq:rectangular-kernel-bound}
 \dim_{\mathfrak B}\ker A_{\mathrm{rect}}(H)
 \ge b_{\mathrm c}\dim_{\mathfrak B}\mathcal U-b_{\mathrm r}\dim_{\mathfrak B}\left(\sum_{i=0}^{m_0-1}A_i\mathcal U\right).
\end{equation}
In particular, suppose that
\begin{equation}\label{eq:rectangular-row-bound}
 0\le b_{\mathrm r}-b_{\mathrm c}<b_{\mathrm r}/s.
\end{equation}
If $A_{\mathrm{rect}}(H)$ is injective, then $A_0,\ldots,A_{m_0-1}$ admit no shrunk subspace.
\end{lemma}

\begin{proof}
Identify $\mathfrak B^{ab_{\mathrm c}}$ with $(\mathfrak B^a)^{b_{\mathrm c}}$ by grouping the coordinates according to the column index of the matrices $H_i$, and similarly identify $\mathfrak B^{ab_{\mathrm r}}$ with $(\mathfrak B^a)^{b_{\mathrm r}}$ according to their row index. Under these identifications, we have a right $\mathfrak B$-linear map $A_{\mathrm{rect}}(H)\colon(\mathfrak B^a)^{b_{\mathrm c}}\to(\mathfrak B^a)^{b_{\mathrm r}}$. For $(u_1,\ldots,u_{b_{\mathrm c}})\in \mathcal U^{b_{\mathrm c}}$ and $1\le j\le b_{\mathrm r}$, we have
\begin{equation}\label{eq:rectangular-component}
 \bigl(A_{\mathrm{rect}}(H)(u_1,\ldots,u_{b_{\mathrm c}})\bigr)_j
 =\sum_{i=0}^{m_0-1}\sum_{r=1}^{b_{\mathrm c}} A_i\bigl((H_i)_{jr}u_r\bigr)
 =\sum_{i=0}^{m_0-1}\sum_{r=1}^{b_{\mathrm c}} A_i\bigl(u_r(H_i)_{jr}\bigr),
\end{equation}
where the first equality follows from the definition of the Kronecker product and the second from $(H_i)_{jr}\in\operatorname{Cent}(\mathfrak B)$. Since $\mathcal U$ is a right subspace, $u_r(H_i)_{jr}\in \mathcal U$. Thus, by~\eqref{eq:rectangular-component}, $A_{\mathrm{rect}}(H)$ maps $\mathcal U^{b_{\mathrm c}}$ into $\bigl(\sum_{i=0}^{m_0-1}A_i\mathcal U\bigr)^{b_{\mathrm r}}$. Consequently, $\left.A_{\mathrm{rect}}(H)\right|_{\mathcal U^{b_{\mathrm c}}}$ has rank at most $b_{\mathrm r}\dim_{\mathfrak B}\bigl(\sum_{i=0}^{m_0-1}A_i\mathcal U\bigr)$. Since $\ker\bigl(\left.A_{\mathrm{rect}}(H)\right|_{\mathcal U^{b_{\mathrm c}}}\bigr)\subseteq\ker A_{\mathrm{rect}}(H)$ and $\dim_{\mathfrak B}\mathcal U^{b_{\mathrm c}}=b_{\mathrm c}\dim_{\mathfrak B}\mathcal U$, \eqref{eq:rectangular-kernel-bound} follows by the rank-nullity theorem.

We prove the final assertion by contraposition. Suppose that~\eqref{eq:rectangular-row-bound} holds and that $\mathcal U$ is a shrunk subspace. Thus, by~\eqref{eq:shrunk-subspace}, \eqref{eq:rectangular-kernel-bound}, and $\dim_{\mathfrak B}\mathcal U\le a\le s$, we have
\[
 \dim_{\mathfrak B}\ker A_{\mathrm{rect}}(H)
 \ge b_{\mathrm r}-(b_{\mathrm r}-b_{\mathrm c})\dim_{\mathfrak B}\mathcal U\ge b_{\mathrm r}-s(b_{\mathrm r}-b_{\mathrm c})>0.
 \qedhere
\]
\end{proof}

To establish the converse of the second assertion of Lemma~\ref{lem:rectangular-obstruction}, we construct the matrices $H_i$ by interpolation. We will need sufficiently many distinct interpolation points, which we obtain by extending the ground field.

Put $e=2m_0^2s$, choose an integer $b_{\mathrm r}>se$, and set $b_{\mathrm c}=b_{\mathrm r}-e$. Then $0\le b_{\mathrm r}-b_{\mathrm c}=e<b_{\mathrm r}/s$, so~\eqref{eq:rectangular-row-bound} holds.

Choose a finite field extension $K\subseteq F$ and an element $\gamma\in F^\times$ of multiplicative order greater than $(m_0+1)b_{\mathrm r}+b_{\mathrm c}$. We specify how to make these choices efficiently in Construction~\ref{con:universal-square}.

By our standing hypotheses, $\mathfrak B_F=\mathfrak B\otimes_K F$ is a division algebra. We regard $\mathfrak B$ as a subalgebra of $\mathfrak B_F$ via $b\mapsto b\otimes 1$ and $F$ as a subfield of $\operatorname{Cent}(\mathfrak B_F)$ via $c\mapsto 1\otimes c$. Throughout the rectangular and square constructions that follow, we fix this extension $K\subseteq F$, take the rectangular matrices $H_i$ to have entries in $F$, and consider $A_{\mathrm{rect}}(H)$ over $\mathfrak B_F$.

For a positive integer $r$, a \emph{stretch} of length $r$ is a sequence of consecutive powers of $\gamma$ of the form $(\gamma^a,\gamma^{a+1},\ldots,\gamma^{a+r-1})$.

\begin{construction}\label{con:rectangular-substitution}
Choose a collection of $m_0+2$ stretches
\[
 \mathscr S=\{\mathscr S_{\mathrm{in}},\mathscr S_{\mathrm{out}},\mathscr S_0,\ldots,\mathscr S_{m_0-1}\}
\]
whose entries are pairwise distinct. Write
\[
 \begin{aligned}
  \mathscr S_{\mathrm{in}}&=(\delta_{\mathrm{in},1},\ldots,\delta_{\mathrm{in},b_{\mathrm c}}),\\
  \mathscr S_{\mathrm{out}}&=(\delta_{\mathrm{out},1},\ldots,\delta_{\mathrm{out},b_{\mathrm r}})
 \end{aligned}
\]
for the input and output stretches of lengths $b_{\mathrm c}$ and $b_{\mathrm r}$, respectively. We call $\mathscr S_0,\ldots,\mathscr S_{m_0-1}$ the private stretches. Their lengths may be arbitrary.

Let $x$ be a central indeterminate over $\mathfrak B_F$. For each $0\le i<m_0$ and $1\le j\le b_{\mathrm c}$, let $L_{i,j}(x)\in F[x]$ be the unique polynomial of degree below $b_{\mathrm c}+|\mathscr S_i|$ satisfying
\[
 L_{i,j}(\delta_{\mathrm{in},r})=
 \begin{cases}
  1 & \text{if }r=j,\\
  0 & \text{otherwise},
 \end{cases}
 \qquad
 L_{i,j}|_{\mathscr S_i}=0.
\]
Such a polynomial exists and is unique by Lagrange interpolation at $b_{\mathrm c}+|\mathscr S_i|$ distinct points. Define $H_i\in\Mat_{b_{\mathrm r}\times b_{\mathrm c}}(F)$ by
\[
 (H_i)_{rj}=L_{i,j}(\delta_{\mathrm{out},r}).\qedhere
\]
\end{construction}

To describe the action of $H_i^{\mathsf T}$ on rows, fix $z=(z_1,\ldots,z_{b_{\mathrm c}})\in \Mat_{1\times b_{\mathrm c}}(F)$. For each~$0\le i<m_0$,~put
\[
 f_i(x)=\sum_{j=1}^{b_{\mathrm c}}z_jL_{i,j}(x).
\]
By construction, $f_i(\delta_{\mathrm{in},j})=z_j$ for $1\le j\le b_{\mathrm c}$ and $f_i|_{\mathscr S_i}=0$. Moreover, the definition of $H_i$ gives
\begin{equation}\label{eq:rectangular-evaluation}
 zH_i^{\mathsf T}=\bigl(f_i(\delta_{\mathrm{out},1}),\ldots,f_i(\delta_{\mathrm{out},b_{\mathrm r}})\bigr).
\end{equation}
Since $F\subseteq\operatorname{Cent}(\mathfrak B_F)$, the same identity holds for $z\in\Mat_{1\times b_{\mathrm c}}(\mathfrak B_F)$.

Since $b_{\mathrm r}>b_{\mathrm c}$, each $H_i$ is injective. Indeed, if $H_i z^{\mathsf T}=0$, then $zH_i^{\mathsf T}=0$ by centrality of the entries of $H_i$. By~\eqref{eq:rectangular-evaluation}, $f_i$ vanishes on both $\mathscr S_i$ and $\mathscr S_{\mathrm{out}}$. These stretches together contain $b_{\mathrm r}+|\mathscr S_i|$ distinct central points, whereas $\deg f_i<b_{\mathrm c}+|\mathscr S_i|\le b_{\mathrm r}+|\mathscr S_i|$. Thus $f_i=0$ and hence~$z=0$. It remains to choose the stretches so that $A_{\mathrm{rect}}(H)$ is injective whenever $A_0,\ldots,A_{m_0-1}$ admit no shrunk subspace over $\mathfrak B_F$. In proving that each $H_i$ is injective, we used the fact that a nonzero polynomial in $\mathfrak B_F[x]$ has at most as many distinct central roots as its degree. We now establish an analogue of this bound for finite-dimensional spaces of polynomials.

The proof of the following lemma adapts the folded Wronskian argument of Guruswami and Kopparty~\cite{GK16} to division algebras. We follow the presentation of Chatterjee, Ghosh, Gurjar, Raj, and Thierauf~\cite[Lemma~2.13]{CGGRT}, using the regular representation of $\mathfrak B$ over its center to reduce the argument to a computation with ordinary determinants.

\begin{lemma}\label{lem:polynomial-vanishing}
Let $\mathfrak B$ be a division algebra finite-dimensional over its center, and let $x$ be a central indeterminate over $\mathfrak B$. Let $d$ be a positive integer and let $\gamma\in\operatorname{Cent}(\mathfrak B)^\times$ have multiplicative order at least $d$.

Let $\mathscr S$ be a finite collection of stretches of consecutive powers of $\gamma$ such that the $\sum_{S\in\mathscr S}|S|$ entries of these stretches are pairwise distinct.

Let $V\subseteq\mathfrak B[x]$ be a $t$-dimensional left $\mathfrak B$-subspace consisting of polynomials of degree below $d$. For each $S\in\mathscr S$, put $V_S=\{f\in V\mid f|_S=0\}$. Then
\begin{equation}\label{eq:polynomial-vanishing}
 \sum_{S\in\mathscr S}(|S|-t+1)\dim_{\mathfrak B}V_S\le t(d-1).
\end{equation}
\end{lemma}

\begin{proof}
The assertion is immediate if $t=0$, so assume $t\ge1$. We may omit stretches of length below $t$, since their contributions to the left-hand side of~\eqref{eq:polynomial-vanishing} are nonpositive.

Put $r=\dim_{\operatorname{Cent}(\mathfrak B)}\mathfrak B$ and fix a basis of $\mathfrak B$ over its center. Let $\rho\colon\mathfrak B\longrightarrow\Mat_r(\operatorname{Cent}(\mathfrak B))$ be the left regular representation in this basis. Since $\rho$ is an algebra homomorphism over $\operatorname{Cent}(\mathfrak B)$ and $x$ is central, it induces an algebra homomorphism
\begin{equation}\label{eq:folded-homomorphism}
 \begin{aligned}
  \Mat_t(\mathfrak B[x])&\longrightarrow\Mat_{rt}(\operatorname{Cent}(\mathfrak B)[x]),\\
  M(x)&\longmapsto\widehat M(x),
 \end{aligned}
\end{equation}
where $\widehat M(x)$ is obtained by replacing each entry $\sum_k b_kx^k$ of $M(x)$ by the $r\times r$ block $\sum_k\rho(b_k)x^k$.

Form the matrix whose rows are the coefficient vectors of a left $\mathfrak B$-basis of $V$, with columns indexed by $x^{d-1},\ldots,x,1$, in that order. Gaussian elimination by left row operations yields a left $\mathfrak B$-basis $g_1(x),\ldots,g_t(x)$ of $V$. Since the pivot columns are pairwise distinct, so are the degrees $d_i=\deg g_i<d$. Let $c_i\in\mathfrak B^\times$ be the leading coefficient of $g_i$ and consider the $t\times t$ polynomial matrix
\begin{equation}\label{eq:folded-matrix}
 M(x)=
 \begin{pmatrix}
  g_1(x)&g_1(\gamma x)&\cdots&g_1(\gamma^{t-1}x)\\
  g_2(x)&g_2(\gamma x)&\cdots&g_2(\gamma^{t-1}x)\\
  \vdots&\vdots&\ddots&\vdots\\
  g_t(x)&g_t(\gamma x)&\cdots&g_t(\gamma^{t-1}x)
 \end{pmatrix}.
\end{equation}

Since $\gamma$ is central, it follows from~\eqref{eq:folded-homomorphism} and~\eqref{eq:folded-matrix} that the coefficient of $x^{d_i}$ in the $(i,j)$ block of $\widehat M(x)$ is $\gamma^{(j-1)d_i}\rho(c_i)$. Thus the matrix of row leading coefficients is
\begin{equation}\label{eq:folded-leading-coefficients}
 \diag\bigl(\rho(c_1),\ldots,\rho(c_t)\bigr)
 \left(
 \begin{pmatrix}
  1&\gamma^{d_1}&\cdots&(\gamma^{d_1})^{t-1}\\
  1&\gamma^{d_2}&\cdots&(\gamma^{d_2})^{t-1}\\
  \vdots&\vdots&\ddots&\vdots\\
  1&\gamma^{d_t}&\cdots&(\gamma^{d_t})^{t-1}
 \end{pmatrix}
 \otimes\Id_r
 \right).
\end{equation}
The elements $\gamma^{d_1},\ldots,\gamma^{d_t}$ are pairwise distinct, since the $d_i$ are distinct with $0\le d_i<d$ and $\gamma$ has multiplicative order at least $d$. Thus the $t\times t$ Vandermonde matrix in the second factor of~\eqref{eq:folded-leading-coefficients} is invertible, and hence so is the second factor itself. Since each $\rho(c_i)$ is also invertible, the matrix of row leading coefficients is invertible. Its determinant is the coefficient of $x^{r(d_1+\cdots+d_t)}$ in $\det\widehat M(x)$. In particular,
\begin{equation}\label{eq:folded-determinant-degree}
 \det\widehat M(x)\ne0,\qquad
 \deg\det\widehat M(x)=r\sum_{i=1}^t d_i\le rt(d-1).
\end{equation}

Changing the left $\mathfrak B$-basis of $V$ replaces $M(x)$ by $CM(x)$ for some invertible $C\in\Mat_t(\mathfrak B)$. Since~\eqref{eq:folded-homomorphism} is an algebra homomorphism, this induces left multiplication of $\widehat M(x)$ by the invertible matrix $\widehat C\in\Mat_{rt}(\operatorname{Cent}(\mathfrak B))$. This multiplies $\det\widehat M(x)$ by the nonzero constant $\det\widehat C$ and hence preserves the multiplicities of its roots.

Fix a stretch $S\in\mathscr S$ of length at least $t$. Choose a left $\mathfrak B$-basis $g_1^{(S)}(x),\ldots,g_t^{(S)}(x)$ of $V$ whose first $\dim_{\mathfrak B}V_S$ elements form a basis of $V_S$. Let $C\in\Mat_t(\mathfrak B)$ be the corresponding change-of-basis matrix, so that $g_i^{(S)}(x)=\sum_{k=1}^t C_{ik}g_k(x)$.
Let $\alpha$ be any of the first $|S|-t+1$ entries of $S$. Since $S$ consists of consecutive powers of $\gamma$, the $t$ consecutive entries of $S$ beginning at $\alpha$ are $\alpha,\gamma\alpha,\ldots,\gamma^{t-1}\alpha$. Thus, by~\eqref{eq:folded-matrix}, for $1\le i\le\dim_{\mathfrak B}V_S$ and $1\le j\le t$,
\begin{equation}\label{eq:folded-vanishing}
 (CM(\alpha))_{ij}
 =\sum_{k=1}^t C_{ik}g_k(\gamma^{j-1}\alpha)
 =g_i^{(S)}(\gamma^{j-1}\alpha)
 =0,
\end{equation}
where the last equality follows from $g_i^{(S)}\in V_S$.

Since $\alpha$ is a power of $\gamma$, it is central, so evaluating at $\alpha$ commutes with applying $\rho$ to the coefficients. Consequently, \eqref{eq:folded-vanishing} implies that the first $r\dim_{\mathfrak B}V_S$ rows of $\widehat C\widehat M(\alpha)$ vanish. Each entry in the corresponding rows of $\widehat C\widehat M(x)$ is divisible by $x-\alpha$. Since $\det(\widehat C\widehat M(x))=\det\widehat C\cdot\det\widehat M(x)$ and $\det\widehat C$ is a nonzero constant, it follows that
\begin{equation}\label{eq:folded-divisibility}
 (x-\alpha)^{r\dim_{\mathfrak B}V_S}\mid\det\widehat M(x).
\end{equation}

The $|S|-t+1$ starting points of each such stretch are distinct, and the stretches are pairwise disjoint. Summing the multiplicity bounds in~\eqref{eq:folded-divisibility} and applying~\eqref{eq:folded-determinant-degree} gives
\[
 r\sum_{\substack{S\in\mathscr S\\|S|\ge t}}(|S|-t+1)\dim_{\mathfrak B}V_S
 \le\deg\det\widehat M(x)\le rt(d-1).
\]
Dividing by $r$ yields~\eqref{eq:polynomial-vanishing}.
\end{proof}

We now choose the stretches in Construction~\ref{con:rectangular-substitution} to obtain the converse of the second assertion of Lemma~\ref{lem:rectangular-obstruction} over $\mathfrak B_F$.
By our choice of $\gamma$, its first $(m_0+1)b_{\mathrm r}+b_{\mathrm c}$ positive powers of $\gamma$ are pairwise distinct. In increasing order of exponent, partition these powers into the input stretch $\mathscr S_{\mathrm{in}}$ of length $b_{\mathrm c}$, the output stretch $\mathscr S_{\mathrm{out}}$ of length $b_{\mathrm r}$, and the $m_0$ private stretches $\mathscr S_0,\ldots,\mathscr S_{m_0-1}$, each of length $b_{\mathrm r}$. Apply Construction~\ref{con:rectangular-substitution} to these stretches to obtain the tuple $H=(H_0,\ldots,H_{m_0-1})$ of $b_{\mathrm r}\times b_{\mathrm c}$ matrices over $F$.

\begin{proposition}\label{prop:rectangular-test}
Let $A$ be an affine linear pencil of size $a\le s$ with coefficient matrices $A_0,\ldots,A_{m_0-1}\in\Mat_a(\mathfrak B)$. For the tuple $H$ constructed above, $A_{\mathrm{rect}}(H)$ is injective over $\mathfrak B_F$ if and only if $A_0,\ldots,A_{m_0-1}$ admit no shrunk subspace in $\mathfrak B_F^a$.
\end{proposition}

\begin{proof}
The forward implication follows from Lemma~\ref{lem:rectangular-obstruction} applied over $\mathfrak B_F$, since~\eqref{eq:rectangular-row-bound} holds. For the converse, suppose that $A_0,\ldots,A_{m_0-1}$ admit no shrunk subspace. That is,
\begin{equation}\label{eq:no-dimension-loss}
 \dim_{\mathfrak B_F}\left(\sum_{i=0}^{m_0-1}A_i\mathcal U\right)\ge\dim_{\mathfrak B_F}\mathcal U
\end{equation}
for every right subspace $\mathcal U\subseteq\mathfrak B_F^a$.

Suppose for contradiction that $A_{\mathrm{rect}}(H)$ is not injective. Under the identification preceding~\eqref{eq:rectangular-component}, choose a nonzero tuple $(u_1,\ldots,u_{b_{\mathrm c}})\in\ker A_{\mathrm{rect}}(H)$ and put $U=(u_1\ \cdots\ u_{b_{\mathrm c}})\in\Mat_{a\times b_{\mathrm c}}(\mathfrak B_F)$. Since the entries of each $H_i$ lie in $F\subseteq\operatorname{Cent}(\mathfrak B_F)$, \eqref{eq:rectangular-component} identifies the $j$th component of $A_{\mathrm{rect}}(H)(u_1,\ldots,u_{b_{\mathrm c}})$ with the $j$th column of $\sum_{i=0}^{m_0-1}A_iUH_i^{\mathsf T}$. Since each of these components vanishes, we obtain
\begin{equation}\label{eq:rectangular-kernel}
 \sum_{i=0}^{m_0-1} A_iUH_i^{\mathsf T}=0.
\end{equation}

Let $\mathcal U\subseteq\mathfrak B_F^a$ be the right column space of $U$ and $\mathcal R\subseteq\Mat_{1\times b_{\mathrm c}}(\mathfrak B_F)$ its left row space. Since left row rank equals right column rank over a division algebra, we have
\[
 1\le\dim_{\mathfrak B_F}\mathcal R=\dim_{\mathfrak B_F}\mathcal U\le a\le s.
\]
We will apply~\eqref{eq:no-dimension-loss} to $\mathcal U$ and use $\mathcal R$ to construct a space of polynomials that violates the bound in Lemma~\ref{lem:polynomial-vanishing}.

For each $0\le i<m_0$, as the row vector $z$ ranges over $\mathcal R$, the polynomial $f_i$ defined immediately before~\eqref{eq:rectangular-evaluation} ranges over the left $\mathfrak B_F$-space
\[
 V_i=\left\{\sum_{j=1}^{b_{\mathrm c}}z_jL_{i,j}(x)\ \middle|\ (z_1,\ldots,z_{b_{\mathrm c}})\in \mathcal R\right\}\subseteq\mathfrak B_F[x].
\]
Evaluating $f_i$ at the successive points of $\mathscr S_{\mathrm{in}}$ recovers $z$, so evaluation on $\mathscr S_{\mathrm{in}}$ gives an isomorphism from $V_i$ to $\mathcal R$. In particular, $\dim_{\mathfrak B_F}V_i=\dim_{\mathfrak B_F}\mathcal R=\dim_{\mathfrak B_F}\mathcal U$. Put $V=V_0+\cdots+V_{m_0-1}$. Then
\begin{equation}\label{eq:interpolant-dimensions}
 \dim_{\mathfrak B_F}\mathcal U\le\dim_{\mathfrak B_F}V\le m_0\dim_{\mathfrak B_F}\mathcal U.
\end{equation}
By Construction~\ref{con:rectangular-substitution}, each $L_{i,j}$ has degree below $b_{\mathrm c}+|\mathscr S_i|=b_{\mathrm c}+b_{\mathrm r}$, as does every polynomial in~$V$.

For each stretch $S\in\mathscr S$, recall that $V_S$ consists of the polynomials in $V$ that vanish on $S$. Evaluation on $\mathscr S_{\mathrm{in}}$ maps each $V_i$ onto $\mathcal R$, so it also maps $V$ onto $\mathcal R$. Since its kernel is $V_{\mathscr S_{\mathrm{in}}}$, the rank-nullity theorem gives
\begin{equation}\label{eq:input-stretch}
 \dim_{\mathfrak B_F}V_{\mathscr S_{\mathrm{in}}}=\dim_{\mathfrak B_F}V-\dim_{\mathfrak B_F}\mathcal R=\dim_{\mathfrak B_F}V-\dim_{\mathfrak B_F}\mathcal U.
\end{equation}
On each private stretch $\mathscr S_i$, every polynomial in $V_i$ vanishes by the definition of the $L_{i,j}$. Thus $V_i\subseteq V_{\mathscr S_i}$ and $\dim_{\mathfrak B_F}V_{\mathscr S_i}\ge\dim_{\mathfrak B_F}V_i=\dim_{\mathfrak B_F}\mathcal U$.

To bound $\dim_{\mathfrak B_F}V_{\mathscr S_{\mathrm{out}}}$, we first bound the rank of evaluation on $\mathscr S_{\mathrm{out}}$. By~\eqref{eq:rectangular-evaluation}, evaluation on $\mathscr S_{\mathrm{out}}$ maps $V_i$ onto $\{rH_i^{\mathsf T}\mid r\in\mathcal R\}$. Since $V=V_0+\cdots+V_{m_0-1}$, the image of $V$ under evaluation is the sum of these images, which is precisely the image of the left $\mathfrak B_F$-linear map
\begin{equation}\label{eq:row-output}
 \mathcal R^{m_0}\longrightarrow\Mat_{1\times b_{\mathrm r}}(\mathfrak B_F),\qquad
 (r_0,\ldots,r_{m_0-1})\longmapsto\sum_{i=0}^{m_0-1}r_iH_i^{\mathsf T}.
\end{equation}

We claim that the left row space of the block matrix $(A_0U\ \cdots\ A_{m_0-1}U)$ is contained in the kernel of~\eqref{eq:row-output}. By left $\mathfrak B_F$-linearity, it suffices to check this for each row. Each row of $A_iU$ is a left linear combination of the rows of $U$ and hence belongs to $\mathcal R$. Applying~\eqref{eq:row-output} to the $j$th row of the block matrix therefore gives the $j$th row of $\sum_{i=0}^{m_0-1}A_iUH_i^{\mathsf T}$, which vanishes by~\eqref{eq:rectangular-kernel}. This proves the claim.

The right column space of the block matrix is $\sum_{i=0}^{m_0-1}A_i\mathcal U$, which has dimension at least $\dim_{\mathfrak B_F}\mathcal U$ by~\eqref{eq:no-dimension-loss}. By our claim and the equality of left row rank and right column rank, the kernel of~\eqref{eq:row-output} has dimension at least $\dim_{\mathfrak B_F}\mathcal U$. Since $\dim_{\mathfrak B_F}\mathcal R^{m_0}=m_0\dim_{\mathfrak B_F}\mathcal U$, the map~\eqref{eq:row-output} has rank at most $(m_0-1)\dim_{\mathfrak B_F}\mathcal U$. Evaluation of $V$ on $\mathscr S_{\mathrm{out}}$ has the same rank. The rank-nullity theorem therefore gives $\dim_{\mathfrak B_F}V_{\mathscr S_{\mathrm{out}}}\ge\dim_{\mathfrak B_F}V-(m_0-1)\dim_{\mathfrak B_F}\mathcal U$. Thus,
\begin{equation}\label{eq:long-stretches}
 \dim_{\mathfrak B_F}V_{\mathscr S_{\mathrm{out}}}+\sum_{i=0}^{m_0-1}\dim_{\mathfrak B_F}V_{\mathscr S_i}
 \ge \dim_{\mathfrak B_F}V-(m_0-1)\dim_{\mathfrak B_F}\mathcal U+m_0\dim_{\mathfrak B_F}\mathcal U
 =\dim_{\mathfrak B_F}V+\dim_{\mathfrak B_F}\mathcal U.
\end{equation}

Using the upper bound in~\eqref{eq:interpolant-dimensions} and $\dim_{\mathfrak B_F}\mathcal U\le s$, we obtain
\begin{equation}\label{eq:rectangular-dimension-bound}
 2(\dim_{\mathfrak B_F}V)^2
 \le 2m_0^2(\dim_{\mathfrak B_F}\mathcal U)^2
 \le 2m_0^2s\dim_{\mathfrak B_F}\mathcal U
 =e\dim_{\mathfrak B_F}\mathcal U.
\end{equation}

A basis of $\mathfrak B$ over its center spans $\mathfrak B_F$ over $\operatorname{Cent}(\mathfrak B_F)$. We may therefore apply Lemma~\ref{lem:polynomial-vanishing} to $\mathfrak B_F$ with $t=\dim_{\mathfrak B_F}V$ and $d=b_{\mathrm c}+b_{\mathrm r}$. The order of $\gamma$ exceeds $d$, and each stretch in~\eqref{eq:long-stretches} has length $b_{\mathrm r}$. By~\eqref{eq:interpolant-dimensions}, $\dim_{\mathfrak B_F}V\le m_0s<b_{\mathrm r}$. Thus,
\[
 \begin{aligned}
 &(b_{\mathrm c}+b_{\mathrm r}-1)\dim_{\mathfrak B_F}V\ge\sum_{S\in\mathscr S}(|S|-\dim_{\mathfrak B_F}V+1)\dim_{\mathfrak B_F}V_S\\
 &\qquad\ge(b_{\mathrm r}-\dim_{\mathfrak B_F}V+1)(\dim_{\mathfrak B_F}V+\dim_{\mathfrak B_F}\mathcal U)+(b_{\mathrm c}-\dim_{\mathfrak B_F}V+1)(\dim_{\mathfrak B_F}V-\dim_{\mathfrak B_F}\mathcal U)\\
 &\qquad=(b_{\mathrm c}+b_{\mathrm r}+2)\dim_{\mathfrak B_F}V+e\dim_{\mathfrak B_F}\mathcal U-2(\dim_{\mathfrak B_F}V)^2\\
 &\qquad\ge(b_{\mathrm c}+b_{\mathrm r}+2)\dim_{\mathfrak B_F}V,
 \end{aligned}
\]
where the first inequality follows from~\eqref{eq:polynomial-vanishing}, the second from~\eqref{eq:input-stretch} and~\eqref{eq:long-stretches}, the equality from $b_{\mathrm r}-b_{\mathrm c}=e$, and the last inequality from~\eqref{eq:rectangular-dimension-bound}. Hence $3\dim_{\mathfrak B_F}V\le0$. This contradicts~\eqref{eq:interpolant-dimensions} since $\dim_{\mathfrak B_F}\mathcal U\ge1$.
\end{proof}

\subsection{A square test}\label{subsec:square-test}

We now construct the tuple of square matrices sought at the beginning of Section~\ref{sec:rank}. More precisely, we seek a tuple $T$ of $h_*\times h_*$ matrices over $K$ such that, for every positive multiple $h$ of $h_*$, $A(T)$ is invertible if and only if $A$ is invertible at a tuple of $h\times h$ matrices whose entries are independent central indeterminates over $\mathfrak B$.

Let $H=(H_0,\ldots,H_{m_0-1})$ be the tuple of rectangular matrices over $F$ from Proposition~\ref{prop:rectangular-test}. Suppose that the coefficient matrices $A_0,\ldots,A_{m_0-1}$ admit no shrunk subspace in $\mathfrak B_F^a$. By Proposition~\ref{prop:rectangular-test}, $A_{\mathrm{rect}}(H)$ is injective over $\mathfrak B_F$ and hence has rank $ab_{\mathrm c}$. Appending $b_{\mathrm r}-b_{\mathrm c}$ zero columns to each $H_i$ gives square matrices $(H_i\;\;0)\in\Mat_{b_{\mathrm r}}(F)$. The resulting square substitution has the same rank as $A_{\mathrm{rect}}(H)$. Its kernel therefore has dimension
\[
 ab_{\mathrm r}-ab_{\mathrm c}=a(b_{\mathrm r}-b_{\mathrm c})<ab_{\mathrm r}/s\le b_{\mathrm r},
\]
where the strict inequality follows from~\eqref{eq:rectangular-row-bound}.

We will deform the matrices $(H_i\;\;0)$ using a central indeterminate $z$, recovering them at $z=1_{\mathfrak B}$ up to a simultaneous change of basis. A Frobenius symmetry will allow us to choose a single value of $z$ in a finite extension of $F$ that works for every such pencil. Indeed, singularity at this value would give a nonzero kernel over the rational function division ring. Specializing at $z=1_{\mathfrak B}$ bounds the dimension of this kernel by $a(b_{\mathrm r}-b_{\mathrm c})<b_{\mathrm r}$, while the same Frobenius symmetry forces it to be divisible by $b_{\mathrm r}$.

We first record the properties of determinant orders needed to establish this divisibility.

Let $D$ be a division ring equipped with a valuation $\mu\colon D^\times\to\Gamma_\mu$, and set $\mu(0)=+\infty$. As in Section~\ref{subsec:three-descriptions}, we call an element of $D$ \emph{integral} if it has nonnegative valuation. A matrix over $D$ is \emph{integral} if all its entries are integral. For such a matrix $M$, write $\overline M$ for its entrywise reduction over the residue division ring of $D$.

Let $M\in\mathrm{GL}_n(D)$, and let $p_1,\ldots,p_n$ and $\rho$ be the pivots and permutation in the Bruhat normal form~\eqref{eq:bruhat-pivots} of $M$ in the original row order, as in Definition~\ref{def:pivot-valuations}. Recall that the \emph{Dieudonn\'e determinant} of $M$ is the class of $\operatorname{sgn}(\rho)p_1\cdots p_n$ in $D^\times/[D^\times,D^\times]$~\cite[Th\'eor\`eme~1 and \S7]{Die43}, \cite[\S20, Definitions~1 and~3]{Dra83}.

The \emph{determinant order} $\orddet_\mu M$ is the valuation of any representative of the Dieudonn\'e determinant of $M$. This is well defined since $\mu$ vanishes on every multiplicative commutator. Since $\mu(-1)=0$, we have
\begin{equation}\label{eq:det-order-pivots}
 \orddet_\mu M=\mu\bigl(\operatorname{sgn}(\rho)p_1\cdots p_n\bigr)=\sum_{i=1}^n\mu(p_i).
\end{equation}
For singular $M$, put $\orddet_\mu M=+\infty$. Over a field, $\orddet_\mu M=\mu(\det M)$.

\begin{lemma}\label{lem:det-order}
Let $M_1,M_2\in\Mat_n(D)$. Then
\[
 \orddet_\mu(M_1M_2)=\orddet_\mu M_1+\orddet_\mu M_2.
\]
Moreover, if $M_1$ is integral, then $\orddet_\mu M_1\ge 0$, with equality if and only if $\overline M_1$ is invertible.
\end{lemma}

\begin{proof}
The first assertion follows from the multiplicativity of the Dieudonn\'e determinant~\cite[\S20, Corollary~1]{Dra83} and our convention for singular matrices. For the second assertion, see Oki~\cite[Propositions~3.9 and~3.10]{Oki23}. Although Oki considers real-valued valuations, the same argument applies to arbitrary totally ordered abelian value groups. Indeed, choosing a nonzero pivot of minimum valuation at each step diagonalizes an integral matrix by elementary operations that preserve determinant order and remain invertible after reduction. The assertion is immediate for diagonal matrices.
\end{proof}

We describe the deformation for an arbitrary tuple $H=(H_0,\ldots,H_{m_0-1})$ of $b_{\mathrm r}\times b_{\mathrm c}$ matrices over $F$ with $1\le b_{\mathrm c}\le b_{\mathrm r}$. As above, append $b_{\mathrm r}-b_{\mathrm c}$ zero columns to each $H_i$ to obtain $(H_i\;\;0)\in\Mat_{b_{\mathrm r}}(F)$.

We first make a simultaneous change of basis so that the Frobenius automorphism acts on the resulting matrices by cyclically permuting their rows and columns. Fix an algebraic closure $\overline F$ of $F$, and let $\operatorname{Frob}_F\colon\overline F\to\overline F$ denote the Frobenius automorphism $c\mapsto c^{|F|}$. Whenever $\operatorname{Frob}_F$ is defined on the entries of a matrix $M=(m_{ij})$, we write ${\operatorname{Frob}_{F,*}(M)=\bigl(\operatorname{Frob}_F(m_{ij})\bigr)_{i,j}}$.

To obtain a cycle of length $b_{\mathrm r}$, let $F^{(b_{\mathrm r})}$ be the unique extension of $F$ of degree $b_{\mathrm r}$ in $\overline F$, and choose $\alpha$ with $F^{(b_{\mathrm r})}=F(\alpha)$. Let $\mathsf V_\alpha\in\Mat_{b_{\mathrm r}}(F^{(b_{\mathrm r})})$ have first row $(1,\alpha,\ldots,\alpha^{b_{\mathrm r}-1})$, with each subsequent row obtained by applying $\operatorname{Frob}_{F,*}$ to the preceding row. Thus $\mathsf V_\alpha$ is the Vandermonde matrix associated with the $b_{\mathrm r}$ distinct conjugates of $\alpha$ over $F$ and is therefore invertible.

For $0\le i<m_0$, put
\[
 M_i=\mathsf V_\alpha(H_i\;\;0)\mathsf V_\alpha^{-1}.
\]
We now multiply the entries of $M_i$ strictly above the diagonal by a central indeterminate $z$, obtaining the matrix $Q_i(z)\in\Mat_{b_{\mathrm r}}(F^{(b_{\mathrm r})}[z])$ given by
\begin{equation}\label{eq:cyclic-deformation}
 (Q_i(z))_{pq}=
 \begin{cases}
  (M_i)_{pq}&\text{if }p\ge q,\\
  z(M_i)_{pq}&\text{if }p<q.
 \end{cases}
\end{equation}

\begin{lemma}\label{lem:cyclic-kernel}
Let $A_0,\ldots,A_{m_0-1}\in\Mat_a(\mathfrak B)$, where $1\le a\le s$, and suppose that $0\le b_{\mathrm r}-b_{\mathrm c}<b_{\mathrm r}/s$. Let $d_z>sb_{\mathrm r}$ be a multiple of $b_{\mathrm r}$. The extension $F^{(d_z)}$ of $F$ of degree $d_z$ in $\overline F$ then contains $F^{(b_{\mathrm r})}$. Choose $\beta$ with $F^{(d_z)}=F(\beta)$. For every tuple $H$ of $b_{\mathrm r}\times b_{\mathrm c}$ matrices over $F$ for which $A_{\mathrm{rect}}(H)$ is injective over $\mathfrak B_F$, the matrices in~\eqref{eq:cyclic-deformation} satisfy
\[
 \sum_{i=0}^{m_0-1} A_i\otimes Q_i(\beta)\ \in\ \mathrm{GL}_{ab_{\mathrm r}}(\mathfrak B_{F^{(d_z)}}).
\]
\end{lemma}

\begin{proof}
Put
\[
 A_{\mathrm{sq}}(z)=\sum_{i=0}^{m_0-1}A_i\otimes Q_i(z)
 \in\Mat_{ab_{\mathrm r}}(\mathfrak B_{F^{(d_z)}}[z]).
\]
By~\eqref{eq:cyclic-deformation},
\[
 A_{\mathrm{sq}}(1_{\mathfrak B})=(\Id_a\otimes\mathsf V_\alpha)
 \left(\sum_{i=0}^{m_0-1}A_i\otimes(H_i\;\;0)\right)
 (\Id_a\otimes\mathsf V_\alpha^{-1}).
\]
Deleting the last $b_{\mathrm r}-b_{\mathrm c}$ columns of each block column of the middle matrix gives $A_{\mathrm{rect}}(H)$. By hypothesis, $A_{\mathrm{rect}}(H)$ is injective over $\mathfrak B_F$ and hence has rank $ab_{\mathrm c}$, the number of its columns. It remains injective over $\mathfrak B_{F^{(d_z)}}$, since a left inverse over $\mathfrak B_F$ is also a left inverse over $\mathfrak B_{F^{(d_z)}}$. Since the deleted columns are zero and conjugation preserves rank, we have $\rank A_{\mathrm{sq}}(1_{\mathfrak B})=ab_{\mathrm c}$, and hence
\begin{equation}\label{eq:cyclic-kernel-bound}
 \dim_{\mathfrak B_{F^{(d_z)}}}\ker A_{\mathrm{sq}}(1_{\mathfrak B})=a(b_{\mathrm r}-b_{\mathrm c})<b_{\mathrm r}.
\end{equation}

Restrict $\operatorname{Frob}_F$ to $F^{(d_z)}$ and extend it to $\mathfrak B_{F^{(d_z)}}[z]$ by fixing $z$ and every element of $\mathfrak B$. As in Section~\ref{subsec:generic-matrices}, let $J_z$ be the $b_{\mathrm r}\times b_{\mathrm r}$ matrix sending the standard basis vector $e_j$ to $e_{j+1}$ for $j<b_{\mathrm r}$ and $e_{b_{\mathrm r}}$ to $ze_1$. For $J(z)=\Id_a\otimes J_z$ we claim that
\begin{equation}\label{eq:kernel-frobenius}
 A_{\mathrm{sq}}(z)J(z)=J(z)\operatorname{Frob}_{F,*}(A_{\mathrm{sq}}(z)).
\end{equation}

Applying $\operatorname{Frob}_{F,*}$ to $\mathsf V_\alpha$ replaces each row by the next one cyclically, so $\operatorname{Frob}_{F,*}(\mathsf V_\alpha)=J_{1_{\mathfrak B}}^{-1}\mathsf V_\alpha$. Since the entries of $H_i$ lie in $F$, we have $\operatorname{Frob}_{F,*}(H_i)=H_i$ and hence $\operatorname{Frob}_{F,*}(M_i)=J_{1_{\mathfrak B}}^{-1}M_iJ_{1_{\mathfrak B}}$. Thus $J_{1_{\mathfrak B}}\operatorname{Frob}_{F,*}(M_i)e_j$ is the column of $M_i$ following column $j$ in cyclic order.

Passing from $M_i$ to $Q_i(z)$ multiplies the first $j-1$ entries of column $j$ by $z$. After the cyclic shift these factors occur in positions $2,\ldots,j$. Using $J_z$ in place of $J_{1_{\mathfrak B}}$ contributes a factor of $z$ in the first position as well. Hence
\[
 J_z\operatorname{Frob}_{F,*}(Q_i(z))e_j
 =\begin{cases}
 Q_i(z)e_{j+1}&\text{if }j<b_{\mathrm r},\\
 zQ_i(z)e_1&\text{if }j=b_{\mathrm r}.
 \end{cases}
\]
In both cases the right-hand side is $Q_i(z)J_ze_j$. Since $\operatorname{Frob}_F$ fixes $\mathfrak B$ pointwise, $\operatorname{Frob}_{F,*}(A_i)=A_i$ for every $i$. This proves the claim in~\eqref{eq:kernel-frobenius}.

Suppose for contradiction that $A_{\mathrm{sq}}(\beta)$ is singular. We will use~\eqref{eq:kernel-frobenius} twice, first to produce a nonzero column vector $p(z)\in\Mat_{ab_{\mathrm r}\times 1}\bigl(\mathfrak B_{F^{(d_z)}}[z]\bigr)$ satisfying $A_{\mathrm{sq}}(z)p(z)=0$, and then to show that the dimension of the right kernel of $A_{\mathrm{sq}}(z)$ over $\mathfrak B_{F^{(d_z)}}(z)$ is divisible by $b_{\mathrm r}$.

Since $\beta$ has degree $d_z>sb_{\mathrm r}\ge ab_{\mathrm r}$ over $F$, the $ab_{\mathrm r}+1$ powers $\beta^{|F|^i}$ for $0\le i\le ab_{\mathrm r}$ are distinct nonzero central elements. Evaluating~\eqref{eq:kernel-frobenius} at $\beta^{|F|^{i+1}}$ gives
\[
 A_{\mathrm{sq}}\bigl(\beta^{|F|^{i+1}}\bigr)J\bigl(\beta^{|F|^{i+1}}\bigr)
 =J\bigl(\beta^{|F|^{i+1}}\bigr)\operatorname{Frob}_{F,*}\bigl(A_{\mathrm{sq}}(\beta^{|F|^i})\bigr)
 \qquad\text{for }0\le i<ab_{\mathrm r}.
\]
Since $J$ is invertible at each of these powers and $A_{\mathrm{sq}}(\beta)$ is singular, it follows by induction that $A_{\mathrm{sq}}(\beta^{|F|^i})$ is singular for every $0\le i\le ab_{\mathrm r}$.

Consider the column vectors
\[
 p(z)=\sum_{j=0}^{ab_{\mathrm r}-1}p_jz^j
 \in\Mat_{ab_{\mathrm r}\times 1}\bigl(\mathfrak B_{F^{(d_z)}}[z]\bigr),
 \qquad
 p_j\in\Mat_{ab_{\mathrm r}\times 1}\bigl(\mathfrak B_{F^{(d_z)}}\bigr).
\]
Since the $ab_{\mathrm r}$ coefficient vectors $p_j$ can be chosen independently, these columns form a right vector space of dimension $(ab_{\mathrm r})^2$ over $\mathfrak B_{F^{(d_z)}}$.

Since the powers of $\beta$ are central, we obtain a right linear map
\begin{equation}\label{eq:cyclic-evaluation}
 p\longmapsto\Bigl(A_{\mathrm{sq}}\bigl(\beta^{|F|^i}\bigr)p\bigl(\beta^{|F|^i}\bigr)\Bigr)_{i=0}^{ab_{\mathrm r}}
 \ \in\ \prod_{i=0}^{ab_{\mathrm r}}\operatorname{im}A_{\mathrm{sq}}\bigl(\beta^{|F|^i}\bigr).
\end{equation}
Each of the $ab_{\mathrm r}+1$ factors in this product is the image of a singular $ab_{\mathrm r}\times ab_{\mathrm r}$ matrix. Thus the map has rank at most $(ab_{\mathrm r}+1)(ab_{\mathrm r}-1)=(ab_{\mathrm r})^2-1$, so its kernel is nontrivial by the rank-nullity theorem.

By~\eqref{eq:cyclic-deformation}, the entries of each $Q_i(z)$ and hence of $A_{\mathrm{sq}}(z)$ have degree at most one. For every $p$ in the domain of~\eqref{eq:cyclic-evaluation}, the entries of $p(z)$ have degree at most $ab_{\mathrm r}-1$, so each entry of $A_{\mathrm{sq}}(z)p(z)$ has degree at most $ab_{\mathrm r}$. By~\eqref{eq:cyclic-evaluation}, $p$ belongs to the kernel if and only if each such entry vanishes at the $ab_{\mathrm r}+1$ distinct central elements $\beta^{|F|^i}$ for $0\le i\le ab_{\mathrm r}$. By the degree bound, this is equivalent to $A_{\mathrm{sq}}(z)p(z)=0$.

Let $\ord_{z-1_{\mathfrak B}}\colon\mathfrak B_{F^{(d_z)}}(z)^\times\to\mathbb Z$ be the Gauss valuation of Lemma~\ref{lem:gauss-valuation} that is trivial on nonzero constants and assigns value one to $z-1_{\mathfrak B}$. Since $z=1_{\mathfrak B}+(z-1_{\mathfrak B})$, the element $z$ is integral with reduction $1_{\mathfrak B}$. Every polynomial in $\mathfrak B_{F^{(d_z)}}[z]$ is therefore integral, and its reduction is obtained by evaluating it at $z=1_{\mathfrak B}$. In particular, $A_{\mathrm{sq}}(z)$ is integral with reduction $A_{\mathrm{sq}}(1_{\mathfrak B})$.

As established in the proof of~\eqref{eq:cyclic-kernel-bound}, $A_{\mathrm{sq}}(1_{\mathfrak B})$ has rank $ab_{\mathrm c}$. Choose an invertible $ab_{\mathrm c}\times ab_{\mathrm c}$ submatrix of $A_{\mathrm{sq}}(1_{\mathfrak B})$. The corresponding submatrix of $A_{\mathrm{sq}}(z)$ is integral with invertible reduction, so by Lemma~\ref{lem:det-order} its determinant order with respect to $\ord_{z-1_{\mathfrak B}}$ is zero. It is therefore invertible over $\mathfrak B_{F^{(d_z)}}(z)$. Thus
\begin{equation}\label{eq:cyclic-rank-comparison}
 \rank A_{\mathrm{sq}}(z)\ge\rank A_{\mathrm{sq}}(1_{\mathfrak B}).
\end{equation}
Consequently,
\begin{equation}\label{eq:cyclic-nullity-bound}
 0<\dim_{\mathfrak B_{F^{(d_z)}}(z)}\ker A_{\mathrm{sq}}(z)
 \le\dim_{\mathfrak B_{F^{(d_z)}}}\ker A_{\mathrm{sq}}(1_{\mathfrak B})<b_{\mathrm r},
\end{equation}
where the first inequality follows since the kernel of~\eqref{eq:cyclic-evaluation} is nontrivial and is contained in the right kernel of $A_{\mathrm{sq}}(z)$, the second follows by applying the rank-nullity theorem to the two $ab_{\mathrm r}\times ab_{\mathrm r}$ matrices in~\eqref{eq:cyclic-rank-comparison}, and the third is~\eqref{eq:cyclic-kernel-bound}.

We now use~\eqref{eq:kernel-frobenius} a second time to show that $b_{\mathrm r}$ divides $\dim_{\mathfrak B_{F^{(d_z)}}(z)}\ker A_{\mathrm{sq}}(z)$, contradicting~\eqref{eq:cyclic-nullity-bound}. Extend $\operatorname{Frob}_F$ to $\mathfrak B_{F^{(d_z)}}(z)$ by applying it to the numerator and denominator of each right fraction. For every column vector $p\in\Mat_{ab_{\mathrm r}\times 1}\bigl(\mathfrak B_{F^{(d_z)}}(z)\bigr)$, we have
\[
 \begin{aligned}
 A_{\mathrm{sq}}(z)J(z)\operatorname{Frob}_{F,*}(p)
 &=J(z)\operatorname{Frob}_{F,*}(A_{\mathrm{sq}}(z))\operatorname{Frob}_{F,*}(p)\\
 &=J(z)\operatorname{Frob}_{F,*}(A_{\mathrm{sq}}(z)p),
 \end{aligned}
\]
where the first equality follows from~\eqref{eq:kernel-frobenius} and the second from multiplicativity of $\operatorname{Frob}_F$. Thus $\phi(p)=J(z)\operatorname{Frob}_{F,*}(p)$ defines a map from $\ker A_{\mathrm{sq}}(z)$ to itself.

Since $\operatorname{Frob}_{F,*}(J(z))=J(z)$, $\operatorname{Frob}_F^{d_z}=\id$, and $J(z)^{b_{\mathrm r}}=z\Id_{ab_{\mathrm r}}$, we have $\phi^{d_z}(p)=J(z)^{d_z}\operatorname{Frob}_{F,*}^{d_z}(p)=z^{d_z/b_{\mathrm r}}p$. In particular, $\phi$ is bijective.

Fix a right basis $(b_j)_j$ of $\ker A_{\mathrm{sq}}(z)$ over $\mathfrak B_{F^{(d_z)}}(z)$, and write $p=\sum_j b_jx_j$, with coordinate column $x$. We compute the coordinates of $\phi^{d_z}(p)$ in two ways. Since $z$ is central,
\begin{equation}\label{eq:kernel-scalar-coordinates}
 \phi^{d_z}(p)=z^{d_z/b_{\mathrm r}}p=\sum_j b_j\bigl(z^{d_z/b_{\mathrm r}}x_j\bigr).
\end{equation}

On the other hand, let $C$ be the square matrix whose $j$th column is the coordinate column of $\phi(b_j)$ in this basis. Since
\[
 \phi(p)=J(z)\operatorname{Frob}_{F,*}\Bigl(\sum_j b_jx_j\Bigr)=\sum_j\phi(b_j)\operatorname{Frob}_F(x_j),
\]
the map $\phi$ in these coordinates is given by $x\mapsto C\operatorname{Frob}_{F,*}(x)$. In particular, the coordinate column of $\phi^2(p)$ is $C\operatorname{Frob}_{F,*}(C)\operatorname{Frob}_{F,*}^2(x)$. Iterating the coordinate map $d_z$ times, using that $\operatorname{Frob}_{F,*}^{d_z}(x)=x$, and comparing with~\eqref{eq:kernel-scalar-coordinates}, we obtain $C\operatorname{Frob}_{F,*}(C)\cdots\operatorname{Frob}_{F,*}^{d_z-1}(C)x=z^{d_z/b_{\mathrm r}}x$. Since this holds for every $x$, we~conclude~that
\begin{equation}\label{eq:kernel-coordinate-product}
 C\operatorname{Frob}_{F,*}(C)\cdots\operatorname{Frob}_{F,*}^{d_z-1}(C)=z^{d_z/b_{\mathrm r}}\Id_{\dim\ker A_{\mathrm{sq}}(z)}.
\end{equation}

Let $\ord_z\colon\mathfrak B_{F^{(d_z)}}(z)^\times\to\mathbb Z$ be the Gauss valuation of Lemma~\ref{lem:gauss-valuation} that is trivial on nonzero constants and assigns value one to $z$. Since $\operatorname{Frob}_F$ fixes $z$ and acts on the coefficients by an automorphism, we have $\ord_z(\operatorname{Frob}_F(f))=\ord_z(f)$ for every $f\in\mathfrak B_{F^{(d_z)}}(z)^\times$. Applying $\operatorname{Frob}_{F,*}$ to the Bruhat normal form~\eqref{eq:bruhat-pivots} of $C$ applies $\operatorname{Frob}_F$ to each pivot. Thus, by~\eqref{eq:det-order-pivots}, $\orddet_{\ord_z}\bigl(\operatorname{Frob}_{F,*}(C)\bigr)=\orddet_{\ord_z} C$. Applying $\orddet_{\ord_z}$ to both sides of~\eqref{eq:kernel-coordinate-product} and using Lemma~\ref{lem:det-order} therefore gives
\[
 d_z\orddet_{\ord_z} C=(d_z/b_{\mathrm r})\dim_{\mathfrak B_{F^{(d_z)}}(z)}\ker A_{\mathrm{sq}}(z).
\]
Thus $\dim_{\mathfrak B_{F^{(d_z)}}(z)}\ker A_{\mathrm{sq}}(z)=b_{\mathrm r}\orddet_{\ord_z} C$ is an integer multiple of $b_{\mathrm r}$. Our assumption that $A_{\mathrm{sq}}(\beta)$ is singular therefore contradicts~\eqref{eq:cyclic-nullity-bound}. Hence $A_{\mathrm{sq}}(\beta)$ is invertible, as claimed.
\end{proof}

The matrices $Q_i(\beta)$ of Lemma~\ref{lem:cyclic-kernel} have entries in $F^{(d_z)}$. To obtain the tuple of matrices over $K$ sought at the beginning of Section~\ref{sec:rank}, we will first normalize $Q_0(\beta)$, corresponding to the homogenizing variable, to the identity and then apply restriction of scalars.

Let $A$ be an affine linear pencil with coefficients $A_0,\ldots,A_{m_0-1}\in\Mat_a(\mathfrak B)$ and let $S=(S_1,\ldots,S_{m_0-1})$ be a tuple of $h\times h$ matrices with entries in $\operatorname{Cent}(\mathfrak B)$. As in~\eqref{eq:incidence-pencil-evaluation}, we have
\[
 A(S)=A_0\otimes\Id_h+\sum_{i=1}^{m_0-1}A_i\otimes S_i
 =A_{\mathrm{rect}}(\Id_h,S_1,\ldots,S_{m_0-1}).
\]
We use the same convention after extending scalars.

We first record that passing from a finite extension back to $K$ by restriction of scalars preserves invertibility. Let $K\subseteq K_1$ be a finite field extension of degree $d$. For $c\in K_1$, let $\rho(c)\in\Mat_d(K)$ be the matrix of multiplication by $c$ on $K_1$ in a fixed $K$-basis. For $S_i\in\Mat_k(K_1)$, let $\rho_*(S_i)\in\Mat_{kd}(K)$ be the block matrix obtained by replacing each entry $c$ of $S_i$ by $\rho(c)$.

\begin{lemma}\label{lem:restriction-scalars}
Let $A$ be an affine linear pencil of size $a$ over $\mathfrak B$ in $m_0-1$ variables. For every tuple $S=(S_1,\ldots,S_{m_0-1})$ of $k\times k$ matrices over $K_1$, the matrix $A(S)$ is invertible over $\mathfrak B_{K_1}$ if and only if $A\bigl(\rho_*(S_1),\ldots,\rho_*(S_{m_0-1})\bigr)$ is invertible over $\mathfrak B$.
\end{lemma}

\begin{proof}
Under the canonical identification $\mathfrak B_{K_1}^{ak}\cong\mathfrak B^a\otimes_K K_1^k$, $A(S)$ represents the~right~$\mathfrak B_{K_1}$-linear~map
\[
 A_0\otimes\id_{K_1^k}+\sum_{i=1}^{m_0-1}A_i\otimes S_i.
\]
Upon restricting scalars from $K_1$ to $K$ on the second factor, each $S_i$ acts on the $kd$-dimensional $K$-vector space $K_1^k$ by the matrix $\rho_*(S_i)$. Thus, viewed as a right $\mathfrak B$-linear map, the same map is represented by $A\bigl(\rho_*(S_1),\ldots,\rho_*(S_{m_0-1})\bigr)$. Since restriction of scalars preserves and reflects bijectivity, the result follows.
\end{proof}

\begin{construction}\label{con:universal-square}
Given $K$ and positive integers $s,m_0$, we construct a tuple $T=(T_1,\ldots,T_{m_0-1})$ of $h_*\times h_*$ matrices over $K$. Recall from Section~\ref{subsubsec:rectangular-test} that $e=2m_0^2s$ and $b_{\mathrm c}=b_{\mathrm r}-e$. Take $b_{\mathrm r}$ to be the least power of two strictly greater than $se$, and put $b_\gamma=(m_0+1)b_{\mathrm r}+b_{\mathrm c}$. Choose the shortest tower of quadratic extensions from $K$ to a field $F$ satisfying $|F^\times|>b_\gamma^2$, and choose $\gamma\in F^\times$ of multiplicative order greater than $b_\gamma$. With these choices, form the matrices $H_0,\ldots,H_{m_0-1}\in\Mat_{b_{\mathrm r}\times b_{\mathrm c}}(F)$ as specified immediately before Proposition~\ref{prop:rectangular-test}.

Let $d_z$ be the least power of two strictly greater than $sb_{\mathrm r}$, so that $b_{\mathrm r}\mid d_z$. Extend the quadratic tower to $F^{(b_{\mathrm r})}$ and then to $F^{(d_z)}$, choose $\alpha,\beta$ with $F^{(b_{\mathrm r})}=F(\alpha)$ and $F^{(d_z)}=F(\beta)$, and form the matrices $Q_i(z)$ in~\eqref{eq:cyclic-deformation}. Finally, using the multiplication representation defined before Lemma~\ref{lem:restriction-scalars} with $K_1=F^{(d_z)}$, set
\[
 T_i=\rho_*\bigl(Q_i(\beta)Q_0(\beta)^{-1}\bigr)
 \qquad\text{for }1\le i<m_0,
\]
where $h_*=b_{\mathrm r}d_z[F:K]$.
\end{construction}

\begin{lemma}\label{lem:universal-square-complexity}
Let $K$ be a finite field of characteristic two, specified by the multiplication table of a basis over $\F_2$. Let $s,m_0\ge 1$ be integers given in unary.

Construction~\ref{con:universal-square} is well defined. Given these data alone, one can compute $h_*$ and a tuple $T=(T_1,\ldots,T_{m_0-1})$ of $h_*\times h_*$ matrices over $K$ prescribed by Construction~\ref{con:universal-square} in deterministic time polynomial in the total bit length of the input. Moreover,
\[
 h_*=O\bigl(m_0^4s^5(1+\log m_0+\log s)\bigr).
\]
\end{lemma}

\begin{proof}
By Construction~\ref{con:universal-square}, $b_{\mathrm r}\le 2se=4m_0^2s^2$ and $d_z\le 2sb_{\mathrm r}$. Suppose that $F\ne K$. The field immediately preceding $F$ in the quadratic tower has degree $[F:K]/2$ over $K$. By minimality of the tower, its multiplicative group has order at most $b_\gamma^2$. Thus
\[
 2^{[F:K]/2}\le |K|^{[F:K]/2}\le b_\gamma^2+1.
\]
Hence $[F:K]=O(1+\log b_\gamma)$, also when $F=K$. Since $b_\gamma=(m_0+1)b_{\mathrm r}+b_{\mathrm c}=O(m_0^3s^2)$, we obtain
\[
 h_*=b_{\mathrm r}d_z[F:K]\le 2sb_{\mathrm r}^2[F:K]=O\bigl(m_0^4s^5(1+\log m_0+\log s)\bigr).
\]

Suppose the current field has $2^r$ elements. To construct its quadratic extension, we test an $\F_2$-basis for an element $c$ of absolute trace one. We compute $\operatorname{Tr}(x)=\sum_{i=0}^{r-1}x^{2^i}$ by repeated squaring and addition. This nonzero polynomial has degree $2^{r-1}<2^r$, so it cannot vanish on the entire field. By $\F_2$-linearity, some basis element has trace one. Since $\operatorname{Tr}(x^2+x)=0$ for every $x$ in the field, $x^2+x+c$ is irreducible~\cite[Chapter~VI, \S6, Theorem~6.4]{Lan02}. Adjoining a root gives the next field in the tower. For $\alpha$ and $\beta$, take the roots adjoined in the steps producing $F^{(b_{\mathrm r})}$ and $F^{(d_z)}$, respectively. Each root generates the corresponding extension of $F$ because the extension degree is a power of two and every proper intermediate field is therefore contained in the preceding field.

At each step, we obtain an $\F_2$-basis of the next field by appending to the current basis the products of its elements with the adjoined root. Since $[F^{(d_z)}:K]=d_z[F:K]$ is polynomially bounded in $m_0$ and $s$, each field operation in the tower takes deterministic time polynomial in the total bit length of the input.

Consider the $b_\gamma$ polynomials $x-1,x^2-1,\ldots,x^{b_\gamma}-1$. Every element of $F^\times$ of multiplicative order at most $b_\gamma$ is a root of at least one of these polynomials. Since $x^j-1$ has at most $j$ distinct roots in $F$, the number of such elements is at most
\[
 \sum_{j=1}^{b_\gamma} j=\frac{b_\gamma(b_\gamma+1)}{2}\le b_\gamma^2.
\]
Since $|F^\times|>b_\gamma^2$, among any $b_\gamma^2+1$ distinct elements of $F^\times$ there is at least one of multiplicative order greater than $b_\gamma$. We take the first $b_\gamma^2+1$ elements of $F^\times$ in lexicographic order of their coordinates in the $\F_2$-basis obtained from the quadratic tower. For each candidate, we compute its first $b_\gamma$ positive powers successively. We take $\gamma$ to be the first candidate for which none of these powers equals $1$. Since $b_\gamma=O(m_0^3s^2)$, this requires $O(b_\gamma^3)=O(m_0^9s^6)$ field operations.

To see that $Q_0(\beta)$ is invertible, apply Lemma~\ref{lem:cyclic-kernel} with $\mathfrak B=K$, $a=1$, $A_0=1$ and $A_i=0$ for $1\le i<m_0$. Indeed, $0\le b_{\mathrm r}-b_{\mathrm c}=e<b_{\mathrm r}/s$, and $A_{\mathrm{rect}}(H)=H_0$ is injective by the argument following~\eqref{eq:rectangular-evaluation}.

Interpolation at $b_{\mathrm c}+b_{\mathrm r}$ points, constructing the Vandermonde matrix $\mathsf V_\alpha$ and its inverse, forming the cyclic deformations $Q_i(z)$ and the products $Q_i(\beta)Q_0(\beta)^{-1}$, and computing the multiplication matrices $\rho(c)$ in the chosen $K$-basis of $F^{(d_z)}$ all require polynomially many field operations in the tower. By the bound on the bit cost of each field operation, the entire construction takes deterministic time polynomial in the total bit length of the input.
\end{proof}

We now use~\eqref{eq:rectangular-kernel-bound} to show that a shrunk subspace forces a loss of rank at every matrix size.

\begin{lemma}\label{lem:dimension-loss-rank}
Let $A$ be an affine linear pencil with coefficients $A_0,\ldots,A_{m_0-1}\in\Mat_a(\mathfrak B)$. Suppose that for some finite field extension $K\subseteq K_1$ there exists a right subspace $\mathcal U\subseteq \mathfrak B_{K_1}^a$ satisfying
\[
 b_0=\dim_{\mathfrak B_{K_1}}\mathcal U-\dim_{\mathfrak B_{K_1}}\left(\sum_{i=0}^{m_0-1}A_i\mathcal U\right)>0.
\]
Let $h\ge 1$ be an integer and let $\mathsf G=(\mathsf G_1,\ldots,\mathsf G_{m_0-1})$ be a tuple of $h\times h$ matrices whose entries are independent central indeterminates over $\mathfrak B$. Then
\begin{equation}\label{eq:square-rank-loss}
 \rank A(\mathsf G)\le(a-b_0)h,
\end{equation}
where the rank is taken over $\mathfrak B(\mathsf G)$.
\end{lemma}

\begin{proof}
Regard the entries of $\mathsf G_1,\ldots,\mathsf G_{m_0-1}$ as independent central indeterminates over $\mathfrak B_{K_1}$. Extending scalars from $\mathfrak B_{K_1}$ to $\mathfrak B_{K_1}(\mathsf G)$ preserves the dimensions of $\mathcal U$ and $\sum_{i=0}^{m_0-1}A_i\mathcal U$.

The kernel bound~\eqref{eq:rectangular-kernel-bound} holds over any division ring. Apply it to the extension of $\mathcal U$ over $\mathfrak B_{K_1}(\mathsf G)$ with $s=a$, $b_{\mathrm r}=b_{\mathrm c}=h$ and $H=(\Id_h,\mathsf G_1,\ldots,\mathsf G_{m_0-1})$. Since we have substituted $\Id_h$ for the homogenizing variable $Z_0$, we have $A_{\mathrm{rect}}(H)=A(\mathsf G)$. Thus~\eqref{eq:rectangular-kernel-bound} gives $\dim\ker A(\mathsf G)\ge hb_0$, and the rank-nullity theorem gives $\rank A(\mathsf G)\le ah-hb_0=(a-b_0)h$. Since rank is invariant under extension of division rings, \eqref{eq:square-rank-loss} holds over $\mathfrak B(\mathsf G)$ as well.
\end{proof}

The following proposition shows that the tuple $T$ of Construction~\ref{con:universal-square} preserves invertibility for all affine linear pencils of size at most $s$ in $m_0-1$ variables.

\begin{proposition}\label{prop:full}
Let $T$ be the tuple of size $h_*$ and $F$ the finite extension of $K$ from Construction~\ref{con:universal-square}. Let $A$ be an affine linear pencil of size $a\le s$ with coefficients $A_0,\ldots,A_{m_0-1}\in\Mat_a(\mathfrak B)$. Let $h$ be a positive multiple of $h_*$ and let $\mathsf G=(\mathsf G_1,\ldots,\mathsf G_{m_0-1})$ be a tuple of $h\times h$ matrices whose entries are independent central indeterminates over $\mathfrak B$. The following are equivalent.
\begin{enumerate}[label=\textup{(\roman*)},ref=\roman*]
 \item\label{item:full-generic} $A(\mathsf G)$ is invertible over $\mathfrak B(\mathsf G)$.
 \item\label{item:full-tuple} $A(T)$ is invertible.
 \item\label{item:full-no-loss} For every right subspace $\mathcal U\subseteq \mathfrak B_F^a$,
 \[
  \dim_{\mathfrak B_F}\left(\sum_{i=0}^{m_0-1}A_i\mathcal U\right)\ge\dim_{\mathfrak B_F}\mathcal U.
 \]
\end{enumerate}
The same equivalence holds with $\mathfrak B(\pi)$ in place of $\mathfrak B$, where $\pi$ is a central indeterminate.
\end{proposition}

\begin{proof}
We prove $\eqref{item:full-generic}\Rightarrow\eqref{item:full-no-loss}$ by contraposition. Suppose that~\eqref{item:full-no-loss} does not hold. Then $A_0,\ldots,A_{m_0-1}$ admit a shrunk subspace in $\mathfrak B_F^a$. Applying Lemma~\ref{lem:dimension-loss-rank} with $K_1=F$, we obtain $\rank A(\mathsf G)<ah$ by~\eqref{eq:square-rank-loss}. Thus $A(\mathsf G)$ is singular over $\mathfrak B(\mathsf G)$, so~\eqref{item:full-generic} does not hold.

We next prove $\eqref{item:full-no-loss}\Rightarrow\eqref{item:full-tuple}$. Suppose that~\eqref{item:full-no-loss} holds. By Proposition~\ref{prop:rectangular-test}, $A_{\mathrm{rect}}(H)$ is injective over $\mathfrak B_F$. By Lemma~\ref{lem:cyclic-kernel}, $A_{\mathrm{sq}}(\beta)=\sum_{i=0}^{m_0-1}A_i\otimes Q_i(\beta)$ is invertible over $\mathfrak B_{F^{(d_z)}}$. Moreover, $Q_0(\beta)$ is invertible by the proof of Lemma~\ref{lem:universal-square-complexity}. Multiplying on the right by $\Id_a\otimes Q_0(\beta)^{-1}$ gives
\begin{equation}\label{eq:normalized-square-evaluation}
 A_{\mathrm{sq}}(\beta)(\Id_a\otimes Q_0(\beta)^{-1})
 =A_0\otimes\Id_{b_{\mathrm r}}+\sum_{i=1}^{m_0-1} A_i\otimes\bigl(Q_i(\beta)Q_0(\beta)^{-1}\bigr).
\end{equation}
On the other hand, by Construction~\ref{con:universal-square},
\begin{equation}\label{eq:restricted-square-evaluation}
 A_0\otimes\Id_{h_*}+\sum_{i=1}^{m_0-1} A_i\otimes\rho_*\bigl(Q_i(\beta)Q_0(\beta)^{-1}\bigr)
 =A(T).
\end{equation}
Applying Lemma~\ref{lem:restriction-scalars} with $K_1=F^{(d_z)}$ and $S_i=Q_i(\beta)Q_0(\beta)^{-1}$ for $1\le i<m_0$, we see that the right-hand side of~\eqref{eq:normalized-square-evaluation} is invertible over $\mathfrak B_{F^{(d_z)}}$ if and only if the left-hand side of~\eqref{eq:restricted-square-evaluation} is invertible over $\mathfrak B$. Since both factors on the left-hand side of~\eqref{eq:normalized-square-evaluation} are invertible, we conclude that $A(T)$ is invertible over $\mathfrak B$, proving~\eqref{item:full-tuple}.

For $\eqref{item:full-tuple}\Rightarrow\eqref{item:full-generic}$, suppose that $A(T)$ is invertible and write $h=ch_*$. Consider the specialization $\mathsf G_i\mapsto T_i^{\oplus c}$ for $1\le i<m_0$. Grouping the rows and columns of the specialized matrix first by the copy of $T_i$ in $T_i^{\oplus c}$ gives $A(T)^{\oplus c}$, which is invertible.

Choose a splitting field $\Omega$ of $\mathfrak B$. By Lemma~\ref{lem:transcendental-extension}, $\Omega(\mathsf G)$ is a splitting field of $\mathfrak B(\mathsf G)$. The image of $A(\mathsf G)$ under the splitting representation has entries in $\Omega[\mathsf G]$, and its determinant is a nonzero polynomial since the above specialization gives an invertible matrix. Thus the image of $A(\mathsf G)$ is invertible over $\Omega(\mathsf G)$. If $A(\mathsf G)$ had a nonzero kernel vector over $\mathfrak B(\mathsf G)$, its image under the splitting representation would be a nonzero matrix annihilated by the image of $A(\mathsf G)$, a contradiction. This proves~\eqref{item:full-generic}.

Finally, by Lemma~\ref{lem:transcendental-extension}, $\mathfrak B(\pi)$ is finite-dimensional over its center $\operatorname{Cent}(\mathfrak B)(\pi)$. For any finite field extension $K\subseteq K_1$, localization commutes with extension of scalars, so $\mathfrak B(\pi)\otimes_K K_1$ is obtained from $\mathfrak B_{K_1}[\pi]$ by inverting the nonzero elements of $\operatorname{Cent}(\mathfrak B)[\pi]$. This algebra has no zero divisors since $\mathfrak B_{K_1}$ is a division algebra by hypothesis. Being finite-dimensional over $\operatorname{Cent}(\mathfrak B)(\pi)$, it is itself a division algebra and hence equals $\mathfrak B_{K_1}(\pi)$. The same proof therefore applies to $\mathfrak B(\pi)$, with the same tuple $T$ since Construction~\ref{con:universal-square} depends only on $K$, $s$, and $m_0$.
\end{proof}

\subsection{Preserving orders under substitution}\label{sec:compress}

In Section~\ref{subsec:square-test} we constructed a single tuple of matrices that preserves invertibility for all affine linear pencils up to a prescribed size. We now work over the division ring $\mathfrak B(\pi)$ with its $\pi$-adic valuation. We show that, under suitable hypotheses, the same substitution preserves minimum entry orders of matrices obtained from the inverse of a pencil. For each nonzero matrix obtained in this way, we further show that the coefficient of the lowest power of $\pi$ occurring in its Laurent expansion is invertible. These results will allow us to update the exponents in Theorem~\ref{thm:scalar} one bit at a time.

Consider an affine linear pencil $A$ of size $a\le s$ with coefficients $A_i\in\Mat_a(\mathfrak B(\pi))$. Suppose that $A$ is invertible at the tuple of Construction~\ref{con:universal-square} for the size bound $s$ and the given number of variables. Multiplying $A$ by a sufficiently large power of $\pi$ makes every coefficient integral, but the resulting pencil may become singular there upon reduction modulo $\pi$. Our first goal is to find $P,Q\in\mathrm{GL}_a(\mathfrak B(\pi))$ such that every $PA_iQ$ is integral and the pencil with coefficients $\overline{PA_iQ}$ remains invertible at this tuple.

In the singular case, Proposition~\ref{prop:full} yields a shrunk subspace over $\mathfrak B_F$, where $K\subseteq F$ is the finite extension in Construction~\ref{con:universal-square}. To perform the necessary changes of basis over $\mathfrak B$, we first show that the existence of such a subspace descends to $\mathfrak B$.

\begin{lemma}\label{lem:descent-shrunk}
Let $K\subseteq F$ be a finite field extension and let $A_0,\ldots,A_{m_*}\in\Mat_a(\mathfrak B)$, where $m_*\ge1$. If $A_0,\ldots,A_{m_*}$ admit a shrunk subspace in $\mathfrak B_F^a$, then they admit a shrunk subspace in $\mathfrak B^a$.
\end{lemma}

\begin{proof}
Let $\mathcal V\subseteq\mathfrak B_F^a$ be a shrunk subspace and put $\mathcal W=\sum_{i=0}^{m_*} A_i\mathcal V$. Fix a $K$-basis of $F$. Restricting scalars from $\mathfrak B_F$ to $\mathfrak B$ identifies $\mathfrak B_F^a$ with $(\mathfrak B^a)^{[F:K]}$ in this basis and multiplies the dimensions of both $\mathcal V$ and $\mathcal W$ by $[F:K]$. In particular,
\begin{equation}\label{eq:shrunk-restriction-dimensions}
 \dim_{\mathfrak B}\mathcal V>\dim_{\mathfrak B}\mathcal W.
\end{equation}
Since each $A_i$ has entries in $\mathfrak B$, it acts componentwise under this identification.

For each $1\le j\le [F:K]$, define the right $\mathfrak B$-linear map
\[
 \begin{aligned}
 \operatorname{pr}_j\colon
 \left\{(x_1,\ldots,x_{[F:K]})\in\mathcal V
 \mid x_i=0\text{ for all }i<j\right\}
 &\longrightarrow\mathfrak B^a,\\
 (x_1,\ldots,x_{[F:K]})&\longmapsto x_j.
 \end{aligned}
\]
Put $\mathcal V_j=\operatorname{im}(\operatorname{pr}_j)$ and define $\mathcal W_j$ analogously.

The domain of $\operatorname{pr}_1$ is $\mathcal V$, the kernel of $\operatorname{pr}_j$ is precisely the domain of $\operatorname{pr}_{j+1}$ for $1\le j<[F:K]$, and $\ker(\operatorname{pr}_{[F:K]})=\{0\}$. Applying the rank-nullity theorem to each $\operatorname{pr}_j$ and arguing similarly for $\mathcal W$ gives
\[
 \sum_{j=1}^{[F:K]}\dim_{\mathfrak B}\mathcal V_j
 =\dim_{\mathfrak B}\mathcal V
 >\dim_{\mathfrak B}\mathcal W
 =\sum_{j=1}^{[F:K]}\dim_{\mathfrak B}\mathcal W_j,
\]
where the inequality follows from~\eqref{eq:shrunk-restriction-dimensions}.

Thus $\dim_{\mathfrak B}\mathcal V_j>\dim_{\mathfrak B}\mathcal W_j$ for some $j$. Since each $A_i$ acts componentwise and $A_i\mathcal V\subseteq\mathcal W$, we have $A_i\mathcal V_j\subseteq\mathcal W_j$ for every $i$. Consequently, $\mathcal V_j$ is a shrunk subspace over $\mathfrak B$.
\end{proof}

Equip $\mathfrak B(\pi)$ with the $\pi$-adic valuation $\ord_\pi$, whose residue division ring is $\mathfrak B$. We use the same convention whenever we extend $\mathfrak B$ by independent central indeterminates, taking $\ord_\pi$ to be trivial on the multiplicative group of the resulting division ring. Reduction modulo $\pi$ sends each integral element of $\mathfrak B(\pi)$ to the constant term of its power series expansion in $\pi$. For an affine linear pencil $A$ over $\mathfrak B(\pi)$ with integral coefficient matrices $A_i$, write $\overline A$ for the pencil over $\mathfrak B$ obtained by replacing each $A_i$ by its entrywise reduction $\overline{A_i}$ and leaving the variables unchanged.

Recall from Lemma~\ref{lem:det-order} that an integral square matrix has nonnegative determinant order, with equality precisely when its reduction is invertible. We now show that we can achieve this equality by applying the same changes of basis to every coefficient of a pencil. For the corresponding scaling framework over a commutative field, see Hirai and Ikeda~\cite{HI22}.

\begin{lemma}\label{lem:integral-normalization}
Let $s\ge1$ and $m_0\ge2$ be integers, and let $T=(T_1,\ldots,T_{m_0-1})$ be a tuple of $h_*\times h_*$ matrices obtained from Construction~\ref{con:universal-square} with inputs $K,s,m_0$. Let $A$ be an affine linear pencil with coefficients $A_0,\ldots,A_{m_0-1}\in\Mat_a(\mathfrak B(\pi))$, where $1\le a\le s$. Suppose that $A(T)$ is invertible. Then there exist $P,Q\in\mathrm{GL}_a(\mathfrak B(\pi))$ such that the pencil $N$ with coefficients $PA_iQ$ satisfies the following properties.
\begin{enumerate}[label=\textup{(\roman*)},ref=\roman*]
 \item Every coefficient $PA_iQ$ is integral.
 \item The evaluation $\overline N(T)$ of the reduced pencil is invertible.
\end{enumerate}
\end{lemma}

\begin{proof}
Multiplying $A$ by a sufficiently large power of $\pi$ makes every coefficient integral and can be absorbed into a left change of basis, so we may assume that all $A_i$ are integral. If $\overline A(T)$ is invertible, there is nothing to prove.

Suppose that $\overline A(T)$ is singular. Let $F$ be the finite extension of $K$ chosen in Construction~\ref{con:universal-square} to obtain $T$. By Proposition~\ref{prop:full}, the coefficient matrices of $\overline A$ admit a shrunk subspace over $\mathfrak B_F$, and Lemma~\ref{lem:descent-shrunk} then gives a right subspace $\mathcal U\subseteq\mathfrak B^a$ with
\[
 \mathcal W=\sum_{i=0}^{m_0-1}\overline A_i\mathcal U,\qquad \dim_{\mathfrak B}\mathcal W<\dim_{\mathfrak B}\mathcal U.
\]
Choose bases of the domain and codomain over $\mathfrak B$ whose first $\dim_{\mathfrak B}\mathcal U$ and $\dim_{\mathfrak B}\mathcal W$ elements span $\mathcal U$ and $\mathcal W$, respectively. These changes of basis preserve integrality. At $T$ they act by invertible matrices over $\mathfrak B$, so they have determinant order zero. Since $\overline A_i\mathcal U\subseteq \mathcal W$ for every $i$, the lower-left $(a-\dim_{\mathfrak B}\mathcal W)\times\dim_{\mathfrak B}\mathcal U$ block of $\overline A_i$ vanishes, so each $A_i$ has block form
\[
 A_i=
 \begin{pmatrix}
  B_i & C_i\\
  \pi D_i & F_i
 \end{pmatrix}
\]
with integral blocks $B_i,C_i,D_i,F_i$.

Define
\[
 P_1=
 \begin{pmatrix}
  \pi\Id_{\dim_{\mathfrak B}\mathcal W} & 0\\
  0 & \Id_{a-\dim_{\mathfrak B}\mathcal W}
 \end{pmatrix},
 \qquad
 Q_1=
 \begin{pmatrix}
  \pi^{-1}\Id_{\dim_{\mathfrak B}\mathcal U} & 0\\
  0 & \Id_{a-\dim_{\mathfrak B}\mathcal U}
 \end{pmatrix}.
\]
Multiplying the first $\dim_{\mathfrak B}\mathcal W$ rows by $\pi$ and dividing the first $\dim_{\mathfrak B}\mathcal U$ columns by $\pi$ yields
\begin{equation}\label{eq:integral-block-scaling}
 P_1A_iQ_1=
 \begin{pmatrix}
  B_i & \pi C_i\\
  D_i & F_i
 \end{pmatrix}.
\end{equation}
Thus every transformed coefficient remains integral, since the only entries whose orders can decrease are those in the lower-left block, all of which are divisible by $\pi$.

With the order of tensor factors in~\eqref{eq:incidence-pencil-evaluation}, replacing each $A_i$ by $P_1A_iQ_1$ multiplies $A(T)$ on the left by $P_1\otimes\Id_{h_*}$ and on the right by $Q_1\otimes\Id_{h_*}$. Each tensor product repeats every diagonal entry of its first factor $h_*$ times, so the two diagonal matrices have determinant orders $h_*\dim_{\mathfrak B}\mathcal W$ and $-h_*\dim_{\mathfrak B}\mathcal U$, respectively. By Lemma~\ref{lem:det-order},
\begin{equation}\label{eq:normalization-decrease}
 \orddet_{\ord_\pi}\bigl((P_1\otimes\Id_{h_*})A(T)(Q_1\otimes\Id_{h_*})\bigr)
 =\orddet_{\ord_\pi} A(T)-h_*(\dim_{\mathfrak B}\mathcal U-\dim_{\mathfrak B}\mathcal W).
\end{equation}
If the reduction of the transformed pencil is still singular at $T$, we repeat the same procedure. At every iteration, the coefficients remain integral by~\eqref{eq:integral-block-scaling} and the evaluation at $T$ remains invertible, so Lemma~\ref{lem:det-order} ensures that its determinant order is a nonnegative integer. Since $\dim_{\mathfrak B}\mathcal U>\dim_{\mathfrak B}\mathcal W$, \eqref{eq:normalization-decrease} shows that this integer strictly decreases at every iteration. The procedure therefore terminates after finitely many steps with a pencil whose reduction is invertible at $T$. Multiplying the left and right basis changes across all iterations produces the required matrices $P$ and $Q$.
\end{proof}

To compare minimum entry orders of inverse blocks at different substitutions, we need only the existence of the matrices $P$ and $Q$ in Lemma~\ref{lem:integral-normalization}. The algorithm in Section~\ref{subsec:bit-update} never needs to compute either matrix.

Let $A$ be an affine linear pencil of size $a$ over $\mathfrak B(\pi)$ and let $S$ be a tuple of $p\times p$ matrices over the center of $\mathfrak B(\pi)$ or of an extension by independent central indeterminates. When $A(S)$ is invertible, the $(i,j)$ block of size $p$ in $A(S)^{-1}$ is $(e_i^{\mathsf T}\otimes\Id_p)A(S)^{-1}(e_j\otimes\Id_p)$ by~\eqref{eq:incidence-pencil-evaluation}. To treat the two lists of variables successively in Section~\ref{subsec:two-list-update}, we allow an arbitrary row $\eta_{\mathrm r}\in\Mat_{1\times a}(\mathfrak B(\pi))$ and column $\eta_{\mathrm c}\in\Mat_{a\times 1}(\mathfrak B(\pi))$ in place of $e_i^{\mathsf T}$ and $e_j$, respectively.

For a matrix $M$ over $\mathfrak B(\pi)$, we call $\min_{i,j}\ord_\pi(M_{ij})$ its \emph{minimum entry order}, taking this to be $+\infty$ if $M=0$. For $M\ne0$, we write $\operatorname{in}_\pi(M)$ for the first nonzero coefficient in the Laurent expansion of $M$ in $\pi$, which we call its \emph{initial matrix}. Equivalently, $\operatorname{in}_\pi(M)$ is obtained by multiplying $M$ by the unique power of $\pi$ that makes its minimum entry order zero and reducing modulo $\pi$. The same definitions apply after adjoining independent central indeterminates to $\mathfrak B$.

\begin{proposition}\label{prop:preservation-output-orders}
For integers $s\ge1$ and $m_0\ge2$, let $T=(T_1,\ldots,T_{m_0-1})$ be a tuple of $h_*\times h_*$ matrices obtained from Construction~\ref{con:universal-square} with inputs $K,s,m_0$. Let $h$ be a positive multiple of $h_*$ and let $\mathsf G=(\mathsf G_1,\ldots,\mathsf G_{m_0-1})$ consist of $h\times h$ matrices whose entries are independent central indeterminates over $\mathfrak B(\pi)$.

For $p\ge1$, let $S=(S_1,\ldots,S_{m_0-1})$ consist of $p\times p$ matrices over $K$. Suppose every affine linear pencil over $\mathfrak B$ of size at most $s$ in $m_0-1$ variables that is invertible at $T$ is also invertible at $S$.

Let $A$ be an affine linear pencil of size $1\le a\le s$ in $m_0-1$ variables over $\mathfrak B(\pi)$. If $A(\mathsf G)$ is invertible, then $A(T)$ and $A(S)$ are invertible. For every row $\eta_{\mathrm r}$ and column $\eta_{\mathrm c}$ of length $a$ over $\mathfrak B(\pi)$, we have
\[
 \begin{aligned}
 \min_{1\le i,j\le h}\ord_\pi\Bigl(\bigl[(\eta_{\mathrm r}\otimes\Id_h)A(\mathsf G)^{-1}(\eta_{\mathrm c}\otimes\Id_h)\bigr]_{ij}\Bigr)
 &=\min_{1\le i,j\le h_*}\ord_\pi\Bigl(\bigl[(\eta_{\mathrm r}\otimes\Id_{h_*})A(T)^{-1}(\eta_{\mathrm c}\otimes\Id_{h_*})\bigr]_{ij}\Bigr)\\
 &=\min_{1\le i,j\le p}\ord_\pi\Bigl(\bigl[(\eta_{\mathrm r}\otimes\Id_p)A(S)^{-1}(\eta_{\mathrm c}\otimes\Id_p)\bigr]_{ij}\Bigr).
 \end{aligned}
\]
If $(\eta_{\mathrm r}\otimes\Id_h)A(\mathsf G)^{-1}(\eta_{\mathrm c}\otimes\Id_h)\ne0$, then $\operatorname{in}_\pi\bigl((\eta_{\mathrm r}\otimes\Id_h)A(\mathsf G)^{-1}(\eta_{\mathrm c}\otimes\Id_h)\bigr)$, $\operatorname{in}_\pi\bigl((\eta_{\mathrm r}\otimes\Id_{h_*})A(T)^{-1}(\eta_{\mathrm c}\otimes\Id_{h_*})\bigr)$ and $\operatorname{in}_\pi\bigl((\eta_{\mathrm r}\otimes\Id_p)A(S)^{-1}(\eta_{\mathrm c}\otimes\Id_p)\bigr)$ are invertible.
\end{proposition}

\begin{proof}
By Proposition~\ref{prop:full}, $A(T)$ is invertible. By Lemma~\ref{lem:integral-normalization}, there exist $P,Q\in\mathrm{GL}_a(\mathfrak B(\pi))$ such that the pencil $N$ with coefficients $N_i=PA_iQ$ is integral and $\overline N(T)$ is invertible. For any such $P,Q$, the matrices $\overline N(\mathsf G)$ and $\overline N(S)$ are invertible by Proposition~\ref{prop:full} and the hypothesis on $S$, respectively. We give the calculations for reduction and inversion at $T$. For the same $P,Q$, these calculations apply with $(T,h_*)$ replaced by $(\mathsf G,h)$ or $(S,p)$. At $\mathsf G$ we work over $\mathfrak B(\mathsf G,\pi)$ with residue division ring $\mathfrak B(\mathsf G)$.

Since the coefficient matrices of $N$ are integral and reduction fixes the entries of $T$, the matrix $N(T)$ is integral and $\overline{N(T)}=\overline N(T)$. This reduction is invertible, so $N(T)$ has determinant order zero by Lemma~\ref{lem:det-order} and is thus invertible. At $S$ this gives invertibility of $N(S)=(P\otimes\Id_p)A(S)(Q\otimes\Id_p)$, and hence of $A(S)$ since $P,Q$ are invertible.

We next show that $N(T)^{-1}$ is integral. If $\min_{i,j}\ord_\pi\bigl([N(T)^{-1}]_{ij}\bigr)<0$, then comparing coefficients of the corresponding power of $\pi$ in the identity $N(T)N(T)^{-1}=\Id_{ah_*}$ gives $\overline N(T)\operatorname{in}_\pi\bigl(N(T)^{-1}\bigr)=0_{ah_*\times ah_*}$, since $N(T)$ is integral. This contradicts the invertibility of $\overline N(T)$, as $\operatorname{in}_\pi\bigl(N(T)^{-1}\bigr)$ is nonzero by definition. Thus $N(T)^{-1}$ is integral, and reducing the same identity modulo $\pi$ gives $\overline{N(T)^{-1}}=\overline N(T)^{-1}$.

If either $\eta_{\mathrm r}$ or $\eta_{\mathrm c}$ is zero, all three products vanish and hence have minimum entry order $+\infty$. The remaining assertions are therefore immediate in this case. We may thus assume that both~$\eta_{\mathrm r}$~and~$\eta_{\mathrm c}$~are~nonzero. Let $d_{\mathrm r}$ and $d_{\mathrm c}$ be the minimum entry orders of $\eta_{\mathrm r}Q$ and $P\eta_{\mathrm c}$, respectively. The row $\pi^{-d_{\mathrm r}}\eta_{\mathrm r}Q$ and the column $\pi^{-d_{\mathrm c}}P\eta_{\mathrm c}$ are integral and each has a unit entry. Using these entries as pivots, we bring the row to $e_a^{\mathsf T}$ by column operations and the column to $e_1$ by row operations. Apply the same column operations to $Q$ and row operations to $P$. Since these operations and their inverses are integral, they preserve the integrality of $N$ and the invertibility of $\overline N(T)$. Thus we may choose $P,Q$ satisfying the additional conditions
\begin{equation}\label{eq:output-basis}
 \eta_{\mathrm r}Q=\pi^{d_{\mathrm r}}e_a^{\mathsf T},\qquad
 P\eta_{\mathrm c}=\pi^{d_{\mathrm c}}e_1.
\end{equation}

By $N(T)=(P\otimes\Id_{h_*})A(T)(Q\otimes\Id_{h_*})$ and~\eqref{eq:output-basis},
\begin{equation}\label{eq:output-inverse-corner}
 (\eta_{\mathrm r}\otimes\Id_{h_*})A(T)^{-1}(\eta_{\mathrm c}\otimes\Id_{h_*})
 =(\eta_{\mathrm r}Q\otimes\Id_{h_*})N(T)^{-1}(P\eta_{\mathrm c}\otimes\Id_{h_*})
 =\pi^{d_{\mathrm r}+d_{\mathrm c}}\bigl(N(T)^{-1}\bigr)_{a,1}.
\end{equation}
Since $N(T)^{-1}$ is integral, the minimum entry order of the product on the left of~\eqref{eq:output-inverse-corner} is at least $d_{\mathrm r}+d_{\mathrm c}$. This product is independent of the choice of $P,Q$. Consequently, if the possible sums $d_{\mathrm r}+d_{\mathrm c}$ are unbounded above, the product vanishes. Suppose now that these sums are bounded above. Since they form a nonempty set of integers, we may choose $P,Q$ attaining the largest such sum.

Since $N$ has size $a$, the inverse $\overline N(T)^{-1}$ is an $a\times a$ array of $h_*\times h_*$ blocks. We will show that its bottom-left block $\bigl(\overline N(T)^{-1}\bigr)_{a,1}$ is invertible. If the pencil $N$ has size one, the inverse consists of a single block, so the assertion is immediate. We may therefore assume that $N$ has size $a>1$. Let $L$ be the pencil obtained by deleting the first row and last column of $\overline N$.

To see why we consider $L$, let $y\in\mathfrak B^{h_*}$ lie in the kernel of the $(a,1)$ block of $\overline N(T)^{-1}$ and put $x=\overline N(T)^{-1}(e_1\otimes y)$. The last block of $x$ vanishes by the choice of $y$, and only the first block of $\overline N(T)x$ can be nonzero. Deleting the last block of $x$ therefore gives a vector in $\ker L(T)$. If $L(T)$ is invertible, then $x=0$ and hence $y=0$, proving invertibility of $\bigl(\overline N(T)^{-1}\bigr)_{a,1}$.

It therefore suffices to show that $L(T)$ is invertible. Suppose otherwise. By Proposition~\ref{prop:full} and Lemma~\ref{lem:descent-shrunk}, the coefficients of $L$ admit a shrunk right subspace $\mathcal U\subseteq\mathfrak B^{a-1}$. Put $\mathcal W=\sum_{i=0}^{m_0-1}L_i\mathcal U$. By the choice of the deleted row and column, every $\overline N_i$ maps $\mathcal U\oplus0$ into $\mathfrak B\oplus\mathcal W$. Since $\overline N(T)$ is invertible, Lemma~\ref{lem:rectangular-obstruction} applied with $H=(\Id_{h_*},T_1,\ldots,T_{m_0-1})$ shows that $\mathcal U\oplus0$ is not shrunk for the coefficients of $\overline N$. Hence
\begin{equation}\label{eq:output-equal-dimensions}
 \dim_{\mathfrak B}\mathcal U\le 1+\dim_{\mathfrak B}\mathcal W\le\dim_{\mathfrak B}\mathcal U,
\end{equation}
where the second inequality holds because $\mathcal U$ is shrunk.

Choose bases over $\mathfrak B$ beginning with a basis of $\mathcal U$ in the first $a-1$ domain coordinates and a basis of $\mathcal W$ in the last $a-1$ codomain coordinates. These changes preserve~\eqref{eq:output-basis}, since they fix the last domain coordinate and the first codomain coordinate. By~\eqref{eq:output-equal-dimensions}, in these bases $\mathcal U\oplus0$ and $\mathfrak B\oplus\mathcal W$ both occupy the first $\dim_{\mathfrak B}\mathcal U$ coordinates. Thus every entry of the lower-left $(a-\dim_{\mathfrak B}\mathcal U)\times\dim_{\mathfrak B}\mathcal U$ block of each $N_i$ is divisible by $\pi$.

As in~\eqref{eq:integral-block-scaling}, multiply the first $\dim_{\mathfrak B}\mathcal U$ rows of each $N_i$ by $\pi$ and divide the first $\dim_{\mathfrak B}\mathcal U$ columns by $\pi$. All coefficients remain integral. By the calculation in~\eqref{eq:normalization-decrease}, these two operations change the determinant order at $T$ by $h_*\dim_{\mathfrak B}\mathcal U$ and $-h_*\dim_{\mathfrak B}\mathcal U$, respectively. Thus the determinant order remains zero, so the reduction at $T$ remains invertible by Lemma~\ref{lem:det-order}. The row scaling multiplies $P\eta_{\mathrm c}$ by $\pi$ since it is supported in the first coordinate. The column scaling leaves $\eta_{\mathrm r}Q$ unchanged since its first $\dim_{\mathfrak B}\mathcal U<a$ entries vanish. Thus $d_{\mathrm c}$ increases by one and $d_{\mathrm r}$ is unchanged in~\eqref{eq:output-basis}, contradicting maximality. Hence $L(T)$ is invertible.

Thus $\bigl(\overline N(T)^{-1}\bigr)_{a,1}$ is invertible for the maximizing pair $P,Q$. Since inversion commutes with reduction, \eqref{eq:output-inverse-corner} shows that $(\eta_{\mathrm r}\otimes\Id_{h_*})A(T)^{-1}(\eta_{\mathrm c}\otimes\Id_{h_*})$ has minimum entry order $d_{\mathrm r}+d_{\mathrm c}$ and
\[
 \operatorname{in}_\pi\bigl((\eta_{\mathrm r}\otimes\Id_{h_*})A(T)^{-1}(\eta_{\mathrm c}\otimes\Id_{h_*})\bigr)=\bigl(\overline N(T)^{-1}\bigr)_{a,1}.
\]
For every choice of $P,Q$ satisfying~\eqref{eq:output-basis}, equation~\eqref{eq:output-inverse-corner} also holds with $(T,h_*)$ replaced by $(\mathsf G,h)$ or $(S,p)$. Since $N(\mathsf G)^{-1}$ and $N(S)^{-1}$ are integral, all three products vanish if the sums $d_{\mathrm r}+d_{\mathrm c}$ are unbounded above.

In the bounded case, use the same maximizing pair $P,Q$. If the pencil $N$ has size $a>1$, then $L$ has size $a-1\le s$, so $L(\mathsf G)$ and $L(S)$ are invertible by Proposition~\ref{prop:full} and the hypothesis on $S$, respectively. The same kernel argument now gives the invertibility of $\bigl(\overline N(\mathsf G)^{-1}\bigr)_{a,1}$ and $\bigl(\overline N(S)^{-1}\bigr)_{a,1}$. For a pencil of size one, these blocks are the entire inverses. Thus, by~\eqref{eq:output-inverse-corner} and compatibility of inversion with reduction, all three products have minimum entry order $d_{\mathrm r}+d_{\mathrm c}$ and invertible initial matrices.
\end{proof}

\section{Computing orders in polynomial time}\label{sec:solve}

It remains to prove Theorem~\ref{thm:scalar}. Recall that our goal is to test whether $A(Z)$ is invertible and, if so, to compute the minimum entry order of each $h^2\times h^2$ block of the block matrix
\[
 A(\pi^{a_1}Z_1,\ldots,\pi^{a_m}Z_m)^{-1},
\]
where $Z_i=\X_i\otimes\Id_h$ and $Z_{m_F+j}=\Id_h\otimes\Y_j$. Using the results of Section~\ref{sec:rank}, we will replace $\X$ and $\Y$ by explicitly constructed tuples of matrices over $K$ while preserving invertibility and these minimum~entry~orders.

The principal difficulty is that the exponents $a_1,\ldots,a_m$ may be exponentially large in their bit lengths. To explain our approach, suppose first that the exponents are nonnegative. We pad their binary expansions with leading zeros so that they all have the same length. Starting with all exponents equal to zero, we read these expansions simultaneously from left to right. Appending a digit $\epsilon\in\{0,1\}$ to the binary expansion of an integer $a$ gives the binary expansion of $2a+\epsilon$. Thus, at each iteration, we double all the current exponents and then increase by one those whose next digit is one.

To avoid recomputing the inverse at each iteration, we retain only a finite number of coefficients of the Laurent expansion of each nonzero block of the inverse. More precisely, if the minimum entry order of such a block is $d$, we store $d$ together with the coefficients of $\pi^d,\ldots,\pi^{d+k-1}$ in that block.

Doubling all the exponents amounts to substituting $\pi^2$ for $\pi$. Since this substitution commutes with inversion, we obtain the new minimum entry order $2d$ and $2k$ coefficients of the resulting block simply by inserting a zero matrix after each stored coefficient.

We then increase the appropriate exponents associated to $\Y$, followed by those associated to $\X$. For a polynomially bounded positive integer $b$ specified in Section~\ref{subsec:two-list-substitutions}, we show in Section~\ref{subsec:two-list-update} that, given $k>3b$ coefficients of a block beginning at its minimum entry order, either update allows us to recover its new minimum entry order and at least $k-3b$ coefficients beginning at that order.

Consequently, it suffices to retain $6b$ coefficients of each nonzero block at the start of each iteration. The number of coefficients we retain throughout the iteration is then
\[
 6b \xrightarrow{\ \pi\mapsto\pi^2\ } 12b
 \xrightarrow{\ \text{update }\Y\ } 9b
 \xrightarrow{\ \text{update }\X\ } 6b.
\]
Thus each iteration leaves us with precisely the information needed to perform the next.

\subsection{Updating the exponents one bit at a time}\label{subsec:bit-update}

Consider, for example, the exponent $13=(1101)_2$. Reading its binary expansion from left to right, we obtain the successive powers
\[
 \pi,\qquad \pi^3,\qquad \pi^6,\qquad \pi^{13}.
\]
At each step we square the current power of $\pi$ and, if the next bit is one, multiply the result by $\pi$.

The difficulty is to update the inverse when we multiply some of the powers by $\pi$. We first show how to do this for a single list of variables using only finitely many Laurent coefficients of the block of interest.

Fix $m_*\ge1$ and $s\ge1$. Let $T=(T_1,\ldots,T_{m_*})$ be the tuple of size $h_*$ from Construction~\ref{con:universal-square} for $K,s,m_*+1$. Let $\mathsf G$ consist of $m_*$ matrices of size $h$ whose entries are independent central indeterminates over $\mathfrak B(\pi)$, where $h$ is a positive multiple of $h_*$. We retain the order of the tensor factors in~\eqref{eq:incidence-pencil-evaluation}. For an affine linear pencil $A$ of size $1\le a\le s$ over $\mathfrak B(\pi)$ and a tuple $S=(S_1,\ldots,S_{m_*})$ of $p\times p$ matrices over the center of $\mathfrak B(\mathsf G,\pi)$, we have
\[
 A(S)=\sum_{i=0}^{m_*} A_i\otimes S_i,\qquad S_0=\Id_p.
\]
When $A(S)$ is invertible, its inverse has $p\times p$ blocks
\begin{equation}\label{eq:bit-output}
 A(S)^{-1}_{r,c}=(e_r^{\mathsf T}\otimes\Id_p)A(S)^{-1}(e_c\otimes\Id_p)
 \qquad\text{for }1\le r,c\le a.
\end{equation}
For $\epsilon=(\epsilon_0,\ldots,\epsilon_{m_*})\in\{0,1\}^{m_*+1}$, put
\begin{equation}\label{eq:bit-change}
 A_\epsilon(S)=\sum_{i=0}^{m_*}\pi^{\epsilon_i}A_i\otimes S_i.
\end{equation}
We allow $\epsilon_0=1$ in order to handle negative exponents in Section~\ref{sec:digits}. Indeed, in this case the pencil $\pi^{-1}A_\epsilon$ has constant coefficient $A_0$ and coefficient $\pi^{\epsilon_i-1}A_i$ of $Z_i$ for $1\le i\le m_*$. Thus we can initialize each exponent at either $0$ or $-1$.

We first bound the change in the minimum entry order of an inverse block.

\begin{lemma}\label{lem:bit-bound}
Let $A$ be an affine linear pencil of size $1\le a\le s$ over $\mathfrak B(\pi)$ with $A(\mathsf G)$ invertible. For every $\epsilon\in\{0,1\}^{m_*+1}$, the matrix $A_\epsilon(\mathsf G)$ is invertible. For every row $\eta_{\mathrm r}$ and column $\eta_{\mathrm c}$ of length $a$ over $\mathfrak B(\pi)$, the matrices
\begin{equation}\label{eq:bit-bound-products}
 (\eta_{\mathrm r}\otimes\Id_h)A(\mathsf G)^{-1}(\eta_{\mathrm c}\otimes\Id_h)
 \quad\text{and}\quad
 (\eta_{\mathrm r}\otimes\Id_h)A_\epsilon(\mathsf G)^{-1}(\eta_{\mathrm c}\otimes\Id_h)
\end{equation}
are either both zero or have minimum entry orders differing by at most $a$.
\end{lemma}

\begin{proof}
For each $1\le i\le m_*$, multiply every entry of $\mathsf G_i$ by $\pi^{\epsilon_i-\epsilon_0}$. Since these entries are independent central indeterminates, this substitution defines an automorphism of $\mathfrak B(\mathsf G,\pi)$ fixing $\mathfrak B(\pi)$ pointwise. By~\eqref{eq:bit-change}, applying this automorphism entrywise sends $A(\mathsf G)$ to $\pi^{-\epsilon_0}A_\epsilon(\mathsf G)$. Since $A(\mathsf G)$ is invertible, so is $A_\epsilon(\mathsf G)$. The automorphism therefore sends $A(\mathsf G)^{-1}$ to $\pi^{\epsilon_0}A_\epsilon(\mathsf G)^{-1}$. Since it fixes the entries of $\eta_{\mathrm r}$ and $\eta_{\mathrm c}$, it sends the first product in~\eqref{eq:bit-bound-products} to $\pi^{\epsilon_0}$ times the second. Thus the first product vanishes if and only if the second does.

We first bound the change in determinant order at $T$. By Proposition~\ref{prop:full}, both pencils are invertible there. Choose $P,Q$ as in Lemma~\ref{lem:integral-normalization} for $A$. The pencil with coefficients $PA_iQ$ has determinant order zero at $T$, whereas the one with coefficients $\pi^{\epsilon_i}PA_iQ$ has nonnegative determinant order by integrality. The same two changes of basis act in both cases, so Lemma~\ref{lem:det-order} gives
\begin{equation}\label{eq:bit-determinants}
 \orddet_{\ord_\pi} A(T)\le \orddet_{\ord_\pi} A_\epsilon(T).
\end{equation}
Now put $\epsilon^*=(1-\epsilon_0,\ldots,1-\epsilon_{m_*})$. Since $A_\epsilon(\mathsf G)$ is invertible, we may apply~\eqref{eq:bit-determinants} with $A_\epsilon$ in place of $A$ and $\epsilon^*$ in place of $\epsilon$. For each $0\le i\le m_*$, we have $\pi^{1-\epsilon_i}(\pi^{\epsilon_i}A_i)=\pi A_i$, so the resulting pencil is $\pi A$. Consequently,
\begin{equation}\label{eq:bit-determinants-upper}
 \orddet_{\ord_\pi} A_\epsilon(T)
 \le \orddet_{\ord_\pi}(\pi A(T))
 =\orddet_{\ord_\pi} A(T)+ah_*,
\end{equation}
where the equality follows from Lemma~\ref{lem:det-order}, since $A(T)$ has size $ah_*$ and $\ord_\pi(\pi)=1$.

Suppose both products in~\eqref{eq:bit-bound-products} are nonzero. Choose bases of the domain and codomain of the coefficient matrices of $A$ over $\mathfrak B(\pi)$ so that $\eta_{\mathrm r}$ is the last coordinate functional on the domain and $\eta_{\mathrm c}$ the last basis vector of the codomain. This is possible since both are nonzero. Use the same bases for $A_\epsilon$ so that~\eqref{eq:bit-change} still holds. In these bases the two products in~\eqref{eq:bit-bound-products} are $A(\mathsf G)^{-1}_{a,a}$ and $A_\epsilon(\mathsf G)^{-1}_{a,a}$ by~\eqref{eq:bit-output}.

Let $L$ be the pencil obtained by deleting the last row and column of each coefficient matrix of $A$ in these bases. Thus $L(T)$ is the upper left submatrix of $A(T)$ formed by its first $a-1$ block rows and columns. Replace the last block column of $\Id_{ah_*}$ by the last block column of $A(T)^{-1}$. Multiplying the resulting matrix on the left by $A(T)$ gives the first $a-1$ block columns of $A(T)$ followed by the last block column of $\Id_{ah_*}$. Hence
\begin{equation}\label{eq:bit-complement}
 A(T)\begin{pmatrix}\Id_{(a-1)h_*}&*\\0&A(T)^{-1}_{a,a}\end{pmatrix}
 =\begin{pmatrix}L(T)&0\\ *&\Id_{h_*}\end{pmatrix}.
\end{equation}
If $\delta$ is the minimum entry order of $A(\mathsf G)^{-1}_{a,a}$, then $\pi^{-\delta}A(T)^{-1}_{a,a}$ is integral with invertible reduction by Proposition~\ref{prop:preservation-output-orders}. Thus $L(T)$ is invertible and Lemma~\ref{lem:det-order} gives
\[
 h_*\delta=\orddet_{\ord_\pi} L(T)-\orddet_{\ord_\pi} A(T).
\]
The same formula holds for $A_\epsilon$ and $L_\epsilon$, since deleting the last row and column commutes with~\eqref{eq:bit-change}. If $a>1$, Proposition~\ref{prop:full} gives invertibility of $L(\mathsf G)$, so both~\eqref{eq:bit-determinants} and~\eqref{eq:bit-determinants-upper} apply to $L$. Thus the two orders on the right increase by amounts in $[0,(a-1)h_*]$ and $[0,ah_*]$, respectively. This proves the bound. When $a=1$, both $L(T)$ and $L_\epsilon(T)$ are empty matrices and hence have determinant order zero.
\end{proof}

Lemma~\ref{lem:bit-bound} bounds the change in the minimum entry order of a nonzero inverse block. To repeat the procedure, however, we must also compute sufficiently many Laurent coefficients of the updated block.

Our idea is to enlarge the tuple $T$ to a tuple $S$ so that, given $\epsilon$, we can update each inverse block using only the Laurent coefficients of that same block from the preceding step.

Suppose $A(\mathsf G)$ is invertible and fix $1\le r,c\le a$. To compute $A_\epsilon(S)^{-1}_{r,c}$, we could solve $A_\epsilon(S)z=e_c\otimes\Id_p$ and extract the $r$th block of $z$. This would require computing the entire $c$th block column of the inverse. Even when the block of interest is integral, other blocks in this column may have arbitrarily large poles. We therefore modify this linear system so that all the data needed to form it and extract the desired block can be recovered from $A(S)^{-1}_{r,c}$.

By Proposition~\ref{prop:full}, $A(T)$ is invertible. Let $e_1$ be the first standard column of $K^{h_*}$ and put
\begin{equation}\label{eq:bit-row-column}
 \begin{aligned}
 R&=(\Id_a\otimes e_1^{\mathsf T})A(T)^{-1}(e_c\otimes\Id_{h_*})
   \in\Mat_{a\times h_*}(\mathfrak B(\pi)),\\
 C&=(e_r^{\mathsf T}\otimes\Id_{h_*})A(T)^{-1}(\Id_a\otimes e_1)
   \in\Mat_{h_*\times a}(\mathfrak B(\pi)).
 \end{aligned}
\end{equation}
Let $S=(S_1,\ldots,S_{m_*})$ be a tuple of $p\times p$ matrices over $K$ such that $A(S)$ and $A_\epsilon(S)$ are invertible. Consider the linear system
\begin{equation}\label{eq:bit-original-system}
 A_\epsilon(S)z=e_c\otimes\Id_p
\end{equation}
in the unknown $z\in\Mat_{ap\times p}(\mathfrak B(\pi))$. Its unique solution is the $c$th block column of $A_\epsilon(S)^{-1}$, so the desired block is $(e_r^{\mathsf T}\otimes\Id_p)z$.

We modify~\eqref{eq:bit-original-system} by substituting $z=(R\otimes\Id_p)x$, where $x\in\Mat_{h_*p\times p}(\mathfrak B(\pi))$, and multiplying both sides on the left by $C\otimes\Id_p$. By~\eqref{eq:bit-change}, the resulting linear system is
\begin{equation}\label{eq:bit-modified-system}
 \left(\sum_{i=0}^{m_*}\pi^{\epsilon_i}CA_iR\otimes S_i\right)x
 =Ce_c\otimes\Id_p.
\end{equation}
Under this substitution, the expression $(e_r^{\mathsf T}\otimes\Id_p)z$ becomes $(e_r^{\mathsf T}R\otimes\Id_p)x$. Thus, to form~\eqref{eq:bit-modified-system} and evaluate this expression, we need only the products
\begin{equation}\label{eq:bit-products}
 e_r^{\mathsf T}R,\qquad Ce_c,\qquad CA_iR\quad\text{for }0\le i\le m_*.
\end{equation}
In particular, we need never compute $R$ or $C$ individually. We now construct $S$ from $T$ alone so that all the products in~\eqref{eq:bit-products} can be read from $A(S)^{-1}_{r,c}$.

\begin{construction}\label{con:probe}
Let $T=(T_1,\ldots,T_{m_*})$ be the tuple of size $h_*$ from Construction~\ref{con:universal-square} with inputs $K,s,m_*+1$. We construct a tuple $S=(S_1,\ldots,S_{m_*})$ of $p\times p$ matrices over $K$, where $p=(m_*+2)h_*$. Partition each $S_i$ into blocks of size $h_*$ indexed by $0,\ldots,m_*+1$. Put $T_i$ in every diagonal block of $S_i$. The only other possibly nonzero blocks are
\begin{equation}\label{eq:probe}
 (S_i)_{0,i}=E_{11},\qquad (S_i)_{0,m_*+1}=T_iE_{11} \qquad\text{for }1\le i\le m_*,
\end{equation}
where $E_{11}=e_1e_1^{\mathsf T}$ is the matrix unit of size $h_*$.
\end{construction}

\begin{example}\label{ex:probe-products}
Take $\mathfrak B=K$, $m_*=1$ and $a=2\le s$. For a positive integer $j$, consider the affine linear pencil $A$ in one variable with coefficient matrices
\[
 A_0=0_{2\times 2},\qquad
 A_1=\begin{pmatrix}\pi^j&-\pi^{2j}\\0&\pi^j\end{pmatrix}.
\]
We will recover the four products in~\eqref{eq:bit-products} for $r=1$ and $c=2$ from the first block row of $A(S)^{-1}_{1,2}$. For a tuple $Z=(Z_1)$ consisting of a single square matrix, we have $A(Z)=A_1\otimes Z_1$. Since $A(Z)$ is block upper triangular with both diagonal blocks equal to $\pi^j Z_1$, it is invertible if and only if $Z_1$ is invertible. In this case, direct multiplication gives
\begin{equation}\label{eq:bit-example-pencil}
 A(Z)=\begin{pmatrix}\pi^j Z_1&-\pi^{2j}Z_1\\0&\pi^j Z_1\end{pmatrix},
 \qquad
 A(Z)^{-1}=\begin{pmatrix}\pi^{-j}Z_1^{-1}&Z_1^{-1}\\0&\pi^{-j}Z_1^{-1}\end{pmatrix}.
\end{equation}

Let $T=(T_1)$ be the tuple of size $h_*$ from Construction~\ref{con:universal-square} with inputs $K,s,2$. Let $\mathsf G=(\mathsf G_1)$, where $\mathsf G_1$ is an $h_*\times h_*$ matrix of independent indeterminates over $K(\pi)$. Its determinant is nonzero since it specializes to $1$ at $\mathsf G_1=\Id_{h_*}$. Thus $A(\mathsf G)$ is invertible, so $A(T)$ is invertible by Proposition~\ref{prop:full}. Since both diagonal blocks of $A(T)$ are $\pi^j T_1$, it follows that $T_1$ is invertible.

Let $e_1$ be the first standard column of $K^{h_*}$ and put $E_{11}=e_1e_1^{\mathsf T}$. Since $m_*=1$, Construction~\ref{con:probe} gives $S=(S_1)$ of size $p=3h_*$, where
\[
 S_1=\begin{pmatrix}
 T_1&E_{11}&T_1E_{11}\\
 0&T_1&0\\
 0&0&T_1
 \end{pmatrix}.
\]
Since $T_1$ is invertible, so is $S_1$ by block upper triangularity. By~\eqref{eq:bit-example-pencil}, the blocks $A(\mathsf G)^{-1}_{1,2}=\mathsf G_1^{-1}$ and $A(S)^{-1}_{1,2}=S_1^{-1}$ both have minimum entry order zero, since they are nonzero and independent of $\pi$. In contrast, the block $A(S)^{-1}_{2,2}=\pi^{-j}S_1^{-1}$ has minimum entry order $-j$.

By~\eqref{eq:bit-row-column}, we form $R$ by taking the first row of each block in the second block column of $A(T)^{-1}$. We form $C$ by taking the first column of each block in the first block row of $A(T)^{-1}$. By~\eqref{eq:bit-example-pencil} with $Z=T$,
\[
 R=\begin{pmatrix}1\\ \pi^{-j}\end{pmatrix}e_1^{\mathsf T}T_1^{-1},
 \qquad
 C=T_1^{-1}e_1\begin{pmatrix}\pi^{-j}&1\end{pmatrix}.
\]
The first row of $R$ is $e_1^{\mathsf T}T_1^{-1}$, the second column of $C$ is $T_1^{-1}e_1$, and $CA_0R=0_{h_*\times h_*}$. For the remaining product, we have
\[
 A_1R=\begin{pmatrix}\pi^j-\pi^{2j}\pi^{-j}\\ \pi^j\pi^{-j}\end{pmatrix}e_1^{\mathsf T}T_1^{-1}
 =\begin{pmatrix}0\\1\end{pmatrix}e_1^{\mathsf T}T_1^{-1},
 \qquad
 CA_1R=T_1^{-1}e_1e_1^{\mathsf T}T_1^{-1}=T_1^{-1}E_{11}T_1^{-1}.
\]

To see how to recover these products from $A(S)^{-1}_{1,2}=S_1^{-1}$, we compute the first block row of $S_1^{-1}$. Direct block multiplication gives
\[
 \begin{pmatrix}T_1^{-1}&-T_1^{-1}E_{11}T_1^{-1}&-E_{11}T_1^{-1}\end{pmatrix}S_1
 =\begin{pmatrix}\Id_{h_*}&0_{h_*\times h_*}&0_{h_*\times h_*}\end{pmatrix}.
\]
Multiplying on the right by $S_1^{-1}$ identifies the three blocks on the left as the first block row of $S_1^{-1}$. The first row and first column of its first block give the required row of $R$ and column of $C$, respectively. Negating the second block gives $CA_1R$, and adding $E_{11}T_1^{-1}$ to the third gives $CA_0R=0_{h_*\times h_*}$. Hence, although $R$ and $C$ contain arbitrarily large negative powers of $\pi$, all four products can be recovered from the first block row of $A(S)^{-1}_{1,2}$.
\end{example}

The following lemma shows that this is a general feature of Construction~\ref{con:probe}.

\begin{lemma}\label{lem:probe-recovery}
Let $S$ be the tuple obtained from $T$ in Construction~\ref{con:probe} and let $A$ be an affine linear pencil of size $1\le a\le s$ in $m_*$ variables over $\mathfrak B(\pi)$. Then $A(S)$ is invertible if and only if $A(T)$ is invertible.

Suppose $A(T)$ is invertible and fix $1\le r,c\le a$. Partition $A(S)^{-1}_{r,c}$ into blocks of size $h_*$. Each diagonal block is $A(T)^{-1}_{r,c}$. For $R,C$ given by~\eqref{eq:bit-row-column}, the ordered tuple of blocks in the first block row of $A(S)^{-1}_{r,c}$ is
\begin{equation}\label{eq:probe-output}
 \bigl(A(T)^{-1}_{r,c},\,-CA_1R,\,\ldots,\,-CA_{m_*}R,\,CA_0R-E_{11}A(T)^{-1}_{r,c}\bigr).
\end{equation}
In particular, the first block row of $A(S)^{-1}_{r,c}$ determines all the products in~\eqref{eq:bit-products}. Thus, given $\epsilon$, we can form the linear system~\eqref{eq:bit-modified-system} and evaluate $(e_r^{\mathsf T}R\otimes\Id_p)x$ for any given $x$. If $A(\mathsf G)$ is invertible and $A(\mathsf G)^{-1}_{r,c}$ is integral, then each product in~\eqref{eq:bit-products} is integral.
\end{lemma}

\begin{proof}
Partition $\Id_p$ into $m_*+2$ block columns $\iota_0,\ldots,\iota_{m_*+1}\in\Mat_{p\times h_*}(K)$, and put
\[
 \Pi=\begin{pmatrix}
 \Id_a\otimes\iota_0 & \cdots & \Id_a\otimes\iota_{m_*+1}
 \end{pmatrix}.
\]
Since the columns of $\Pi$ are precisely the columns of $\Id_{ap}$ in a different order, $\Pi$ is a permutation matrix. Using $\iota_j^{\mathsf T}S_i\iota_k=(S_i)_{j,k}$, we obtain
\begin{equation}\label{eq:probe-slices}
 \Pi^{\mathsf T}A(S)\Pi
 =\left[\sum_{i=0}^{m_*}A_i\otimes(S_i)_{j,k}\right]_{0\le j,k\le m_*+1}.
\end{equation}
By~\eqref{eq:probe}, every diagonal block of~\eqref{eq:probe-slices} is $A(T)$, and all off-diagonal blocks outside the first block row vanish. Thus~\eqref{eq:probe-slices} is block upper triangular and is invertible if and only if $A(T)$ is invertible. Since $\Pi$ is invertible, $A(S)$ is invertible if and only if~\eqref{eq:probe-slices} is invertible.

Suppose $A(T)$ is invertible. Since $\Pi^{-1}=\Pi^{\mathsf T}$, the inverse of~\eqref{eq:probe-slices} is $\Pi^{\mathsf T}A(S)^{-1}\Pi$. By the definition of $\Pi$, the $(j,k)$ block of $\Pi^{\mathsf T}A(S)^{-1}\Pi$ is $(\Id_a\otimes\iota_j^{\mathsf T})A(S)^{-1}(\Id_a\otimes\iota_k)$. Taking the $(r,c)$ block of size $h_*$ within this block gives $\iota_j^{\mathsf T}A(S)^{-1}_{r,c}\iota_k$. By block upper triangularity, every diagonal block of $\Pi^{\mathsf T}A(S)^{-1}\Pi$ is $A(T)^{-1}$. Thus $\iota_j^{\mathsf T}A(S)^{-1}_{r,c}\iota_j=A(T)^{-1}_{r,c}$ for $0\le j\le m_*+1$.

For $1\le i\le m_*$, block column $i$ of~\eqref{eq:probe-slices} has $A_i\otimes E_{11}$ in block row $0$, $A(T)$ in block row $i$ and zeros elsewhere. Multiplying the first block row of $\Pi^{\mathsf T}A(S)^{-1}\Pi$ by this block column gives zero, so the $(0,i)$ block of $\Pi^{\mathsf T}A(S)^{-1}\Pi$ is $-A(T)^{-1}(A_i\otimes E_{11})A(T)^{-1}$. Taking its $(r,c)$ block of size $h_*$ gives $\iota_0^{\mathsf T}A(S)^{-1}_{r,c}\iota_i=-CA_iR$ by~\eqref{eq:bit-row-column} and $E_{11}=e_1e_1^{\mathsf T}$. For the last block column of~\eqref{eq:probe-slices}, the same calculation uses the identity
\[
 \sum_{i=1}^{m_*}A_i\otimes T_iE_{11}
 =A(T)(\Id_a\otimes E_{11})-A_0\otimes E_{11}.
\]
Thus $\iota_0^{\mathsf T}A(S)^{-1}_{r,c}\iota_{m_*+1}=CA_0R-E_{11}A(T)^{-1}_{r,c}$, proving~\eqref{eq:probe-output}.

By~\eqref{eq:bit-row-column}, $e_r^{\mathsf T}R$ and $Ce_c$ are the first row and column of $A(T)^{-1}_{r,c}$, respectively. Adding $E_{11}A(T)^{-1}_{r,c}$ to the last block in~\eqref{eq:probe-output} gives $CA_0R$. Thus we obtain all the products in~\eqref{eq:bit-products}. The tuples $T$ and $S$ are constructed over $K$ independently of $\mathfrak B$. Thus, for every division algebra $\mathfrak B$ satisfying the hypotheses of Section~\ref{sec:rank}, the block upper triangular form in~\eqref{eq:probe-slices} shows that every affine linear pencil over $\mathfrak B$ of size at most $s$ in $m_*$ variables is invertible at $T$ if and only if it is invertible at $S$. This verifies the hypothesis of Proposition~\ref{prop:preservation-output-orders}. If $A(\mathsf G)$ is invertible and $A(\mathsf G)^{-1}_{r,c}$ is integral, that proposition gives the integrality of $A(S)^{-1}_{r,c}$ and hence of all the products in~\eqref{eq:bit-products}.
\end{proof}

We are now ready to complete the update for a single list of variables. By Lemma~\ref{lem:probe-recovery}, given $\epsilon$, we can form~\eqref{eq:bit-modified-system} using only $A(S)^{-1}_{r,c}$. It remains to show that, by solving this system to finite precision, we can recover sufficiently many Laurent coefficients of $A_\epsilon(S)^{-1}_{r,c}$ to repeat the procedure.

Writing $z=(R\otimes\Id_p)x$ restricts the possible solutions of~\eqref{eq:bit-original-system}, while multiplying by $C\otimes\Id_p$ may introduce new ones. To address the first of these issues, we give a criterion for expressing a column as a right linear combination of given columns with integral coefficients.

\begin{lemma}\label{lem:integral-columns}
Let $R\in\Mat_{a\times n}(\mathfrak B(\pi))$ have columns $R_1,\ldots,R_n$, and let $z\in\mathfrak B(\pi)^a$. The equation $Rx=z$ has an integral solution $x\in\mathfrak B(\pi)^n$ if and only if
\begin{equation}\label{eq:column-order-test}
 \ord_\pi(\theta z)\ge\min_{1\le j\le n}\ord_\pi(\theta R_j)
 \qquad\text{for every row $\theta\in\Mat_{1\times a}(\mathfrak B(\pi))$}.
\end{equation}
Moreover, if~\eqref{eq:column-order-test} holds, there exists a subset $J\subseteq[n]$ such that the columns $R_j$, $j\in J$, form a basis of the right column space of $R$ over $\mathfrak B(\pi)$ and $z=\sum_{j\in J}R_jx_j$ for some integral $x_j\in\mathfrak B(\pi)$.

The analogous assertions hold for left linear combinations of the rows of $R$. In this case, $z$ is a row of length $n$, and the corresponding inequality is obtained by multiplying $z$ and each row of $R$ on the right by an arbitrary column $\eta\in\mathfrak B(\pi)^n$.
\end{lemma}

\begin{proof}
Suppose $Rx=z$ for some integral $x$. For every row $\theta$ of length $a$ over $\mathfrak B(\pi)$, we have
\[
 \ord_\pi(\theta z)
 =\ord_\pi\left(\sum_{j=1}^n(\theta R_j)x_j\right)
 \ge\min_{1\le j\le n}\ord_\pi(\theta R_j),
\]
where the inequality follows from the integrality of the $x_j$ and the ultrametric inequality. This proves~\eqref{eq:column-order-test}.

Conversely, suppose~\eqref{eq:column-order-test} holds. We perform row reduction on $R$, applying the same row operations to $z$. At each step, choose a nonzero entry of minimum order among the entries of the rows of the current coefficient matrix that have not yet been used as pivot rows. Multiply the corresponding row on the left by the inverse of this entry and clear the remaining entries of its column by subtracting left multiples of the new pivot row. Continue until all remaining rows of the coefficient matrix are zero.

By the choice of pivot, the new pivot row of the coefficient matrix is integral after normalization. If the previous pivot rows are integral, then so are the entries to be cleared in those rows. Clearing these entries therefore subtracts an integral left multiple of the new pivot row from each previous pivot row, preserving integrality. Thus, by induction, all pivot rows of the coefficient matrix are integral after each step.

Each row of the resulting augmented matrix has the form $(\theta R,\theta z)$ for some row $\theta$ of length $a$ over $\mathfrak B(\pi)$. Since $\theta R$ is integral,~\eqref{eq:column-order-test} gives $\ord_\pi(\theta z)\ge0$. Moreover, if $\theta R=0$, then~\eqref{eq:column-order-test} gives \mbox{$\ord_\pi(\theta z)=+\infty$, so $\theta z=0$}.

Let $J\subseteq[n]$ index the pivot columns. In the reduced coefficient matrix, these columns are the standard basis vectors corresponding to the pivot rows. Since all other rows are zero and elementary row operations preserve right linear relations among columns, the columns $R_j$, $j\in J$, form a basis of the right column space of $R$. For each $j\in J$, take $x_j$ to be the entry of the transformed right-hand side in the corresponding pivot row, and put $x_j=0$ for $j\notin J$. This gives an integral solution of the reduced system and hence of $Rx=z$.

For left linear combinations of rows, the same argument applies using column operations, multiplying pivot columns by the inverse pivot on the right and subtracting right multiples of pivot columns.
\end{proof}

We now apply Lemma~\ref{lem:integral-columns} to the columns of $R$ and the rows of $C$. In both applications, multiplication by $\pi^b$ for $b\ge a$ compensates for the possible decrease in minimum entry order established in Lemma~\ref{lem:bit-bound}.

\begin{lemma}\label{lem:bit-factors}
Let $A$ be an affine linear pencil of size $1\le a\le s$ over $\mathfrak B(\pi)$ with $A(\mathsf G)$ invertible. Fix $1\le r,c\le a$ and let $R,C$ be given by~\eqref{eq:bit-row-column}. Let $S$ be given by Construction~\ref{con:probe}.

For every $\epsilon\in\{0,1\}^{m_*+1}$ and integer $b\ge a$, the matrix $A_\epsilon(S)$ is invertible and there exist integral matrices $x_0\in\Mat_{h_*p\times p}(\mathfrak B(\pi))$ and $y\in\Mat_{p\times h_*p}(\mathfrak B(\pi))$ satisfying
\begin{equation}\label{eq:integral-witnesses}
 \begin{aligned}
 (R\otimes\Id_p)x_0&=\pi^b A_\epsilon(S)^{-1}(e_c\otimes\Id_p),\\
 y(C\otimes\Id_p)&=\pi^b(e_r^{\mathsf T}\otimes\Id_p)A_\epsilon(S)^{-1}.
 \end{aligned}
\end{equation}
\end{lemma}

\begin{proof}
By Lemma~\ref{lem:bit-bound}, $A_\epsilon(\mathsf G)$ is invertible, so $A_\epsilon(S)$ is invertible by Proposition~\ref{prop:full} and Lemma~\ref{lem:probe-recovery}.

To solve the first equation in~\eqref{eq:integral-witnesses}, take column $j$ and apply $\Id_a\otimes e_i^{\mathsf T}$ on the left, where $e_i$ is the $i$th standard column of length $p$. For each $1\le i,j\le p$ we must express the column
\[
 z=\pi^b(\Id_a\otimes e_i^{\mathsf T})A_\epsilon(S)^{-1}(e_c\otimes e_j)
\]
as a right linear combination of the columns of $R$ with integral coefficients. These coefficients form the column $(\Id_{h_*}\otimes e_i^{\mathsf T})x_0e_j$. As $i,j$ vary, each entry of $x_0$ occurs exactly once.

Fix a row $\theta$ of length $a$ over $\mathfrak B(\pi)$. By~\eqref{eq:bit-row-column}, $\theta R$ is the first row of the first matrix below, and $\theta z$ is $\pi^b$ times entry $(i,j)$ of the second.
\[
 (\theta\otimes\Id_{h_*})A(T)^{-1}(e_c\otimes\Id_{h_*}),
 \qquad
 (\theta\otimes\Id_p)A_\epsilon(S)^{-1}(e_c\otimes\Id_p).
\]
By Proposition~\ref{prop:preservation-output-orders}, replacing $T$ and $S$ by $\mathsf G$ preserves the minimum entry order of each matrix. Thus, by Lemma~\ref{lem:bit-bound} with $\eta_{\mathrm r}=\theta$ and $\eta_{\mathrm c}=e_c$, these matrices are either both zero or have minimum entry orders differing by at most $a$. In the first case~\eqref{eq:column-order-test} holds with both sides equal to $+\infty$. In the second, the first matrix has invertible initial matrix by Proposition~\ref{prop:preservation-output-orders}, so its first row attains its minimum entry order. Since $b\ge a$, this gives~\eqref{eq:column-order-test}. Lemma~\ref{lem:integral-columns} now gives $x_0$. For $y$, fix the row $e_r^{\mathsf T}$ and let the column vary. The same argument uses the first column of the product at $T$ and the row assertion of Lemma~\ref{lem:integral-columns}.
\end{proof}

For integers $b\ge a$ and $k\ge1$, we multiply the right-hand side of~\eqref{eq:bit-modified-system} by $\pi^b$ and solve modulo $\pi^k$. We show that if $A(\mathsf G)^{-1}_{r,c}$ is integral, the resulting congruence has an integral solution. Multiplying the output of any such solution by $\pi^b$ gives $\pi^{2b}A_\epsilon(S)^{-1}_{r,c}$ modulo $\pi^k$. Each identity in~\eqref{eq:integral-witnesses} contributes one factor of $\pi^b$.

\begin{proposition}\label{prop:bit-update}
Let $A$ be an affine linear pencil of size $1\le a\le s$ over $\mathfrak B(\pi)$ with $A(\mathsf G)$ invertible. Fix $1\le r,c\le a$ such that $A(\mathsf G)^{-1}_{r,c}$ is integral. Let $S$ be given by Construction~\ref{con:probe} and let \mbox{$k\ge1$ and $b\ge a$ be integers.}

Given $\epsilon=(\epsilon_0,\ldots,\epsilon_{m_*})\in\{0,1\}^{m_*+1}$ and $A(S)^{-1}_{r,c}$ modulo $\pi^k$, we can recover $\pi^{2b}A_\epsilon(S)^{-1}_{r,c}$ modulo $\pi^k$, where $A_\epsilon$ is defined by~\eqref{eq:bit-change}. More precisely, for $R,C$ given by~\eqref{eq:bit-row-column}, the congruence
\begin{equation}\label{eq:bit-congruence}
 \Big(\sum_{i=0}^{m_*}\pi^{\epsilon_i} CA_iR\otimes S_i\Big)x
 \equiv\pi^b(Ce_c\otimes\Id_p)\pmod{\pi^k}
\end{equation}
has an integral solution and every such solution satisfies
\begin{equation}\label{eq:bit-answer}
 \pi^b(e_r^{\mathsf T}R\otimes\Id_p)x
 \equiv\pi^{2b} A_\epsilon(S)^{-1}_{r,c}\pmod{\pi^k}.
\end{equation}
\end{proposition}

\begin{proof}
By Lemma~\ref{lem:probe-recovery}, the products in~\eqref{eq:bit-products} are integral. Since their recovery from $A(S)^{-1}_{r,c}$ in~\eqref{eq:probe-output} uses only entry extraction, addition, negation and multiplication by $E_{11}$, we can work modulo~$\pi^k$.

Let $x_0,y$ be the integral matrices given by Lemma~\ref{lem:bit-factors}. By~\eqref{eq:bit-change}, the coefficient matrix in~\eqref{eq:bit-congruence} is $(C\otimes\Id_p)A_\epsilon(S)(R\otimes\Id_p)$. Multiplying the first identity in~\eqref{eq:integral-witnesses} on the left by $(C\otimes\Id_p)A_\epsilon(S)$ gives
\[
 (C\otimes\Id_p)A_\epsilon(S)(R\otimes\Id_p)x_0=\pi^b(Ce_c\otimes\Id_p).
\]
Thus $x_0$ is an integral solution of~\eqref{eq:bit-congruence}. Now let $x$ be any integral solution of~\eqref{eq:bit-congruence}. Then
\[
 \pi^b(e_r^{\mathsf T}R\otimes\Id_p)x
 =y(C\otimes\Id_p)A_\epsilon(S)(R\otimes\Id_p)x
 \equiv\pi^b y(Ce_c\otimes\Id_p)=\pi^{2b}A_\epsilon(S)^{-1}_{r,c}\pmod{\pi^k},
\]
where both equalities follow from the second identity in~\eqref{eq:integral-witnesses} and the congruence follows by multiplying~\eqref{eq:bit-congruence} on the left by the integral matrix $y$. This proves~\eqref{eq:bit-answer}.
\end{proof}

Equating coefficients of $1,\pi,\ldots,\pi^{k-1}$ in~\eqref{eq:bit-congruence} gives a linear system over $\mathfrak B$ for the first $k$ coefficients of $x$. By~\eqref{eq:bit-answer}, any solution suffices. In particular, we need never compute the matrices $x_0$ and $y$ of Lemma~\ref{lem:bit-factors}.

We now determine how many coefficients of the updated inverse block we can recover. Suppose $A(\mathsf G)^{-1}_{r,c}$ has minimum entry order zero. By Lemma~\ref{lem:bit-bound} and Proposition~\ref{prop:preservation-output-orders}, the minimum entry order of $\pi^{2b}A_\epsilon(S)^{-1}_{r,c}$ lies between $b$ and $3b$. Thus, for $k>3b$, we can determine this order from~\eqref{eq:bit-answer} and, upon dividing by the corresponding power of $\pi$, recover at least $k-3b$ coefficients. In Section~\ref{sec:digits}, we use the fact that substituting $\pi^2$ for $\pi$ doubles the available precision to offset the loss incurred in updating both lists of variables.

In the following example, we use Proposition~\ref{prop:bit-update} to update an inverse block even though every coefficient matrix of the original pencil vanishes modulo $\pi^k$ and the coefficient matrix of~\eqref{eq:bit-congruence} is singular.

\begin{example}\label{ex:bit-singular}
We return to the pencil $A$ of Example~\ref{ex:probe-products}. Take integers $j\ge k>6$, so that both $A_0$ and $A_1$ vanish modulo $\pi^k$. By~\eqref{eq:bit-example-pencil}, $A(\mathsf G)^{-1}_{1,2}=\mathsf G_1^{-1}$ has minimum entry order zero. Given $A(S)^{-1}_{1,2}=S_1^{-1}$ modulo $\pi^k$, we apply Proposition~\ref{prop:bit-update} with $\epsilon=(0,1)$ and $b=2$, so $k>3b$.

We can predict the answer directly. By~\eqref{eq:bit-change}, we keep $A_0$ and replace $A_1$ by $\pi A_1$. Since $A_0=0_{2\times 2}$, we have $A_\epsilon(S)=\pi A(S)$ and hence $A_\epsilon(S)^{-1}_{1,2}=\pi^{-1}S_1^{-1}$. Thus the scaled block we should recover in~\eqref{eq:bit-answer} is $\pi^4 A_\epsilon(S)^{-1}_{1,2}=\pi^3 S_1^{-1}$ modulo $\pi^k$.

Recall from Example~\ref{ex:probe-products} that for $r=1$ and $c=2$ the second column of $C$ is $T_1^{-1}e_1$, $CA_0R=0_{h_*\times h_*}$ and $CA_1R=T_1^{-1}E_{11}T_1^{-1}$. Substituting these products into~\eqref{eq:bit-congruence}, we seek an integral matrix $x\in\Mat_{h_*p\times p}(K(\pi))$ satisfying
\[
 (\pi T_1^{-1}E_{11}T_1^{-1}\otimes S_1)x
 \equiv\pi^2(T_1^{-1}e_1\otimes\Id_p)\pmod{\pi^k}.
\]
Since $T_1$ is invertible, $T_1^{-1}E_{11}T_1^{-1}$ has rank one. The coefficient matrix therefore has rank $1\cdot p=p$ over $K(\pi)$ by multiplicativity of rank under Kronecker products. Since $h_*>1$ by Construction~\ref{con:universal-square}, this rank is strictly less than the size $h_*p$ of the coefficient matrix. Thus the coefficient matrix is singular. One integral solution is $x=\pi(T_1e_1\otimes S_1^{-1})$. Indeed, substituting this value on the left gives $\pi^2(T_1^{-1}E_{11}e_1\otimes\Id_p)=\pi^2(T_1^{-1}e_1\otimes\Id_p)$, since $E_{11}e_1=e_1$.

Now let $x$ be any integral solution. Multiplying on the left by $\pi(e_1^{\mathsf T}T_1\otimes S_1^{-1})$ preserves the congruence since this matrix is integral. Using $e_1^{\mathsf T}E_{11}=e_1^{\mathsf T}$ and $e_1^{\mathsf T}e_1=1$, we obtain
\[
 \pi^2(e_1^{\mathsf T}T_1^{-1}\otimes\Id_p)x
 \equiv\pi^3 S_1^{-1}\pmod{\pi^k}.
\]
Since $e_1^{\mathsf T}T_1^{-1}$ is the first row of $R$, the left-hand side is precisely the output in~\eqref{eq:bit-answer}. Thus every integral solution gives the predicted scaled block. Its first nonzero coefficient occurs at order $3$, so the updated block has minimum entry order $3-2b=-1$. Dividing by $\pi^3$ gives $S_1^{-1}$ modulo $\pi^{k-3}$, so we retain $k-3$ coefficients. The general bound guarantees at least $k-3b=k-6$.
\end{example}

\subsection{Substitutions for two lists of variables}\label{subsec:two-list-substitutions}

We now turn to the two lists $\X=(\X_1,\ldots,\X_{m_F})$ and $\Y=(\Y_1,\ldots,\Y_{m_G})$ of $h\times h$ matrices in Theorem~\ref{thm:scalar}, whose entries are jointly algebraically independent over $K$. We seek tuples $S_X$ and $S_Y$ of matrices over $K$ that we can substitute for $\X$ and $\Y$, respectively, while preserving invertibility and the minimum entry order of each inverse block.

The difficulty is to choose a single pair of tuples $(S_X,S_Y)$ for which both updates are valid. Substituting matrices for either list increases the size of the pencil in the other list. Choosing the size of each substitution in terms of the other would therefore be circular. We first construct $S_X$ by regarding the matrices in $\Y$ as elements of a division algebra. We then construct $S_Y$ and show that the equations~\eqref{eq:integral-witnesses} used to update the exponents associated to $\X$ still admit integral solutions after replacing $\Y$ by $S_Y$.

Let $K$ be a finite field of characteristic two and let $s\ge1$ be the size bound in Theorem~\ref{thm:scalar}. As explained at the beginning of Section~\ref{sec:rank}, we may assume that $m_F,m_G\ge1$. We first construct the two substitutions.

Apply Construction~\ref{con:universal-square} with inputs $K,s,m_F+1$ to obtain a tuple $T_X$ of size $h_X$, and apply Construction~\ref{con:probe} to obtain $S_X$ of size $p=(m_F+2)h_X$. Similarly, using inputs $K,2ps,m_G+1$, construct $T_Y$ of size $h_Y$ and $S_Y$ of size $q=(m_G+2)h_Y$. Put
\begin{equation}\label{eq:two-list-sizes}
 h_0=h_Xh_Y,\qquad b=ps.
\end{equation}

Let $A$ be an affine linear pencil of size $t\le s$ over $K$ in $m=m_F+m_G$ variables. For $\alpha\in\mathbb Z^m$, put
\begin{equation}\label{eq:two-list-pencil}
 A_\alpha(S_X,S_Y)=A_0\otimes\Id_{pq}
 +\sum_{i=1}^{m_F}\pi^{\alpha_i}A_i\otimes S_{X,i}\otimes\Id_q
 +\sum_{j=1}^{m_G}\pi^{\alpha_{m_F+j}}A_{m_F+j}\otimes\Id_p\otimes S_{Y,j}.
\end{equation}
We use the same notation for any pair of tuples of matrices over a common extension of $K$, adjusting $p,q$ to their respective sizes and taking $\pi$ indeterminate over this extension. Fixing $S_X$ in~\eqref{eq:two-list-pencil} gives a pencil of size $pt\le ps$ in the $m_G$ variables corresponding to $\Y$. In the construction of $T_Y$, we used the larger size bound $2ps$ to accommodate an auxiliary pencil needed to transfer the integral solutions of~\eqref{eq:integral-witnesses}.

Let $h$ be any positive multiple of $h_0$, and let $\X,\Y$ be the two lists of $h\times h$ matrices in Theorem~\ref{thm:scalar}. The divisibility hypotheses in Propositions~\ref{prop:full} and~\ref{prop:preservation-output-orders} require only that $h_X$ and $h_Y$ divide $h$, even if $p$ or $q$ does not divide $h$. By~\eqref{eq:vectorized-products}, we have $A_\alpha(\X,\Y)=A(\pi^{\alpha_1}Z_1,\ldots,\pi^{\alpha_m}Z_m)$. We first show that replacing $\X$ and $\Y$ successively by $S_X$ and $S_Y$ preserves invertibility and the minimum entry order of each inverse block.

\begin{lemma}\label{lem:scalar-blocks}
The matrices $A_\alpha(\X,\Y)$, $A_\alpha(S_X,\Y)$ and $A_\alpha(S_X,S_Y)$ are simultaneously singular or simultaneously invertible. In the latter case, for each $1\le r,c\le t$ the blocks
\[
 A_\alpha(\X,\Y)^{-1}_{r,c},\qquad A_\alpha(S_X,\Y)^{-1}_{r,c},\qquad
 A_\alpha(S_X,S_Y)^{-1}_{r,c}
\]
have the same minimum entry order, possibly $+\infty$.
\end{lemma}

\begin{proof}
By Proposition~\ref{prop:generic-realization}\eqref{item:realization-matrices}, applied to $\Y$ with the scalar tuple empty, there exist a field extension $K(\Y)\subseteq\Omega$ and a division algebra $E\subseteq\Mat_h(\Omega)$ of degree $h$ containing the matrices $\Y_1,\ldots,\Y_{m_G}$. Moreover, $\Omega$ is a splitting field of $E$. Take $\pi$ and the entries of $\X$ algebraically independent over $\Omega$. By Proposition~\ref{prop:generic-realization}\eqref{item:realization-extension}, $E$ satisfies the hypotheses on $\mathfrak B$ in Section~\ref{sec:rank}.

We first compare $A_\alpha(\X,\Y)$ and $A_\alpha(S_X,\Y)$. To do so, we incorporate the terms involving $\Y$ in~\eqref{eq:two-list-pencil} into the constant coefficient of an affine linear pencil in the $m_F$ variables corresponding to $\X$. Taking $\mathfrak B=E$ and $\mathsf G=\X$, define the pencil $M$ of size $t$ over $E(\pi)$ by
\begin{equation}\label{eq:first-list-coefficients}
 M_0=A_0\otimes\Id_h+\sum_{j=1}^{m_G}\pi^{\alpha_{m_F+j}}A_{m_F+j}\otimes \Y_j,\qquad
 M_i=\pi^{\alpha_i} A_i\otimes\Id_h\quad\text{for }1\le i\le m_F.
\end{equation}
Since $\Y_j\in E$ and $K\Id_h\subseteq E$, each $M_i$ belongs to $\Mat_t(E(\pi))$.

Consider $M(S_X)\in\Mat_{tp}(E(\pi))$. Splitting $E$ over $\Omega$ replaces each entry of $M(S_X)$ by its $h\times h$ matrix over $\Omega(\pi)$. In particular, the $(r,c)$ block of size $p$ becomes the matrix
\[
 \Id_p\otimes(M_0)_{r,c}+\sum_{i=1}^{m_F}S_{X,i}\otimes(M_i)_{r,c}.
\]
Substituting~\eqref{eq:first-list-coefficients} into this expression gives precisely the $(r,c)$ block of $A_\alpha(S_X,\Y)$ in~\eqref{eq:two-list-pencil}. Thus splitting carries $M(S_X)$ to $A_\alpha(S_X,\Y)$ and, by the same argument, $M(\X)$ to $A_\alpha(\X,\Y)$.

A square matrix is invertible if and only if its image under splitting is invertible. Indeed, an inverse maps to an inverse, while a nonzero kernel vector maps to a matrix with a nonzero column in the kernel. Since $h$ is a multiple of $h_0=h_Xh_Y$, Proposition~\ref{prop:full} shows that $M(\X)$ is invertible if and only if $M(T_X)$ is invertible. By Lemma~\ref{lem:probe-recovery}, this is equivalent to the invertibility of $M(S_X)$. Thus $A_\alpha(\X,\Y)$ is invertible if and only if $A_\alpha(S_X,\Y)$ is invertible.

Suppose these matrices are invertible and fix $1\le r,c\le t$. Lemma~\ref{lem:probe-recovery} also ensures that $S_X$ satisfies the hypothesis of Proposition~\ref{prop:preservation-output-orders}. Applying Proposition~\ref{prop:preservation-output-orders} to $M$ with $\eta_{\mathrm r}=e_r^{\mathsf T}$ and $\eta_{\mathrm c}=e_c$, we conclude by~\eqref{eq:bit-output} that $M(\X)^{-1}_{r,c}$ and $M(S_X)^{-1}_{r,c}$ have the same minimum entry order. By Proposition~\ref{prop:generic}\eqref{item:generic-min}, the order of each nonzero entry of either block is the minimum order of the entries of its $h\times h$ matrix under splitting. Taking the minimum over all entries of each block, we conclude that $A_\alpha(\X,\Y)^{-1}_{r,c}$ and $A_\alpha(S_X,\Y)^{-1}_{r,c}$ have the same minimum entry order.

We next compare $A_\alpha(S_X,\Y)$ and $A_\alpha(S_X,S_Y)$. We now take $\mathfrak B=K$ and $\mathsf G=\Y$. Fixing $S_X$ in~\eqref{eq:two-list-pencil} gives an affine linear pencil of size $pt$ over $K(\pi)$ in the $m_G$ variables corresponding to $\Y$. Since $pt\le 2ps$ and $h_Y\mid h$, Proposition~\ref{prop:full} shows that $A_\alpha(S_X,\Y)$ is invertible if and only if $A_\alpha(S_X,T_Y)$ is invertible. By Lemma~\ref{lem:probe-recovery}, this is equivalent to the invertibility of $A_\alpha(S_X,S_Y)$.

Suppose these matrices are invertible and fix $1\le r,c\le t$. Partition $A_\alpha(S_X,\Y)^{-1}_{r,c}$ and $A_\alpha(S_X,S_Y)^{-1}_{r,c}$ into $p\times p$ arrays of blocks of sizes $h$ and $q$, respectively. By the order of the tensor factors in~\eqref{eq:two-list-pencil}, the $(i,j)$ block of each array is the block in row $(r,i)$ and column $(c,j)$ of the inverse of the pencil of size $pt$ evaluated at $\Y$ and $S_Y$, respectively. Applying Proposition~\ref{prop:preservation-output-orders} with $\eta_{\mathrm r}=e_{(r,i)}^{\mathsf T}$ and $\eta_{\mathrm c}=e_{(c,j)}$, we conclude by~\eqref{eq:bit-output} that these two blocks have the same minimum entry order. Taking the minimum over all $p^2$ pairs $(i,j)$ gives the desired equality of minimum entry orders.
\end{proof}

\subsection{Updating two lists of exponents}\label{subsec:two-list-update}

We retain the division algebra $E$ from the proof of Lemma~\ref{lem:scalar-blocks} and the pencil $M$ defined by~\eqref{eq:first-list-coefficients}. To update the exponents associated to $\X$, we wish to use the congruence~\eqref{eq:bit-congruence} with $A=M$ and $S=S_X$ after substituting $S_Y$ for $\Y$. Recall that the proof of Proposition~\ref{prop:bit-update} relies on the existence of integral matrices $x_0$ and $y$ satisfying~\eqref{eq:integral-witnesses}. When $M(\X)$ is invertible, Lemma~\ref{lem:bit-factors} supplies such matrices over $E(\pi)$. We must show that~\eqref{eq:integral-witnesses} still admits integral solutions after the substitution.

The difficulty is that specialization can introduce poles. For example, $1/(z+\pi)$ has order zero over $K(z,\pi)$ but order $-1$ at $z=0$. In the following lemma, we express both a suitably chosen solution and the residual of its equations in terms of the inverse of a single auxiliary pencil in the $m_G$ variables corresponding to $\Y$. Proposition~\ref{prop:preservation-output-orders} then ensures that the solution remains integral and the residual remains zero.

\begin{lemma}\label{lem:two-solves}
Let $N$ be an affine linear pencil of size $d$ over $K(\pi)$ in $m_G$ variables, and suppose that $N(\Y)$ is invertible over $E(\pi)$. Let $t,n\ge1$ satisfy $d+t\le 2ps$. Then $N(S_Y)$ is invertible over $K(\pi)$ and the following assertions hold.
\begin{enumerate}[label=\textup{(\roman*)},ref=\roman*]
\item\label{item:two-solves-column}
Let $P\in\Mat_{t\times d}(K(\pi))$, $Q\in\Mat_{d\times n}(K(\pi))$ and let $\eta_{\mathrm c}$ be a column of length $d$ over $K(\pi)$. If $(PN(\Y)^{-1}Q)x=PN(\Y)^{-1}\eta_{\mathrm c}$ has an integral solution $x\in E(\pi)^n$, then $(P\otimes\nobreak\Id_q)\allowbreak N(S_Y)^{-1}\allowbreak (Q\otimes\nobreak\Id_q)x=(P\otimes\nobreak\Id_q)\allowbreak N(S_Y)^{-1}\allowbreak (\eta_{\mathrm c}\otimes\nobreak\Id_q)$ has an integral solution $x\in\Mat_{nq\times q}(K(\pi))$.
\item\label{item:two-solves-row}
Let $P\in\Mat_{n\times d}(K(\pi))$, $Q\in\Mat_{d\times t}(K(\pi))$ and let $\eta_{\mathrm r}$ be a row of length $d$ over $K(\pi)$. If $y(PN(\Y)^{-1}Q)=\eta_{\mathrm r}N(\Y)^{-1}Q$ has an integral solution $y\in\Mat_{1\times n}(E(\pi))$, then $y(P\otimes\nobreak\Id_q)\allowbreak N(S_Y)^{-1}\allowbreak (Q\otimes\nobreak\Id_q)=(\eta_{\mathrm r}\otimes\nobreak\Id_q)\allowbreak N(S_Y)^{-1}\allowbreak (Q\otimes\nobreak\Id_q)$ has an integral solution $y\in\Mat_{q\times nq}(K(\pi))$.
\end{enumerate}
\end{lemma}

\begin{proof}
Since $N(\Y)$ is invertible over $E(\pi)$, its image under splitting is invertible over $\Omega(\pi)$. Its entries lie in $K(\Y)(\pi)$, so it is already invertible over this field. Since $d\le 2ps$ and $h_Y\mid h$, Proposition~\ref{prop:full}, applied with $\mathfrak B=K$ and $\mathsf G=\Y$, implies that $N(T_Y)$ is invertible. Thus $N(S_Y)$ is invertible by Lemma~\ref{lem:probe-recovery}.

To prove~\eqref{item:two-solves-column}, put $R=PN(\Y)^{-1}Q$ and $z=PN(\Y)^{-1}\eta_{\mathrm c}$. By hypothesis, $Rx=z$ has an integral solution. By Lemma~\ref{lem:integral-columns}, we may choose a subset $J\subseteq[n]$ such that the columns of $R$ indexed by $J$ form a basis of its right column space over $E(\pi)$, and an integral solution $x$ such that $x_j=0$ for $j\notin J$. Since these columns are linearly independent, we may choose a subset $I\subseteq[t]$ of cardinality $|J|$ such that $R_{I,J}$ is invertible. If $R=0$, we take $I=J=\varnothing$.

We express $x_J$ using the inverse of an auxiliary affine linear pencil in the same $m_G$ variables as $N$. Let $Q_J$ consist of the columns of $Q$ indexed by $J$ and $P_I$ of the rows of $P$ indexed by $I$. Consider the system
\begin{equation}\label{eq:two-solves}
 \begin{pmatrix}N(\Y)&Q_J\\ P_I&0\end{pmatrix}
 \begin{pmatrix}z_N\\ x_J\end{pmatrix}
 =\begin{pmatrix}\eta_{\mathrm c}\\0\end{pmatrix}.
\end{equation}
Eliminating $z_N$ from~\eqref{eq:two-solves} gives $R_{I,J}x_J=z_I$. Since $R_{I,J}$ is invertible and the integral solution chosen above satisfies these equations, they uniquely determine the chosen $x_J$. The first block row of~\eqref{eq:two-solves} then uniquely determines $z_N$, since $N(\Y)$ is invertible. Thus the coefficient matrix in~\eqref{eq:two-solves} is invertible. Moreover, the auxiliary pencil has size $d+|J|\le d+t\le 2ps$. By the first block row of~\eqref{eq:two-solves} and the fact that $Q_Jx_J=Qx$, we have
\begin{equation}\label{eq:residual}
 Pz_N=PN(\Y)^{-1}(\eta_{\mathrm c}-Q_Jx_J)=z-Rx=0.
\end{equation}
In particular, $Pz_N$ vanishes even on the rows outside $I$.

By Proposition~\ref{prop:full} and Lemma~\ref{lem:probe-recovery}, the auxiliary pencil in~\eqref{eq:two-solves} is also invertible at $S_Y$. By~\eqref{eq:two-solves}, each entry of $x_J$ and of $Pz_N$ is obtained by multiplying the inverse of the coefficient matrix on the right by $\left(\begin{smallmatrix}\eta_{\mathrm c}\\0\end{smallmatrix}\right)$ and on the left by a row of
\[
 \begin{pmatrix}0&\Id_{|J|}\end{pmatrix}
 \qquad\text{and}\qquad
 \begin{pmatrix}P&0\end{pmatrix},
\]
respectively. Since $x_J$ is integral, Proposition~\ref{prop:generic}\eqref{item:generic-min} implies that, after splitting, each $h\times h$ block corresponding to an entry of $x_J$ has minimum entry order at least zero. By~\eqref{eq:residual}, each block corresponding to an entry of $Pz_N$ has minimum entry order $+\infty$.

At $S_Y$, let $z_N$ and $x_J$ now denote the two blocks of the unique solution of
\begin{equation}\label{eq:two-solves-specialized}
 \begin{pmatrix}
  N(S_Y)&Q_J\otimes\Id_q\\
  P_I\otimes\Id_q&0
 \end{pmatrix}
 \begin{pmatrix}z_N\\ x_J\end{pmatrix}
 =\begin{pmatrix}\eta_{\mathrm c}\otimes\Id_q\\0\end{pmatrix}.
\end{equation}
Applying Proposition~\ref{prop:preservation-output-orders} to the auxiliary pencil with the rows and column specified above, we conclude that each of the $|J|$ blocks of size $q$ of $x_J$ has minimum entry order at least zero and each of the $t$ blocks of size $q$ of $(P\otimes\Id_q)z_N$ has minimum entry order $+\infty$. Thus $x_J$ is integral and $(P\otimes\Id_q)z_N=0_{tq\times q}$.

Extend $x_J$ by zero blocks in the positions outside $J$ to obtain an integral matrix $x\in\Mat_{nq\times q}(K(\pi))$. By the first block row of~\eqref{eq:two-solves-specialized}, we have
\[
 \begin{aligned}
  0_{tq\times q}
  &=(P\otimes\Id_q)z_N\\
  &=(P\otimes\Id_q)N(S_Y)^{-1}
    \bigl(\eta_{\mathrm c}\otimes\Id_q-(Q_J\otimes\Id_q)x_J\bigr)\\
  &=(P\otimes\Id_q)N(S_Y)^{-1}
    \bigl(\eta_{\mathrm c}\otimes\Id_q-(Q\otimes\Id_q)x\bigr),
 \end{aligned}
\]
where the last equality follows from the definition of $x$. Thus $x$ is the required integral solution, proving~\eqref{item:two-solves-column}.

\begin{samepage}
To prove~\eqref{item:two-solves-row}, put $R=PN(\Y)^{-1}Q$ and $z=\eta_{\mathrm r}N(\Y)^{-1}Q$. By Lemma~\ref{lem:integral-columns}, we may choose a subset $I\subseteq[n]$ such that the rows of $R$ indexed by $I$ form a basis of its left row space over $E(\pi)$, and an integral solution $y$ of $yR=z$ such that $y_i=0$ for $i\notin I$. Choose $J\subseteq[t]$ of cardinality $|I|$ such that $R_{I,J}$ is invertible. Consider~the~system
\[
 \begin{pmatrix}z_N&y_I\end{pmatrix}
 \begin{pmatrix}N(\Y)&Q_J\\ P_I&0\end{pmatrix}
 =\begin{pmatrix}\eta_{\mathrm r}&0\end{pmatrix}.
\]
Eliminating $z_N$ gives $y_I R_{I,J}=z_J$, so the second block must equal the chosen $y_I$. Moreover,
\[
 z_N Q=(\eta_{\mathrm r}-y_I P_I)N(\Y)^{-1}Q=z-yR=0.
\]
\end{samepage}

As in~\eqref{item:two-solves-column}, the auxiliary pencil has size $d+|I|\le d+t\le 2ps$ and is invertible at both $\Y$ and $S_Y$. At $S_Y$, let $z_N$ and $y_I$ now denote the two blocks of the unique solution over $K(\pi)$ of
\[
 \begin{pmatrix}z_N&y_I\end{pmatrix}
 \begin{pmatrix}
  N(S_Y)&Q_J\otimes\Id_q\\
  P_I\otimes\Id_q&0
 \end{pmatrix}
 =\begin{pmatrix}\eta_{\mathrm r}\otimes\Id_q&0\end{pmatrix}.
\]
Applying Proposition~\ref{prop:preservation-output-orders} to the auxiliary pencil with the row $\begin{pmatrix}\eta_{\mathrm r}&0\end{pmatrix}$ and the columns of $\left(\begin{smallmatrix}0\\\Id_{|I|}\end{smallmatrix}\right)$ and $\left(\begin{smallmatrix}Q\\0\end{smallmatrix}\right)$, respectively, we conclude as in~\eqref{item:two-solves-column} that $y_I$ is integral and $z_N(Q\otimes\Id_q)=0_{q\times tq}$.

Extend $y_I$ by zero blocks in the positions outside $I$ to obtain an integral matrix $y\in\Mat_{q\times nq}(K(\pi))$. Multiplying the first block equation on the right by $N(S_Y)^{-1}(Q\otimes\Id_q)$ now gives precisely the~equation~in~\eqref{item:two-solves-row}, completing the proof.
\end{proof}

We now show that the same pair $(S_X,S_Y)$ allows us to update the exponents associated to either $\X$ or $\Y$ with a loss of at most $3b$ coefficients.

\begin{proposition}\label{prop:two-list-update}
Let $\alpha\in\mathbb Z^m$ and suppose that $A_\alpha(S_X,S_Y)$ is invertible. Fix $1\le r,c\le t$ such that $A_\alpha(S_X,S_Y)^{-1}_{r,c}$ is nonzero, and let $d$ be its minimum entry order. Let $k>3b$ be an integer, where $b=ps$.

Choose either the $m_F$ exponents associated to $\X$ or the $m_G$ exponents associated to $\Y$. Let $\epsilon_0\in\{0,1\}$ and, for each chosen exponent $\alpha_i$, let $\epsilon_i\in\{0,1\}$. Put $\alpha'_i=\alpha_i+\epsilon_i-\epsilon_0$ for the chosen exponents \mbox{and $\alpha'_i=\alpha_i$ otherwise.}

Then $A_{\alpha'}(S_X,S_Y)$ is invertible and $A_{\alpha'}(S_X,S_Y)^{-1}_{r,c}$ is nonzero. Its minimum entry order $d'$ satisfies $|d'-d-\epsilon_0|\le b$. Given these choices, $d$ and the matrix
\begin{equation}\label{eq:two-list-table}
 \pi^{-d}A_\alpha(S_X,S_Y)^{-1}_{r,c}\bmod\pi^k,
\end{equation}
we can compute $d'$ and $\pi^{-d'}A_{\alpha'}(S_X,S_Y)^{-1}_{r,c}\bmod\pi^{k-3b}$.
\end{proposition}

\begin{proof}
By Lemma~\ref{lem:scalar-blocks}, $A_\alpha(\X,\Y)$ is invertible. We work with the scaled pencil $\pi^d A_\alpha$. Since this scaling multiplies the inverse by $\pi^{-d}$, the $(r,c)$ block of its inverse at $(S_X,S_Y)$ has minimum entry order zero and is given modulo $\pi^k$ by~\eqref{eq:two-list-table}. Regard $\pi^d A_\alpha$ as a pencil in the variables corresponding to the chosen exponents, incorporating the terms involving the other variables into the constant coefficient. Applying~\eqref{eq:bit-change} multiplies this constant coefficient by $\pi^{\epsilon_0}$ and the coefficient of each chosen variable by $\pi^{\epsilon_i}$. Since $\alpha_i+\epsilon_i=\alpha'_i+\epsilon_0$ for each chosen exponent, the resulting pencil is $\pi^{d+\epsilon_0}A_{\alpha'}$. For either choice of variables, we will show that this pencil is invertible at $(S_X,S_Y)$ and that the $(r,c)$ block of its inverse is nonzero with minimum entry order $d'-d-\epsilon_0$ between $-b$ and $b$. As in~\eqref{eq:bit-answer}, we will compute this block multiplied by $\pi^{2b}$, namely
\begin{equation}\label{eq:two-list-scaled}
 \pi^{2b-d-\epsilon_0} A_{\alpha'}(S_X,S_Y)^{-1}_{r,c}\bmod\pi^k.
\end{equation}

\smallskip
We first prove the proposition for the exponents associated to $\Y$. In this case, we can apply Proposition~\ref{prop:bit-update} directly. Indeed, fixing $S_X$ in~\eqref{eq:two-list-pencil} and multiplying by $\pi^d$ gives an affine linear pencil of size $pt$ over $K(\pi)$ in the $m_G$ variables corresponding to $\Y$. By Lemma~\ref{lem:scalar-blocks}, the $(r,c)$ block of the inverse of $\pi^d A_\alpha(S_X,\Y)$ has minimum entry order zero. As in the proof of Lemma~\ref{lem:scalar-blocks}, partition this block into a $p\times p$ array of blocks of size $h$, so that the $(i,j)$ block of the array has block row $(r,i)$ and block column $(c,j)$ in the inverse of the pencil of size $pt$.

By Lemma~\ref{lem:bit-bound}, $\pi^{d+\epsilon_0}A_{\alpha'}(S_X,\Y)$ is invertible. Moreover, applying~\eqref{eq:bit-bound-products} with $\eta_{\mathrm r}=e_{(r,i)}^{\mathsf T}$ and $\eta_{\mathrm c}=e_{(c,j)}$, we see that each zero block of the array remains zero and the minimum entry order of each nonzero block changes by at most $pt\le b$. Since the minimum over the array was zero, it now lies between $-b$ and $b$. Applying Lemma~\ref{lem:scalar-blocks} with $\alpha'$ in place of $\alpha$ gives the asserted invertibility and nonvanishing at $(S_X,S_Y)$ and the bound $|d'-d-\epsilon_0|\le b$.

Finally, since every block of the original array is integral, we may apply Proposition~\ref{prop:bit-update} with $S=S_Y$ and block indices $(r,i),(c,j)$ for each $1\le i,j\le p$. By~\eqref{eq:bit-answer}, this recovers each of the $p^2$ blocks of size $q$ in~\eqref{eq:two-list-scaled} from the corresponding block in~\eqref{eq:two-list-table}.

\smallskip
We now prove the proposition for the exponents associated to $\X$. Fixing $S_Y$ in~\eqref{eq:two-list-pencil} would give a pencil of size $qt$, which need not satisfy the size bound $s$ used in the construction of $T_X$. We therefore first work over the division algebra $E$, incorporating the terms involving $\Y$ into the constant coefficient of the pencil.

Let $M$ be the affine linear pencil of size $t$ over $E(\pi)$ defined by~\eqref{eq:first-list-coefficients}, and let $M_\epsilon$ be obtained from $M$ by~\eqref{eq:bit-change}. By the proof of Lemma~\ref{lem:scalar-blocks}, $\pi^d M(\X)$ is invertible and the $(r,c)$ block of its inverse has minimum entry order zero. By Lemma~\ref{lem:bit-bound}, $\pi^d M_\epsilon(\X)$ is invertible. Moreover, applying~\eqref{eq:bit-bound-products} with $\eta_{\mathrm r}=e_r^{\mathsf T}$ and $\eta_{\mathrm c}=e_c$, we conclude that the $(r,c)$ block of its inverse is nonzero with minimum entry order between $-t$ and $t$. By~\eqref{eq:first-list-coefficients}, splitting carries $\pi^d M_\epsilon(\X)$ to $\pi^{d+\epsilon_0}A_{\alpha'}(\X,\Y)$ and, as in the proof of Lemma~\ref{lem:scalar-blocks}, preserves the minimum entry order of each inverse block. Applying Lemma~\ref{lem:scalar-blocks} with $\alpha'$ in place of $\alpha$ gives the asserted invertibility and nonvanishing at $(S_X,S_Y)$ and the bound $|d'-d-\epsilon_0|\le t\le b$.

It remains to compute~\eqref{eq:two-list-scaled} for the exponents associated to $\X$. To do so, we must justify using the congruence~\eqref{eq:bit-congruence} after substituting $S_Y$ for $\Y$. Recall that in the proof of Proposition~\ref{prop:bit-update}, the first identity in~\eqref{eq:integral-witnesses} gives an integral solution of~\eqref{eq:bit-congruence}, while the second ensures that every integral solution of~\eqref{eq:bit-congruence} satisfies~\eqref{eq:bit-answer}.

Since $M(\X)$ is invertible, $M(T_X)$ is invertible by Proposition~\ref{prop:full}. Let $R,C$ be defined by~\eqref{eq:bit-row-column} with $A=M$ and $T=T_X$. Applying Lemma~\ref{lem:bit-factors} with $A=M$ and $S=S_X$, we conclude that $M_\epsilon(S_X)$ is invertible and that there exist integral matrices $x_0,y$ over $E(\pi)$ satisfying~\eqref{eq:integral-witnesses}. We will use Lemma~\ref{lem:two-solves} to show that these equations still admit integral solutions after substituting $S_Y$ for $\Y$.

Consider the first equation in~\eqref{eq:integral-witnesses}. As in the proof of Lemma~\ref{lem:bit-factors}, for each $1\le i,j\le p$, take its $j$th column and multiply on the left by $\Id_t\otimes e_i^{\mathsf T}$. This gives $R(\Id_{h_X}\otimes e_i^{\mathsf T})x_0e_j=z$, where, recalling~\eqref{eq:bit-row-column},~we~have
\begin{equation}\label{eq:two-list-column-products}
 \begin{aligned}
  R&=(\Id_t\otimes e_1^{\mathsf T})M(T_X)^{-1}(e_c\otimes\Id_{h_X}),\\
  z&=\pi^b(\Id_t\otimes e_i^{\mathsf T})M_\epsilon(S_X)^{-1}(e_c\otimes e_j).
 \end{aligned}
\end{equation}
Thus we must express each such $z$ as a right linear combination of the columns of $R$ with integral coefficients. By~\eqref{eq:first-list-coefficients}, $M(T_X)$ and $M_\epsilon(S_X)$ are evaluations at $\Y$ of affine linear pencils over $K(\pi)$ of sizes $h_Xt$~and~$pt$,~respectively.

To apply Lemma~\ref{lem:two-solves}\eqref{item:two-solves-column}, we wish to express both $R$ and $z$ in terms of the inverse of a single pencil. Let $N$ be the direct sum of the two pencils in~\eqref{eq:two-list-column-products}, so that $N(\Y)=M(T_X)\oplus M_\epsilon(S_X)$ is invertible~over~$E(\pi)$.~Put
\[
 \begin{aligned}
  P&=\begin{pmatrix}
   \Id_t\otimes e_1^{\mathsf T}&\pi^b(\Id_t\otimes e_i^{\mathsf T})
  \end{pmatrix},\\
  \begin{pmatrix}Q&\eta_{\mathrm c}\end{pmatrix}
  &=\begin{pmatrix}
   e_c\otimes\Id_{h_X}&0\\
   0&e_c\otimes e_j
  \end{pmatrix}.
 \end{aligned}
\]
By~\eqref{eq:two-list-column-products}, we have $R=PN(\Y)^{-1}Q$ and $z=PN(\Y)^{-1}\eta_{\mathrm c}$. Moreover, since $p=(m_F+2)h_X$, the size of $N$ plus $t$ is $(h_X+p+1)t\le 2pt\le 2ps$. Thus Lemma~\ref{lem:two-solves}\eqref{item:two-solves-column} gives an integral solution in $\Mat_{h_Xq\times q}(K(\pi))$ for each $1\le i,j\le p$ after substituting $S_Y$ for $\Y$.

To see how to assemble these solutions, regard $x_0$ in~\eqref{eq:integral-witnesses} as a vertical stack of $h_X$ matrices of size $p$. The column $(\Id_{h_X}\otimes e_i^{\mathsf T})x_0e_j$ consists precisely of the $(i,j)$ entries of these matrices. After substitution, the corresponding solution consists of $h_X$ blocks of size $q$, which we place in these same positions. As $i,j$ vary, this determines every block of $x_0$ exactly once, giving an integral solution of the first equation~in~\eqref{eq:integral-witnesses}~at~$S_Y$.

Consider the second equation in~\eqref{eq:integral-witnesses}. For each $1\le i,j\le p$, take its $i$th row and multiply on the right by $\Id_t\otimes e_j$. This gives
\begin{equation}\label{eq:two-list-row-equation}
 e_i^{\mathsf T}y(\Id_{h_X}\otimes e_j)C
 =\pi^b(e_r^{\mathsf T}\otimes e_i^{\mathsf T})M_\epsilon(S_X)^{-1}(\Id_t\otimes e_j).
\end{equation}
To apply Lemma~\ref{lem:two-solves}\eqref{item:two-solves-row}, retain the pencil $N$ and now put
\[
 \begin{aligned}
  Q&=\begin{pmatrix}
   \Id_t\otimes e_1\\
   \Id_t\otimes e_j
  \end{pmatrix},\\
  \begin{pmatrix}P\\\eta_{\mathrm r}\end{pmatrix}
  &=\begin{pmatrix}
   e_r^{\mathsf T}\otimes\Id_{h_X}&0\\
   0&\pi^b(e_r^{\mathsf T}\otimes e_i^{\mathsf T})
  \end{pmatrix}.
 \end{aligned}
\]
By~\eqref{eq:bit-row-column}, we have $C=PN(\Y)^{-1}Q$, and the right-hand side of~\eqref{eq:two-list-row-equation} is $\eta_{\mathrm r}N(\Y)^{-1}Q$. Thus Lemma~\ref{lem:two-solves}\eqref{item:two-solves-row} gives an integral solution in $\Mat_{q\times h_Xq}(K(\pi))$ for each $i,j$ after substituting $S_Y$ for $\Y$. Regarding $y$ as a horizontal concatenation of $h_X$ matrices of size $p$, we assemble these solutions as before to obtain an integral solution of the second equation in~\eqref{eq:integral-witnesses} at $S_Y$.

To compute~\eqref{eq:two-list-scaled} from~\eqref{eq:two-list-table}, we must now consider the scaled pencil $\pi^d M$. By~\eqref{eq:bit-row-column}, replacing $M$ by $\pi^d M$ replaces $R$ and $C$ by $\pi^{-d}R$ and $\pi^{-d}C$, respectively. Moreover, by~\eqref{eq:bit-change}, we have $(\pi^d M)_\epsilon=\pi^d M_\epsilon$. Thus both sides of each equation in~\eqref{eq:integral-witnesses} are multiplied by $\pi^{-d}$, so the same integral matrices $x_0,y$ satisfy~\eqref{eq:integral-witnesses} for the scaled pencil after substituting $S_Y$ for $\Y$. Each of the products in~\eqref{eq:bit-products} is likewise multiplied by $\pi^{-d}$. This is immediate for $e_r^{\mathsf T}R$ and $Ce_c$, and for $CM_iR$ follows from the identity $(\pi^{-d}C)(\pi^d M_i)(\pi^{-d}R)=\pi^{-d}CM_iR$.

After substituting $S_Y$ for $\Y$, the block calculation in the proof of Lemma~\ref{lem:probe-recovery} applies to $A_\alpha(S_X,S_Y)$ with $\Pi\otimes\Id_q$ in place of $\Pi$. In particular, the block upper triangular matrix in~\eqref{eq:probe-slices} now has $A_\alpha(T_X,S_Y)$ in every diagonal block. Since $A_\alpha(S_X,S_Y)$ is invertible, so is $A_\alpha(T_X,S_Y)$.

After substituting $S_Y$ for $\Y$, we continue to write $R$ and $C$ for the matrices $(P\otimes\Id_q)N(S_Y)^{-1}(Q\otimes\Id_q)$ obtained using the choices of $P,Q$ in our applications of Lemma~\ref{lem:two-solves}\eqref{item:two-solves-column} and~\eqref{item:two-solves-row}, respectively. In both cases, only the first diagonal block $A_\alpha(T_X,S_Y)^{-1}$ of $N(S_Y)^{-1}$ contributes. Thus $R$ and $C$ are obtained from~\eqref{eq:bit-row-column} by replacing $A(T)^{-1}$ by $A_\alpha(T_X,S_Y)^{-1}$ and tensoring the factors on either side of the inverse on the right with $\Id_q$. In the following calculations, we regard $R$ and $C$ as matrices over $\Mat_q(K(\pi))$, identify each scalar with its multiple of $\Id_q$, and use~\eqref{eq:first-list-coefficients} with $(\Y,h)$ replaced by $(S_Y,q)$.

Partition~\eqref{eq:two-list-table} into blocks of size $h_Xq$. By~\eqref{eq:probe-output}, the first diagonal block is $\pi^{-d}A_\alpha(T_X,S_Y)^{-1}_{r,c}$ modulo $\pi^k$. Partition this diagonal block further into blocks of size $q$. By~\eqref{eq:bit-row-column}, its first block row and column give $\pi^{-d}e_r^{\mathsf T}R$ and $\pi^{-d}Ce_c$, respectively. The next $m_F$ blocks in the first block row of~\eqref{eq:two-list-table} give $-\pi^{-d}CM_iR$ for $1\le i\le m_F$. Finally, adding $E_{11}\otimes\Id_q$ times the first diagonal block to the last block in this row gives $\pi^{-d}CM_0R$. Thus we recover all the scaled products in~\eqref{eq:bit-products} modulo $\pi^k$.

We can now form the congruence~\eqref{eq:bit-congruence}. By the order of the tensor factors in~\eqref{eq:two-list-pencil}, the coefficient matrix in~\eqref{eq:bit-congruence} is an $h_X\times h_X$ array of blocks of size $pq$, whose $(j,l)$ block is
\[
 \sum_{i=0}^{m_F}\pi^{\epsilon_i}
 S_{X,i}\otimes(\pi^{-d}CM_iR)_{j,l},
\]
where $S_{X,0}=\Id_p$. Similarly, the $j$th block of the right-hand side of~\eqref{eq:bit-congruence} and the $l$th block of the matrix multiplying $x$ in~\eqref{eq:bit-answer} are
\[
 \pi^b\Id_p\otimes(\pi^{-d}Ce_c)_j
 \qquad\text{and}\qquad
 \pi^b\Id_p\otimes(\pi^{-d}e_r^{\mathsf T}R)_l,
\]
respectively.

As in the proof of Proposition~\ref{prop:bit-update}, the first identity in~\eqref{eq:integral-witnesses} gives an exact solution $x_0$. By the second identity, multiplying~\eqref{eq:bit-congruence} on the left by the integral matrix $y$ gives~\eqref{eq:bit-answer}. Thus every integral solution of the congruence yields~\eqref{eq:two-list-scaled}. The algorithm need never compute the index sets $I,J$ in~\eqref{eq:two-solves}.

For either choice of variables, we have now computed~\eqref{eq:two-list-scaled} and established that $|d'-d-\epsilon_0|\le b$. Since $d'$ is the minimum entry order of $A_{\alpha'}(S_X,S_Y)^{-1}_{r,c}$, multiplying this block by $\pi^{2b-d-\epsilon_0}$ gives a matrix of minimum entry order $e=2b+d'-d-\epsilon_0$. Thus $b\le e\le 3b<k$, so we can determine $e$ as the least exponent of $\pi$ with a nonzero matrix coefficient in~\eqref{eq:two-list-scaled}. We therefore recover $d'=d+e-2b+\epsilon_0$. Dividing~\eqref{eq:two-list-scaled} by $\pi^e$ gives $\pi^{-d'}A_{\alpha'}(S_X,S_Y)^{-1}_{r,c}$ modulo $\pi^{k-e}$. Since $k-e\ge k-3b$, this proves the proposition.
\end{proof}

\subsection{Proof of Theorem~\ref{thm:scalar}}\label{sec:digits}

We are now ready to complete the proof of Theorem~\ref{thm:scalar} and hence of Theorem~\ref{thm:main}. By Lemma~\ref{lem:scalar-blocks}, we may replace $\X$ and $\Y$ by the fixed tuples $S_X$ and $S_Y$ while preserving invertibility and the minimum entry order of each inverse block. Proposition~\ref{prop:two-list-update} allows us to update these blocks as we read the binary expansions of the exponents. The key observation is that the number of coefficients we must retain throughout this computation is independent of the magnitudes of the exponents.

\begin{proof}[Proof of Theorem~\ref{thm:scalar}]
Given $K,s,m_F,m_G$ alone, construct $T_X,S_X,T_Y,S_Y$ as described before~\eqref{eq:two-list-sizes} and put $h_0=h_Xh_Y$ and $b=ps$. Let $h$ be any positive multiple of $h_0$.

Given $A$ and the exponents $a_1,\ldots,a_m$, set $\alpha=0$ and test $A_\alpha(S_X,S_Y)$ for invertibility over $K$. By Lemma~\ref{lem:scalar-blocks}, this matrix is invertible if and only if $A(Z)$ is invertible. If the test fails, we stop. Otherwise, compute $A_\alpha(S_X,S_Y)^{-1}$. For any $\alpha\in\mathbb Z^m$, the substitutions $\X_i\mapsto\pi^{\alpha_i}\X_i$ and $\Y_j\mapsto\pi^{\alpha_{m_F+j}}\Y_j$ define an automorphism of $K(\X,\Y,\pi)$ over $K(\pi)$ sending $A(Z)$ to $A_\alpha(\X,\Y)$. Thus $A_\alpha(\X,\Y)$ is invertible for every $\alpha$, and the positions of the zero blocks in its inverse are independent of $\alpha$. Since a block vanishes if and only if its minimum entry order is $+\infty$, Lemma~\ref{lem:scalar-blocks} gives the same conclusion for $A_\alpha(S_X,S_Y)^{-1}$. We may therefore return $+\infty$ for each block that vanishes at $\alpha=0$.

For each remaining block, we store its minimum entry order $d$ and the matrix~\eqref{eq:two-list-table} with $k=6b$. Thus we retain the coefficients of $\pi^d,\ldots,\pi^{d+6b-1}$ in that block. Initially $d=0$, and these coefficients are the block itself followed by $6b-1$ zero matrices.

Given $\epsilon_0,\ldots,\epsilon_m\in\{0,1\}$, one iteration replaces each $\alpha_i$ by $2\alpha_i+\epsilon_i-\epsilon_0$. We perform the following three steps, using the same $\epsilon_0$ in both applications of Proposition~\ref{prop:two-list-update}.
\begin{enumerate}[label=\textup{(\roman*)},ref=\roman*]
 \item Substitute $\pi^2$ for $\pi$ in~\eqref{eq:two-list-table} and double $d$. By~\eqref{eq:two-list-pencil}, this substitution replaces $A_\alpha(S_X,S_Y)$ by $A_{2\alpha}(S_X,S_Y)$. Since substitution commutes with inversion, we obtain $12b$ coefficients of each updated block by inserting a zero matrix after each stored coefficient.
 \item\label{item:binary-second-list} Apply Proposition~\ref{prop:two-list-update} with $k=12b$ to update the exponents associated to $\Y$, recovering the new minimum entry order of each block and retaining $9b$ coefficients beginning at that order.
 \item\label{item:binary-first-list} Apply Proposition~\ref{prop:two-list-update} with $k=9b$ to update the exponents associated to $\X$, recovering the new minimum entry order of each block and retaining $6b$ coefficients beginning at that order.
\end{enumerate}
Thus for each updated nonzero block we again have $d$ and the matrix~\eqref{eq:two-list-table} with $k=6b$.

We now specify how to choose $\epsilon_0,\ldots,\epsilon_m$ in each iteration. Let $j$ be the maximum binary length of $|a_1|,\ldots,|a_m|$, counting zero as one digit. In an initial iteration, take $\epsilon_0=1$ and set $\epsilon_i=0$ if $a_i<0$ and $\epsilon_i=1$ otherwise. Since initially $\alpha_i=0$, this sets $\alpha_i=-1$ if $a_i<0$ and $\alpha_i=0$ otherwise. For the next $j$ iterations, take $\epsilon_0=0$. For each $i$, read the binary expansion of $a_i$ if $a_i\ge0$ and of $2^j+a_i$ otherwise, padding each expansion to $j$ digits with leading zeros. At each iteration, take $\epsilon_i$ to be the next digit, starting with the most significant. Since each iteration replaces $\alpha_i$ by $2\alpha_i+\epsilon_i$, we obtain $\alpha_i=a_i$ for nonnegative exponents and $\alpha_i=-2^j+(2^j+a_i)=a_i$ for negative exponents. Thus, by Lemma~\ref{lem:scalar-blocks}, the stored orders together with the values $+\infty$ returned at initialization are precisely the minima required by Theorem~\ref{thm:scalar} for every positive multiple $h$ of $h_0$.

\smallskip
It remains to show that the algorithm runs in deterministic polynomial bit time. By Lemma~\ref{lem:universal-square-complexity} and Construction~\ref{con:probe}, the values of $h_X,p$ and the time to construct $T_X,S_X$ are polynomially bounded in the total bit length of the field description and the unary encodings of $s,m_F,m_G$. In particular, the size bound $2ps$ used to construct $T_Y$ has polynomial length in unary. Applying Lemma~\ref{lem:universal-square-complexity} with inputs $K,2ps,m_G+1$ and then Construction~\ref{con:probe} gives the corresponding bounds for $h_Y,q$ and the time to construct $T_Y,S_Y$. Thus, by~\eqref{eq:two-list-sizes}, both the values of $h_0,b$ and the time to compute them are polynomially bounded in the total bit length of these initial data.

Given $A$, we form the matrix of size $tpq$ in~\eqref{eq:two-list-pencil} at $\alpha=0$ and use Gaussian elimination to test invertibility and, if possible, compute its inverse. Since $t\le s$, this requires polynomially many operations in $K$.

By Proposition~\ref{prop:two-list-update}, each iteration doubles $d$ and then changes it by at most $b+1$ in each of the two updates. Since $d$ starts at zero, after at most $j+1$ iterations we have $|d|\le 2(b+1)(2^{j+1}-1)$. Thus $d$ has bit length $O(j+\log(b+1))$. We store $d$ in binary and never form $\pi^{-d}$. For each nonzero block, we retain $6b$ coefficient matrices of size $pq$ over $K$ between iterations, and the precision never exceeds $12b$ coefficients during an iteration.

For each nonzero block, we solve the congruences~\eqref{eq:bit-congruence} described in the proof of Proposition~\ref{prop:two-list-update}. Writing each entry of $x$ modulo $\pi^k$ as a polynomial of degree less than $k$ and equating coefficients of $1,\pi,\ldots,\pi^{k-1}$ gives linear systems over $K$. In step~\eqref{item:binary-second-list}, where $k=12b$, we obtain $p^2$ systems of size $12bqh_Y$, each with $q$ right-hand sides. In step~\eqref{item:binary-first-list}, where $k=9b$, we obtain one system of size $9bph_Xq$ with $pq$ right-hand sides. As shown in the proof of Proposition~\ref{prop:two-list-update}, these systems are consistent and every solution yields the same matrix in~\eqref{eq:bit-answer}. We may therefore solve them by Gaussian elimination, setting all free variables to zero.

Since the matrix sizes and the precision $k\le12b$ are polynomially bounded, forming and solving these systems and evaluating~\eqref{eq:bit-answer} require polynomially many operations in $K$. Each such operation takes polynomial bit time using the multiplication table. Thus the total running time for all $t^2$ blocks and all $j+1$ iterations is polynomial in the total bit length of the field description, the unary encodings of $s,m_F,m_G$, the coefficient matrices of $A$ and the binary encodings of the exponents.
\end{proof}

This completes the proof of Theorem~\ref{thm:main}.

\appendix
\makeatletter
\def\toclevel@section{0}
\def\toclevel@subsection{1}
\makeatother
\section{The weight formula in rank seven}\label{app:rank-seven}

We work out the counting rule of Theorem~\ref{thm:formula} for the triple
\[
 \mathbf w=(u,v;w)=(2154376,1432765;4571263)
\]
of Remark~\ref{rem:basis-dependence}. Here $\ell(u)=5$, $\ell(v)=6$ and $\ell(w)=11$, so the triple is balanced. We first use the basis in~\eqref{eq:weights}, as in Theorem~\ref{thm:main}, and obtain three consistent labels of weight one. We then change the basis and see how the same coefficient arises from just two labels, of weights one and two. The accompanying repository~\cite{SchubertCounting} contains the Python script \texttt{verify\_labels.py}, which verifies the consistency, weights and completeness of the two lists of labels.

\subsection{Three labels of weight one}\label{subsec:three-labels}

We begin by constructing the strictly Monge basis in~\eqref{eq:weights} for $n=7$. Write $ij$ for the position $(i,j)$. There are $N=\binom{7+1}{2}=28$ lower triangular positions. We index the coordinates of $\Q^{28}$ by these positions, reading the strictly lower triangular positions column by column from left to right and from bottom to top within each column, followed by the diagonal positions $11,\ldots,77$. Writing $e_{ij}$ for the corresponding standard basis vector, we set $\omega_{ij}=\sum_{r=j}^i e_{rj}$. For instance, $\omega_{33}=e_{33}$, $\omega_{43}=e_{43}+e_{33}$ and $\omega_{64}=e_{64}+e_{54}+e_{44}$. Recall from Section~\ref{subsec:admissibility} that $\nu_\omega(g_{ij})=\omega_{ij}$.

We next compute $L_F$ and $L_G$ by applying Construction~\ref{con:deodhar} with $\gamma=w_0w=4317625$ and with $\tau=w_0u=6734512$ and $\tau=w_0v=7456123$, respectively. Writing $q=(x_1,\ldots,x_6,y_1,\ldots,y_5)$ for the nonzero Deodhar parameters, we obtain
\[
\begin{aligned}
L_F&=(\Id+x_1E_{32})(\Id+x_2E_{21})(\Id+x_3E_{43})(\Id+x_4E_{54})(\Id+x_5E_{64})(\Id+x_6E_{73}),\\
L_G&=(\Id+y_1E_{43})(\Id+y_2E_{54})(\Id+y_3E_{41})(\Id+y_4E_{64})(\Id+y_5E_{74}).
\end{aligned}
\]
Rearranging the incidence equation $g=L_FS L_G^{-1}$ in~\eqref{eq:chart} gives $S=L_F^{-1}gL_G$. For $i>j$, \eqref{eq:chart} prescribes $S_{ij}=0$ precisely when $i$ occurs after $j$ in $4317625$. This gives eleven equations, one for each of the positions $21,51,52,53,54,61,63,64,71,73,74$. For example, taking the $(6,3)$ entry of $L_F^{-1}gL_G$ gives
\begin{equation}\label{eq:seven-zero}
 0=S_{63}=g_{63}+y_1g_{64}-x_5g_{43}-x_5y_1g_{44}+x_3x_5g_{33}.
\end{equation}

We now construct the labels. By Definition~\ref{def:label}, each label consists of a partition of the $28$ positions into $M=N-\ell(w)=17$ blocks and a nonsingular $11\times11$ integer exponent matrix with entries in $[-17,17]$. We give the partitions, derive their exponent matrices from the incidence equations and use the weight formula to check completeness.

For $L_1$ take the nonsingleton blocks to be
\[
 \{11,21,31\},\quad \{32,52\},\quad \{33,64,74\},\quad
 \{41,75\},\quad \{51,65,66\},\quad \{53,54,55\},\quad \{76,77\}.
\]
The remaining ten positions are singletons. The anchor of a block is its lexicographically least position. Thus $33$ is the anchor of $\{33,64,74\}$. The eleven nonanchor positions are
\[
 21,31,52,54,55,64,65,66,74,75,77.
\]
To obtain the anchor equations~\eqref{eq:graph}, we want to prescribe the seventeen anchor entries of $g$ freely and express these eleven other entries in terms of them. The positions of the prescribed zeros of $S$ tell us which equations to use. The partition tells us which entries of $g$ to solve for.

For example, of the five positions $33,43,44,63,64$ appearing in~\eqref{eq:seven-zero}, only $64$ is a nonanchor position. Since $y_1\ne0$, we can solve for $g_{64}$, obtaining
\begin{equation}\label{eq:seven-first64}
 g_{64}=-\underline{\frac{x_3x_5}{y_1}g_{33}}+\frac{x_5}{y_1}g_{43}+x_5g_{44}-\frac{1}{y_1}g_{63}.
\end{equation}
The block containing $64$ has anchor $33$, so we have underlined the term involving $g_{33}$. By Lemma~\ref{lem:consistent-terms} and~\eqref{eq:graphbounds}, consistency requires this term to have valuation $\omega_{64}$ and every other term to have strictly larger valuation. Recall from Definition~\ref{def:label} that the rows of $\mathcal E$ are indexed by the nonanchor positions and its columns by the parameters $x_1,\ldots,x_6,y_1,\ldots,y_5$, in that order. Since the coefficient of $g_{33}$ in~\eqref{eq:seven-first64} is the single Laurent monomial $-x_3x_5/y_1$, Lemma~\ref{lem:consistent-terms} requires that
\[
 \mathcal E_{64}=(0,0,1,0,1,0,-1,0,0,0,0).
\]
We will check the required valuation inequalities once we have all eleven rows.

We solve the remaining ten equations in the following order. The second row gives the entry we solve for at each step, and the third gives its coefficient in the equation $S_{ij}=0$.
\[
\begin{array}{c|*{10}{c}}
 ij&21&52&53&54&51&61&64&73&71&74\\ \hline
 \text{entry}&g_{21}&g_{52}&g_{54}&g_{55}&g_{31}&g_{65}&g_{66}&g_{74}&g_{75}&g_{77}\\
 \text{coefficient}&1&1&y_1&y_2&x_3x_4&y_2y_3&y_4&y_1&y_2y_3&y_5
\end{array}
\]
In this order each equation contains just one as yet undetermined nonanchor entry. For instance, $S_{53}=0$ gives $g_{54}$, so the only unknown left in $S_{54}=g_{54}-x_4g_{44}+y_2g_{55}=0$ is $g_{55}$.

In this appendix we check consistency by hand using the criterion of Lemma~\ref{lem:consistent-terms}. The preceding ordering makes it particularly easy to derive the anchor equations, but such an ordering need not exist, as one can check in Example~\ref{ex:minor-cancellation}. The polynomial-time consistency test of Theorem~\ref{thm:admissibility} does not require one.

Listing the results in the order of the nonanchor positions and underlining the term involving the anchor in each equation gives
\begin{equation}\label{eq:seven-incidence}
\begin{aligned}
g_{21}&=\underline{x_2g_{11}},\\
g_{31}&=\underline{x_1x_2g_{11}}+\frac{1}{x_3}g_{41}-\frac{1}{x_3x_4}g_{51},\\
g_{52}&=x_1x_3x_4g_{22}-\underline{x_3x_4g_{32}}+x_4g_{42},\\
g_{54}&=-\frac{x_3x_4}{y_1}g_{33}+\frac{x_4}{y_1}g_{43}+x_4g_{44}-\underline{\frac{1}{y_1}g_{53}},\\
g_{55}&=\frac{x_3x_4}{y_1y_2}g_{33}-\frac{x_4}{y_1y_2}g_{43}+\underline{\frac{1}{y_1y_2}g_{53}},\\
g_{65}&=\frac{x_3x_5}{y_1y_2}g_{33}-\frac{x_5}{y_1y_2}g_{43}+\underline{\frac{x_5}{x_4y_2y_3}g_{51}}-\frac{1}{y_2y_3}g_{61}+\frac{1}{y_1y_2}g_{63},\\
g_{66}&=-\underline{\frac{x_5}{x_4y_3y_4}g_{51}}+\frac{1}{y_3y_4}g_{61},\\
g_{74}&=\underline{\frac{x_6}{y_1}g_{33}}-\frac{1}{y_1}g_{73},\\
g_{75}&=-\frac{x_6}{y_1y_2}g_{33}+\underline{\frac{x_6}{x_3y_2y_3}g_{41}}-\frac{x_6}{x_3x_4y_2y_3}g_{51}-\frac{1}{y_2y_3}g_{71}+\frac{1}{y_1y_2}g_{73},\\
g_{77}&=-\frac{x_6}{x_3y_3y_5}g_{41}+\frac{x_6}{x_3x_4y_3y_5}g_{51}+\frac{1}{y_3y_5}g_{71}-\underline{\frac{y_4}{y_5}g_{76}}.
\end{aligned}
\end{equation}
Recall from Section~\ref{subsec:incidence} that $\Inc(q)$ is the $28\times17$ matrix expressing the lower triangular entries of $g=L_FS L_G^{-1}$ in terms of the seventeen free entries of $S$. By~\eqref{eq:seven-first64} and~\eqref{eq:seven-incidence}, for every choice of nonzero parameters the seventeen anchor entries determine $g$ uniquely and can be prescribed arbitrarily. Thus the $17\times17$ submatrix $\Inc_{\mathcal A}(q)$ consisting of the anchor rows is invertible, as required in Lemma~\ref{lem:consistent-terms}.

As in the calculation of $\mathcal E_{64}$, we obtain the remaining rows of $\mathcal E$ by reading off the exponents of the underlined coefficients in~\eqref{eq:seven-incidence}. In this case, all entries of $\mathcal E$ lie in $\{-1,0,1\}$. Direct computation gives $|\det\mathcal E|=1$, so $L_1$ has weight one.

It remains to check that $L_1$ is consistent. To this end, we first compute the valuations prescribed by $L_1$ for the Deodhar parameters. Writing $\alpha_i$ and $\beta_j$ for the prescribed valuations of $x_i$ and $y_j$, respectively, we obtain from~\eqref{eq:orders} the following system with coefficient matrix $\mathcal E$.
\begin{equation}\label{eq:seven-orders}
\begin{array}{r|rcl}
21 & \alpha_2 &=& \omega_{21}-\omega_{11}\\
31 & \alpha_1+\alpha_2 &=& \omega_{31}-\omega_{11}\\
52 & \alpha_3+\alpha_4 &=& \omega_{52}-\omega_{32}\\
54 & -\beta_1 &=& \omega_{54}-\omega_{53}\\
55 & -\beta_1-\beta_2 &=& \omega_{55}-\omega_{53}\\
64 & \alpha_3+\alpha_5-\beta_1 &=& \omega_{64}-\omega_{33}\\
65 & \alpha_5-\alpha_4-\beta_2-\beta_3 &=& \omega_{65}-\omega_{51}\\
66 & \alpha_5-\alpha_4-\beta_3-\beta_4 &=& \omega_{66}-\omega_{51}\\
74 & \alpha_6-\beta_1 &=& \omega_{74}-\omega_{33}\\
75 & \alpha_6-\alpha_3-\beta_2-\beta_3 &=& \omega_{75}-\omega_{41}\\
77 & \beta_4-\beta_5 &=& \omega_{77}-\omega_{76}.
\end{array}
\end{equation}
For example, to compute $\alpha_4$, we add row $64$ to row $75$ and subtract rows $65$ and $74$. All unknowns except $\alpha_4$ cancel, giving
\begin{equation}\label{eq:seven-elimination}
\begin{aligned}
 \alpha_4&=\omega_{75}-\omega_{65}+\omega_{64}-\omega_{74}+\omega_{51}-\omega_{41}\\
 &=e_{75}-e_{74}+e_{51}.
\end{aligned}
\end{equation}
With $\alpha_4$ known, we can solve the remaining ten equations successively in the order in which they appear in~\eqref{eq:seven-orders}. In particular, row $52$ gives $\alpha_3=e_{52}+e_{42}-\alpha_4$.

By Lemma~\ref{lem:valuation-fiber}, we may choose nonzero Deodhar parameters $x_i,y_j$ satisfying $\nu_\omega(x_i)=\alpha_i$ and $\nu_\omega(y_j)=\beta_j$. We now verify~\eqref{eq:graphbounds}. In the equation for $g_p$ in~\eqref{eq:seven-first64} or~\eqref{eq:seven-incidence}, the underlined term has valuation $\omega_p$ by~\eqref{eq:orders}. Thus it suffices to check that every other term has valuation strictly greater than $\omega_p$. To do so, we subtract $\omega_p$ from its valuation and check that the first nonzero coordinate of the resulting vector is positive.

For example, consider the term involving $g_{43}$ in~\eqref{eq:seven-first64}. We have
\[
\begin{aligned}
 \nu_\omega\left(\frac{x_5}{y_1}g_{43}\right)-\omega_{64}
 &=\alpha_5-\beta_1+\omega_{43}-(\alpha_3+\alpha_5-\beta_1+\omega_{33})\\
 &=e_{43}-\alpha_3\\
 &=e_{51}-e_{52}-e_{42}+e_{43}-e_{74}+e_{75},
\end{aligned}
\]
where the first equality uses row $64$ of~\eqref{eq:seven-orders} and the last uses row $52$ of~\eqref{eq:seven-orders} and~\eqref{eq:seven-elimination}. The first nonzero coordinate is therefore indexed by $51$ and has value $1$, as required.

For the terms involving $g_{44}$ and $g_{63}$ in~\eqref{eq:seven-first64}, the first nonzero coordinates are similarly indexed by $51$ and $63$, respectively. We therefore record $51,51,63$ in column $64$ of the following table. For each nonanchor position $p$, we list these indices in the order in which the terms appear in~\eqref{eq:seven-first64} and~\eqref{eq:seven-incidence}, skipping the underlined term. A dash means there are no other terms.
\[
\setlength{\arraycolsep}{3pt}
\begin{array}{c|*{11}{c}}
p &21&31&52&54&55&64&65&66&74&75&77\\ \hline
L_1 & - &51,51&31,51&52,51,51&52,51&51,51,63&64,51,61,63&61&73&74,74,71,73&75,74,71
\end{array}
\]
In every case the indicated coordinate has value $1$. This verifies~\eqref{eq:graphbounds} at every nonanchor position. At an anchor the equation is simply $g_p=g_p$. Hence $L_1$ is consistent by Lemma~\ref{lem:consistent-terms}.

For $L_2$, take the nonsingleton blocks
\[
 \{11,21,31\},\quad \{32,52\},\quad \{33,43,74\},\quad
 \{41,75,77\},\quad \{44,65\},\quad \{51,66\},\quad \{53,54,55\}.
\]
For $L_3$, take the nonsingleton blocks
\[
 \{11,21,31\},\quad \{32,42\},\quad \{41,75\},\quad \{43,53,63\},\quad
 \{51,65,66\},\quad \{54,55\},\quad \{73,74\},\quad \{76,77\}.
\]
Proceeding exactly as for $L_1$, one obtains the corresponding exponent matrices and verifies that both labels are consistent. In both cases $\det\mathcal E=1$, so each label has weight one.

We have exhibited three distinct consistent labels of weight one. To see that there are no others, we compute $c^w_{u,v}=3$ independently using Monk's rule. Since every consistent label has positive integer weight, Theorem~\ref{thm:formula} implies that there are at most three consistent labels for any strictly Monge basis. Thus $L_1,L_2,L_3$ are precisely the consistent labels for the basis in~\eqref{eq:weights}.

\subsection{A label of weight two}\label{subsec:weight-two}

We now construct a second strictly Monge basis of $\Q^{28}$. We choose its first coordinate so that the comparisons of valuations below can all be made in that coordinate alone.

Begin with the $28\times28$ identity matrix, indexing its rows by the lower triangular positions, with $31$ first and the remaining positions in lexicographic order. Replace the first entry of each row $ij$ by $\binom{i-j}{2}$ and let $\omega_{ij}$ be the resulting row. Since $\binom{3-1}{2}=1$, the resulting matrix is lower unitriangular, so its rows form a basis of $\Q^{28}$. For $j<l\le i<k$ the first coordinate of $\omega_{il}+\omega_{kj}-\omega_{ij}-\omega_{kl}$ is $(k-i)(l-j)>0$, proving~\eqref{eq:monge}.

Changing the basis changes the right-hand sides of~\eqref{eq:orders}. For a fixed label the anchor equations, the underlined terms and the exponent matrix stay the same. We must solve for the parameter valuations again and check whether the underlined terms still have least valuation.

Of the three labels constructed in Section~\ref{subsec:three-labels}, only $L_3$ remains consistent. For $L_2$, the anchor of $77$ is $41$, but in the equation for $g_{77}$ in~\eqref{eq:seven-incidence} the term involving $g_{76}$ has smaller valuation than that involving $g_{41}$. For $L_1$, the valuations of the four terms on the right of~\eqref{eq:seven-first64} have first coordinates $1,0,1,2$, respectively. Thus the term involving $g_{43}$ has strictly smaller valuation than the prescribed term involving $g_{33}$.

This suggests changing the anchor of $64$ from $33$ to $43$. Moving $64$ from the block $\{33,64,74\}$ of $L_1$ to the singleton $\{43\}$ gives a fourth label $L_4$ with nonsingleton blocks
\[
 \{11,21,31\},\quad \{32,52\},\quad \{33,74\},\quad \{41,75\},\quad
 \{43,64\},\quad \{51,65,66\},\quad \{53,54,55\},\quad \{76,77\}.
\]
The set of anchors is unchanged, so~\eqref{eq:seven-first64} and~\eqref{eq:seven-incidence} still hold. Moving the underline in~\eqref{eq:seven-first64} gives
\begin{equation}\label{eq:seven-fourth64}
 g_{64}=-\frac{x_3x_5}{y_1}g_{33}+\underline{\frac{x_5}{y_1}g_{43}}+x_5g_{44}-\frac{1}{y_1}g_{63}.
\end{equation}
Consequently, the only change to the exponent matrix is that the exponent of $x_3$ in row $64$ drops from one to zero. Direct computation now gives $\det\mathcal E=2$.

With the parameter valuations prescribed by $L_4$, the valuations of the four terms on the right of~\eqref{eq:seven-fourth64} have first coordinates $3/2,1,2,2$, respectively. Thus the newly underlined term is the unique term of least valuation, and by~\eqref{eq:orders} its valuation is $\omega_{64}$. One checks similarly that~\eqref{eq:graphbounds} holds at every other position. Hence $L_4$ is consistent and has weight two.

Since $L_3$ and $L_4$ contribute $1+2=3$ to~\eqref{eq:formula}, they exhaust the consistent labels for this basis.

\section*{Acknowledgments}

The first author thanks Yibo Gao, Nate Lesnevich, Jeremy~Martin, Igor Pak, Oliver Pechenik, \mbox{Martha Precup}, Ed Richmond, Colleen Robichaux, Linus Setiabrata, Avery St.~Dizier, Anna Weigandt, Alex~Woo, and Alex Yong for many helpful discussions of the Schubert problem over~the~years.

\section*{Use of AI}

We used AI tools (GPT-5.6 Sol, GPT-6 Astra, GPT-6.2 Astra, GPT-6.3 Astra, Claude Fable 5.1 and 5.2, and Claude Opus 5.5) extensively in developing the arguments in this paper over the last several months. We pursued both our own ideas and ideas suggested by the models. In Sections~\ref{sec:rank} and~\ref{sec:solve}, which allow for the polynomial-time computation of the minimum entry orders needed to test whether a given label is consistent, the contributions of GPT-6.3 Astra were particularly pronounced.

We also used AI tools to suggest expository edits, look for errors in the proofs, help check references and attributions, and find connections to the literature.

With the assistance of GPT-6.2 Sol and Claude Opus 5.5, we formalized all of the paper's mathematical statements and proofs in Lean. The proofs use only the standard axioms of Lean's classical logic. These are \texttt{propext}, \texttt{Classical.choice}, and \texttt{Quot.sound}. The accompanying repository~\cite{SchubertCounting} contains the formalization in Lean~4~\cite{deMouraUllrich2021} using Mathlib~\cite{mathlib2020}. It also contains the Python file \texttt{verify\_labels.py}, which verifies the label counts and weights for the rank-fourteen and rank-seven examples in Remarks~\ref{rem:nonunit-weights} and~\ref{rem:basis-dependence}, respectively.

The authors take full responsibility for all mathematical content in this manuscript.

\begingroup
\raggedbottom
\setlength{\bibsep}{2pt plus 1pt minus 1pt}
\bibliographystyle{abbrvnat}
\bibliography{schubertcounting}

@article{LR34,
    author = {Littlewood, D. E. and Richardson, Archibald Read},
    title = {Group characters and algebra},
    journal = {Philosophical Transactions of the Royal Society of London. Series A, Containing Papers of a Mathematical or Physical Character},
    volume = {233},
    number = {721--730},
    pages = {99--141},
    year = {1934},
    issn = {0264-3952},
    doi = {10.1098/rsta.1934.0015},
}

@article {BKT04,
    AUTHOR = {Buch, Anders Skovsted and Kresch, Andrew and Tamvakis, Harry},
     TITLE = {Littlewood-{R}ichardson rules for {G}rassmannians},
   JOURNAL = {Adv. Math.},
  FJOURNAL = {Advances in Mathematics},
    VOLUME = {185},
      YEAR = {2004},
    NUMBER = {1},
     PAGES = {80--90},
      ISSN = {0001-8708,1090-2082},
   MRCLASS = {05E10 (14M15)},
  MRNUMBER = {2058780},
MRREVIEWER = {Marc\ A. A. van Leeuwen},
       DOI = {10.1016/S0001-8708(03)00165-8},
}

@incollection {S00,
    AUTHOR = {Stanley, Richard P.},
     TITLE = {Positivity problems and conjectures in algebraic
              combinatorics},
 BOOKTITLE = {Mathematics: frontiers and perspectives},
     PAGES = {295--319},
 PUBLISHER = {Amer. Math. Soc., Providence, RI},
      YEAR = {2000},
      ISBN = {0-8218-2070-2},
   MRCLASS = {05-02 (05E05 26C10 52B05)},
  MRNUMBER = {1754784},
MRREVIEWER = {Timothy\ Y.\ Chow},
}

@article {M59,
    AUTHOR = {Monk, D.},
     TITLE = {The geometry of flag manifolds},
   JOURNAL = {Proc. London Math. Soc. (3)},
  FJOURNAL = {Proceedings of the London Mathematical Society. Third Series},
    VOLUME = {9},
      YEAR = {1959},
     PAGES = {253--286},
      ISSN = {0024-6115,1460-244X},
   MRCLASS = {14.00 (50.00)},
  MRNUMBER = {106911},
MRREVIEWER = {W.\ Burau},
       DOI = {10.1112/plms/s3-9.2.253},
}

@article {S96,
    AUTHOR = {Sottile, Frank},
     TITLE = {Pieri's formula for flag manifolds and {S}chubert polynomials},
   JOURNAL = {Ann. Inst. Fourier (Grenoble)},
  FJOURNAL = {Universit\'{e} de Grenoble. Annales de l'Institut Fourier},
    VOLUME = {46},
      YEAR = {1996},
    NUMBER = {1},
     PAGES = {89--110},
      ISSN = {0373-0956,1777-5310},
   MRCLASS = {14M15 (05E05 05E15)},
  MRNUMBER = {1385512},
MRREVIEWER = {Paolo\ Aluffi},
       DOI = {10.5802/aif.1508},
}

@article {BKPT16,
    AUTHOR = {Buch, Anders Skovsted and Kresch, Andrew and Purbhoo, Kevin
              and Tamvakis, Harry},
     TITLE = {The puzzle conjecture for the cohomology of two-step flag
              manifolds},
   JOURNAL = {J. Algebraic Combin.},
  FJOURNAL = {Journal of Algebraic Combinatorics. An International Journal},
    VOLUME = {44},
      YEAR = {2016},
    NUMBER = {4},
     PAGES = {973--1007},
      ISSN = {0925-9899,1572-9192},
   MRCLASS = {05E05 (14M15 14N15 14N35)},
  MRNUMBER = {3566227},
MRREVIEWER = {Frank\ Sottile},
       DOI = {10.1007/s10801-016-0697-3},
}

@article {B15,
    AUTHOR = {Buch, Anders Skovsted},
     TITLE = {Mutations of puzzles and equivariant cohomology of two-step
              flag varieties},
   JOURNAL = {Ann. of Math. (2)},
  FJOURNAL = {Annals of Mathematics. Second Series},
    VOLUME = {182},
      YEAR = {2015},
    NUMBER = {1},
     PAGES = {173--220},
      ISSN = {0003-486X,1939-8980},
   MRCLASS = {14M15 (05E10 14F43)},
  MRNUMBER = {3374959},
MRREVIEWER = {Michael\ Orin\ Joyce},
       DOI = {10.4007/annals.2015.182.1.4},
}

@article {KZ26a,
    AUTHOR = {Knutson, Allen and Zinn-Justin, Paul},
     TITLE = {Schubert puzzles and integrability {I}: {I}nvariant trilinear
              forms},
   JOURNAL = {Commun. Am. Math. Soc.},
  FJOURNAL = {Communications of the American Mathematical Society},
    VOLUME = {6},
      YEAR = {2026},
     PAGES = {1--67},
      ISSN = {2692-3688},
   MRCLASS = {14M15 (16G20 81R12)},
  MRNUMBER = {5010494},
       DOI = {10.1090/cams/56},
}

@article {H23,
    AUTHOR = {Huang, Daoji},
     TITLE = {Schubert products for permutations with separated descents},
   JOURNAL = {Int. Math. Res. Not. IMRN},
  FJOURNAL = {International Mathematics Research Notices. IMRN},
    VOLUME = {2023},
      YEAR = {2023},
    NUMBER = {20},
     PAGES = {17461--17493},
      ISSN = {1073-7928,1687-0247},
   MRCLASS = {05E14 (05E05 14N15)},
  MRNUMBER = {4659856},
MRREVIEWER = {Yibo\ Gao},
       DOI = {10.1093/imrn/rnac299},
}

@article {KZ26b,
    AUTHOR = {Knutson, Allen and Zinn-Justin, Paul},
     TITLE = {Schubert {P}uzzles and {I}ntegrability {III}: {S}eparated
              {D}escents},
   JOURNAL = {Electron. J. Combin.},
  FJOURNAL = {Electronic Journal of Combinatorics},
    VOLUME = {33},
      YEAR = {2026},
    NUMBER = {4},
     PAGES = {P4.39},
      ISSN = {1077-8926},
   MRCLASS = {05E14 (14 17)},
  MRNUMBER = {5159591},
       DOI = {10.37236/14581},
}

@article {ARY19,
    AUTHOR = {Adve, Anshul and Robichaux, Colleen and Yong, Alexander},
     TITLE = {Vanishing of {L}ittlewood-{R}ichardson polynomials is in {P}},
   JOURNAL = {Comput. Complexity},
  FJOURNAL = {Computational Complexity},
    VOLUME = {28},
      YEAR = {2019},
    NUMBER = {2},
     PAGES = {241--257},
      ISSN = {1016-3328,1420-8954},
   MRCLASS = {05E05 (03D15 14M15 14N15)},
  MRNUMBER = {3950166},
MRREVIEWER = {Praise\ Adeyemo},
       DOI = {10.1007/s00037-019-00183-6},
}

@incollection {P24,
    AUTHOR = {Pak, Igor},
     TITLE = {What is a combinatorial interpretation?},
 BOOKTITLE = {Open problems in algebraic combinatorics},
    SERIES = {Proc. Sympos. Pure Math.},
    VOLUME = {110},
     PAGES = {191--260},
 PUBLISHER = {Amer. Math. Soc., Providence, RI},
      YEAR = {2024},
      ISBN = {[9781470473334]; [9781470477974]},
   MRCLASS = {05-02 (05A19 05A20 05C30 05E10 68R05)},
  MRNUMBER = {4780731},
       DOI = {10.1090/pspum/110/02007},
}

@article {LS82,
    AUTHOR = {Lascoux, Alain and Sch\"{u}tzenberger, Marcel-Paul},
     TITLE = {Polyn\^{o}mes de {S}chubert},
   JOURNAL = {C. R. Acad. Sci. Paris S\'{e}r. I Math.},
  FJOURNAL = {Comptes Rendus des S\'{e}ances de l'Acad\'{e}mie des Sciences.
              S\'{e}rie I. Math\'{e}matique},
    VOLUME = {294},
      YEAR = {1982},
    NUMBER = {13},
     PAGES = {447--450},
      ISSN = {0249-6291},
   MRCLASS = {14M17 (05A10 14N10)},
  MRNUMBER = {660739},
}

@article {V79,
    AUTHOR = {Valiant, L. G.},
     TITLE = {The complexity of computing the permanent},
   JOURNAL = {Theoret. Comput. Sci.},
  FJOURNAL = {Theoretical Computer Science},
    VOLUME = {8},
      YEAR = {1979},
    NUMBER = {2},
     PAGES = {189--201},
      ISSN = {0304-3975,1879-2294},
   MRCLASS = {68C25 (15A15)},
  MRNUMBER = {526203},
       DOI = {10.1016/0304-3975(79)90044-6},
}

@misc {LM26margins,
    AUTHOR = {Liu, Chenghua and Meng, Boning},
     TITLE = {A complexity dichotomy for counting matrices with prescribed margins},
      YEAR = {2026},
      NOTE = {arXiv:2612.34544},
       URL = {https://arxiv.org/abs/2612.34544},
}

@misc {P26,
    AUTHOR = {Panova, Greta},
     TITLE = {Counting contingency tables, {K}ostka numbers, and
              {L}ittlewood--{R}ichardson coefficients with unary inputs is
              \#{P}-complete},
      YEAR = {2026},
      NOTE = {Hexagon preprint 2611.01117, version 1},
       URL = {https://hexagonmath.org/2611.01117v1},
}

@misc {HY26,
    AUTHOR = {Hodges, Reuven and Yin, Hanzhang},
     TITLE = {A {S}chubert sandwich: {\#P}-hardness and conditional completeness},
      YEAR = {2026},
      NOTE = {arXiv:2612.11453},
       URL = {https://arxiv.org/abs/2612.11453},
}

@article {PR25a,
    AUTHOR = {Pak, Igor and Robichaux, Colleen},
     TITLE = {Signed combinatorial interpretations in algebraic
              combinatorics},
   JOURNAL = {Algebr. Comb.},
  FJOURNAL = {Algebraic Combinatorics},
    VOLUME = {8},
      YEAR = {2025},
    NUMBER = {2},
     PAGES = {495--519},
      ISSN = {2589-5486},
   MRCLASS = {05E05 (05E10)},
  MRNUMBER = {4897853},
MRREVIEWER = {Timothy\ Y.\ Chow},
       DOI = {10.5802/alco.413},
}

@article {PR26a,
    AUTHOR = {Pak, Igor and Robichaux, Colleen},
     TITLE = {Signed puzzles for {S}chubert coefficients},
   JOURNAL = {Algebr. Comb.},
  FJOURNAL = {Algebraic Combinatorics},
    VOLUME = {9},
      YEAR = {2026},
    NUMBER = {5},
     PAGES = {1479--1495},
      ISSN = {2589-5486},
   MRCLASS = {05E14 (05B45 05E05 52C20)},
  MRNUMBER = {5148619},
       DOI = {10.5802/alco.517},
}

@misc {PR26b,
    AUTHOR = {Pak, Igor and Robichaux, Colleen},
     TITLE = {Vanishing of {S}chubert coefficients in probabilistic polynomial time},
      YEAR = {2026},
      NOTE = {arXiv:2509.16467},
       URL = {https://arxiv.org/abs/2509.16467},
}

@article {IQS18,
    AUTHOR = {Ivanyos, G{\'a}bor and Qiao, Youming and Subrahmanyam, K. V.},
     TITLE = {Constructive non-commutative rank computation is in deterministic polynomial time},
   JOURNAL = {Comput. Complexity},
    VOLUME = {27},
      YEAR = {2018},
    NUMBER = {4},
     PAGES = {561--593},
       DOI = {10.1007/s00037-018-0165-7},
}

@incollection {B05,
    AUTHOR = {Brion, Michel},
     TITLE = {Lectures on the geometry of flag varieties},
 BOOKTITLE = {Topics in cohomological studies of algebraic varieties},
    SERIES = {Trends Math.},
     PAGES = {33--85},
 PUBLISHER = {Birkh\"{a}user, Basel},
      YEAR = {2005},
      ISBN = {3-7643-7214-1; 978-3-7643-7214-9},
   MRCLASS = {14M15 (14C35 19E08)},
  MRNUMBER = {2143072},
MRREVIEWER = {Christian\ Ohn},
       DOI = {10.1007/3-7643-7342-3_2},
}

@book {BK05,
    AUTHOR = {Brion, Michel and Kumar, Shrawan},
     TITLE = {{F}robenius splitting methods in geometry and representation theory},
    SERIES = {Progress in Mathematics},
    VOLUME = {231},
 PUBLISHER = {Birkh{\"a}user Boston, Inc., Boston, MA},
      YEAR = {2005},
       DOI = {10.1007/b137486},
}

@book {BB05,
    AUTHOR = {Bj{\"o}rner, Anders and Brenti, Francesco},
     TITLE = {Combinatorics of {C}oxeter groups},
    SERIES = {Graduate Texts in Mathematics},
    VOLUME = {231},
 PUBLISHER = {Springer, New York},
      YEAR = {2005},
       DOI = {10.1007/3-540-27596-7},
}

@article {MR04,
    AUTHOR = {Marsh, R. J. and Rietsch, K.},
     TITLE = {Parametrizations of flag varieties},
   JOURNAL = {Represent. Theory},
    VOLUME = {8},
      YEAR = {2004},
     PAGES = {212--242},
       DOI = {10.1090/S1088-4165-04-00230-4},
}

@book {Cas97,
    AUTHOR = {Cassels, J. W. S.},
     TITLE = {An introduction to the geometry of numbers},
    SERIES = {Classics in Mathematics},
 PUBLISHER = {Springer-Verlag, Berlin},
      YEAR = {1997},
       DOI = {10.1007/978-3-642-62035-5},
}

@article {Die43,
    AUTHOR = {Dieudonn\'e, Jean},
     TITLE = {Les d\'eterminants sur un corps non commutatif},
   JOURNAL = {Bull. Soc. Math. France},
    VOLUME = {71},
      YEAR = {1943},
     PAGES = {27--45},
       DOI = {10.24033/bsmf.1345},
       URL = {https://www.numdam.org/item/BSMF_1943__71__27_0/},
}

@incollection {Kuh11,
    AUTHOR = {Kuhlmann, Franz-Viktor},
     TITLE = {The defect},
 BOOKTITLE = {Commutative algebra},
    EDITOR = {Fontana, Marco and Kabbaj, Salah-Eddine and Olberding, Bruce and Swanson, Irena},
     PAGES = {277--318},
 PUBLISHER = {Springer, New York},
      YEAR = {2011},
       DOI = {10.1007/978-1-4419-6990-3_11},
}

@incollection {ACM24,
    AUTHOR = {Arvind, V. and Chatterjee, Abhranil and Mukhopadhyay, Partha},
     TITLE = {Trading determinism for noncommutativity in {E}dmonds'
              problem},
 BOOKTITLE = {2024 {IEEE} 65th {A}nnual {S}ymposium on {F}oundations of
              {C}omputer {S}cience---{FOCS} 2024},
     PAGES = {539--559},
 PUBLISHER = {IEEE Computer Soc., Los Alamitos, CA},
      YEAR = {2024},
      ISBN = {979-8-3315-1674-1},
   MRCLASS = {68R05 (16S10 16S50)},
  MRNUMBER = {4849238},
       DOI = {10.1109/FOCS61266.2024.00042},
       URL = {https://doi.org/10.1109/FOCS61266.2024.00042},
}

@article {HI22,
    AUTHOR = {Hirai, Hiroshi and Ikeda, Motoki},
     TITLE = {A cost-scaling algorithm for computing the degree of determinants},
   JOURNAL = {Comput. Complexity},
  FJOURNAL = {Computational Complexity},
    VOLUME = {31},
      YEAR = {2022},
    NUMBER = {2},
     PAGES = {Paper No. 10},
       DOI = {10.1007/s00037-022-00227-4},
       URL = {https://doi.org/10.1007/s00037-022-00227-4},
}

@article {KL72,
    AUTHOR = {Kleiman, S. L. and Laksov, Dan},
     TITLE = {Schubert calculus},
   JOURNAL = {Amer. Math. Monthly},
    VOLUME = {79},
      YEAR = {1972},
    NUMBER = {10},
     PAGES = {1061--1082},
       DOI = {10.2307/2317421},
}

@book {S79,
    AUTHOR = {Schubert, Hermann},
     TITLE = {Kalk\"ul der abz\"ahlenden {G}eometrie},
 PUBLISHER = {B. G. Teubner, Leipzig},
      YEAR = {1879},
}

@article {H02,
    AUTHOR = {Hilbert, David},
     TITLE = {Mathematical problems},
      NOTE = {Translated by Mary Winston Newson},
   JOURNAL = {Bull. Amer. Math. Soc.},
    VOLUME = {8},
      YEAR = {1902},
    NUMBER = {10},
     PAGES = {437--479},
       DOI = {10.1090/S0002-9904-1902-00923-3},
}

@article {V06,
    AUTHOR = {Vakil, Ravi},
     TITLE = {A geometric {L}ittlewood--{R}ichardson rule},
   JOURNAL = {Ann. of Math. (2)},
    VOLUME = {164},
      YEAR = {2006},
    NUMBER = {2},
     PAGES = {371--422},
       DOI = {10.4007/annals.2006.164.371},
}

@article {Vak06,
    AUTHOR = {Vakil, Ravi},
     TITLE = {Schubert induction},
   JOURNAL = {Ann. of Math. (2)},
    VOLUME = {164},
      YEAR = {2006},
    NUMBER = {2},
     PAGES = {489--512},
       DOI = {10.4007/annals.2006.164.489},
}

@article {Bel06,
    AUTHOR = {Belkale, Prakash},
     TITLE = {Geometric proofs of {H}orn and saturation conjectures},
   JOURNAL = {J. Algebraic Geom.},
    VOLUME = {15},
      YEAR = {2006},
    NUMBER = {1},
     PAGES = {133--173},
       DOI = {10.1090/S1056-3911-05-00420-0},
       URL = {https://arxiv.org/abs/math/0208107},
}

@article {Sot03,
    AUTHOR = {Sottile, Frank},
     TITLE = {Elementary transversality in the {S}chubert calculus in any characteristic},
   JOURNAL = {Michigan Math. J.},
    VOLUME = {51},
      YEAR = {2003},
    NUMBER = {3},
     PAGES = {651--666},
       DOI = {10.1307/mmj/1070919565},
}

@article {PS09,
    AUTHOR = {Postnikov, Alexander and Stanley, Richard P.},
     TITLE = {Chains in the {B}ruhat order},
   JOURNAL = {J. Algebraic Combin.},
    VOLUME = {29},
      YEAR = {2009},
    NUMBER = {2},
     PAGES = {133--174},
       DOI = {10.1007/s10801-008-0125-4},
}

@misc {ST26,
    AUTHOR = {Spink, Hunter and Tewari, Vasu},
     TITLE = {A nonnegative formula for {S}chubert structure constants},
      YEAR = {2026},
      NOTE = {arXiv:2612.18835},
       URL = {https://arxiv.org/abs/2612.18835},
}

@misc {Lam26,
    AUTHOR = {Lam, Thomas},
     TITLE = {A combinatorial rule for {S}chubert multiplication},
      YEAR = {2026},
      NOTE = {arXiv:2612.22673v2},
       URL = {https://arxiv.org/abs/2612.22673v2},
}

@article {RYY20,
    AUTHOR = {Robichaux, Colleen and Yadav, Harshit and Yong, Alexander},
     TITLE = {The {A{\textperiodcentered}B{\textperiodcentered}C{\textperiodcentered}D}s of {S}chubert calculus},
   JOURNAL = {S\'em. Lothar. Combin.},
    VOLUME = {85},
      YEAR = {2020},
     PAGES = {Art. B85a, 12 pp.},
       URL = {https://www.mat.univie.ac.at/~slc/wpapers/s85yong.html},
}

@article {D85,
    AUTHOR = {Deodhar, Vinay V.},
     TITLE = {On some geometric aspects of {B}ruhat orderings. {I}. {A}
              finer decomposition of {B}ruhat cells},
   JOURNAL = {Invent. Math.},
  FJOURNAL = {Inventiones Mathematicae},
    VOLUME = {79},
      YEAR = {1985},
    NUMBER = {3},
     PAGES = {499--511},
       DOI = {10.1007/BF01388520},
}

@article {CS25,
    AUTHOR = {Can, Mahir Bilen and Saha, Pinakinath},
     TITLE = {Toric {R}ichardson varieties},
   JOURNAL = {Comm. Algebra},
  FJOURNAL = {Communications in Algebra},
    VOLUME = {53},
      YEAR = {2025},
    NUMBER = {5},
     PAGES = {1770--1790},
       DOI = {10.1080/00927872.2024.2422028},
       URL = {https://doi.org/10.1080/00927872.2024.2422028},
}

@article{PV,
 author={Porat, M. and Vinnikov, V.},
 title={Realizations of non-commutative rational functions around a matrix centre, {I}: synthesis, minimal realizations and evaluation on stably finite algebras},
 journal={J. Lond. Math. Soc. (2)},
 volume={104},
 year={2021},
 pages={1250--1299},
 doi={10.1112/jlms.12459}
}

@article {GK16,
    AUTHOR = {Guruswami, Venkatesan and Kopparty, Swastik},
     TITLE = {Explicit subspace designs},
   JOURNAL = {Combinatorica},
    VOLUME = {36},
      YEAR = {2016},
    NUMBER = {2},
     PAGES = {161--185},
       DOI = {10.1007/s00493-014-3169-1},
}

@misc {CGGRT,
    AUTHOR = {Chatterjee, A. and Ghosh, S. and Gurjar, R. and Raj, R. and Thierauf, T.},
     TITLE = {Bipartite matching is in {NC}},
      YEAR = {2026},
      NOTE = {November 13 version},
       URL = {https://image.informatik.htw-aalen.de/~thierauf/Papers/BPM_NC.pdf},
}

@misc {OAI26,
    AUTHOR = {{OpenAI}},
     TITLE = {Polynomial hitting lists for noncommutative rational formulas},
HOWPUBLISHED = {\href{https://github.com/openai/math/tree/main/preprints/Polynomial-Hitting-Lists-for-Noncommutative-Rational-Formulas-September-24-2026}{Preprint}},
     MONTH = sep,
      YEAR = {2026},
}

@article {BKR96,
    AUTHOR = {Burkard, Rainer E. and Klinz, Bettina and Rudolf, R{\"u}diger},
     TITLE = {Perspectives of {M}onge properties in optimization},
   JOURNAL = {Discrete Appl. Math.},
    VOLUME = {70},
      YEAR = {1996},
     PAGES = {95--161},
       DOI = {10.1016/0166-218X(95)00103-X},
       URL = {https://doi.org/10.1016/0166-218X(95)00103-X},
}

@article {KMY09,
    AUTHOR = {Knutson, Allen and Miller, Ezra and Yong, Alexander},
     TITLE = {Gr{\"o}bner geometry of vertex decompositions and of flagged tableaux},
   JOURNAL = {J. Reine Angew. Math.},
    VOLUME = {630},
      YEAR = {2009},
     PAGES = {1--31},
       DOI = {10.1515/CRELLE.2009.033},
       URL = {https://doi.org/10.1515/CRELLE.2009.033},
}

@article {GN18,
    AUTHOR = {Gaubert, St{\'e}phane and Niv, Adi},
     TITLE = {Tropical totally positive matrices},
   JOURNAL = {J. Algebra},
    VOLUME = {515},
      YEAR = {2018},
     PAGES = {511--544},
       DOI = {10.1016/j.jalgebra.2018.07.005},
       URL = {https://doi.org/10.1016/j.jalgebra.2018.07.005},
}

@article {BRX20,
    AUTHOR = {Bamberg, John and Ram, Arun and Xu, Jon},
     TITLE = {The thickness of {S}chubert cells as incidence structures},
   JOURNAL = {J. Aust. Math. Soc.},
  FJOURNAL = {Journal of the Australian Mathematical Society},
    VOLUME = {109},
    NUMBER = {2},
     PAGES = {145--156},
      YEAR = {2020},
       DOI = {10.1017/S1446788719000363},
}

@article {Oki23,
    AUTHOR = {Oki, Taihei},
     TITLE = {Computing valuations of the {D}ieudonn{\'e} determinants},
   JOURNAL = {J. Symbolic Comput.},
    VOLUME = {116},
      YEAR = {2023},
     PAGES = {284--323},
       DOI = {10.1016/j.jsc.2022.10.010},
}

@book {Dra83,
    AUTHOR = {Draxl, P. K.},
     TITLE = {Skew fields},
    SERIES = {London Mathematical Society Lecture Note Series},
    VOLUME = {81},
 PUBLISHER = {Cambridge University Press, Cambridge},
      YEAR = {1983},
       DOI = {10.1017/CBO9780511661907},
}

@article {Ful92,
    AUTHOR = {Fulton, William},
     TITLE = {Flags, {S}chubert polynomials, degeneracy loci, and determinantal formulas},
   JOURNAL = {Duke Math. J.},
    VOLUME = {65},
    NUMBER = {3},
      YEAR = {1992},
     PAGES = {381--420},
       DOI = {10.1215/S0012-7094-92-06516-1},
}

@article {Ric92,
    AUTHOR = {Richardson, R. W.},
     TITLE = {Intersections of double cosets in algebraic groups},
   JOURNAL = {Indag. Math. (N.S.)},
    VOLUME = {3},
    NUMBER = {1},
      YEAR = {1992},
     PAGES = {69--77},
       DOI = {10.1016/0019-3577(92)90028-J},
}

@article {Kle74,
    AUTHOR = {Kleiman, Steven L.},
     TITLE = {The transversality of a general translate},
   JOURNAL = {Compositio Math.},
    VOLUME = {28},
    NUMBER = {3},
      YEAR = {1974},
     PAGES = {287--297},
       URL = {https://www.numdam.org/item/CM_1974__28_3_287_0/},
}

@book {AM69,
    AUTHOR = {Atiyah, M. F. and Macdonald, I. G.},
     TITLE = {Introduction to commutative algebra},
 PUBLISHER = {Addison-Wesley Publishing Co., Reading, MA},
      YEAR = {1969},
}

@book {Ful98,
    AUTHOR = {Fulton, William},
     TITLE = {Intersection theory},
    SERIES = {Ergebnisse der Mathematik und ihrer Grenzgebiete. 3. Folge},
    VOLUME = {2},
   EDITION = {Second},
 PUBLISHER = {Springer-Verlag, Berlin},
      YEAR = {1998},
       DOI = {10.1007/978-1-4612-1700-8},
}

@book {Har77,
    AUTHOR = {Hartshorne, Robin},
     TITLE = {Algebraic geometry},
    SERIES = {Graduate Texts in Mathematics},
    VOLUME = {52},
 PUBLISHER = {Springer-Verlag, New York},
      YEAR = {1977},
       DOI = {10.1007/978-1-4757-3849-0},
}

@book {Lan02,
    AUTHOR = {Lang, Serge},
     TITLE = {Algebra},
    SERIES = {Graduate Texts in Mathematics},
    VOLUME = {211},
   EDITION = {Revised third},
 PUBLISHER = {Springer-Verlag, New York},
      YEAR = {2002},
       DOI = {10.1007/978-1-4613-0041-0},
}

@book {Sha13,
    AUTHOR = {Shafarevich, Igor R.},
     TITLE = {Basic algebraic geometry. 1},
   EDITION = {Third},
 PUBLISHER = {Springer, Heidelberg},
      YEAR = {2013},
       DOI = {10.1007/978-3-642-37956-7},
}

@article {AL17,
    AUTHOR = {Alonso, M. Emilia and Lombardi, Henri},
     TITLE = {Local {B}{\'e}zout theorem for {H}enselian rings},
   JOURNAL = {Collect. Math.},
    VOLUME = {68},
    NUMBER = {3},
      YEAR = {2017},
     PAGES = {419--432},
       DOI = {10.1007/s13348-016-0184-0},
}

@article {ES96,
    AUTHOR = {Eisenbud, David and Sturmfels, Bernd},
     TITLE = {Binomial ideals},
   JOURNAL = {Duke Math. J.},
    VOLUME = {84},
    NUMBER = {1},
      YEAR = {1996},
     PAGES = {1--45},
       DOI = {10.1215/S0012-7094-96-08401-X},
}

@book {CdS01,
    AUTHOR = {Cannas da Silva, Ana},
     TITLE = {Lectures on symplectic geometry},
    SERIES = {Lecture Notes in Mathematics},
    VOLUME = {1764},
 PUBLISHER = {Springer-Verlag, Berlin},
      YEAR = {2001},
       DOI = {10.1007/978-3-540-45330-7},
}

@book {Coh95,
    AUTHOR = {Cohn, P. M.},
     TITLE = {Skew fields. {T}heory of general division rings},
    SERIES = {Encyclopedia of Mathematics and its Applications},
    VOLUME = {57},
 PUBLISHER = {Cambridge University Press, Cambridge},
      YEAR = {1995},
       DOI = {10.1017/CBO9781139087193},
}

@article {Les25,
    AUTHOR = {Lesnevich, Nathan R. T.},
     TITLE = {Splines on {C}ayley graphs of the symmetric group},
   JOURNAL = {Forum Math. Sigma},
    VOLUME = {13},
      YEAR = {2025},
     PAGES = {Paper No. e96},
       DOI = {10.1017/fms.2025.10037},
}

@book {Lam01,
    AUTHOR = {Lam, T. Y.},
     TITLE = {A first course in noncommutative rings},
    SERIES = {Graduate Texts in Mathematics},
    VOLUME = {131},
   EDITION = {Second},
 PUBLISHER = {Springer-Verlag, New York},
      YEAR = {2001},
       DOI = {10.1007/978-1-4419-8616-0},
}

@incollection {Wad02,
    AUTHOR = {Wadsworth, A. R.},
     TITLE = {Valuation theory on finite dimensional division algebras},
 BOOKTITLE = {Valuation theory and its applications, {V}ol. {I}},
    SERIES = {Fields Institute Communications},
    VOLUME = {32},
     PAGES = {385--449},
 PUBLISHER = {Amer. Math. Soc., Providence, RI},
      YEAR = {2002},
       URL = {https://mathweb.ucsd.edu/~wadswrth/survey/survey.pdf},
}

@misc {SchubertCounting,
    AUTHOR = {{rhodges-math}},
     TITLE = {{Lean} formalization and computational examples for ``{The Weight of Three Flags}''},
      YEAR = {n.d.},
HOWPUBLISHED = {GitHub repository},
       URL = {https://github.com/rhodges-math/schubert-counting},
}

@inproceedings {deMouraUllrich2021,
    AUTHOR = {de Moura, Leonardo and Ullrich, Sebastian},
     TITLE = {The {Lean} 4 theorem prover and programming language},
 BOOKTITLE = {Automated Deduction---{CADE} 28},
 PUBLISHER = {Springer},
      YEAR = {2021},
     PAGES = {625--635},
       DOI = {10.1007/978-3-030-79876-5_37},
}

@inproceedings {mathlib2020,
    AUTHOR = {{The mathlib Community}},
     TITLE = {The {Lean} mathematical library},
 BOOKTITLE = {Proceedings of the 9th {ACM} {SIGPLAN} International Conference on Certified Programs and Proofs},
 PUBLISHER = {ACM},
      YEAR = {2020},
       DOI = {10.1145/3372885.3373824},
}

@article {KTW04,
    AUTHOR = {Knutson, Allen and Tao, Terence and Woodward, Christopher},
     TITLE = {The honeycomb model of {${\rm GL}_n(\Bbb C)$} tensor products.
              {II}. {P}uzzles determine facets of the
              {L}ittlewood-{R}ichardson cone},
   JOURNAL = {J. Amer. Math. Soc.},
  FJOURNAL = {Journal of the American Mathematical Society},
    VOLUME = {17},
      YEAR = {2004},
    NUMBER = {1},
     PAGES = {19--48},
      ISSN = {0894-0347,1088-6834},
   MRCLASS = {14N15 (05E10 15A69 52B12)},
  MRNUMBER = {2015329},
MRREVIEWER = {Anders\ Skovsted\ Buch},
       DOI = {10.1090/S0894-0347-03-00441-7},
       URL = {https://doi.org/10.1090/S0894-0347-03-00441-7},
}

@article {PuS09,
    AUTHOR = {Purbhoo, Kevin and Sottile, Frank},
     TITLE = {A {L}ittlewood-{R}ichardson rule for {G}rassmannian
              permutations},
   JOURNAL = {Proc. Amer. Math. Soc.},
  FJOURNAL = {Proceedings of the American Mathematical Society},
    VOLUME = {137},
      YEAR = {2009},
    NUMBER = {6},
     PAGES = {1875--1882},
      ISSN = {0002-9939,1088-6826},
   MRCLASS = {14N15 (05E10 14M15)},
  MRNUMBER = {2480266},
MRREVIEWER = {David\ E.\ Anderson},
       DOI = {10.1090/S0002-9939-09-09637-3},
       URL = {https://doi.org/10.1090/S0002-9939-09-09637-3},
}

@article {R12,
    AUTHOR = {Richmond, Edward},
     TITLE = {A multiplicative formula for structure constants in the
              cohomology of flag varieties},
   JOURNAL = {Michigan Math. J.},
  FJOURNAL = {Michigan Mathematical Journal},
    VOLUME = {61},
      YEAR = {2012},
    NUMBER = {1},
     PAGES = {3--17},
      ISSN = {0026-2285,1945-2365},
   MRCLASS = {14N15 (14C17 14F25 14M15)},
  MRNUMBER = {2903999},
MRREVIEWER = {Christian\ Ohn},
       DOI = {10.1307/mmj/1331222845},
       URL = {https://doi.org/10.1307/mmj/1331222845},
}

@article {HP26,
    AUTHOR = {Huang, Daoji and Pylyavskyy, Pavlo},
     TITLE = {R{SK} insertion and {K}nuth moves for {S}chubert polynomials},
   JOURNAL = {Israel J. Math.},
  FJOURNAL = {Israel Journal of Mathematics},
    VOLUME = {273},
      YEAR = {2026},
    NUMBER = {1},
     PAGES = {319--373},
      ISSN = {0021-2172,1565-8511},
   MRCLASS = {14M15 (05E05)},
  MRNUMBER = {5014072},
       DOI = {10.1007/s11856-025-2833-z},
       URL = {https://doi.org/10.1007/s11856-025-2833-z},
}

@article {K01,
    AUTHOR = {Kogan, Mikhail},
     TITLE = {R{C}-graphs and a generalized {L}ittlewood-{R}ichardson rule},
   JOURNAL = {Internat. Math. Res. Notices},
  FJOURNAL = {International Mathematics Research Notices},
      YEAR = {2001},
    NUMBER = {15},
     PAGES = {765--782},
      ISSN = {1073-7928,1687-0247},
   MRCLASS = {05E10 (05E05)},
  MRNUMBER = {1849481},
MRREVIEWER = {Markus\ E.\ Fulmek},
       DOI = {10.1155/S1073792801000393},
       URL = {https://doi.org/10.1155/S1073792801000393},
}

@article {W13,
    AUTHOR = {Wyser, Benjamin J.},
     TITLE = {Schubert calculus of {R}ichardson varieties stable under
              spherical {L}evi subgroups},
   JOURNAL = {J. Algebraic Combin.},
  FJOURNAL = {Journal of Algebraic Combinatorics. An International Journal},
    VOLUME = {38},
      YEAR = {2013},
    NUMBER = {4},
     PAGES = {829--850},
      ISSN = {0925-9899,1572-9192},
   MRCLASS = {14M15 (14M17 14N15)},
  MRNUMBER = {3119360},
MRREVIEWER = {Harry\ Tamvakis},
       DOI = {10.1007/s10801-013-0427-z},
       URL = {https://doi.org/10.1007/s10801-013-0427-z},
}

@article {PW24,
    AUTHOR = {Pechenik, Oliver and Weigandt, Anna},
     TITLE = {An inverse {G}rassmannian {L}ittlewood-{R}ichardson rule and
              extensions},
   JOURNAL = {Forum Math. Sigma},
  FJOURNAL = {Forum of Mathematics. Sigma},
    VOLUME = {12},
      YEAR = {2024},
     PAGES = {Paper No. e114, 24},
      ISSN = {2050-5094},
   MRCLASS = {14N15 (05E05 05E14 14M15)},
  MRNUMBER = {4833666},
       DOI = {10.1017/fms.2024.65},
       URL = {https://doi.org/10.1017/fms.2024.65},
}

@article {KM05,
    AUTHOR = {Knutson, Allen and Miller, Ezra},
     TITLE = {Gr\"{o}bner geometry of {S}chubert polynomials},
   JOURNAL = {Ann. of Math. (2)},
  FJOURNAL = {Annals of Mathematics. Second Series},
    VOLUME = {161},
      YEAR = {2005},
    NUMBER = {3},
     PAGES = {1245--1318},
      ISSN = {0003-486X,1939-8980},
   MRCLASS = {05E15 (13C40 13F55 13P10 14M15 14N15)},
  MRNUMBER = {2180402},
MRREVIEWER = {Harry\ Tamvakis},
       DOI = {10.4007/annals.2005.161.1245},
       URL = {https://doi.org/10.4007/annals.2005.161.1245},
}

@article {KMS06,
    AUTHOR = {Knutson, Allen and Miller, Ezra and Shimozono, Mark},
     TITLE = {Four positive formulae for type {$A$} quiver polynomials},
   JOURNAL = {Invent. Math.},
  FJOURNAL = {Inventiones Mathematicae},
    VOLUME = {166},
      YEAR = {2006},
    NUMBER = {2},
     PAGES = {229--325},
      ISSN = {0020-9910,1432-1297},
   MRCLASS = {14M15 (05E15)},
  MRNUMBER = {2249801},
MRREVIEWER = {Harry\ Tamvakis},
       DOI = {10.1007/s00222-006-0505-0},
       URL = {https://doi.org/10.1007/s00222-006-0505-0},
}

@article {BF99,
    AUTHOR = {Buch, Anders Skovsted and Fulton, William},
     TITLE = {Chern class formulas for quiver varieties},
   JOURNAL = {Invent. Math.},
  FJOURNAL = {Inventiones Mathematicae},
    VOLUME = {135},
      YEAR = {1999},
    NUMBER = {3},
     PAGES = {665--687},
      ISSN = {0020-9910,1432-1297},
   MRCLASS = {14N15 (05E10 14C17 14M15)},
  MRNUMBER = {1669280},
MRREVIEWER = {Gary\ P.\ Kennedy},
       DOI = {10.1007/s002220050297},
       URL = {https://doi.org/10.1007/s002220050297},
}

@article {BSY05,
    AUTHOR = {Buch, Anders Skovsted and Sottile, Frank and Yong, Alexander},
     TITLE = {Quiver coefficients are {S}chubert structure constants},
   JOURNAL = {Math. Res. Lett.},
  FJOURNAL = {Mathematical Research Letters},
    VOLUME = {12},
      YEAR = {2005},
    NUMBER = {4},
     PAGES = {567--574},
      ISSN = {1073-2780},
   MRCLASS = {14M15 (14C35)},
  MRNUMBER = {2155232},
MRREVIEWER = {\c{S}erban\ B\u{a}rc\u{a}nescu},
       DOI = {10.4310/MRL.2005.v12.n4.a10},
       URL = {https://doi.org/10.4310/MRL.2005.v12.n4.a10},
}

@article {BKTY04,
    AUTHOR = {Buch, Anders S. and Kresch, Andrew and Tamvakis, Harry and
              Yong, Alexander},
     TITLE = {Schubert polynomials and quiver formulas},
   JOURNAL = {Duke Math. J.},
  FJOURNAL = {Duke Mathematical Journal},
    VOLUME = {122},
      YEAR = {2004},
    NUMBER = {1},
     PAGES = {125--143},
      ISSN = {0012-7094,1547-7398},
   MRCLASS = {05E15 (14M15 14N15)},
  MRNUMBER = {2046809},
MRREVIEWER = {Sara\ C.\ Billey},
       DOI = {10.1215/S0012-7094-04-12214-6},
       URL = {https://doi.org/10.1215/S0012-7094-04-12214-6},
}

@article {D05,
    AUTHOR = {Duan, Haibao},
     TITLE = {Multiplicative rule of {S}chubert classes},
   JOURNAL = {Invent. Math.},
  FJOURNAL = {Inventiones Mathematicae},
    VOLUME = {159},
      YEAR = {2005},
    NUMBER = {2},
     PAGES = {407--436},
      ISSN = {0020-9910,1432-1297},
   MRCLASS = {14N15 (14M15)},
  MRNUMBER = {2116279},
MRREVIEWER = {E.\ Aky\i ld\i z},
       DOI = {10.1007/s00222-004-0394-z},
       URL = {https://doi.org/10.1007/s00222-004-0394-z},
}

@article {BR15,
    AUTHOR = {Berenstein, Arkady and Richmond, Edward},
     TITLE = {Littlewood-{R}ichardson coefficients for reflection groups},
   JOURNAL = {Adv. Math.},
  FJOURNAL = {Advances in Mathematics},
    VOLUME = {284},
      YEAR = {2015},
     PAGES = {54--111},
      ISSN = {0001-8708,1090-2082},
   MRCLASS = {20G05 (14M15 20F55 20G44)},
  MRNUMBER = {3391071},
MRREVIEWER = {Emmanuel\ Tsukerman},
       DOI = {10.1016/j.aim.2015.07.017},
       URL = {https://doi.org/10.1016/j.aim.2015.07.017},
}

@article {S80,
    AUTHOR = {Schwartz, J. T.},
     TITLE = {Fast probabilistic algorithms for verification of polynomial
              identities},
   JOURNAL = {J. Assoc. Comput. Mach.},
  FJOURNAL = {Journal of the Association for Computing Machinery},
    VOLUME = {27},
      YEAR = {1980},
    NUMBER = {4},
     PAGES = {701--717},
      ISSN = {0004-5411,1557-735X},
   MRCLASS = {68C20 (03B35 12-04)},
  MRNUMBER = {594695},
       DOI = {10.1145/322217.322225},
       URL = {https://doi.org/10.1145/322217.322225},
}

@incollection {Z79,
    AUTHOR = {Zippel, Richard},
     TITLE = {Probabilistic algorithms for sparse polynomials},
 BOOKTITLE = {Symbolic and algebraic computation ({EUROSAM} '79, {I}nternat.
              {S}ympos., {M}arseille, 1979)},
    SERIES = {Lecture Notes in Comput. Sci.},
    VOLUME = {72},
     PAGES = {216--226},
 PUBLISHER = {Springer, Berlin-New York},
      YEAR = {1979},
      ISBN = {3-540-09519-5},
   MRCLASS = {68C20},
  MRNUMBER = {575692},
}
\endgroup

\end{document}